\ifdefined\AOSVersion
\else
  \documentclass[aos,preprint]{imsart}
  \def\AOSVersion{0}
\fi
\usepackage{fix-cm}
\RequirePackage{amsthm,amsmath,amsfonts,amssymb}
\RequirePackage[numbers]{natbib}
\usepackage{dsfont}
\usepackage[T1]{fontenc}
\usepackage{newtxtext}
\usepackage{textcomp}
\usepackage{bigints}
\usepackage{aliascnt}
\usepackage{algorithm}
\usepackage{algpseudocode}
\usepackage{caption}
\ifnum\AOSVersion>0\relax
  \makeatletter
  \@load@xr@or@xr@hyperfalse
  \makeatother

  \usepackage{xr-hyper}
\fi
\usepackage{hyperref}
\usepackage{cleveref}
\ifcase\AOSVersion\relax
\or
\or
\fi
\usepackage{graphicx}
\usepackage{placeins}
\usepackage{booktabs}
\usepackage{multirow}
\usepackage{array}
\usepackage{etoc}
\usepackage{refcount}
\Crefname{assumption}{Assumption}{Assumptions}
\Crefname{proposition}{Proposition}{Propositions}
\usepackage{xcolor}
\definecolor{darkgreen}{RGB}{20,80,0}
\usepackage{amssymb}

\allowdisplaybreaks

\startlocaldefs
\theoremstyle{plain}
\newtheorem{theorem}{Theorem}[section] 
\newaliascnt{lemma}{theorem}
\newtheorem{lemma}[lemma]{Lemma} 
\aliascntresetthe{lemma}
\newaliascnt{corollary}{theorem}
\newtheorem{corollary}[corollary]{Corollary}
\aliascntresetthe{corollary}
\crefname{corollary}{Corollary}{Corollaries}
\Crefname{corollary}{Corollary}{Corollaries}
\newaliascnt{proposition}{theorem}
\newtheorem{proposition}[proposition]{Proposition}
\aliascntresetthe{proposition}
\Crefname{proposition}{Proposition}{Propositions}
\crefname{proposition}{proposition}{propositions}
\theoremstyle{definition}
\newtheorem{definition}{Definition}
\newtheorem{assumption}{Assumption}
\newtheorem{remark}{Remark}[section]

\endlocaldefs

\begin{document}
\etocdepthtag.toc{main}
\ifnum\AOSVersion=2\relax
\else
\begin{frontmatter}
\title{High-dimensional Skew-Symmetric Laplace Approximations: sharper error bounds and a hyperbolic refinement}
\runtitle{High-dimensional Skew-Symmetric LA}

\begin{aug}
\author[A]{\fnms{Alberto}~\snm{Peiretti}\ead[label=e1]{alberto.peiretti@essec.edu}}
\author[A]{\fnms{Miko{\l}aj J.}~\snm{Kasprzak}\ead[label=e2]{mikolaj.kasprzak@essec.edu}}
\address[A]{Department of Information Systems, Data Analytics and Operations, \\ ESSEC Business School\printead[presep={,\\ }]{e1,e2}}

\end{aug}

\begin{abstract}
The Laplace approximation is widely used when exact posterior inference is analytically intractable, but its Gaussian symmetry can limit its accuracy for asymmetric distributions. We sharpen the theoretical guarantees for a Skew-symmetric Laplace approximation by improving the dimensional dependence of its error bounds, introducing an effective dimension formulation, and explicitly tracking model-dependent quantities. We then propose the Skew-cosh Laplace approximation, which uses a hyperbolic correction to better capture regions of pronounced asymmetry and further improves approximation accuracy without requiring third-order tensor contractions during evaluation or sampling. Third-order tensors are used only during sampler construction to represent cubic envelope terms, rather than third derivatives of the log-posterior. We also establish Bernstein-von Mises type results for both approximations under model misspecification. A Bayesian linear inverse problem illustrates the role of effective dimension, while a challenging logistic regression study demonstrates the finite-sample advantages of the Skew-cosh Laplace approximation.

\end{abstract}



\end{frontmatter}

\section{Introduction}
\subsection{Motivation}
Bayesian inference is commonly used in modern statistical practice to perform point estimation and quantify uncertainty of unknown quantities. At the core of the Bayesian framework is the task of characterizing the posterior distribution of the parameters of interest \cite{gelman1995bayesian,robert2007bayesian}. However, achieving a precise analytical characterization of the posterior is challenging or impossible in most models, except for conjugate ones. Relying solely on conjugate families, despite their analytical tractability, significantly restricts the space of possible models, thus potentially compromising the flexibility and fidelity of the statistical analysis. To accommodate more realistic scenarios, practitioners routinely turn to non-conjugate specifications. However, this frequently renders the resulting posterior distribution analytically intractable, a challenge further exacerbated by the growing prevalence of high-dimensional settings. To address this issue, two broad families of solutions have been developed in the literature: exact inference via Markov Chain Monte Carlo, which generates samples from the true posterior \cite{robert2004monte,brooks2011handbook}; and deterministic approximations that reduce the computational cost of evaluating functionals of interest \cite{minka2001expectation,bishop2006pattern,blei2017variational}. 

A deterministic method that has long attracted attention is the Laplace approximation (\cite{tierney1986accurate,mackay1992practical,rossell2021approximate} and \cite[Chapter 4.4]{bishop2006pattern}). The Laplace approximation owes its popularity to its remarkable analytical tractability and conceptual simplicity. This technique is based on a second-order Taylor expansion of the log-posterior distribution around the Maximum A Posteriori (MAP). In recent years, the Laplace approximation has experienced renewed interest in the deep learning literature. For example, it is widely adopted as an approximate inference tool for neural networks \cite{daxberger2021laplace} and as a mechanism to refine and regularize weights in the last-layer regime \cite{kristiadi2020being}. Nevertheless, a major drawback of this approximation is the symmetry inherited from its Gaussian base distribution. This rigid symmetry can increase the approximation error, since finite-sample posterior distributions in realistic settings are often highly skewed. 

To address this limitation, \cite{pozza2026skew} has introduced a skew-symmetric extension of the Laplace approximation. The authors propose an efficient and optimal algorithm for incorporating skewness into the Laplace approximation that is able to capture the asymmetry introduced by the third-order expansion of the log-posterior. Furthermore, they provide an error bound for the discrepancy between this deterministic approximation and the true posterior. Their bound is of order $\frac{d^3}{n}$, up to model-dependent terms and logarithmic terms, where $d$ denotes the dimension and $n$ denotes the sample size. The discrepancies they control include the total variation distance, Kullback--Leibler (KL) divergence, reverse Kullback--Leibler divergence, and $\alpha$-Rényi divergence for $\alpha \in (0,1)$. 

\subsection{Our contribution}
We establish effective-dimension error bounds for the accuracy of the Skew-symmetric Laplace approximation, improving both the dimensional dependence and the convergence rates of existing guarantees. In particular, we sharpen the total variation bound of \cite{pozza2026skew} to order $\frac{p^2}{n}$, up to model-dependent terms, where $p\leq d$ is an effective dimension defined in \cite{katsevich2025unified}. 
Our bounds for the KL divergence and $\alpha$-R{\'e}nyi divergence scale, up to model-dependent terms, as $\frac{p^4}{n^2}$, yielding an $n^{-2}$ rate under fixed dimension and uniformly bounded model-dependent quantities. This improves on the $n^{-1}$ bounds of \cite{pozza2026skew}, all of which additionally include logarithmic factors. For the reverse--KL divergence we obtain a bound of order $\min\{\frac{d^2}{n},\frac{d^5}{n^2}\}$, up to model-dependent and poly-logarithmic terms. We make the bounds more precise and explicit by tracking the dependence of model-dependent terms on the dimension. We illustrate, through an example, how these terms may affect the order of the bound and therefore cannot be ignored. Another contribution is the control of both the 1- and 2-Wasserstein distances, a result that, to the best of our knowledge, is missing from the literature on (skewed) Laplace approximations. These optimal transport metrics are attracting significant attention in machine learning, generative modeling, gradient flows, and diffusion models \cite{peyre2019computational}. For both distances, we obtain a bound of order $\frac{p^2}{n}$, up to model-dependent terms, in the rescaled coordinates and weighted metric used in our results.

The second main contribution of our work is a novel refinement of the skew-symmetric approximation that introduces a hyperbolic-cosine perturbation inside an ellipsoid centered at the MAP. Such a modification yields a further improvement in the dimension dependence of the upper error bound, bringing its order down to $\frac{d^{3/2}}{n}$ for the TV distance, up to model-dependent terms and poly-logarithmic factors. As we show, it also improves the leading dimension dependence of the bounds in the 1- and 2-Wasserstein distances and the KL, reverse-KL and $\alpha$-Rényi divergences. The perturbation is computed from pointwise evaluations of the log-posterior, without requiring higher-order derivatives. We describe an acceptance-rejection sampling method for the refined approximation, based on piecewise envelopes. However, we note that generating i.i.d. samples may still become computationally prohibitive for
unfavorable target geometries.
Furthermore, we obtain Bernstein-von Mises type theorems for both approximations, under model misspecification and with explicit dimension dependence.

At the heart of our analysis is the use of functional inequalities, such as the log-Sobolev inequality (LSI), transportation-information, Poincaré and Pinsker's inequalities, and the hypercontractivity property of the Ornstein--Uhlenbeck semigroup. It is precisely these tools that have made us obtain the sharpest bounds available in the literature so far.
To illustrate our results, we obtain a bound on the error of the Skew-symmetric Laplace approximation for Bayesian linear inverse problems which is sharper than both the bound implied by the theory of \cite{pozza2026skew} and the existing Gaussian Laplace bounds.

\subsection{Related work}
\subsubsection{Laplace approximation}
The Laplace approximation was adapted to modern Bayesian inference in a line of work that includes \cite{lidley1980approximate,tierney1986accurate}. In recent years, the study of its finite-sample accuracy has attracted significant attention (e.g., \cite{huggins2018practical,dehaene2019deterministic,schillings2019convergence,helin2022non,fischer2022normal}). Among the available results, the sharpest non-asymptotic bounds have been obtained by \cite{spokoiny2023dimension,katsevich2025improved,kasprzak2025good,katsevich2025unified}, although through distinct methodological approaches and structural assumptions. In particular, \cite{spokoiny2023dimension} considers a specific Gaussian prior and log-concave likelihood leading to a strongly log-concave posterior, for which the Laplace approximation achieves an error of order $\frac{p_c(d)^{3/2}}{n^{1/2}}$. Here $p_c(d)$ stands for an effective dimension, defined differently from the definition we will adopt in the present paper, which follows \cite{katsevich2025unified}. \cite{katsevich2025improved} derives a deterministic bound on the total variation error of the Laplace approximation, with leading term of order $\frac{d}{n^{1/2}}$ up to a model-dependent term, and uses it to establish improved dimension dependence in the Bernstein–von Mises theorem. Complementing this analysis, \cite{kasprzak2025good} develops explicit, computable finite-sample bounds that also control errors in posterior means and covariances, which total variation bounds alone do not generally control. Specifically, \cite{kasprzak2025good} considers total variation, 1-Wasserstein distance, and an integral probability metric that controls covariance discrepancies. What makes their contribution particularly attractive from a practical perspective is its data-driven nature, which does not require knowledge of the true parameter. From a theoretical standpoint, this flexible architecture is made rigorous by assuming local log-concavity of the posterior distribution. This structural property allows the authors to use the LSI, which is the key functional tool underlying their sharp $\frac{d}{n^{1/2}}$ error scaling. This result was further improved in \cite[Theorem 2.5]{katsevich2025unified}, by using an effective dimension approach, as we discuss in \Cref{sec: idea of proof}. The same work provides an application to a general Bayesian linear inverse problem, giving a theoretical analysis of its approximation error. 
\subsubsection{Skewed Laplace approximations}\label{sec:skewed laplace approximations}

Following these works, a new line of research has focused on developing a skewed version of a Gaussian approximation. These approximations are constructed either by perturbing \cite{durante2024skewed,pozza2026skew,katsevich2023laplace} or through a push-forward construction that approximates the posterior by transporting a Gaussian distribution through a polynomial map \cite{katsevich2026high}. Specifically, \cite{durante2024skewed} studies a Bernstein-von Mises theorem for a Skew-symmetric Laplace approximation under model misspecification. In their framework, skewness is introduced by multiplying the Gaussian distribution by a skewing factor, $F(\alpha_n(\cdot))$, where $F(\cdot)$ is any univariate cumulative distribution function satisfying $F(-x) = 1- F(x)$, and $\alpha_n(\cdot)$ is a scalar-valued odd polynomial constructed from the third derivative of the log-likelihood evaluated at the pseudo-true parameter. This Gaussian distribution is centered at a data-dependent point near the pseudo-true 
parameter, $\theta^*$, with a covariance matrix given by the inverse of a corrected version of the observed Fisher information matrix evaluated at $\theta^*$. By replacing the pseudo-true parameter with the MAP estimator $\widetilde{\theta}$, the authors obtain a Skew-symmetric Laplace approximation with a convergence rate of order $\frac{d^3}{n}$. Nevertheless, this approximation can be difficult to handle in practice, as computing the third-order tensor obtained from the third derivative of the log-likelihood to generate skewed samples is computationally demanding in high dimensions. 

To overcome this problem, \cite{pozza2026skew} introduces a different skewing factor, denoted $w^*(\cdot)$, proving that it is optimal among those satisfying the skew-symmetry property. Moreover, this skewing factor no longer relies on a third-order tensor, but is instead given by the posterior density divided by the sum of the density evaluated at a point and at its reflection around the MAP. Specifically, this factor can be computed in closed form because the normalizing constant of the posterior cancels out. In addition, this procedure can be applied to any symmetric approximation, regardless of the method used to obtain it. Since the skewness is introduced after the initial distribution is specified, this technique can be readily extended to other frameworks, such as Gaussian Variational Inference and Gaussian Expectation Propagation.

Another skewed Laplace approximation is proposed by \cite{katsevich2023laplace}. It is constructed by matching the third-order terms in Taylor expansions of the approximation and the posterior, in such a way that the contribution to the error arises only from the fourth-order term. In this framework, the skewed Laplace approximation is defined as $\phi_s = (1+S)\phi$, where $\phi$ is the Laplace approximation and $S$ is the term involving the negative third derivative of the log-posterior. This correction yields an approximation error of order  $\frac{d^2}{n}$, up to model-dependent terms. This represents a significant improvement in dimensional dependence relative to \cite{pozza2026skew}, and still admits closed-form expressions for all moments. However, a major drawback is that the resulting approximation is a signed measure, which introduces difficulties in sampling from it or construct confidence intervals. In addition, it shares the same computational bottleneck as \cite{durante2024skewed} since it still involves a contraction of the third derivative tensor of the log-posterior.

To circumvent the signed-measure issue while maintaining high-order accuracy, \cite{katsevich2026high} introduces a new higher-order skewed approximation based on an iterative change of variables and a push-forward construction. Rather than correcting the target density additively, the authors approximate the posterior by transporting a Gaussian reference measure through an explicit polynomial map, $x_L, \, L\ge 1$. In particular, if $Z$ is distributed as $\mathcal N(0, n^{-1} I_{d \times d})$, then the approximate sample is given by $x_L(Z)$, a vector-valued polynomial in Z. More specifically, $x_L$ is constructed as a composition of a linear map Q and polynomial corrections $T_0, \ldots, T_{L-1}$ that progressively remove the non-quadratic terms in the Taylor expansion of the log-posterior. This procedure yields an approximation that is a proper distribution, with error in total variation of order $\frac{d^{L+1}}{n^L}$, up to model-dependent terms. Constructing the polynomial map \(x_L\) uses derivatives of the log-posterior up to order \(2L+1\), evaluated at the posterior mode \cite[Theorem 8.3, Remark 8.5]{katsevich2026high}. Each Gaussian draw is then transformed by this map. For \(L=2\), the construction uses derivatives through fifth order. A direct contraction with a dense fifth-order tensor costs \(O(d^5)\). 
This may become computationally demanding in very high-dimensional settings, while obtaining a sharper rate requires increasing L, thereby adding to the overall computational cost.

\subsubsection{Our focus}
In the present work, we take as our starting point the skew-symmetric approach proposed by \cite{pozza2026skew}, due to its tractability and computational practicality. Indeed, while methods such as \cite{katsevich2023laplace} and \cite{katsevich2026high} offer stronger theoretical convergence rates, they either fail to define a valid probability density or require expensive higher-order derivatives. In contrast, the approach in \cite{pozza2026skew} circumvents the use of third-order tensors entirely and the resulting approximation can be sampled from efficiently. The evaluation of contractions involving third or fifth-order derivative tensors of the log-posterior is also avoided by our novel approximation, presented in \Cref{sec:skew-cos}, which refines the approach of \cite{pozza2026skew} while achieving faster-decaying error bounds.

\subsection{Structure of the Paper}
In \Cref{sec:notation} we present our setup and notation. \Cref{sec:skewed_laplace} provides novel, sharper error bounds for the approximation introduced in \cite{pozza2026skew}. In \Cref{sec:skew-cos} we present our new approximation, establish its error bounds, and discuss how it can be sampled from it. In \Cref{sec:bvm} we provide a skewed Bernstein-von Mises theorem under model misspecification, constructed using the skewing factor of \cite{pozza2026skew}. In \Cref{sec: sim} we study the performance of the skewed approximations discussed in \Cref{sec:skewed_laplace,sec:skew-cos} with two different examples, including a simulation study. In \Cref{sec: concl} we present our conclusions and discuss possible directions for future research. In Appendix \ref{app: add not} we make a brief summary on the distances, divergences and inequality that we use, the proofs of the results from \Cref{sec:skewed_laplace,sec:skew-cos,sec:bvm} are in Appendices \ref{app: skewed_laplace} to \ref{app: Bvm}. In Appendix \ref{app: tec bip} we present technical derivations and proofs necessary for \Cref{sec: bip}. In Appendix \ref{app: logi reg} we discuss an adaptation of the sampler that we propose with an additional simulation, and in Appendix \ref{app: tec lemm} we state and prove useful lemmas needed in our central proofs.

\section{Setup and notation}\label{sec:notation}
Our setup and assumptions are similar to those of \cite{pozza2026skew}. Let $\pi_n$ be the generalized posterior density:
\begin{equation*}
    \pi_n(\theta) :=\frac{e^{\ell_n(\theta)}\pi(\theta)}{z_n},
\end{equation*}
where $\pi:\mathbb{R}^d\rightarrow\mathbb{R}$ is a Lebesgue probability density function, which we call the prior density and we denote the associated probability measure by $\Pi$, $\ell_n:\mathbb{R}^d\rightarrow\mathbb{R}$ is the generalized log-likelihood and $z_n \in \mathbb{R}_+$ is the normalizing constant. We denote by $L_n(\theta):=\log (\pi_n(\theta))$
the generalized log-posterior. 
\subsection{Maximum A Posteriori and Empirical Fisher Information} \label{MAP}
We denote the Maximum A Posteriori (MAP) by
$\widetilde{\theta}=\arg\max_{\theta \subseteq \Theta} L_n(\theta)$,
where $\Theta \subseteq \mathbb{R}^d$ is a general parameter space.
In addition, we let 
$\mathbb{D}_G^{2}=-L_n''(\widetilde{\theta})$
be the empirical Fisher information matrix evaluated at the MAP. 

\subsection{Symmetrized version of the posterior}
    Given a generalized posterior density $\pi_n$, we define its symmetrized version about the MAP by $\overline{\pi}_n(\theta) := \frac{\pi_n(\theta)+\pi_n(2\widetilde \theta-\theta)}{2}.$
The symmetrization can be modified by replacing $\widetilde \theta$ with any point of symmetry $\hat{\theta} \in \Theta \subseteq \mathbb{R}^d$. However, for simplicity, in the present work we do not consider such modifications.
We will often use the following change of variables, $\widetilde{h}=T_n(\theta):=\sqrt{n}(\theta-\widetilde{\theta})$. The corresponding push-forward symmetrized posterior is then given by
$\overline{\pi}_{0,n}(\widetilde{h}) = \frac{\pi_n\left(\widetilde{\theta}+\frac{\widetilde{h}}{\sqrt{n}}\right)+\pi_n\left(\widetilde{\theta}-\frac{\widetilde{h}}{\sqrt{n}}\right)}{2n^{\frac{d}{2}}},$
denoting the corresponding probability measure by $\overline \Pi_{0,n}$.
Using the reparameterization defined by $\widetilde h$ we define $\pi_{0,n}(\widetilde h):=n^{-d/2}\pi_n\left(\widetilde\theta +\frac{\widetilde h}{\sqrt{n}}\right),$
and we use $\Pi_{0,n}$ to denote the corresponding probability measure.
\noindent
\subsection{Skewing factor and Skew-symmetric Laplace approximation}
\label{sec: notation skew factor}

Following \cite{pozza2026skew}, we define the skewing factor $w^*_{0,n}(\widetilde{h})$ as
\begin{equation*} 
	\begin{aligned}
w^*_{0,n}(\widetilde{h})&:=\frac{\pi_n\left(\widetilde{\theta}+\frac{\widetilde{h}}{\sqrt{n}}\right)}{\pi_n\left(\widetilde{\theta}+\frac{\widetilde{h}}{\sqrt{n}}\right)+\pi_n\left(\widetilde{\theta}-\frac{\widetilde{h}}{\sqrt{n}}\right)}.
\end{aligned}
\end{equation*}
and let $w^*_{0,n}(\widetilde h )=\frac{1}{2}$, if $\pi_n\left(\widetilde{\theta}+\frac{\widetilde{h}}{\sqrt{n}}\right)=\pi_n\left(\widetilde{\theta}-\frac{\widetilde{h}}{\sqrt{n}}\right)=0$ as specified in \cite[Remark 3]{pozza2026skew}.
This factor satisfies $w^*_{0,n}(\widetilde{h}) \in [0,1]$ and $w^*_{0,n}(\widetilde{h})=1-w^*_{0,n}(-\widetilde{h})$. 
We let the Gaussian approximation obtained by the Laplace method be given by $\overline{q}^*_{\widetilde{\theta},n}(\theta)=\phi(\theta,\widetilde{\theta},\mathbb{D}_G^{-2})$,
where $\phi(\theta,\mu,\Sigma) $ denotes the density of a Gaussian random variable with mean $\mu$ and covariance $\Sigma$, evaluated at $\theta$. In addition, we shall often write
\[
\overline{q}^*_{0,n}(\widetilde{h})=n^{-d/2}\overline{q}^*_{\widetilde{\theta},n}\left(\widetilde{\theta}+\frac{\widetilde{h}}{\sqrt{n}}\right)=\phi(\widetilde{h},0,\widetilde\Omega_n),\qquad\text{where}\qquad\widetilde \Omega_n^{-1}=\mathbb{D}_G^{2}/n.
\]
We denote by $\overline Q^*_{0,n}$ the associated probability measure.
The skew-symmetric density perturbation of the Laplace approximation, introduced in \cite{pozza2026skew}, takes the following form:
\[
q^*_{0,n,(1)}(\widetilde{h}):=2\phi(\widetilde{h},0,\widetilde\Omega_n)w^*_{0,n}(\widetilde{h}).
\]
Furthermore, we denote the corresponding probability measure by $Q^*_{0,n,(1)}$.
\subsection{Skew-cosh Laplace approximation}
In this paper, we introduce a second approximation, which we call the Skew-cosh Laplace approximation. We first define a new symmetric approximation: 
\[
\overline{q}^*_{0,n,(2)}(\widetilde{h}):=\frac{\phi(\widetilde{h},0,\widetilde \Omega_n)J(\widetilde h)}{\mathbb{E}_{\mathcal{N}(0,\widetilde \Omega_n)}[J]}.
\]
Here, $\mathbb{E}_{\mathcal N(0,\widetilde \Omega_n)}[[J] = \int \phi(\widetilde{h},0,\widetilde \Omega_n)J(\widetilde h)d\widetilde h$ and $J(\cdot)$ is defined by
\begin{equation} \label{hyperbolic correction}
    J(\widetilde h):=\cosh \left(\frac{L_n\left(\widetilde \theta+ \frac{\widetilde h}{\sqrt{n}}\right)- L_n\left(\widetilde \theta- \frac{\widetilde h}{\sqrt{n}}\right)}{2}\right)\mathds{1}_{\{ \widetilde h\in \widetilde K_{0,n}^\mathbb{D}\}}+\mathds{1}_{\{ \widetilde h \in (\widetilde K_{0,n}^{\mathbb{D}})^c\}},
\end{equation}
where
\begin{align} \label{central ellipsoid}
    \widetilde K_{0,n}^\mathbb{D}=\{\widetilde{h}\in\mathbb{R}^d\,:\,\|\widetilde{h}\|_\mathbb{D}\leq 2M_n\sqrt{d}\}, \, \text{with } M_n:=\sqrt{c_0\log n} , \text{ and } c_0>0,
\end{align}
and $c_0$ is a constant that we keep fixed according to the assumptions of each result.
Finally, we define our new approximating density by
\[
q^*_{0,n,(2)}(\widetilde{h}):= 2\overline{q}^*_{0,n,(2)}(\widetilde{h})w^*_{0,n}(\widetilde{h}),
\]
and we denote the associated probability measure by $Q^*_{0,n,(2)}$.
The resulting function is nonnegative. By truncating the corrective terms to set $\widetilde K_{0,n}^\mathbb{D}$ in \cref{central ellipsoid}, we ensure that, under \Cref{diff log-posterior} below, the resulting approximation, $q^*_{0,n,(2)}(\widetilde{h})$, possesses a finite normalizing constant. Consequently, this construction yields a well-defined probability density function.

\subsection{Effective dimension } \label{effective-dimension}
Let $\mathbb{D}\succ 0$ be a symmetric matrix and let
\[
\alpha(\mathbb{D}) = || \mathbb{D}_G^{-1}\mathbb{D}|| = || \mathbb{D}\mathbb{D}_G^{-1}|| = \sqrt{||\mathbb{D}_G^{-1}\mathbb{D}^2\mathbb{D}_G^{-1}||,}
\]
where $\mathbb{D}_G$ is specified in \Cref{MAP}. Moreover, let $\alpha_1(\mathbb{D}):=\|\mathbb{D}\widetilde\Omega_n^{1/2}\|$. Following \cite{katsevich2025unified}, we let the effective dimension be given by
\[
p(\mathbb{D}) = \frac{\text{Tr}[\mathbb{D}_G^{-1}\mathbb{D}^2\mathbb{D}_G^{-1}]}{||\mathbb{D}_G^{-1}\mathbb{D}^2\mathbb{D}_G^{-1}||} = \frac{\text{Tr}[\mathbb{D}_G^{-2}\mathbb{D}^2]}{||\mathbb{D}_G^{-1}\mathbb{D}||^2} = \text{Tr}\left[\widetilde \Omega_n\left(\frac{\mathbb{D}}{\alpha_1(\mathbb{D})}\right)^2\right].
\]
\begin{remark}
     We recall the observations made in \cite{katsevich2025unified} that $ 1 \le p(\mathbb{D}) \le d$, $p(\mathbb{D}) = p(a\mathbb{D)}$ for any $a>0$. In addition, if $\mathbb{D}=\mathbb{D}_G/\sqrt n$ then $p(\mathbb{D}) = d$. 
\end{remark}

\subsection{Norms, derivatives, eigenvalues and distributions}\label{sec:norms_and_derivatives}
We denote by $\| f\|_{L^p(\tau)} = \left(\int |f|^pd\tau \right)^{1/p}$ the $L^p$ (quasi-)norm for $p>0$ with respect to a generic measure $\tau$.
For a given matrix $\mathbb{D}$, we let $\|\cdot\|_{\mathbb{D}} := \|\mathbb{D}\cdot\|$, where $\| \cdot\|$ denotes the Euclidean or spectral norm, depending on whether the input is a vector or a matrix. Using this norm, we define the following set: $\widetilde K_{n}^\mathbb{D}(\widetilde \theta):=\{\theta \in \Theta:||\sqrt{n}(\theta-\widetilde \theta)||_\mathbb{D}\le 2M_n\sqrt{d}\}.$
For any integer \(k\geq 1\) and \(f\in C^k(\mathbb{R}^d;\mathbb{R})\), we denote by \(f^{(k)}(\theta)\) its \(k\)-th Fréchet derivative, viewed as a symmetric \(k\)-linear form on \((\mathbb{R}^d)^k\), defined by
$$
f^{(k)}(\theta)[u_1,\ldots,u_k]
:=
\sum_{i_1,\ldots,i_k=1}^d
\frac{\partial^k f}
{\partial\theta_{i_1}\cdots\partial\theta_{i_k}}(\theta)
\prod_{\ell=1}^k (u_\ell)_{i_\ell}.
$$
For \(k=1\), we identify \(f^{(1)}\) with the gradient \(f'\) through the Euclidean inner product, while \(f^{(2)}=f''\) is the Hessian. In particular, \(f^{(3)}=f'''\) and \(f^{(4)}=f''''\).

Moreover, let \(u^{\otimes k}\) denote the \(k\)-fold tensor product \(u^{\otimes k}={u\otimes \cdots \otimes u}
\). For simplicity, with a  slight abuse of notation, we write, for a symmetric \(k\)-linear form \(f^{(k)}(\theta)\),
\[
f^{(k)}(\theta)u^{\otimes k}
:=
\left\langle f^{(k)}(\theta),u^{\otimes k}\right\rangle
=
f^{(k)}(\theta)[u,\ldots,u].
\]
Furthermore, for any integer $k\ge 1$, we equip $f^{(k)}(\theta)$ with the $\mathbb D$-weighted operator norm: 
    \begin{equation} \label{tensor norm}
    \begin{aligned}
    &||f^{(k)}(\theta)||^*_{\mathbb{D}} := \sup_{ \|\mathbb D u_\ell\|=1,\ \ell=1,\ldots,k} \left|f^{(k)}(\theta)[u_1,\ldots,u_k]\right|.
    \end{aligned}
    \end{equation}

We let $\lambda_{\min}(H)$ be the smallest eigenvalue of a generic matrix $H \in \mathbb{R}^{d\times d}$ and  $\lambda_{\max}(H)$ its largest eigenvalue. By $\mathcal N(\varepsilon,\Sigma)$ we denote the Gaussian distribution with mean $\varepsilon$ and covariance $\Sigma$.
$I_{d\times d}$ will always denote the $d$-dimensional identity matrix. 

We consider independent, not necessarily identically distributed observations \(X_i\sim P_{0,i}\), with joint distribution \(P_0^n=\bigotimes_{i=1}^n P_{0,i}\). We work with an additive generalized log-likelihood \(\ell_n(\theta)=\sum_{i=1}^n\ell_i(\theta,X_i)\), where \(\ell_i\) denotes the contribution of the \(i\)-th observation and may, for example, be the negative of a loss function. We define the pseudo-true parameter as \(\theta^*\in\arg\max_{\theta\in\Theta}\sum_{i=1}^n \mathbb E_{P_{0,i}}[\ell_i(\theta,X_i)]\).

 Furthermore, $x \vee z$ and $x \wedge z$ correspond to $\max\{x,z\}$ and $\min\{x,z\}$. For two positive sequences $a_n,b_n$ we use $a_n \lesssim b_n$ if there exists an absolute positive constant $C$, such that $a_n \le Cb_n$, while we use $a_n \gtrsim b_n$ when $a_n \ge Cb_n$. In addition, when both $a_n \lesssim b_n$ and $b_n \lesssim a_n$ hold, we write $a_n \asymp b_n$. Lastly, for two matrices $A,B$ we write \(A \precsim B\) if there exists an absolute
constant \(\underline c>0\) such that \(A \preceq \underline cB\) in the Loewner order. The notation $|A|\lesssim B$ means that $|u^TAu|\leq eu^TBu$ for all $u\in\mathbb{R}^p$ and some constant $e>0$.

\section{Skew-symmetric Laplace 
approximation}\label{sec:skewed_laplace}
This section presents sharper upper bounds on the error of the Skew-symmetric Laplace approximation proposed in \cite{pozza2026skew}. We control several divergences, including total variation distance, KL and reverse-KL divergences, $\alpha$-R\'enyi divergence, and the $1$- and $2$-Wasserstein distances, whose definitions are recalled in Appendix~\ref{app: dist}. Below, we collect the assumptions used to establish our bounds. Each of our results in this section uses only the subset of these assumptions explicitly specified in its statement. Throughout this section, we fix a generic positive-definite matrix $\mathbb{D}$.
\begin{assumption} \label{diff log-posterior}
    For $M_n$ as in \cref{central ellipsoid}, with $P_0^n$-probability tending to one, $L_n$ is finite and four times differentiable on an open subset of $\Theta$, containing
    \[
    \left\{\widetilde \theta+\frac{h}{\sqrt{n}}\,:\,h\in\mathbb{R}^d,\,\|\mathbb{D}h\|\leq 2M_n\sqrt{d}\right\}.
    \]
\end{assumption}

\begin{assumption} \label{MAP concentration}
    The MAP estimator $\widetilde \theta$ satisfies $\mathbb{E}_{P_0^n}[||\widetilde \theta - \theta^*||^2_\mathbb{D}] = O(d/n)$.
\end{assumption}

\begin{assumption} \label{bound likelihood}
    There exists a constant $c_1>0$ such that, for $M_n$ as in \cref{central ellipsoid}, we have 
    \[
    \lim_{n\rightarrow+\infty}P_0^n\left(\int_{ \|\theta-\theta^*\|_{\mathbb{D}}>\frac{M_n\sqrt{d}}{\sqrt{n}}} e^{\ell_n(\theta)-\ell_n(\theta^*)}\Pi(d\theta)<{e^{-c_1M_n^2d}}\right)=1.
    \]
\end{assumption}
\begin{remark}
   \Cref{bound likelihood} controls the likelihood ratio integrated with respect to the prior over the tail region. In this formulation, directions with insufficient likelihood separation can be accommodated if the prior assigns sufficiently little mass to the corresponding regions.
   This is particularly relevant in Bayesian inverse problems, where the smoothing operator weakens likelihood separation along high-frequency directions, while the Gaussian prior increasingly penalizes those directions. A uniform likelihood bound of the type of \cite[Assumption 3]{pozza2026skew}, when applied to the same tail region with the same threshold, implies our \Cref{bound likelihood}, while the converse may not hold.  
\end{remark}
\begin{assumption} \label{test functions}
    Assume that for $C_T>0$ and $c_2>0$, independent of $n$ and $d$, and $M_n$ as in \cref{central ellipsoid}, there exists a sequence of tests $(\phi_n)$ such that:
    \begin{align*}
        P_0^n(\phi_n=1)\to0;
        \qquad
        \sup_{\theta\in\Theta}
        \mathbb{E}_{P_0^n}\!\left[
        (1-\phi_n)\mathds{1}_{\left\{\|\theta-\theta^*\|_{\mathbb{D}}>\frac{M_n\sqrt{d}}{\sqrt{n}}\right\}}e^{\ell_n(\theta)-\ell_n(\theta^*)}
        \right]
        \le C_Te^{-c_2M_n^2d}.
    \end{align*}
\end{assumption}
\begin{remark}
 \Cref{bound likelihood} is weaker than \Cref{test functions}. When our analysis requires tail moment bounds, which depend on how far this mass lies from $\theta^*$, we impose \Cref{test functions}.
\end{remark}
\begin{assumption} \label{bound log-post third}
    There exist two positive quantities $L_{\mathbb{D},n}$ and $K_{\mathbb{D},n}$ such that the inequalities $||L_n'''(\theta)||^*_\mathbb{D}/n<L_{\mathbb{D},n}$ and $||L_n''''(\theta)||^*_\mathbb{D}/n<K_{\mathbb{D},n}$ hold uniformly over $\theta \in \widetilde K_{n}^\mathbb{D}(\widetilde \theta)$, with $P_0^n-$probability tending to one, for $M_n$ and $c_0$ as in \cref{central ellipsoid}. 
\end{assumption}
\begin{remark}
    When $\mathbb{D}= \widetilde\Omega^{-1/2}_n$, we replace $L_{\mathbb{D},n}$ and $K_{\mathbb{D},n}$, by the simpler notation $L_{d,n}$ and $K_{d,n}$. Accordingly, the bounds on the operator norms in \Cref{bound log-post third} then become $||L_n'''(\theta)||_{\widetilde\Omega^{-1/2}_n}^*/n<L_{d,n}$ and $||L_n''''(\theta)||_{\widetilde\Omega^{-1/2}_n}^*/n<K_{d,n}$. 
\end{remark}

\begin{assumption} \label{bound log posterior}
    There exist positive constants $s$ and $R$, independent of $n$ and $d$, such that $|\log \pi_{0,n}(\widetilde h)| \le s||\widetilde h||_\mathbb{D}^R \vee1$, for all $ \widetilde h \notin \widetilde K_{0,n}^\mathbb{D}$.
\end{assumption}

\begin{assumption} \label{prior mass condition}
    Let $\epsilon_n^2=d\log n/n$ and $\Delta_i(\theta):=\ell_i(\theta^*,X_i)-\ell_i(\theta,X_i)$. Define
    \[
    B_n(\epsilon_n)
    :=
    \left\{
    \theta:
    \frac{1}{n}\sum_{i=1}^n
    \mathbb{E}_{P_{0,i}}[\Delta_i(\theta)]
    \le \epsilon_n^2,\quad
    \frac{1}{n}\sum_{i=1}^n
    \operatorname{Var}_{P_{0,i}}[\Delta_i(\theta)]
    \le \epsilon_n^2
    \right\}.
    \]
    Then $\Pi(B_n(\epsilon_n))\ge e^{-c_\pi n\epsilon_n^2}$ for some constant $c_\pi>0$ independent of $n$ and $d$.
    \begin{remark}
      \Cref{prior mass condition} requires the prior to assign sufficient aggregate mass to a statistically relevant neighborhood of the pseudo-true parameter. By comparison, \cite[eq. (C.1)]{durante2024skewed} imposes uniform pointwise control on log-prior variation around the pseudo-true parameter. Although our results can also be established under \cite[eq. (C.1)]{durante2024skewed}, the prior-mass formulation is less sensitive to isolated unfavorable directions. 
   
    In particular, \Cref{prior mass condition} is not new in the context of linear Bayesian inverse problems. In the Gaussian white-noise setting considered in \cite{ray2013bayesian}, it takes the form of a small-ball condition, as in \cite[eq. (2.6)]{ray2013bayesian}, which requires the prior to assign sufficient mass to a neighborhood of the true signal in the geometry induced by the smoothing operator.
\end{remark}
\end{assumption}

\begin{assumption} \label{c_0 rev-KL}
    Let $c_0$ as in \cref{central ellipsoid}, $c_1$ be as in \Cref{bound likelihood}, $c_\pi$ as in \Cref{prior mass condition}, and fix $c_3>0$. Assume that 
    \begin{align*}
        c_0 \ge \frac{2(1+c_3+c_\pi)}{c_1}\vee\frac{4}{c_1d}\vee\frac{8\alpha_1(\mathbb{D})^2}{d}.
    \end{align*}
\end{assumption}

\begin{assumption} \label{c_0 rev-KL 2}
   Let $c_0$ as in \cref{central ellipsoid}, $c_\pi$ as in \Cref{prior mass condition}, $c_2$ as in \Cref{test functions}, and fix $c_3>0$ and $R>0$. Assume that 
    \begin{align*}
        c_0 >\frac{2(1+c_3+c_\pi)+(R\vee2)}{c_2}\vee\frac{8}{c_2d}\vee\frac{8\alpha_1(\mathbb{D})^2}{d}.
    \end{align*}
\end{assumption}

\begin{assumption} \label{log-sob pos}
    For the same $M_n$ as in \cref{central ellipsoid}, the same $L_{\mathbb{D},n}$ as in \Cref{bound log-post third} and the same $\alpha_1
    (\mathbb{D})$ as in \Cref{effective-dimension}, assume $\alpha_1(\mathbb{D})^{-2}>\frac{2L_{\mathbb{D},n}M_nd^{1/2}}{n^{1/2}},$
    with $\frac{2L_{\mathbb{D},n}M_nd^{1/2}}{n^{1/2}}=o(1)$.
\end{assumption}
\Cref{diff log-posterior,MAP concentration,bound likelihood,test functions} ensure that the model is sufficiently regular and the posterior concentrates sufficiently rapidly around $\theta^*$. \Cref{bound log-post third} requires that the likelihood and the prior be regular. In particular, these requirements are needed to control Taylor remainder used in the proofs of theorems and propositions in this section and \Cref{sec:skew-cos}. 
\Cref{bound log posterior} imposes an additional regularity condition on the posterior, which is crucial to bound the tails when we consider the KL divergence and the reversed-KL. Furthermore, \Cref{c_0 rev-KL,c_0 rev-KL 2} are necessary in order to make the mass in the tails negligible (see \Cref{gaussian decay mahalonobis,tails control post,Lemma tail moment posterior}). In particular, \Cref{c_0 rev-KL} is used in theorems and propositions that require only tail mass control, whereas \Cref{c_0 rev-KL 2} is used when the proof requires at least one control of a tail moment under the posterior. Finally, \Cref{log-sob pos} presents the requirement on the log-concavity of the posterior distribution inside the convex set $\widetilde K_{n}^\mathbb{D}$, also used in \cite{kasprzak2025good}. This condition is fundamental, since it allows us to show that the posterior locally satisfies the log-Sobolev inequality. \Cref{diff log-posterior,MAP concentration,bound likelihood,test functions,bound log-post third,prior mass condition,c_0 rev-KL,c_0 rev-KL 2,bound log posterior,log-sob pos} allow us to state the following theorem and propositions where all the distances and divergences considered are defined in Appendix~\ref{app: dist}.

\begin{theorem} \label{Bound lap}
    Suppose that \Cref{diff log-posterior,MAP concentration,bound likelihood,bound log-post third,c_0 rev-KL,prior mass condition,log-sob pos} hold.
    Assume also that $\alpha_1(\mathbb{D})\le 1$ and
	define
	\[
	\varepsilon_{\mathbb D,n}:=
	\frac{L_{\mathbb D,n}^2p(\mathbb D)^2}{n}
	+\frac{L_{\mathbb D,n}K_{\mathbb D,n}p(\mathbb D)^3}{n^{3/2}}
	+\frac{K_{\mathbb D,n}p(\mathbb D)^{3/2}}{n}.
	\]
	Then
	\begin{align*}
	    TV[Q^*_{0,n,(1)}, \Pi_{0,n}]
	    = O_{P_0^n}\!\left(
	    \varepsilon_{{\mathbb D,n}}+\frac{1}{n^2}\right).
	\end{align*}
   Suppose further that \Cref{bound log posterior} holds. For the same $R>0$ as in \Cref{bound log posterior}, let 
    \begin{align*}
		A_{\mathbb D,n}:=\|\mathbb D^{-1}\widetilde\Omega_n^{-1/2}\|_{\mathrm{op}}^2p(\mathbb D)
		+p(\mathbb D)^{R/2}+\log 2
		&+\left|\frac d2\log(2\pi)
		+\frac12\log\det\widetilde\Omega_n\right|.
	\end{align*}
    Then
	\[
	\mathcal{D}[Q^*_{0,n,(1)}\,||\, \Pi_{0,n}]
	= O_{P_0^n}\!\left(
	\varepsilon_{\mathbb D,n}^{\,2}+\frac{A_{\mathbb D,n}}{n^2}\right),
	\]
	where $\mathcal D$ is the Kullback--Leibler divergence or the
	$\alpha-$Rényi divergence of any fixed order $\alpha\in(0,1)$.
	In particular, if
	$A_{\mathbb D,n}/n^2= O_{P_0^n}(\varepsilon_{\mathbb D,n}^{\,2})$,
	then the bound reduces to $O_{P_0^n}(\varepsilon_{\mathbb D,n}^{\,2})$.
\end{theorem}

\begin{proposition} \label{Wasserstein skew-sym}
    Suppose that \Cref{diff log-posterior,MAP concentration,test functions,bound log-post third,c_0 rev-KL 2,prior mass condition,log-sob pos} hold.
    Assume also that $\alpha_1(\mathbb{D})\le 1$, $M_\Pi := \sup_{\|u\|=1}  \mathbb{E}_\Pi|u^T\theta|^{2}= O(d^\xi)$  for some $\xi \ge 0$, $\|\mathbb{D}\|_{\mathrm{op}}=O_{P^n_0}(1)$ and $\|\theta^*\|_\infty=O(1)$.
	Define
	\[
	\varepsilon_{\mathbb D,n}:=
	\frac{L_{\mathbb D,n}^2p(\mathbb D)^2}{n}
	+\frac{L_{\mathbb D,n}K_{\mathbb D,n}p(\mathbb D)^3}{n^{3/2}}
	+\frac{K_{\mathbb D,n}p(\mathbb D)^{3/2}}{n},
	\]
	and let $A_{\mathbb D,n}:=d^{(1+\xi)/2}+M_n\sqrt d.$
	Then
	\begin{align*}
	    & W_{p,\mathbb{D}}[Q^*_{0,n,(1)}, \Pi_{0,n}]
	    = O_{P_0^n}\!\left(
	    \varepsilon_{{\mathbb D,n}}+\frac{A_{\mathbb D,n}}{n^2}\right), \text{ for } p=1,2.
	\end{align*}
    In particular, if
	$A_{\mathbb D,n}/n^2 = O_{P_0^n}(\varepsilon_{\mathbb D,n})$,
	then the bound reduces to $O_{P_0^n}(\varepsilon_{\mathbb D,n})$.
\end{proposition}
\begin{proposition} \label{reverse--KL q_1}
    Suppose that \Cref{diff log-posterior,MAP concentration,test functions,bound log-post third,prior mass condition,c_0 rev-KL 2,bound log posterior} hold for $\mathbb{D}= \widetilde\Omega_n^{-1/2}$. Assume also that $M_\Pi = \sup_{\|u\|=1}  \mathbb{E}_\Pi|u^T\theta|^{R\vee2}= O(d^\xi)$ for $\xi \ge 0$, $\|\mathbb{D}\|_{\mathrm{op}}=O_{P^n_0}(1)$ and $\|\theta^*\|_\infty=O(1)$.
    Define
	\[
	\varepsilon_{\widetilde\Omega_n^{-1/2},n}:=
	\min \left\{\frac{L_{d,n}^2M_n^4d^2}{n}, \frac{L_{d,n}^4M_n^{10}d^5}{n^2} +\frac{L_{d,n}^2K_{d,n}^2M_n^{12}d^6}{n^{3}}  \right\}+\frac{K^2_{d,n}M_n^6d^3}{n^2},
	\]
	and, with $R$ as in \Cref{bound log posterior}, let
	\begin{align*}
		A_{\widetilde\Omega_n^{-1/2},n}:=d^{\xi+\max\{1,R/2\}}+d^{1+\xi}+\left|\frac{d}{2}\log(2\pi)+\frac{1}{2}\log\det\widetilde\Omega_n\right|.
	\end{align*}
	Then
	\[
	KL[ \Pi_{0,n}\,||\,Q^*_{0,n,(1)}]
	= O_{P_0^n}\!\left(
	\varepsilon_{\widetilde\Omega_n^{-1/2},n}+\frac{A_{\widetilde\Omega_n^{-1/2},n}}{n^2}\right).
	\]
    In particular, if
	$A_{\widetilde\Omega_n^{-1/2},n}/n^2= O_{P_0^n}(\varepsilon_{\widetilde\Omega_n^{-1/2},n})$,
	then the bound reduces to $O_{P_0^n}(\varepsilon_{\widetilde\Omega_n^{-1/2},n})$.
   
\end{proposition}
We note that all our error bounds for the Skew-symmetric Laplace approximation decay faster than those proved in \cite{pozza2026skew}. In particular, for the KL divergence, the $\alpha$-Rényi divergence, and the reverse-KL divergence, the rate with respect to the sample size, up to model-dependent terms, improves from $n^{-1}$ to $n^{-2}$ when the dimension is fixed. This gain is a direct consequence of the functional-inequalities approach underlying our proofs.

Moreover, for all discrepancies except the reverse-KL divergence, the leading terms of our bounds depend on the effective dimension rather than the dimension of the model, which yields a further improvement over classical full-dimensional rates. For the reverse-KL divergence, the proof requires bounds on moments under the posterior. Since our effective-dimension argument does not yield these bounds, we set $\mathbb{D}=\widetilde\Omega_n^{-1/2}$. 
Finally, our proof strategy removes any dependence of the leading terms on the poly-logarithmic factor $M_n$, except in the reverse-KL case; such factors would otherwise slow the convergence rate. 

The contribution of the effective dimension approach becomes clear in \Cref{sec: bip}. There, we show that with an appropriate choice of $\mathbb{D}$ the resulting error bound can be made independent of the dimension of the model, in a certain class of examples. Moreover, in those examples, even the full-dimensional choice $\mathbb{D} = \mathbb{D}_G/\sqrt{n}=\widetilde\Omega_n^{-1/2}$, for which $p(\mathbb D)=d$, yields a total-variation bound without explicit factors of $M_n$.

\subsection{Idea of the proofs} \label{sec: idea of proof}
We briefly describe the general approach adopted in the proofs of \Cref{Bound lap} and \Cref{Wasserstein skew-sym,reverse--KL q_1} and compare it with the approach of \cite{pozza2026skew}. Our aim is to analyze the discrepancy between the Skew-symmetric Laplace approximation $Q^*_{0,n,(1)}$ and the distribution of $\widetilde h :=\sqrt n(\theta-\widetilde \theta)$, where $\theta \sim \Pi_n$. To this end, we split the rescaled parameter space into two regions: an inner ellipsoid $\widetilde K_{0,n}^{\mathbb{D}}$, defined in  \cref{central ellipsoid}, 
and its complement $(\widetilde K_{0,n}^{\mathbb{D}})^c$. This reduces the problem to studying the tails of $Q^*_{0,n,(1)}$ and $\Pi_{0,n}$ separately and bounding the discrepancy between the two distributions inside the inner region. To control the tails, we use technical estimates presented in \Cref{gaussian decay mahalonobis,tails control post,Lemma tail moment posterior} in Appendix~\ref{app: tec lemm}.

To analyze the discrepancy between the two distributions within the ellipsoid, we define their normalized restrictions to the inner region as follows: 
\begin{equation*}
\pi^{\widetilde K_{0,n}^\mathbb{D}}_{0,n}(\widetilde{h})=\frac{\pi_{0,n}(\widetilde{h})\mathds{1}_{\{\widetilde{h}\in\widetilde K_{0,n}^\mathbb{D}\}}}{\int\pi_{0,n}(w)\mathds{1}_{\{w\in\widetilde K_{0,n}^\mathbb{D}\}}dw} \quad \text{and} \quad q^{*,\widetilde K_{0,n}^\mathbb{D}}_{0,n,(1)}(\widetilde{h})=\frac{q^*_{0,n,(1)}(\widetilde{h})\mathds{1}_{\{\widetilde{h}\in\widetilde K_{0,n}^\mathbb{D}\}}}{\int q^*_{0,n,(1)}(w)\mathds{1}_{\{w\in\widetilde K_{0,n}^\mathbb{D}\}}dw},
\end{equation*}
where the densities are taken with respect to the Lebesgue measure. We use Talagrand's, Pinsker's, and Poincaré inequalities, together with the LSI to bound the relevant distances and divergences in terms of the Fisher divergence. We then control the latter through a Taylor expansion of the gradient of the log-ratio of the two restricted densities, $\pi^{\widetilde K_{0,n}^\mathbb{D}}_{0,n}$ and $q^{*,\widetilde K_{0,n}^\mathbb{D}}_{0,n,(1)}$. This use of functional inequalities to reduce the problem to gradient control is the main methodological difference from \cite{pozza2026skew}, where the log-density terms are expanded directly within the compact inner region. Under suitable conditions, we also use Gaussian hypercontractivity to bound the $L^q$ norms of the terms arising in the expansion in terms of their $L^p$ norms, with $p<q$. Related applications of functional inequalities to Gaussian Laplace approximation appear in \cite{kasprzak2025good,katsevich2025unified}, including the combination of LSI with effective dimention in \cite[Lemma 2.8]{katsevich2025unified}.

The approach in \cite{pozza2026skew} yields a leading term for the approximation error of order $\frac{L_{d,n}^2d^3}{n}$. By contrast, our gradient-based expansion produces a leading term controlled by $\frac{L_{\mathbb{D},n}^2p(\mathbb{D})^2}{n}$ for total variation and Wasserstein distances, $\left(\frac{L_{\mathbb{D},n}^2p(\mathbb{D})^2}{n}\right)^2$ for KL and $\alpha-$Rényi divergences and $  \min \left\{\frac{L_{d,n}^2M_n^4d^2}{n}, \frac{L_{d,n}^4M_n^{10}d^5}{n^2}  \right\}$ for the reverse--KL.
\begin{remark}
    Our effective-dimension argument relies on controlling the Fisher divergence through Gaussian moments, which is possible for all discrepancies considered in \Cref{sec:skewed_laplace} except the reverse-KL. The Gaussian structure is crucial, as it allows us to apply Wick's formula \cite[Lemma 11.6.1]{adler2007random}; for instance, for the fourth moment we have $\mathbb{E}[\|X\|^4] = \text{Tr}(\Sigma)^2 + 2\text{Tr}(\Sigma^2)$, for $X\sim \mathcal{N}(0,\Sigma)$. These Gaussian moment identities explain the appearance of effective dimension $p(\mathbb{D})$, defined in \cite{katsevich2025unified} and recalled in \Cref{effective-dimension}, which is based on the trace of a transformed covariance matrix.
\end{remark}
\begin{remark}
    For the reverse--KL divergence, we obtain a weaker bound because the relevant moments are taken with respect to the posterior distribution rather than the Gaussian approximation. In this case, we cannot generally apply the same Gaussian moment estimates and instead bound the gradient uniformly over the inner ellipsoid.
\end{remark}

The gradient calculation underlying the bounds in \Cref{Bound lap} and \Cref{Wasserstein skew-sym,reverse--KL q_1} also paves the way for our novel refined approximation, analyzed in \Cref{sec:skew-cos}. By expanding the gradient of the log-ratio of the truncated densities, we identify the leading error term to be proportional to $\frac{L_{d,n}}{\sqrt n}\|\widetilde h\|_\mathbb{D}^2\tanh(\Delta_n(\widetilde h))$. We cancel out this term by multiplying the Gaussian base measure by a hyperbolic correction factor $J(\widetilde h)$ given in \cref{hyperbolic correction}. Crucially, this multiplicative perturbation preserves both the symmetry and the positivity of the approximating distribution. After this correction, the remaining gradient term is bounded by a constant times $\frac{K_{d,n}\| \widetilde h\|_\mathbb{D}^3}{n}$, giving a uniform bound of order $\frac{K_{d,n}M_n^3d^{3/2}}{n}$ over the inner ellipsoid.

\section{Skew-cosh Laplace approximation} \label{sec:skew-cos}
In this section, we introduce our novel refinement based on the hyperbolic adjustment defined in \cref{hyperbolic correction}. We first provide a geometric interpretation and intuition for the construction.

In many applications, posteriors are skewed and exhibit heavy tails; a Laplace approximation may give a poor representation of the true posterior, most notably by enforcing symmetry and Gaussian tail decay. The Skew-symmetric Laplace approximation $q^*_{0,n,(1)}$, introduced in \cite{pozza2026skew}, addresses the first issue by modifying the allocation of mass between each point $\theta$ and its reflection. This is achieved through the skewing factor defined in \cite[Proposition~2]{pozza2026skew}, which captures the direction of asymmetry. However, it largely retains the tail decay of its Gaussian base, limiting its ability to capture heavy-tailed posteriors.

The Skew-cosh Laplace approximation, $q^*_{0,n,(2)}$, provides additional flexibility in the representation of posterior tails by reallocating mass across reflected pairs. This adjustment can produce locally thicker tails within the truncation ellipsoid, while retaining Gaussian tail decay outside it. Specifically, within the ellipsoid, $q^*_{0,n,(1)}$ is multiplied, up to normalization, by the hyperbolic-cosine factor

\[
    \cosh\bigl(\Delta_n(\widetilde h)\bigr),
    \qquad
    \Delta_n(\widetilde h)
    =
    \frac{1}{2}
    \left[
        L_n\left(
            \widetilde\theta+\frac{\widetilde h}{\sqrt n}
        \right)
        -
        L_n\left(
            \widetilde\theta-\frac{\widetilde h}{\sqrt n}
        \right)
    \right].
\]
Since $\Delta_n(-\widetilde h)=-\Delta_n(\widetilde h)$ and the
hyperbolic cosine is an even function, the same multiplicative correction
is applied to both points in each reflected pair. Therefore, this factor
does not alter the relative allocation of mass within the pair, which is
already determined by the skewing factor, but instead modifies the total
mass assigned to the pair. At the approximation center,
$\Delta_n(0)=0$, and hence the correction equals one. Since the
hyperbolic cosine increases with $|\Delta_n(\widetilde h)|$, the correction favours reflected pairs exhibiting greater posterior asymmetry. In directions where this asymmetry becomes more pronounced away from the center, peripheral pairs gain weight relative to those closer to the center. This explains how the correction can produce locally thicker tails and better represent posterior mass in these regions. Taken together, the skewing factor redistributes
mass within each reflected pair, whereas the hyperbolic-cosine factor
reallocates mass across different pairs. This complementary mechanism
underlies the sharper dimension-dependent approximation error bounds
established in the following theorem and corollaries. In addition, from an asymptotic perspective, the choice of the ellipsoid in the definition of $J(\widetilde h)$ is motivated by the fact that both the posterior and the Skew-symmetric Laplace approximation concentrate their mass within this region, assigning negligible mass to its complement.

Before stating the following theorem and corollaries, we point out that these results rely on the same set of assumptions introduced in \Cref{sec:skewed_laplace}. Moreover, in this section we use $\mathbb{D} =\widetilde\Omega_n^{-1/2}$. For this choice of $\mathbb D$, the effective dimension satisfies $p(\mathbb D)=d$ and we write $K_{d,n}$ in place of $K_{\mathbb{D},n}$. The following results are with respect to distances and divergences that are defined in Appendix~\ref{app: dist}.
\begin{theorem} \label{TV q_2}
    Suppose that  \Cref{diff log-posterior,MAP concentration,bound likelihood,bound log-post third,c_0 rev-KL,prior mass condition,log-sob pos} hold for $\mathbb{D}= \widetilde\Omega_n^{-1/2}$. 
    Define, $ \varepsilon_{\widetilde\Omega_n^{-1/2},n} := \frac{K_{d,n}M_n^3d^{3/2}}{n}.$
    Then
	\begin{align*}
	    & TV[Q^*_{0,n,(2)}, \Pi_{0,n}]
	    = O_{P_0^n}\!\left(
	    \varepsilon_{\widetilde\Omega_n^{-1/2},n}+\frac{1}{n^2}\right).
	\end{align*}
    Suppose further that \Cref{bound log posterior} holds. For the same $R>0$ as in \Cref{bound log posterior}, let
    \begin{align*}
        A_{\widetilde\Omega_n^{-1/2},n}:=d+d^{R/2} + \log 2+\left|\frac{d}{2}\log(2\pi)+\frac{1}{2}\log\det\widetilde\Omega_n+\log \int \phi(\widetilde{h},0,\widetilde \Omega_n)J(\widetilde h)d\widetilde h\right|.
    \end{align*}
    Then
	\[
	\mathcal{D}[Q^*_{0,n,(2)} \,||\, \Pi_{0,n}]
	= O_{P_0^n}\!\left(
	\varepsilon_{\widetilde\Omega_n^{-1/2},n}^{\,2}+\frac{A_{\widetilde\Omega_n^{-1/2},n}}{n^2}\right),
	\]
    where $\mathcal{D}(\cdot,\cdot)$ denotes the KL divergence or $\alpha$-Rényi divergence, with $\alpha\in(0,1)$. In particular, if
	$A_{\widetilde\Omega_n^{-1/2},n}/n^2 = O_{P_0^n}(\varepsilon_{\widetilde\Omega_n^{-1/2},n}^{\, 2})$,
	then the bound reduces to $O_{P_0^n}(\varepsilon_{\widetilde\Omega_n^{-1/2},n}^{\, 2})$.
\end{theorem}

\begin{proposition}
\label{Wasserstein q_2}
    Suppose that  \Cref{diff log-posterior,MAP concentration,bound log-post third,c_0 rev-KL 2,test functions,prior mass condition,log-sob pos} hold for $\mathbb{D}= \widetilde\Omega_n^{-1/2}$. Assume also that $M_\Pi = \sup_{\|u\|=1}  \mathbb{E}_\Pi|u^T\theta|^{2}= O(d^\xi)$ for $\xi \ge 0$, $\|\mathbb{D}\|_{\mathrm{op}}=O_{P^n_0}(1)$ and $\|\theta^*\|_\infty=O(1)$. 
    Define, $ \varepsilon_{\widetilde\Omega_n^{-1/2},n} := \frac{K_{d,n}M_n^3d^{3/2}}{n},$
    and $A_{\widetilde\Omega_n^{-1/2},n}:=d^{(1+\xi)/2}+M_n\sqrt d.$
    Then
	\begin{align*}
	    & W_{p,\widetilde\Omega_n^{-1/2}}[Q^*_{0,n,(2)}, \Pi_{0,n}]
	    = O_{P_0^n}\!\left(
	    \varepsilon_{\widetilde\Omega_n^{-1/2},n}+\frac{A_{\widetilde\Omega_n^{-1/2},n}}{n^2}\right), \text{ for } p=1,2.
	\end{align*}
     In particular, if
	$A_{\widetilde\Omega_n^{-1/2},n}/n^2 = O_{P_0^n}(\varepsilon_{\widetilde\Omega_n^{-1/2},n})$,
	then the bound reduces to $O_{P_0^n}(\varepsilon_{\widetilde\Omega_n^{-1/2},n})$.
\end{proposition}

\begin{proposition} \label{KL rev q2}
   Suppose that \Cref{diff log-posterior,MAP concentration,bound log-post third,c_0 rev-KL 2,test functions,prior mass condition,bound log posterior,log-sob pos} 
    hold for $\mathbb{D}=\widetilde\Omega_n^{-1/2}$. Assume also that $M_\Pi = \sup_{\|u\|=1}  \mathbb{E}_\Pi|u^T\theta|^{R\vee 2}= O(d^\xi)$ for some $\xi \ge 0$, $\|\mathbb{D}\|_{\mathrm{op}}=O_{P^n_0}(1)$ and $\|\theta^*\|_\infty=O(1)$. Define, $\varepsilon_{\widetilde\Omega_n^{-1/2},n} := \frac{K_{d,n}M_n^3d^{3/2}}{n},$
    and let
    \begin{align*}
        A_{\widetilde\Omega_n^{-1/2},n}& :=d^{\xi+\max\{1,R/2\}}+d^{1+\xi}\\
        &+\left|\frac{d}{2}\log(2\pi)+\frac{1}{2}\log\det\widetilde\Omega_n+\log \int \phi(\widetilde{h},0,\widetilde \Omega_n)J(\widetilde h)d\widetilde h\right|.
    \end{align*}
    Then
	\[
	KL[ \Pi_{0,n}\,||\,Q^*_{0,n,(2)}]
	= O_{P_0^n}\!\left(
	\varepsilon_{\widetilde\Omega_n^{-1/2},n}^{\,2}+\frac{A_{\widetilde\Omega_n^{-1/2},n}}{n^2}\right).
	\]
    In particular, if
	$A_{\widetilde\Omega_n^{-1/2},n}/n^2 = O_{P_0^n}(\varepsilon_{\widetilde\Omega_n^{-1/2},n}^{\, 2})$,
	then the bound reduces to $O_{P_0^n}(\varepsilon_{\widetilde\Omega_n^{-1/2},n}^{\, 2})$. 
\end{proposition}
The approximation error bounds for the new refinement $q^*_{0,n,(2)}$ are competitive with those obtained in \cite{katsevich2026high} in terms of their dependence on dimension. For the total variation distance, \cite{katsevich2026high} derives rates of order $\frac{d^2}{n}$ for $L=1$ and $\frac{d^3}{n^2}$ for $L=2$ (see the discussion in \Cref{sec:skewed laplace approximations}). To achieve these rates, their construction uses derivatives of the log-posterior up to third order for \(L=1\) and up to fifth order for \(L=2\), all evaluated once at the posterior mode. Each Gaussian draw is then transformed by a polynomial map whose evaluation involves tensor contractions that depend on the draw. This requirement introduces a substantial dimension-dependent computational burden, since explicitly forming a derivative tensor of order $k$ involves $\mathcal{O}(d^k)$ entries, while implementations based on automatic differentiation can avoid storing the full tensor but may incur additional computational costs if the directional derivatives are recomputed for each draw. Moreover, although automatic differentiation avoids truncation errors, it remains subject to floating-point error propagation and cancellation. As the dimension and derivative order increase, the enlargement of the computational graph and the aggregation of a growing number of derivative contributions may therefore impair numerical accuracy, depending on the structure and conditioning of the model. In contrast, the Skew-cosh Laplace approximation avoids higher-order differentiation during evaluation and sampling, while retaining competitive dimensional dependence in its approximation-error bounds. To construct the local upper bounds used by the rejection sampler described below, we represent cubic polynomial terms by third-order coefficient tensors. These tensors are needed only when constructing the bounds and are not third derivatives of the log-posterior; see Appendix~\ref{analysis sampler}.

We now focus on sampling from $q_{0,n,(2)}^*(\widetilde h)$, which can be nontrivial due to the presence of the skewing factor $w^*_{0,n}(\widetilde h)$. However, we can use the approach proposed in \cite[Algorithm 1]{pozza2026skew}, which only requires specifying how to sample from the symmetrized version $\overline q_{0,n,(2)}^*(\widetilde h)$. Because of the discontinuity at the boundary of $\widetilde K_{0,n}^\mathbb{D}$, gradient-based sampling techniques (such as MALA or HMC) cannot be applied directly. One possibility is to bypass this discontinuity by analyzing a smoothed version of the distribution via the Moreau envelope and then applying an unadjusted Langevin algorithm or a Metropolis-adjusted Langevin algorithm. This technique is known as the Moreau-Yosida Unadjusted Langevin Algorithm (MYULA) or Proximal-MALA \cite{pereyra2016proximal}. However, such methods would largely offset the computational advantages of our approximation. We therefore focus on derivative-free methods that only require pointwise evaluation of the target distribution, such as acceptance-rejection. 

To implement the acceptance-rejection algorithm, it suffices that the target density $\overline q^*_{0,n,(2)}(\widetilde h)$ be bounded above by a finite multiple of the proposal density.
The argument of the hyperbolic cosine satisfies
\begin{align*}
    |\Delta_n(\widetilde h)| \le \sup_{\widetilde{h}\in \widetilde{K}_{0,n}^\mathbb{D}}
  \frac{\left\|L_n'''\left(\widetilde{\theta}+\frac{\widetilde{h}}{\sqrt{n}}\right)\right\|^*_\mathbb{D}}{6n^{3/2}}\|\widetilde h\|^3_\mathbb{D}\le \frac{2L_{\mathbb{D},n}M_n^3d^{3/2}}{\sqrt{n}}=: e_n
\end{align*}
by \Cref{bound log-post third}.
Hence, for $B_n:=\cosh(e_n)$, we obtain
$J(\widetilde h)\le B_n$,
which gives $\overline q^*_{0,n,(2)}(\widetilde h)
\le
M_n^{\mathrm{AR}}\phi(\tilde h;0;\tilde\Omega_n),$ for $M_n^{\mathrm{AR}}:=\frac{B_n}{\mathbb{E}_{\mathcal{N}(0,\widetilde \Omega_n)}[J]}<\infty.$
Consequently, the number of trials $T_n$ required to obtain one accepted draw follows a geometric distribution,
$T_n\sim
\operatorname{Geom}\left((M_n^{\mathrm{AR}})^{-1}\right)$. However, a sufficient condition for the above bound to guarantee a uniformly bounded expected number of proposals is \(L_{\mathbb D,n}^{2}M_n^{6}d^{3}/n=O(1)\). Ignoring the factors \(M_n\) and \(L_{\mathbb D,n}\), this corresponds to the cubic scaling \(n\gtrsim d^3\).

The cubic scaling arises from the use of a single global
upper bound for $J(\widetilde h)$. This limitation can be alleviated by replacing the
global envelope with a piecewise envelope that also accounts for where
large values of $J(\widetilde h)$ occur relative to the Gaussian, \cite[Chapter 2.3]{hormann2004automatic}.

To this end, let $\mathbb R^d=\bigcup_{i=1}^K B_i
$ be a partition of the sample space and define $M_i
:=
\sup_{\widetilde h\in B_i}\log J(\widetilde h)$ for $i\in\{1,\ldots,K\}.$
Then, for every $\widetilde h\in B_i$, we have that
$J(\widetilde h)\le e^{M_i}$,
and therefore $\overline q_{0,n,(2)}^*(\widetilde h)
\le
\frac{
\phi(\widetilde h,0,\widetilde\Omega_n)e^{M_i}
}{
Z_n
},$ where $Z_n
:=
\mathbb E_{\mathcal{N}(0,\widetilde\Omega_n)}[J]$.
The resulting unnormalized envelope is $u(\widetilde h)
=
\sum_{i=1}^K
\phi(\widetilde h,0,\widetilde\Omega_n)
e^{M_i}
\mathds{1}_{\{\widetilde h\in B_i\}}.$
Its normalizing constant is
\[
T
=
\sum_{i=1}^K T_i,
\qquad
T_i
= \int e^{M_i}\phi(\widetilde h,0,\widetilde \Omega_n)\mathds{1}_{\{\widetilde h \in B_i\}}d\widetilde h =
e^{M_i}
\mathbb P_{\mathcal{N}(0,\widetilde\Omega_n)}
(\widetilde h\in B_i).
\]
Hence, the corresponding proposal density is
\[
t(\widetilde h)
=
\frac{u(\widetilde h)}{T}
= \sum_{i=1}^K \frac{T_i}{T} \frac{
\phi(\widetilde h,0,\widetilde\Omega_n)
\mathds{1}_{\{\widetilde h\in B_i\}}
}{
\mathbb P_{\mathcal{N}(0,\widetilde\Omega_n)}
(\widetilde h\in B_i)
}=:
\sum_{i=1}^K w_i g_i(\widetilde h).
\]
Here, $w_i$ is the probability of selecting region $B_i$, while
$g_i$ is the Gaussian proposal conditioned to lie in that region.
Moreover,
$\overline q_{0,n,(2)}^*(\widetilde h)
\le
M_n^{\mathrm{loc}}\,t(\widetilde h),$ for $
M_n^{\mathrm{loc}}
=
\frac{T}{Z_n}.$

This expression makes clear why the local construction can substantially
improve over the global rejection sampler. A large upper bound $e^{M_i}$
is not problematic by itself, since its contribution to the rejection
constant is weighted by the Gaussian probability of the corresponding
region. Consequently, very large values of $J(\widetilde h)$ occurring
only in regions with negligible Gaussian mass may have a limited effect
on the overall envelope. Moreover, whenever the product 
$e^{M_i}
\mathbb P_{\mathcal{N}(0,\widetilde\Omega_n)}
(\widetilde h\in B_i)$
is small, the corresponding mixture weight $w_i$ is also small, so that
the algorithm is unlikely to propose points from that region. In this
sense, the construction exploits not only the magnitude of the local
upper bounds, but also their location relative to the Gaussian proposal.

This does not guarantee efficient sampling in every regime. Its performance can deteriorate when large local bounds occur in regions carrying non-negligible Gaussian mass, and therefore remains sensitive to the geometry of the approximation. However, this limitation is qualitatively different from the conservative cubic scaling \(n\gtrsim d^3\) suggested by the global bound, before accounting for the factors \(M_n\) and \(L_{\mathbb D,n}\). The scaling \(n\gtrsim d^3\) reflects a sufficient condition for controlling the global envelope, up to these factors, without accounting for how the problematic values of \(J(\cdot)\) are distributed over the sample space. By contrast, the local construction controls the rejection constant through local bounds weighted by the Gaussian mass of each region: sampling may become inefficient for unfavorable target geometries, but such difficulties are not specific to the method and may also arise for other sampling schemes when the proposal poorly matches the target. Hence, although the local envelope does not remove all sampling difficulties, it can mitigate the conservatism of the global bound and allow the method to remain usable in substantially broader regimes.

\Cref{alg:local} summarizes the local composition-rejection sampling procedure described above. Appendix~\ref{analysis sampler} develops the refined local envelopes used in our numerical simulations. In \Cref{sec: logistic regression} we apply this implementation in settings with $n\approx d^{1.9}$, below the cubic scaling suggested by the global bound. This lets us investigate the potential gains of the Skew-cosh Laplace approximation over the Laplace and Skew-symmetric Laplace approximations.

\begin{algorithm}[H]
\caption{Composition--Rejection to sample from
$\overline Q^*_{0,n,(2)}$}
\label{alg:local}
\begin{algorithmic}[1]
\State For $i=1,\ldots,K$, set
\[
p_i
:=
\mathbb P_{\mathcal{N}(0,\widetilde\Omega_n)}
(\widetilde h\in B_i),
\qquad
T_i:=e^{M_i}p_i,
\qquad
w_i:=\frac{T_i}{\sum_{j=1}^K T_j}.
\]
\State Draw $I\sim\operatorname{Categorical}(w_1,\ldots,w_K).$
\State Draw $X\sim
\mathcal{N}(0,\widetilde\Omega_n)
\mid \{X\in B_I\}$.
\State Sample $U\sim\operatorname{Unif}(0,1)$.
\State If $U\le \frac{J(X)}{e^{M_I}},$
accept $X$.
\State Repeat Steps 2--5 until $N$ points have been accepted.

\end{algorithmic}
\end{algorithm}

\section{Bernstein--von Mises theorems} \label{sec:bvm}
\subsection{Pseudo-true parameter centered notation}
We first introduce the objects and definitions required for this section. These definitions parallel those introduced above, with the MAP $\widetilde \theta$ replaced by the pseudo-true parameter $\theta^*$. In what follows, we introduce $\delta_n>0$, such that $\delta_n\xrightarrow{n\to\infty}\infty$, which should be interpreted as the local rescaling sequence associated with the Bernstein--von Mises parameterization, rather than as the full approximation rate. In fixed-dimensional settings, the posterior contracts around $\theta^*$ on the scale $\delta_n^{-1}$. Using this rescaling sequence, we define a new reparametrization $h^* :=\delta_n(\theta-\theta^*)$, which leads to $\pi_{0,n}^*(h^*):=\delta_n^{-d}\pi_n\left(\theta^*+\frac{h^*}{\delta_n} \right). $
The corresponding probability measure is denoted by $\Pi_{0,n}^*$.
The empirical Fisher information matrix evaluated at $\theta^*$ is given by $(\Omega^*_n)^{-1} := -\frac{1}{\delta_n^2}L_n''(\theta^*)$ and the random quantity needed for the centering of the limiting approximation density is $s_n := \Omega_n^*\frac{L_n'(\theta^*)}{\delta_n}$.
In addition, we define an inner region $K_{0,n}^* = \{h^* \in \mathbb{R}^d: \| h^*\| \le 2M_n^*\sqrt{d}\}$, where $M_n^* = \sqrt{c_4\log \delta_n}$ and $c_4>0$ is a constant, independent of $n$ and $d$ and held fixed throughout the section. The skewing factor is given by
\begin{equation*} 
w^\#_{0,n}(u)=\frac{\pi_n\left(\theta^*+\frac{s_n+u}{\delta_n}\right)}{\pi_n\left(\theta^*+\frac{s_n+u}{\delta_n}\right)+\pi_n\left(\theta^*+\frac{s_n-u}{\delta_n}\right)},
\end{equation*}
where $u :=h^*-s_n$. The shift $s_n$ is motivated by the Taylor expansion in \Cref{sec:construction and theorem}. We set $w^*_{0,n}(\widetilde h )=\frac{1}{2}$, if $\pi_n\left(\theta^*+\frac{s_n+u}{\delta_n}\right)=\pi_n\left(\theta^*+\frac{s_n-u}{\delta_n}\right)=0$ as in \Cref{sec: notation skew factor}.
\subsection{Construction and theorem}\label{sec:construction and theorem}
In this section, we establish a Bernstein--von Mises theorem for the Skew-symmetric and Skew-cosh Laplace approximations, taking into account the dimensional dependence of the rate.

We first consider the Taylor expansion of \(L_n(\theta^*+h^*/\delta_n)-L_n(\theta^*)\), since this quantity determines the local geometry of the log-posterior around the pseudo-true parameter and allows us to identify the appropriate centering of the leading Gaussian approximation. This Taylor expansion is central to the Bernstein–von Mises argument, since, after bounding the remainder and exponentiating the resulting expansion, the leading term becomes Gaussian.
\begin{align} \label{shifted approximation 1}
    L_n\left(\theta^*+\frac{h^*}{\delta_n}\right) - L_n(\theta^*) &= \frac{L_n'(\theta^*)}{\delta_n}h^*+\frac{(h^*)^TL_n''(\theta^*)h^*}{2\delta_n^2} \notag \\
    &+ \frac{1}{2\delta_n^3}\int_0^1(1-t)^2L_n'''\left(\theta^*+t\frac{h^*}{\delta_n}\right)\left[(h^{*})^{\otimes3}\right]dt \notag \\
    & = -\frac{(h^*-s_n)^T(\Omega_n^*)^{-1}(h^*-s_n)}{2} + \frac{s_n^{T}(\Omega_n^*)^{-1}s_n}{2} \notag \\
    &+  \frac{1}{2\delta_n^3}\int_0^1(1-t)^2L_n'''\left(\theta^*+t\frac{h^*}{\delta_n}\right)\left[(h^{*})^{\otimes3}\right]dt.
\end{align}
After exponentiation, this expression decomposes into three contributions: a Gaussian kernel, a term that does not depend on $h^*$ and is therefore absorbed into the normalizing constant, and a higher-order remainder. The latter contains the asymmetric contribution that will be captured by the skewing factor $w^\#_{0,n}(h^*-s_n)$. \Cref{shifted approximation 1} therefore suggests using a shifted Gaussian distribution centered at $s_n$, $\phi(h^*,s_n,\Omega_n^*)$, rather than the classical Gaussian kernel centered at the origin. This choice is key to the proof of the theorem, because the shift $s_n$ absorbs the non-vanishing gradient of the log-posterior at $\theta^*$. For convenience, we reparameterize our Gaussian distribution according to $u = h^*-s_n$, which allows us to write the Gaussian density $\phi(h^*,s_n,\Omega_n^*)$ as $\phi(u,0,\Omega_n^*)$. Since the coordinates have been shifted, we work on \(u\in K_{0,n}^*\), which corresponds to the region \(\{h^*\in\mathbb R^d:\|h^*-s_n\|\le 2M_n^*\sqrt d\}\) in the original coordinates. To improve the convergence rate of the approximation error, we correct the covariance matrix as follows: $\mathcal{I^*}:=(\Omega_n^*)^{-1}- \frac{L_n'''(\theta^*)}{\delta_n^3}[s_n,\cdot,\cdot]$. Finally, we define the density of our skew-symmetric approximation as $q_{*,(1)}(u) := 2 \phi(u,0,(\mathcal{I}^*)^{-1})w^\#_{0,n}(u)$ and denote the corresponding probability measure by $Q_{*,(1)}$, with $\overline Q_{*,(1)}$ representing its symmetrized counterpart. We also define the Skew-cosh version
\begin{align*}
    q_{*,(2)}(u) := \frac{2\phi(u,0,(\mathcal{I}^*)^{-1})J(u)^*w^\#_{0,n}(u)}{\mathbb{E}_{\mathcal{N}(0,(\mathcal{I}^*)^{-1})}[J^*]}, 
\end{align*}
\begin{align*}
    J(u)^*:=\cosh \left(\frac{L_n\left(\theta^*+ \frac{s_n+u}{\delta_{n}}\right)- L_n\left(\theta^*+ \frac{s_n-u}{\delta_{n}}\right)}{2}\right)\mathds{1}_{\left\{ u \in  K^*_{0,n}\right\}}+\mathds{1}_{\left\{ u \in  \left(K_{0,n}^{*}\right)^c\right\}}
\end{align*}
and we denote the corresponding probability measure by $Q_{*,(2)}$. Since we introduce the shifted coordinates $u=h^*-s_n$ for the Gaussian approximation, we apply the same translation to the posterior, defining $\pi_{u,n}^*(u):=\pi_{0,n}^*(u+s_n)$, denoting $\Pi_{u,n}^*$ as the corresponding probability measure. \Cref{unique proj,diff log-posterior 1,FIM bounded BVM 1,bound log-post third*,cond c_4*,* log-sob,ass tail post BVM 1} used in the following theorems are listed in Appendix~\ref{app: assump BvM}.
\begin{theorem} \label{BvM skew-lap}
    Suppose that \Cref{unique proj,diff log-posterior 1,FIM bounded BVM 1,bound log-post third*,cond c_4*,* log-sob,ass tail post BVM 1} hold. Then, if $\theta^* \in \Theta$, it holds
    \begin{align*}
    TV(\Pi_{u,n}^*,Q_{*,(1)})
    =
    O_{P_0^n}\!\left(
    \frac{
    1+(L_{d,n}^*)^2d^2
    +K_{d,n}^*d^{3/2}
    \left(
    1+\frac{L_{d,n}^*d^{3/2}}{\delta_n}
    \right)
    }{\delta_n^2}
    \right).
    \end{align*}
\end{theorem}
\begin{theorem} \label{BvM Skew-cosh}
    Suppose that \Cref{unique proj,diff log-posterior 1,FIM bounded BVM 1,bound log-post third*,cond c_4*,* log-sob,ass tail post BVM 1} hold. Then, if $\theta^* \in \Theta$, it holds
    \begin{align*}
        TV(\Pi_{u,n}^*,Q_{*,(2)}) = O_{P^n_0}\left(  \frac{K^*_{d,n}(M_n^*)^3d^{3/2}}{\delta_n^2}+\frac{1}{\delta_n^{2}}\right).
    \end{align*}
\end{theorem}

\begin{remark}
   Formulating the Bernstein--von Mises theorem in terms of the pseudo-true parameter $\theta^*$ allows us, under our assumptions, to obtain the same convergence result when $\theta^*$ is replaced by any efficient estimator, such as the MLE or the MAP. 
\end{remark}

\section{Applications} \label{sec: sim}
\subsection{Generalized linear inverse problem} \label{sec: bip}
In this section, we apply \Cref{Bound lap} to the generalized linear inverse problem framework of \cite{katsevich2025unified}. Following \cite{katsevich2025unified}, we choose an appropriate scaling matrix $\mathbb{D}$ which allows us to replace the true dimension with the effective dimension. We obtain an upper bound on the approximation error of the Skew-symmetric Laplace approximation in total variation distance.

\subsubsection{Setup}
Let $\mathcal R:E \subseteq L^2[0,1]\rightarrow L^2[0,1]$ be a bounded linear operator, and let $\{\phi_k\}_{k=1}^\infty$ be a complete orthonormal basis of $E$ consisting of the eigenfunctions of $\mathcal R^T\mathcal R$. We denote the corresponding eigenvalues by $\lambda_k$, ordered so that $\lambda_1\ge\lambda_2\ge\dots\ge0$. We assume that the eigenvalues satisfy $\lambda_k \asymp k^{-2\beta}$ for all $k\ge1$ and some $\beta\ge0$.
Furthermore, we define the auxiliary functions
\begin{align} \label{eigenfunctions psi}
    \psi_k = \frac{\mathcal R\phi_k}{\sqrt{\lambda_k}},
\end{align}
which constitute a complete orthonormal basis for the range space of $\mathcal R$ and serve as the eigenfunctions of the operator $\mathcal R\mathcal R^T$ associated with the same eigenvalues $\lambda_k$.

We consider independent observations $X_j$ satisfying
\[
    X_j \sim \eta\bigl(\cdot \mid (\mathcal R f^*)(j/n)\bigr), \qquad j=1,\ldots,n,
\]
where $f^*$ is the unknown target signal, $f^* \in E\subseteq L^2[0,1]$, $\mathcal R$ is a linear smoothing operator, and $\eta(\cdot\mid\cdot)$ belongs to a nondegenerate natural exponential family with natural parameter space $\mathbb{R}$. Following the non--asymptotic approach of \cite{katsevich2025unified}, the unknown function $f^*$ is approximated within the span of the first $d$ eigenfunctions of $\mathcal R^T\mathcal R$. This yields a finite-dimensional model with parameter space $\mathbb R^d$. We therefore replace \(f^\ast\) by \(f_\theta\), which for \(\theta\in\mathbb R^d\) is defined as $f_\theta=\sum_{k=1}^d \theta_k\phi_k $, 
and work with the approximate likelihood
\[
    X_j \sim \eta\bigl(\cdot \mid (\mathcal R f_\theta)(j/n)\bigr),
    \qquad \theta\in\mathbb R^d,\quad j=1,\ldots,n .
\]
Let $\theta^*$ denote the pseudo-true parameter of this finite-dimensional working model.
We can rewrite $(\mathcal R f_\theta)(j/n) = R_j^T\theta$, where $R^T_1,...,R^T_n \in \mathbb{R}^d$ are the rows of the $n \times d$ matrix $R$ with entries:
\begin{align*}
    R_{jk} = (\mathcal R\phi_k)(j/n), \quad j=1,...,n, \quad k=1,...,d.
\end{align*}
Since the likelihood $\eta(\cdot|\cdot)$ belongs to an exponential family, the log-likelihood takes, up to an additive constant independent of $\theta$, the form: 
\begin{align*}
    \ell_n(\theta) = \sum_{i=1}^n[X_iR^T_i\theta-h(R_i^T\theta)],
\end{align*}
where $h$ is the log-partition function of the exponential family, given by $
h(R_i^\top\theta)
=\log\int_{\mathbb R}e^{xR_i^\top\theta}\,\nu(dx)
$ and $\nu$ is the reference measure.
To complete the model setup, we assume a diagonal Gaussian prior $\theta \sim \mathcal N(0,U^{-2})$, where $U^2 = $ diag$(k^{2\gamma})^d_{k=1}$ for $\gamma\ge0$. This, up to an additive constant $C_n$ independent of $\theta$, yields the log-posterior:
\begin{align*}
    L_n(\theta) = \sum_{j=1}^n[X_jR^T_j\theta-h(R_j^T\theta)] -\frac{1}{2}\|U\theta||^2+C_n.
\end{align*}
Moreover, we let $\widetilde \theta$ denote the posterior mode associated with the finite-dimensional
model.
\subsubsection{Assumptions}
In order to state our result, we need the assumptions listed below.
\begin{assumption} \label{L_inf bound eigenfun}
   The eigenfunctions defined in \cref{eigenfunctions psi} satisfy $\sup_{k\geq 1}\|\psi_k\|_\infty\lesssim 1$.
\end{assumption}
\begin{assumption} \label{err bip bound}
    Let $\Psi \in \mathbb{R}^{d\times d}$ with entries $\Psi_{kl}=\sum_{j=1}^n\psi_k(j/n)\psi_l(j/n)$. There exists $\lambda \in \mathbb{R}$ independent of $d$ and $n$ such that $|\Psi-nI_{d\times d}|\lesssim \text{diag}(k^\lambda)_{k=1}^d.$
\end{assumption}

\begin{assumption} \label{inf norm fin operator}
There exists a constant $a>0$, independent of $d$ and
$n$, such that $\|\mathcal R f_{\widetilde \theta}\|_\infty \le a$ holds with $P_0^n$-probability going to one.
\end{assumption}

\subsubsection{Our bound}
To state our bound, we introduce the following family of reparameterization matrices $\mathbb{D}$:
\begin{equation*}
    \mathbb{D}^2(\gamma_0) := -(\ell_n''(\widetilde \theta) - \text{diag}(k^{2\gamma_0})_{k=1}^d)  = -(\ell_n''(\widetilde \theta) -G^2_0) , \quad \gamma_0 \le \gamma,
\end{equation*}
where $G_0^2=\text{diag}(k^{2\gamma_0})_{k=1}^d$. This family naturally includes the negative Hessian of the log-posterior evaluated at the MAP, $\mathbb{D}^2_G =  -(\ell_n''(\widetilde \theta) - \text{diag}(k^{2\gamma})_{k=1}^d)$, as a special case when $\gamma_0 = \gamma$. 
Since $\gamma\ge\gamma_0$, we have $\frac{\mathbb{D}_G^2}{n} \succeq \frac{\mathbb{D}^2(\gamma_0)}{n}$. By this ordering, we have that $\mathbb{D}(\gamma_0)^{-1}{\mathbb{D}_G^2}\mathbb{D}(\gamma_0)^{-1} \succeq I_{d\times d} $, hence, $\lambda_{\min}(\mathbb{D}(\gamma_0)^{-1}{\mathbb{D}_G^2}\mathbb{D}(\gamma_0)^{-1}) \ge1$.
Applying \Cref{Bound lap}, with $\mathbb{D}=\frac{\mathbb{D}(\gamma_0)}{\sqrt{n}}$, we obtain the following result.
\begin{proposition} \label{BIP bound eff norm}
Suppose that \Cref{MAP concentration,bound likelihood,bound log-post third,c_0 rev-KL,prior mass condition,log-sob pos} hold for $\mathbb{D}=\frac{\mathbb{D}(\gamma_0)}{\sqrt{n}}$. 
    Let
    \begin{align*}
        \varepsilon_{\mathbb{D}(\gamma_0)/\sqrt{n},n} & = p(\mathbb{D}(\gamma_0))^{2}\sup_{\theta \in \widetilde{K}_n^{\mathbb{D}(\gamma_0)/\sqrt{n}}(\widetilde\theta)}(||L_n'''( \theta)||^*_{{\mathbb{D}(\gamma_0)} })^2 \notag \\
        & +p(\mathbb{D}(\gamma_0))^3 \sup_{\theta \in \widetilde{K}_n^{\mathbb{D}(\gamma_0)/\sqrt{n}}(\widetilde\theta)}||L_n'''(\theta)||^*_{
        {\mathbb{D}(\gamma_0)}}\sup_{\theta \in \widetilde{K}_n^{\mathbb{D}(\gamma_0)/\sqrt{n}}(\widetilde\theta)}||L_n''''(\theta)||^*_{
        {\mathbb{D}(\gamma_0)}}\notag  \\
        & + p(\mathbb{D}(\gamma_0))^{3/2} \sup_{\theta \in \widetilde{K}_n^{\mathbb{D}(\gamma_0)/\sqrt{n}}(\widetilde\theta)}||L_n''''(\theta)||^*_{
        {\mathbb{D}(\gamma_0)}}, 
    \end{align*}
    where the effective dimension $p(\mathbb{D}(\gamma_0))$ is defined in \cref{effective-dimension} and $\widetilde{K}_n^{\mathbb{D}(\gamma_0)/\sqrt{n}}(\widetilde\theta):=\left\{ \theta\,:\,\|\mathbb{D}(\gamma_0)(\theta-\widetilde\theta)\|<2M_n\sqrt{d}  \right\}$.
    Then, it holds
    \begin{align} \label{skew bound BIP gen}
    TV(\Pi_{0,n},  Q^*_{0,n,(1)}) 
     = O_{P^n_0} \left(\varepsilon_{\mathbb{D}(\gamma_0)/\sqrt{n},n} +n^{-2} \right).
    \end{align}
\end{proposition}
In order to state the next result, we need the following requirements and definitions: 
\begin{equation} \label{conditions BIP}
\begin{aligned}
     &\beta \ge 0; \quad \gamma\ge 0;\quad 2\beta + 2\gamma > \max\{2+\sqrt{2},\lambda+1\};  \\ & m:= n ^{1/(2\beta+2\gamma)};\quad\gamma_0^* := \gamma - \frac{1}{2} - \frac{1}{2m};\quad m_0^*:= n ^{1/(2\beta+2\gamma_0^*)}.
\end{aligned}
\end{equation}
Moreover, for $k\in\{1,\dots,d\}$, let
\(T_k^{\theta^*}=(\theta_1^*,\ldots,\theta_k^*,0,\ldots,0)\in\mathbb{R}^d\).
We have the following result, which specializes \Cref{BIP bound eff norm} to the optimal choice $\mathbb{D}=\frac{\mathbb{D}(\gamma_0^*)}{\sqrt{n}}$. 
\begin{corollary}\label{BIP bound eff} 
Suppose that \Cref{MAP concentration,c_0 rev-KL,L_inf bound eigenfun,err bip bound,inf norm fin operator} hold for $\mathbb{D}=\frac{\mathbb{D}(\gamma_0^*)}{\sqrt{n}}$. Assume that \(n^{-1}\sum_{i=1}^n
\operatorname{Var}_{P_{0,i}}(X_i)\le V\) for some $V>0$ and fix $c$ satisfying $0<c\le (\max\{\sup_{|s|<a+2}h''(s)/2,V\})^{-1/2}$. 
Let \(k=k_n\) be the smallest index in \(\{1,\ldots,d\}\)
such that
\(\|\mathcal R f_{\theta^*-T_k^{\theta^*}}\|_\infty
\le \frac{c\sqrt{d\log n}}{2\sqrt{n}}\). Assume further that
\(\|UT_k^{\theta^*}\|^2
=\sum_{\ell=1}^k\ell^{2\gamma}|\theta_\ell^*|^2
\lesssim d\log n\), $d\ge m_0^*$ and $\frac{dm_0^*\log n}{n}\to 0$.  
Then, it holds 
    \begin{align} \label{skew bound BIP cond}
        TV(\Pi_{0,n},  Q^*_{0,n,(1)}) 
        &= O_{P^n_0} \left( \frac{m^2m_0^*}{n}+ \frac{m^{3}(m_0^*)^{3/2}}{n^{3/2}}+\frac{m^{3/2}m_0^*}{n} +n^{-2}\right) \notag \\ 
        & = O_{P^n_0}\left(n^{\frac{2}{2\beta+2\gamma}+\frac{1}{2\beta+2\gamma_0^*}-1}\right).
    \end{align}
\end{corollary}
The proof of \Cref{BIP bound eff} is given in \Cref{proof BIP} and follows from the derivations in \Cref{app: third deriv,app: sum bound eff dim,valid ass 6,valid ass 4}, where we retrieve crucial bounds on the effective dimensions and we verify \Cref{prior mass condition,bound likelihood}.
\begin{remark}
    Assumption $ \sum_{\ell=1}^{k}\left(\frac{\theta_l^*}{\ell^{-\gamma}}\right)^2\lesssim d\log n$ expresses compatibility between the fixed Gaussian prior and the retained low-frequency components of $\theta^*$. The prior must place sufficient mass near these components, while the contribution of the discarded high frequencies is controlled through the smoothing operator.
\end{remark}
\begin{remark} \label{remark bound S_tau}
    We define $S_\tau(\gamma_0^*):=\left( \sum_{k=1}^d \frac{1}{n + k^{2\gamma_0^*+2\beta}}\right)^{1/2}$. In order to obtain \cref{skew bound BIP cond} from \cref{skew bound BIP gen}, we show in  Appendix \ref{app: third deriv} and \ref{app: sum bound eff dim} the following:
\begin{align*}
    & p(\mathbb{D}(\gamma_0^*)) \asymp m\wedge d, \quad S_\tau(\gamma_0^*) \asymp \sqrt{\frac{m^*_0\wedge d}{n}}; \\
    &\sup_{\theta \in \widetilde{K}_n^{\mathbb{D}(\gamma_0^*)/\sqrt{n}}(\widetilde\theta)}||L_n'''( \theta)||^*_{\mathbb{D}(\gamma_0^*)} \lesssim S_\tau(\gamma_0^*),\quad  \sup_{\theta \in \widetilde{K}_n^{\mathbb{D}(\gamma_0^*)/\sqrt{n}}(\widetilde\theta)}||L_n''''( \theta)||^*_{\mathbb{D}(\gamma_0^*)} \lesssim S_\tau(\gamma_0^*)^2 .
\end{align*}
\end{remark}

\subsubsection{Comparison with the Laplace approximation}
\Cref{BIP bound eff} gives a total variation bound of order
$m^2m_0^*/n$, whereas the corresponding bound for the classical
Laplace approximation is of order $m\sqrt{m_0^*}/\sqrt n$
\cite[Remark 3.6]{katsevich2025unified}.
Under the conditions in \cref{conditions BIP}, we have
$m^2m_0^*/n\to0$, and hence
\[
\frac{m^2m_0^*}{n}
=
o\left(\frac{m\sqrt{m_0^*}}{\sqrt n}\right).
\]
Thus, our bound has a sharper asymptotic rate than the corresponding
bound for the classical Laplace approximation.

\subsubsection{Comparison with full-dimensional bounds} \label{sec: BIP comparison Skew-symmetric}
In order to demonstrate the advantages of replacing the true dimension with the effective-dimension, we specialize the bound of \Cref{BIP bound eff norm} to $\mathbb{D} = \mathbb{D}_G/\sqrt{n}$, for which $p(\mathbb{D}) = d$. We compare the resulting bound with the effective-dimension bound of \cref{BIP bound eff} and then with the bound obtained by adapting the proof of \cite{pozza2026skew}. 
Applying \cref{skew bound BIP gen} with $\mathbb{D} = \mathbb{D}_G/\sqrt{n}$, we obtain
\begin{align*} 
    & TV(\Pi_{0,n},  Q^*_{0,n,(1)}) \notag 
     = O_{P^n_0} \left(n^{-2}+  d^{2}\sup_{\theta \in \widetilde{K}_n^{\mathbb{D}_G/\sqrt{n}}(\widetilde\theta)}(||L_n'''( \theta)||^*_{{\mathbb{D}_G}
    })^2 \right.\notag \\
    & \left. +d^3 \sup_{\theta \in \widetilde{K}_n^{\mathbb{D}_G/\sqrt{n}}(\widetilde\theta)}||L_n'''(\theta)||^*_{
    {\mathbb{D}_G}}\sup_{\theta \in \widetilde{K}_n^{\mathbb{D}_G/\sqrt{n}}(\widetilde\theta)}||L_n''''(\theta)||^*_{
    {\mathbb{D}_G}}+ d^{3/2} \sup_{\theta \in \widetilde{K}_n^{\mathbb{D}_G/\sqrt{n}}(\widetilde\theta)}||L_n''''(\theta)||^*_{
    {\mathbb{D}_G}} \right).
    \end{align*}
In addition, we note that under the conditions stated in \cref{conditions BIP}, \Cref{L_inf bound eigenfun,err bip bound,inf norm fin operator} and $d>n^{1/(2\beta+2\gamma)}$, we have
\begin{align*}
    \sup_{\theta \in \widetilde{K}_n^{\mathbb{D}_G/\sqrt{n}}(\widetilde\theta)}||L_n'''( \theta)||^*_{{\mathbb{D}_G}
    } \lesssim n^{\frac{1}{2(2\beta + 2\gamma)}-\frac{1}{2}}, \quad
    \sup_{\theta \in \widetilde{K}_n^{\mathbb{D}_G/\sqrt{n}}(\widetilde\theta)}||L_n''''( \theta)||^*_{{\mathbb{D}_G}
    }\lesssim n^{\frac{1}{2\beta + 2\gamma}-1},
\end{align*}
and hence 
\begin{align} \label{BIP full dim}
   TV(\Pi_{0,n},  Q^*_{0,n,(1)})
     & = O_{P^n_0} \left(  d^{2}n^{\frac{1}{2\beta + 2\gamma}-1}+d^3 n^{\frac{3}{2(2\beta + 2\gamma)}-\frac{3}{2}} + d^{3/2}n^{\frac{1}{2\beta + 2\gamma}-1}\right) \notag \\
     & =O_{P^n_0}(d^2n^{\frac{1}{2\beta + 2\gamma}-1}).
\end{align}
Compared with the rate in \Cref{BIP bound eff}, \cref{skew bound BIP cond}, the rate in \cref{BIP full dim} has a less favourable dependence on the dimension $d$. This is because of the choice of the scaling matrix: $\mathbb D=\mathbb D_G/\sqrt{n}$ gives $p(\mathbb{D})=d$, whereas $\mathbb D=\mathbb D(\gamma_0^*)/\sqrt{n}$ yields $p(\mathbb{D}) \asymp m \wedge d$ by \cite[Lemma~3.12]{katsevich2025unified}.

We next compare the bound obtained in \cref{BIP full dim} with the one derived by adapting the proof of \cite[Theorem 3]{pozza2026skew}. In Appendix \ref{app: bound TV Pozza} we repeat the relevant argument of \cite{pozza2026skew} while explicitly keeping track of the model-dependent quantities that
are required for a complete characterization of the resulting bound. The resulting bound is
\begin{align*}
     TV(\Pi_{0,n},  Q^*_{0,n,(1)}) & =  O_{P^n_0} \left(   d^2M_n^4n^{\frac{1}{2\beta + 2\gamma}-1} +d^3M_n^6n^{\frac{1}{2\beta + 2\gamma}-1}\right) = O_{P^n_0}(d^3M_n^6n^{\frac{1}{2\beta + 2\gamma}-1}).
\end{align*}
The rate derived from \cite{pozza2026skew} in the preceding result is $dM_n^6$ times that obtained in \cref{BIP full dim}, showing that the use of functional inequalities yields a sharper error bound. Thus, even when $p(\mathbb D)=d$, our use of functional inequalities improves the leading-order dependence on $d$ from cubic to quadratic and eliminates the factors involving $M_n=\sqrt{c_0\log n}$. The effective-dimension bound in \Cref{BIP bound eff} yields a further improvement.
 
\subsection{Skewed Bayesian logistic regression} \leavevmode\unskip\footnote{The code for this section is available at: \url{https://github.com/Alberto-Peiretti/Skew-cosh-Laplace-Approximation}}\enspace
\label{sec: logistic regression} 
In this section, we conduct a simulation study to investigate whether the
sharper approximation error bounds for the Skew-cosh Laplace
approximation translate into improved finite-sample performance.
Specifically, we compare the Skew-cosh, Gaussian and Skew-symmetric Laplace approximations as importance-sampling proposals.
We consider a Bayesian logistic regression model:
\begin{align*}
    y_i\mid X_i,\beta_0
    &\sim \operatorname{Bernoulli}(p_i),\quad 
    \operatorname{logit}(p_i)
    =X_i^\top\beta_0,
    \quad i=1,\ldots,n,
\end{align*}
where $X_i\in\mathbb{R}^d$, $\beta_0\in\mathbb{R}^d$, and
$y_i\in\{0,1\}$. The entries of the design matrix
$X\in\mathbb{R}^{n\times d}$ are generated independently according to $X_{ij}\sim\operatorname{Unif}[0,1]$,
while the data-generating parameter is sampled as $ \beta_0\sim\mathcal{N}(0,I_{d\times d})$.
The use of positive, non-centered covariates is intended to generate a
challenging design in which the linear predictors may attain relatively large
absolute values. This can produce response probabilities close to the
boundaries of the unit interval and a more anisotropic posterior geometry,
thereby providing a meaningful setting in which to compare the different
approximations.
We assign the prior
$\beta\sim\mathcal{N}(0,4I_{d\times d})$, which is broader than the distribution used to generate $\beta_0$ and is chosen
to avoid imposing excessive shrinkage toward zero. 

The analysis compares the Gaussian Laplace approximation, the Skew-symmetric Laplace approximation $q^*_{0,n,(1)}$, and the Skew-cosh Laplace approximation $q^*_{0,n,(2)}$. We consider the four dimension-sample size configurations:
\[
    (d,n)\in
    \left\{
        (20,350),
        (30,700),
        (40,1300),
        (50,1850)
    \right\},
\]
and generate four independent datasets for each configuration. The sample sizes are chosen to satisfy $n\approx d^{1.9}$. This places the experiments below the quadratic sample size scaling suggested by the leading error bounds for the Gaussian and Skew-symmetric Laplace approximations. Although $d^{1.9}$ exceeds the $d^{3/2} $polynomial factor in the Skew-cosh bound, the latter also contains a $(\log n)^{3/2}$ factor, which is substantial at the dimensions considered here. Thus, the available bounds do not by themselves guarantee a small finite-sample error for any of the three approximations.

For each dataset and each approximation, we perform 100 independent importance sampling runs, each consisting of $N=1000$ draws from the approximation used as the proposal distribution. Both the dataset and the approximation are held fixed across these 100 runs. For each run, we compute the conventional ESS following \cite{kong1992note,kong1994sequential}. This diagnostic summarizes the
concentration of the normalized importance weights obtained when each
approximation is used as a proposal for the target posterior. Values close to
the nominal sample size $N$ indicate that the weights are nearly uniform and
that the contribution to the importance-sampling estimator is distributed
across most of the sampled points. Conversely, small ESS values indicate that
the estimator is dominated by a limited number of samples, resulting in greater
weight degeneracy and lower importance-sampling efficiency.
The ESS is not used here as a direct estimator of the probability distances
controlled by our theoretical results, nor as an empirical verification of
their convergence rates. Rather, it provides a complementary operational
diagnostic for assessing whether the sharper theoretical accuracy of the
Skew-cosh Laplace approximation is accompanied by more stable importance
weights and a more efficient correction toward the target posterior. To estimate the importance-sampling ESS when using the Skew-cosh Laplace approximation as the proposal distribution, we draw samples from this approximation using the adaptation of \Cref{alg:local} described in Appendix~\ref{analysis sampler}. 
\begin{figure}[!htbp]
    \centering
    \includegraphics[width=\linewidth,height=0.4\textheight]{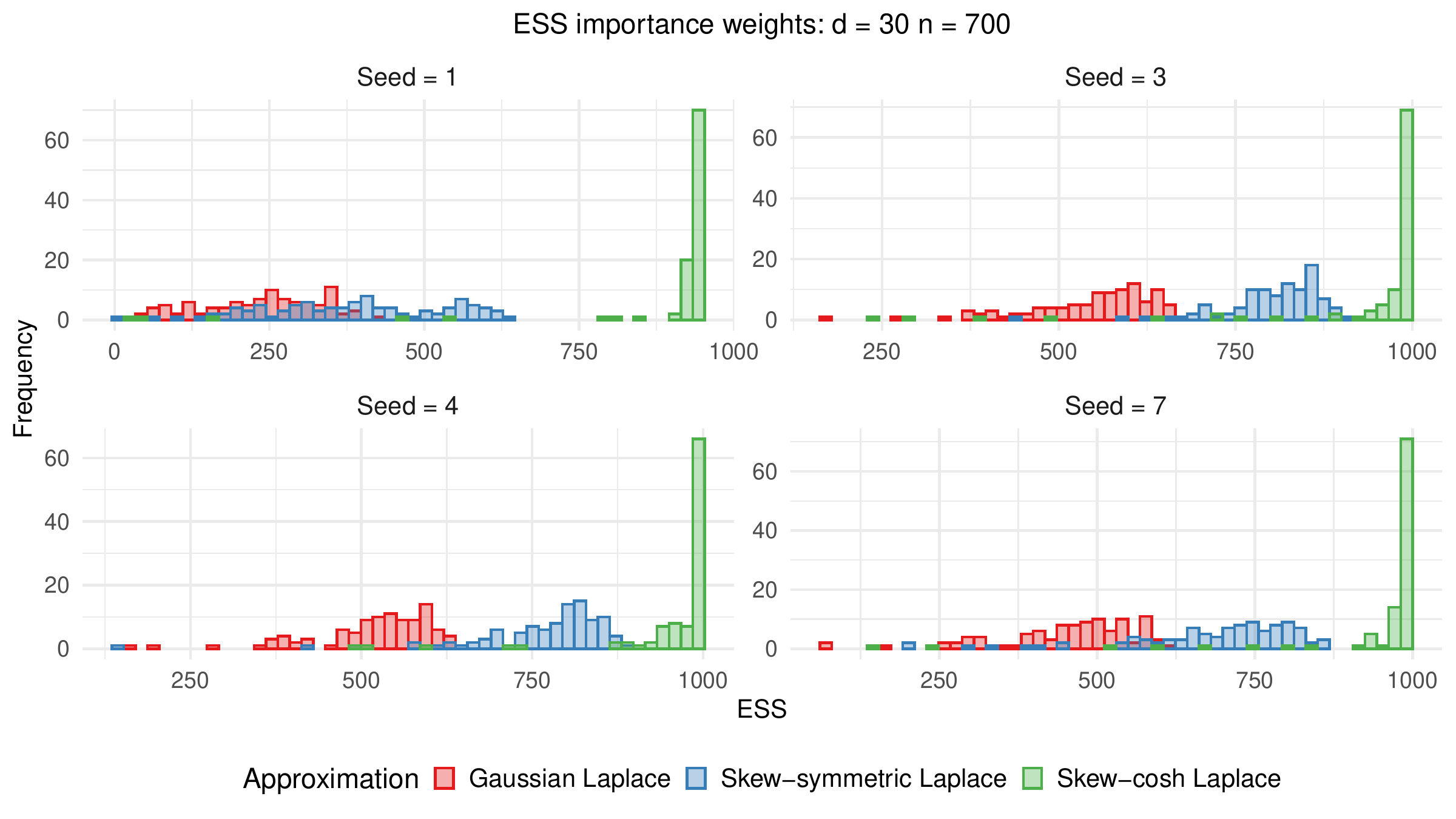}
    \caption{Effective Sample Size comparison among the Laplace approximation, the Skew-symmetric Laplace and the Skew-cosh Laplace across the four different datasets for $d=30$ and $n=700$.}
    \label{Plot ESS datasets}
\end{figure}

\Cref{Plot ESS datasets} displays the empirical distributions of the
ESS for each dataset and
each approximation with dimension $d=30$ and sample size $n=700$.
Across all four datasets, the results show a clear improvement when a
skewed approximation is used instead of the symmetric Gaussian Laplace
approximation, consistent with the findings of
\cite{pozza2026skew}. The Gaussian Laplace approximation yields
systematically lower ESS values, and its empirical distribution varies
considerably across datasets. Moreover, some replications produce
particularly small ESS values, indicating substantial weight degeneracy
and hence poor importance-sampling efficiency.
The Skew-symmetric Laplace approximation provides a substantial
improvement over the Gaussian Laplace approximation. However, its ESS
distribution is systematically concentrated at lower ESS values than that of the Skew-cosh Laplace approximation. 
In contrast, the Skew-cosh Laplace approximation shows substantially more
stable behavior across the four datasets. In every panel, at least half of the 100 replications yield ESS values concentrated in the uppermost region of the scale, close to the maximal value \(N=1000\). 

These findings are consistent with the geometric motivation in \Cref{sec:skew-cos}. The hyperbolic-cosine correction is designed to assign greater mass to reflected pairs exhibiting larger posterior log-density discrepancies, while preserving the allocation of mass within each pair determined by the skewing factor. The resulting improvement in the match between proposal and target is reflected empirically in less variable importance weights and higher ESS.

\begin{table}[htbp]
    \centering
    \resizebox{\linewidth}{!}{%
        \begingroup
\fontsize{10}{12}\selectfont

\begin{tabular}[t]{lrcrcrcrc}
\toprule
\multicolumn{9}{c}{ESS of importance weights} \\
\cmidrule(l{3pt}r{3pt}){1-9}
\multicolumn{3}{c}{ } & \multicolumn{2}{c}{Gaussian Laplace} & \multicolumn{2}{c}{Skew-symmetric Laplace} & \multicolumn{2}{c}{Skew-cosh Laplace} \\
\cmidrule(l{3pt}r{3pt}){4-5} \cmidrule(l{3pt}r{3pt}){6-7} \cmidrule(l{3pt}r{3pt}){8-9}
Dimension & $n$ & Seed & Median & 5th--95th & Median & 5th--95th & Median & 5th--95th\\
\midrule
 & 350 & 1 & 669.9 & {}[562.3, 737.4] & 887.7 & {}[778.0, 928.8] & 985.5 & {}[884.2, 988.7]\\

 & 350 & 3 & 664.1 & {}[480.0, 734.9] & 879.1 & {}[763.7, 920.8] & 986.3 & {}[886.5, 989.0]\\

 & 350 & 4 & 698.9 & {}[545.7, 763.6] & 902.5 & {}[797.7, 937.0] & 984.6 & {}[825.6, 988.1]\\

\multirow[t]{-3}{*}[\normalbaselineskip]{\raggedright\arraybackslash $d = 20$} & 350 & 7 & 603.7 & {}[416.7, 679.6] & 835.9 & {}[648.9, 890.8] & 985.0 & {}[830.8, 988.1]\\
\cmidrule{1-9}
 & 700 & 1 & 247.1 & {}[60.6, 360.1] & 384.8 & {}[153.0, 600.1] & 935.9 & {}[780.7, 941.4]\\

 & 700 & 3 & 572.6 & {}[375.4, 647.1] & 818.4 & {}[679.2, 882.5] & 989.3 & {}[724.0, 991.5]\\

 & 700 & 4 & 538.8 & {}[375.5, 613.1] & 802.3 & {}[616.0, 861.8] & 991.3 & {}[859.8, 992.8]\\

\multirow[t]{-3}{*}[\normalbaselineskip]{\raggedright\arraybackslash $d = 30$} & 700 & 7 & 476.7 & {}[268.0, 583.5] & 720.8 & {}[414.5, 829.4] & 988.3 & {}[738.4, 990.3]\\
\cmidrule{1-9}
 & 1,300 & 1 & 585.8 & {}[423.0, 655.2] & 848.7 & {}[704.7, 896.2] & 993.4 & {}[946.2, 994.4]\\

 & 1,300 & 3 & 294.7 & {}[100.4, 375.9] & 487.3 & {}[239.3, 616.3] & 966.1 & {}[370.3, 970.3]\\

 & 1,300 & 4 & 557.8 & {}[398.0, 625.9] & 823.1 & {}[615.1, 888.9] & 993.7 & {}[915.8, 995.0]\\

\multirow[t]{-3}{*}[\normalbaselineskip]{\raggedright\arraybackslash $d = 40$} & 1,300 & 7 & 558.5 & {}[426.3, 640.7] & 837.3 & {}[696.0, 880.8] & 993.4 & {}[788.8, 994.5]\\
\cmidrule{1-9}
 & 1,850 & 1 & 359.4 & {}[167.4, 463.3] & 608.4 & {}[271.1, 727.6] & 989.5 & {}[434.5, 990.8]\\

 & 1,850 & 3 & 536.5 & {}[371.6, 605.0] & 810.6 & {}[659.3, 856.4] & 993.4 & {}[925.7, 994.2]\\

 & 1,850 & 4 & 502.0 & {}[347.0, 569.9] & 776.4 & {}[535.2, 822.1] & 993.7 & {}[906.4, 994.5]\\

\multirow[t]{-3}{*}[\normalbaselineskip]{\raggedright\arraybackslash $d = 50$} & 1,850 & 7 & 474.0 & {}[346.1, 545.7] & 745.5 & {}[596.1, 820.7] & 993.5 & {}[881.6, 994.5]\\
\bottomrule
\end{tabular}
\endgroup

    }
    \caption{Effective Sample Size comparison for the Laplace approximation, the Skew-symmetric Laplace and the Skew-cosh Laplace across the four different datasets and $d=\{20,30,40,50\}$.}
    \label{table ESS}
\end{table}

We next examine the ESS of the importance weights across datasets and dimension–sample size configurations using the summaries reported in \Cref{table ESS}. The results uniformly preserve the ordering observed above: for every dataset and configuration considered, the Skew-cosh Laplace approximation attains the largest median ESS, followed by the Skew-symmetric and Gaussian Laplace approximations. In particular, the advantage of the Skew-cosh Laplace approximation is especially pronounced in the more challenging datasets. For example, for \((d,\mathrm{seed})=(30,1)\), and $(40,3)$, the median ESS is approximately $2.4$ and $2$ times that of the Skew-symmetric Laplace approximation, respectively. A similar improvement is observed for \((d,\mathrm{seed})=(50,1)\), where the median ESS increases by a factor of approximately $1.6$. 

Notably, the Skew-cosh Laplace approximation attains a median ESS above $980$ in 14 out of 16 settings. The lower percentiles nevertheless reveal that a small number of replications may still exhibit appreciable weight degeneracy in some datasets. Thus, the Skew-cosh correction does not completely eliminate low-ESS events, but it substantially shifts the bulk of the ESS distribution toward its maximal value. Importantly, the same ordering is preserved in the lower tail: in all 16 settings, the 5th percentile of the ESS is largest for the Skew-cosh Laplace approximation, followed by the Skew-symmetric and Gaussian Laplace approximations. Hence, the improvement is not restricted to the median but extends to the less favorable sampling replications. Further evidence of this lower-tail improvement comes from the simpler setting considered in Appendix~\ref{app: simpler logistic regression}, where the minimum observed ESS for the Skew-cosh Laplace approximation is never lower than that of the Skew-symmetric Laplace approximation.

\section{Conclusion} \label{sec: concl}
In this article, we develop sharper and more explicit error bounds for the Skew-symmetric Laplace approximation introduced in \cite{pozza2026skew}. Our approach combines functional inequalities with estimates based on  the skew-symmetric structure, controlling several distances and divergences with bounds explicit in their dependence on dimension and model-dependent quantities.  In particular, in the full-dimensional case, our total-variation bound attains the same leading-order rate as the signed correction proposed in \cite{katsevich2023laplace}. At the same time, our approximation is given by a genuine probability distribution rather than a signed measure. Furthermore, we obtain bounds expressed in terms of the effective dimension \cite{katsevich2025unified,spokoiny2023dimension} that may be substantially smaller than the ambient dimension. 

We subsequently introduce a novel refinement of the Skew-symmetric Laplace approximation based on an additional hyperbolic perturbation. While the skewing factor determines the direction of the asymmetry, the hyperbolic correction increases the relative weight of pairs exhibiting larger absolute log-posterior discrepancies within the truncation ellipsoid. The resulting Skew-cosh Laplace approximation satisfies an even sharper error bound, attaining the same nominal dimension-growth condition $d=o(n^{2/3})$, up to logarithmic and model dependent terms, as the corresponding second-order construction proposed in \cite{katsevich2026high}. It has the additional computational advantage of not requiring the explicit sample-wise contraction of a third-order derivative tensor. On the other hand, the higher-order constructions developed in \cite{katsevich2026high} can achieve sharper error rates, at the cost of computing derivatives and tensors of progressively higher order.

We also establish Bernstein–von Mises theorems for both approximations under model misspecification, with explicit dimension dependence, using the pseudo-true parameter formulation developed in  \Cref{sec:bvm}.

As illustrated in \Cref{sec: bip}, another main focus of this work is the role of model-dependent quantities and their scaling with dimension. By considering the Bayesian linear inverse problem studied in \cite{katsevich2025unified}, we make this dimensional dependence explicit and obtain a bound with a sharper asymptotic rate than the corresponding known bound for the Gaussian Laplace approximation.

In \Cref{sec: logistic regression}, we illustrate the finite-sample performance of the Skew-cosh Laplace approximation in a Bayesian logistic regression model. The numerical results show less variable importance weights and higher effective sample sizes for the Skew-cosh approximation in the settings considered. These findings are consistent with the reweighting mechanism described in \Cref{sec:skew-cos}, which favors reflected pairs exhibiting greater posterior asymmetry and may also improve tail coverage locally, within the truncation ellipsoid.

From a computational perspective, the main remaining challenge is the construction of a sufficiently tight rejection envelope. The proposed local envelope substantially extends the range in which exact i.i.d. sampling is practically feasible beyond that suggested by the global bound, although its efficiency can still deteriorate for unfavorable target geometries. Designing sampling strategies that retain this exactness while being less sensitive to such geometric configurations is therefore a natural direction for future work. Further work could also investigate how to adapt the correction to posterior tail geometry, with the aim of improving both approximation accuracy and sampling efficiency.

\section*{Acknowledgments}
The authors thank Daniele Durante, Pierre E. Jacob, Anya Katsevich and Francesco Pozza for interesting discussions. MK was supported by France 2030.
\fi 
\ifnum\AOSVersion=1\relax
\else
\begin{appendix}
\etocdepthtag.toc{appendix}

\begingroup
\etocsettagdepth{main}{none}
\etocsettagdepth{appendix}{all}
\etocsetnexttocdepth{subsection}

\etocsettocstyle
  {\par\bigskip
   \noindent{\large\bfseries Contents\par}
   \medskip}
  {\par\bigskip}

\tableofcontents
\endgroup

\section{Additional notation} \label{app: add not}
\subsection{Distances and divergences} \label{app: dist}
In the present paper, we study the following distances and divergences:
\begin{enumerate}
    \item The total variation (TV) distance, which, for two probability measures $\tau_1$ and $\tau_2$ on a measurable space $(\Omega_n, \mathcal F)$ is defined by
    \begin{equation*}
        TV(\tau_1, \tau_2) := \sup_{A\in \mathcal{F}} |\tau_1(A) - \tau_2(A)|.
    \end{equation*}
    If $\tau_1$ and $\tau_2$ are absolutely continuous with respect to the Lebesgue measure $\lambda$, with densities $p_1=\frac{d\tau_1}{d\lambda}$ and $p_2=\frac{d\tau_2}{d\lambda}$, then: 
    \begin{align*}
        TV(\tau_1, \tau_2) :=\frac{1}{2}\int |p_1(x)-p_2(x)|dx.
    \end{align*}
    \item The $\alpha$-Rényi divergence ($\mathcal D_\alpha$), which, for two probability measures \(\tau_1\) and \(\tau_2\), with \(\tau_1\) absolutely continuous with respect to \(\tau_2\), is defined by
    \begin{align*}
        \mathcal D_{\alpha}(\tau_1\|\tau_2) = \frac{1}{\alpha-1}\log\left(  \int d\tau_1 \left( \frac{d\tau_1}{d\tau_2}\right)^{\alpha-1}\right), \, \alpha>0, \, \alpha \neq 1.
    \end{align*}
    The limit as \(\alpha\uparrow 1\) is the Kullback–Leibler (KL) divergence
    \begin{equation*}
        KL(\tau_1\|\tau_2) = \int \log \left(  \frac{d\tau_1}{d\tau_2} \right) d\tau_1. 
    \end{equation*}
    The reverse Kullback--Leibler divergence is obtained by exchanging the two arguments. Assuming that $\tau_2$ is absolutely continuous with respect to $\tau_1$, it is defined by
     \begin{equation*}
        KL(\tau_2\|\tau_1) = \int \log \left( \frac{d\tau_2}{d\tau_1} \right) d\tau_2. 
    \end{equation*}
    \item Let \({Adm}(\tau_1,\tau_2)\) denote the set of couplings of \(\tau_1\) and \(\tau_2\). If the two measures have finite first moments, their \(1\)-Wasserstein distance is defined by 
    \begin{align*}
        W_{1,\mathbb{D}}(\tau_1,\tau_2) = \inf_{\zeta \in \textit{Adm}(\tau_1,\tau_2)} \int \| x-y\|_\mathbb{D}d\zeta(x,y).
    \end{align*}
    In addition, by the Kantorovich duality, \cite[Theorem 5.10]{villani2009optimal},
    \begin{align*}
        W_{1,\mathbb{D}}(\tau_1,\tau_2) = \sup_{\substack{g: \mathbb{R}^d\rightarrow\mathbb{R},\\ 
        \sup_{x\neq y}
        \frac{|g(x)-g(y)|}{\|x-y\|_{\mathbb D}}
        \le 1}}\left| \mathbb{E}_{\tau_1}g - \mathbb{E}_{\tau_2}g \right|.
    \end{align*}
    \item Let \({Adm}(\tau_1,\tau_2)\) denote the set of couplings of \(\tau_1\) and \(\tau_2\). If the two measures have finite second moments, their \(2\)-Wasserstein distance is defined by
    \begin{align*}
        W_{2,\mathbb{D}}(\tau_1,\tau_2) = \left(\inf_{\zeta \in \textit{Adm}(\tau_1,\tau_2)} \int \| x-y\|_\mathbb{D}^2d\zeta(x,y)\right)^{1/2}.
    \end{align*}
\end{enumerate}
\begin{remark}
   We define the Wasserstein distances with respect to the Mahalanobis metric induced by \(\mathbb D\). Setting \(\mathbb D=I_{d\times d}\) recovers the standard Euclidean Wasserstein distances.
\end{remark}
Moreover, for two probability measures \(\tau_1\ll\tau_2\), both absolutely continuous with respect to the Lebesgue measure with densities $p_1=\frac{d\tau_1}{d\lambda}$ and $p_2=\frac{d\tau_2}{d\lambda}$, we define the Fisher divergence (FI) in the following way:
\begin{equation*}
    FI_\mathbb{D}(\tau_1\|\tau_2) := \int \left\|\mathbb{D}^{-1}\nabla\log\left(\frac{p_1(x)}{p_2(x)}\right)\right\|^2p_1(x)dx.
\end{equation*}
\begin{remark}
    As for the Wasserstein distances, setting \(\mathbb D=I_{d\times d}\) recovers the classical Fisher divergence.
\end{remark}
\subsection{Functional inequalities}
In this subsection, we present the functional inequalities used throughout the proofs. Apart from the Poincaré inequality, the main considerations and a more detailed discussion can be found in \cite[Appendix~D.3]{kasprzak2025good}. The central tool for our purposes is the log-Sobolev inequality, for which we refer to \cite[Chapter~5]{bakry2014analysis}.
\begin{definition}[log-Sobolev inequality (LSI)] \label{LSI}
    Let $\tau$ be a probability measure on $\Omega \subset \mathbb{R}^d$ and let
    $\mu>0$. We say that $\tau$ satisfies the log-Sobolev inequality with
    constant $\mu$, or $\operatorname{LSI}(\mu)$ for short, if
    \begin{equation*}
        \int f^2 \log f^2 \,\mathrm{d}\tau
        -
        \left(\int f^2 \,\mathrm{d}\tau\right)
        \log\left(\int f^2 \,\mathrm{d}\tau\right)
        \leq
        \frac{2}{\mu}
        \int \lVert \mathbb{D}^{-1}f' \rVert^2 \,\mathrm{d}\tau,
    \end{equation*}
    for every nonegative $f\in C^1(\overline{\Omega})$ such that
$f,\|\mathbb{D}^{-1} f'\|\in L^2(\tau)$.
    
    Equivalently, we say that $\tau$ satisfies $\operatorname{LSI}(\mu)$ if,
    for any probability measure $\nu$ on $\Omega$ such that $\nu\ll\tau$,
    \begin{equation*}
        \operatorname{KL}(\nu\Vert\tau)
        \leq
        \frac{1}{2\mu}
        \operatorname{FI}_\mathbb{D}(\nu\Vert\tau).
    \end{equation*}
\end{definition}
We also state the Bakry-Émery criterion on convex set that we use to define the log-Sobolev constant \cite[Theorem 2.1]{kolesnikov2016riemannian}.
\begin{proposition}[Bakry-Émery criterion] \label{Bakry-Émery}
Let $\Omega\subset\mathbb{R}^d$ be convex, let
$H\colon\Omega\to\mathbb{R}$, $H\in C^2$ and consider the probability measure
\[
    \tau(\mathrm{d}x)
    \propto
    e^{-H(x)}\mathds{1}_{\Omega}(x)\,\mathrm{d}x.
\]
Assume that
\[
    H''(x)\succeq \mu \mathbb{D}^2
\]
for some $\mu>0$. Then $\tau$ satisfies
$\operatorname{LSI}(\mu)$.
\end{proposition}
We next introduce the weaker Poincaré inequality \cite[Theorem 3.1]{kolesnikov2016riemannian}. 
\begin{definition}[Poincaré inequality] \label{Poincaré ineq}
Let $\tau$ be a probability measure on $\Omega\subseteq\mathbb{R}^d$
and let $\mu>0$. We say that $\tau$ satisfies the Poincaré inequality
with curvature constant $\mu$, or $\operatorname{PI}(\mu)$ for short,
if
\begin{equation*}
    \operatorname{Var}_{\tau}(f)
    :=
    \int_{\Omega} f^2\,\mathrm{d}\tau
    -
    \left(\int_{\Omega} f\,\mathrm{d}\tau\right)^2
    \leq
    \frac{1}{\mu}
    \int_{\Omega}\|\mathbb{D}^{-1} f'\|^2\,\mathrm{d}\tau,
    \label{eq:poincare-inequality}
\end{equation*}
for every $f\in C^1(\overline{\Omega})$ such that
$f,\|\mathbb{D}^{-1} f'\|\in L^2(\tau)$,
\end{definition}
By \Cref{Bakry-Émery}, the curvature lower bound yields LSI\((\mu)\); moreover, \cite[Proposition 5.1.3]{bakry2014analysis} implies that LSI\((\mu)\) entails PI\((\mu)\).

Another key ingredient is Pinsker's inequality, which allows us to bound the total variation distance in terms of the Kullback--Leibler divergence and hence to combine it with the log-Sobolev inequality. \cite[Theorem 2.16]{massart2007concentration}.
\begin{proposition}[Pinsker's inequality] \label{Pinsker ineq}
    For any two probability measures $\tau$ and $\nu$ such that $\nu \ll \tau$, we have 
    \begin{equation*}
        TV(\tau,\nu)\le\sqrt{\frac{1}{2}KL(\nu \|\tau)}
    \end{equation*}
\end{proposition}

Lastly, we make use of a Talagrand inequality in order to bound the 1-Wasserstein and 2-Wasserstein distances \cite[Theorem 4.1]{gozlan2009characterization}.
\begin{proposition} \label{Talagrand ineq}
Let $\tau$ be a probability measure on the closed ball
$\left\{u:\|u\|\leq\eta\right\}$,
for some $\eta>0$, such that $\tau$ is absolutely continuous with
respect to the Lebesgue measure. Suppose that $\tau$ satisfies
$\operatorname{LSI}(\mu)$ on $\{u:\|u\|\leq\eta\}$. Then, for any
probability measure $\nu\ll\tau$ on $\{u:\|u\|\leq\eta\}$, we have
\[
    W_{2,\mathbb{D}}(\tau,\nu)^2
    \leq
    \frac{2}{\mu}\operatorname{KL}(\nu\Vert\tau).
\]
\end{proposition}
\section{Proofs of theorem and corollaries for the Skew-symmetric Laplace approximation} \label{app: skewed_laplace}
\subsection{Proof of Theorem \ref{Bound lap}}
Throughout this section, to save space and avoid excessively long expressions, we adopt the convention that any omitted arguments of a multilinear form are left free. More precisely, for any symmetric \(k\)-linear form \(f^{(k)}(\theta)\) and \(1\leq j\leq k\), we write
\[
f^{(k)}(\theta)\left(\bigotimes_{i=1}^{j}u_i\right)
:=
f^{(k)}(\theta)
[\underbrace{u_1,\dots,u_j}_{j},
\underbrace{\cdot,\dots,\cdot}_{k-j}].
\]
In particular, when \(u_1=\cdots=u_j=u\), we recover the notation \(f^{(k)}(\theta)u^{\otimes j}\), which coincides with the full contraction \(\langle f^{(k)}(\theta),u^{\otimes k}\rangle\) for \(j=k\), as defined in \Cref{sec:norms_and_derivatives}. Furthermore, whenever the index range \(i=1,\dots,j\) is specified, we use \(u_i\) as shorthand for the corresponding collection of arguments \(u_1,\dots,u_j\). For instance,
\[
\sup_{\substack{\|\mathbb{D}u_i\|=1,\\i=1,\dots,k}}
f^{(k)}(\theta)[u_i]
:=
\sup_{\substack{\|\mathbb{D}u_i\|=1,\\i=1,\dots,k}}
f^{(k)}(\theta)[u_1,\dots,u_k].
\]

\subsubsection{Proof of the TV bound}
\begin{proof}
We recall the definition of the set $\widetilde{K}_{0,n}^\mathbb{D}=\{\widetilde h \in \mathbb{R}^d:||\widetilde h||_\mathbb{D}\leq 2M_n\sqrt{d}\}$, where $M_n=\sqrt{c_0\log n}$. Then:
\begin{equation} \label{TV decomposition}
\begin{split}
    TV(\Pi_{0,n},Q^*_{0,n,(1)})=&\frac{1}{2}\int|\pi_{0,n}(\widetilde{h})-q^*_{0,n,(1)}(\widetilde{h})|d\widetilde{h} \\
     \leq&\frac{1}{2} \int\left(|\pi_{0,n}(\widetilde{h})-\pi^{\widetilde K_{0,n}^\mathbb{D}}_{0,n}(\widetilde{h})|+|\pi^{\widetilde K_{0,n}^\mathbb{D}}_{0,n}(\widetilde{h})-q^{*,\widetilde K_{0,n}^\mathbb{D}}_{0,n,(1)}(\widetilde{h})| \right. \\
    & \left.+|q^*_{0,n,(1)}(\widetilde{h})-q^{*,\widetilde K_{0,n}^\mathbb{D}}_{0,n,(1)}(\widetilde{h})|\right)d\widetilde{h} ,
\end{split}
\end{equation}
where $\pi^{\widetilde K_{0,n}^\mathbb{D}}_{0,n}(\widetilde h)=\frac{\pi_{0,n}(\widetilde{h})\mathds{1}_{\{\widetilde{h}\in\widetilde K_{0,n}^\mathbb{D}\}}}{\int\pi_{0,n}(w)\mathds{1}_{\{w\in\widetilde K_{0,n}^\mathbb{D}\}}dw}$ and $q^{*,\widetilde K_{0,n}^\mathbb{D}}_{0,n,(1)}(\widetilde{h})=\frac{q^*_{0,n,(1)}(\widetilde{h})\mathds{1}_{\{\widetilde{h}\in\widetilde K_{0,n}^\mathbb{D}\}}}{\int q^*_{0,n,(1)}(w)\mathds{1}_{\{w\in\widetilde K_{0,n}^\mathbb{D}\}}dw}$ are the renormalized restrictions of $\pi_{0,n}(\widetilde{h})$ and $q^*_{0,n,(1)}(\widetilde{h})$ to the set $\widetilde{K}_{0,n}^\mathbb{D}$. The first term of \cref{TV decomposition}, can be bounded in the following way: 
\begin{align*}
    \int|\pi_{0,n}(\widetilde{h})-\pi^{\widetilde K_{0,n}^\mathbb{D}}_{0,n}(\widetilde{h})|d\widetilde{h} =&\int_{\widetilde K_{0,n}^\mathbb{D}}|\pi_{0,n}(\widetilde{h})-\pi^{\widetilde K_{0,n}^\mathbb{D}}_{0,n}(\widetilde{h})|d\widetilde{h}+ \int_{(\widetilde K_{0,n}^{\mathbb{D}})^c} |\pi_{0,n}(\widetilde{h})-\pi^{\widetilde K_{0,n}^\mathbb{D}}_{0,n}(\widetilde{h})|d\widetilde{h} \\
    =& \int_{\widetilde K_{0,n}^\mathbb{D}} \left|\pi_{0,n}(\widetilde h) \left( 1-\frac{1}{\Pi_{0,n}(\widetilde K_{0,n}^\mathbb{D})}\right)\right|d\widetilde h+\Pi_{0,n}((\widetilde K_{0,n}^{\mathbb{D}})^c) \\ 
     \overset{(*)}{=}&\left( \frac{1}{\Pi_{0,n}(\widetilde K_{0,n}^\mathbb{D})}-1\right) \int_{\widetilde K_{0,n}^\mathbb{D}} \pi_{0,n}(\widetilde h)d\widetilde{h} + \Pi_{0,n}((\widetilde K_{0,n}^{\mathbb{D}})^c) \\
     =& (1 - \Pi_{0,n}(\widetilde K_{0,n}^\mathbb{D})) + \Pi_{0,n}((\widetilde K_{0,n}^{\mathbb{D}})^c) \\
    =& 2\Pi_{0,n}((\widetilde K_{0,n}^{\mathbb{D}})^c),
\end{align*}
where at $(*)$ we use the fact that $\Pi_{0,n}(\widetilde K_{0,n}^\mathbb{D})<1$. Then, by Lemma \ref{tails control post}, applied with the same $c_0$ and $c_3$ as in \Cref{c_0 rev-KL} we have $\Pi_{0,n}((\widetilde K_{0,n}^{\mathbb{D}})^c) = O_{P_0^n}(n^{-2})$, which yields
\[
\int|\pi_{0,n}(\widetilde{h})-\pi^{\widetilde K_{0,n}^\mathbb{D}}_{0,n}(\widetilde{h})|d\widetilde{h} =  O_{P_0^n}(n^{-2}).
\]
Then, we analyze the third term of \cref{TV decomposition} observing that we can repeat the same steps as before, obtaining
\[
\int|q^*_{0,n,(1)}(\widetilde{h})-q^{*,\widetilde K_{0,n}^\mathbb{D}}_{0,n,(1)}(\widetilde{h})|d\widetilde{h} = 2Q_{0,n,(1)}^*((\widetilde K_{0,n}^{\mathbb{D}})^c)=2\overline Q_{0,n}^*((\widetilde K_{0,n}^{\mathbb{D}})^c).
\]
Recall that $q^*_{0,n,(1)}(\widetilde{h})$ is the Skew-symmetric Laplace approximation, but from  \cite[Proposition 1.4]{azzalini2013skew} we have the skew-symmetric invariance for even functions implies that this probability coincides with the corresponding Gaussian probability. Then, using Lemma \ref{gaussian decay mahalonobis} with the choice of $c_0$ as in \Cref{c_0 rev-KL} we have $\overline Q_{0,n}^*((\widetilde K_{0,n}^{\mathbb{D}})^c) = O_{P_0^n}(n^{-2})$, which yields the following:
\[
\int|q^*_{0,n,(1)}(\widetilde{h})-q^{*,\widetilde K_{0,n}^\mathbb{D}}_{0,n,(1)}(\widetilde{h})|d\widetilde{h}  = O_{P_0^n}(n^{-2}).
\]
We next consider the middle term of \cref{TV decomposition}:
\begin{equation}  \label{Tv rist}
\begin{split}
     &\int|{\pi}^{\widetilde K_{0,n}^\mathbb{D}}_{0,n}(\widetilde{h})-{q}^{*,\widetilde K_{0,n}^\mathbb{D}}_{0,n,(1)}(\widetilde{h})|d\widetilde{h}=2\,TV({\Pi}^{\widetilde K_{0,n}^\mathbb{D}}_{0,n},{Q}^{*,\widetilde K_{0,n}^\mathbb{D}}_{0,n,(1)}) \\
     &\overset{(*)}{\leq} 2 \sqrt{\frac{1}{2}KL({Q}^{*,\widetilde K_{0,n}^\mathbb{D}}_{0,n,(1)}\,||\,{\Pi}^{\widetilde K_{0,n}^\mathbb{D}}_{0,n})}  \overset{(**)}{\leq}\sqrt{\frac{{FI_\mathbb{D}({Q}^{*,\widetilde K_{0,n}^\mathbb{D}}_{0,n,(1)}\,||\,{\Pi}^{\widetilde K_{0,n}^\mathbb{D}}_{0,n})}}{\mu}},
\end{split}
\end{equation}
where $(*)$ follows from Pinsker's inequality, \Cref{Pinsker ineq}, and $(**)$ is the application of the log-Sobolev inequality, \Cref{LSI}. In addition, we define the log-Sobolev constant as $\mu>0$ but we postpone its evaluation. Then, we examine the Fisher divergence using an application of \cite[Lemma 2.8]{katsevich2025unified}, obtaining
\begin{align} \label{FI divergence}
    &\sqrt{FI_\mathbb{D}({Q}^{*,\widetilde K_{0,n}^\mathbb{D}}_{0,n,(1)}\,||\,{\Pi}^{\widetilde K_{0,n}^\mathbb{D}}_{0,n})} = \sqrt{\int \left\| \mathbb{D}^{-1}\nabla_{\widetilde h}\left(\log\frac{{q}^{*,\widetilde K_{0,n}^\mathbb{D}}_{0,n,(1)}(\widetilde{h})}{{\pi}^{\widetilde K_{0,n}^\mathbb{D}}_{0,n}(\widetilde h)}\right)\right\|^2 {q}^{*,\widetilde K_{0,n}^\mathbb{D}}_{0,n,(1)}(\widetilde{h})d\widetilde{h}} \notag \\
    & \overset{(*)}{=} \sqrt{\int \left\| \nabla_y\left(\log\frac{q^{*,\widetilde K_{0,n}^\mathbb{D}}_{0,n,(1)}(\mathbb{D}^{-1}y)}{{\pi}^{\widetilde K_{0,n}^\mathbb{D}}_{0,n}\left(\mathbb{D}^{-1}y\right)}\right)\right\|^2 {q}^{*,\widetilde K_{0,n}^\mathbb{D}}_{0,n,(1)}(\mathbb{D}^{-1}y) \,\det(\mathbb{D}^{-1})dy} \notag \\
    & = \left(\mathbb{E}_{{Q}^{*,\mathbb{D}\widetilde K_{0,n}^\mathbb{D}}_{0,n,(1)}} \left\| \nabla_y\left(\log\phi(\mathbb{D}^{-1}y, 0, \widetilde \Omega_n) + \log w^*_{0,n}(\mathbb{D}^{-1}y) - \log{\pi}_{0,n}(\mathbb{D}^{-1}y)\right)\right\|^2 \right)^{1/2} \notag \\
    & = \left(\mathbb{E}_{{Q}^{*,\mathbb{D}\widetilde K_{0,n}^\mathbb{D}}_{0,n,(1)}}  \left\| \nabla_y\left( \log\phi(\mathbb{D}^{-1}y, 0, \widetilde \Omega_n) \right. \right. \right. \notag \\
    & \left. \left. \left. + \log \frac{{\pi}_{n}\left(\widetilde\theta + \frac{\mathbb{D}^{-1}y}{\sqrt{n}}\right)}{{\pi}_{n}\left(\widetilde\theta + \frac{\mathbb{D}^{-1}y}{\sqrt{n}}\right) + {\pi}_{n}\left(\widetilde\theta - \frac{\mathbb{D}^{-1}y}{\sqrt{n}}\right)} - \log{\pi}_{n}\left(\widetilde\theta + \frac{\mathbb{D}^{-1}y}{\sqrt{n}}\right)\right)\right\|^2\right)^{1/2}\notag \\
    & = \left(\mathbb{E}_{{Q}^{*,\mathbb{D}\widetilde K_{0,n}^\mathbb{D}}_{0,n,(1)}}  \left\| \nabla_y\left( \log\phi(\mathbb{D}^{-1}y, 0, \widetilde \Omega_n) - \log \left(e^{L_n(\widetilde{\theta}+\frac{\mathbb{D}^{-1}y}{\sqrt{n}})}+e^{L_n(\widetilde{\theta}-\frac{\mathbb{D}^{-1}y}{\sqrt{n}})}\right)\right)\right\|^2 \right)^{1/2}\notag \\
    & = \left(\mathbb{E}_{{Q}^{*,\mathbb{D}\widetilde K_{0,n}^\mathbb{D}}_{0,n,(1)}} \left\| \mathbb{D}^{-1}\widetilde \Omega_n^{-1}\mathbb{D}^{-1}y+\frac{\mathbb{D}^{-1}L_n'(\widetilde{\theta}+\frac{\mathbb{D}^{-1}y}{\sqrt{n}})e^{L_n(\widetilde{\theta}+\frac{\mathbb{D}^{-1}y}{\sqrt{n}})}}{\sqrt{n}\left(e^{L_n(\widetilde{\theta}+\frac{\mathbb{D}^{-1}y}{\sqrt{n}})}+e^{L_n(\widetilde{\theta}-\frac{\mathbb{D}^{-1}y}{\sqrt{n}})}\right)} \right. \right. \notag \\
    & \left. \left. - \frac{\mathbb{D}^{-1}L_n'(\widetilde{\theta}-\frac{\mathbb{D}^{-1}y}{\sqrt{n}})e^{L_n(\widetilde{\theta}-\frac{\mathbb{D}^{-1}y}{\sqrt{n}})}}{\sqrt{n}\left(e^{L_n(\widetilde{\theta}+\frac{\mathbb{D}^{-1}y}{\sqrt{n}})}+e^{L_n(\widetilde{\theta}-\frac{\mathbb{D}^{-1}y}{\sqrt{n}})}\right)}\right\|^2\right)^{1/2}.
\end{align}
In particular, at the step marked $(*)$, we introduce the change of variable $y=\mathbb{D}\widetilde h$. We then apply Taylor's theorem to the reparameterized score around \(y=0\), obtaining the following expansions:
	\begin{align*}
    \mathbb{D}^{-1}\frac{L_n'(\widetilde{\theta}+\frac{\mathbb{D}^{-1}y}{\sqrt{n}})}{\sqrt{n}}=& \mathbb{D}^{-1}\frac{L_n'(\widetilde{\theta})}{\sqrt{n}}+\mathbb{D}^{-1}\frac{L_n''(\widetilde{\theta})}{n}\mathbb{D}^{-1}y+\mathbb{D}^{-1}\frac{L_n'''(\widetilde{\theta})}{2n^{3/2}} [\mathbb{D}^{-1}y,\mathbb{D}^{-1}y]\\
	&+\frac{1}{2n^2}\mathbb{D}^{-1}\int_0^1(1-t)^2L_n''''\left(\widetilde{\theta}+t\frac{\mathbb{D}^{-1} y}{\sqrt{n}}\right)[\mathbb{D}^{-1}y,\mathbb{D}^{-1}y,\mathbb{D}^{-1}y]dt; \\
    \mathbb{D}^{-1}\frac{L_n'(\widetilde{\theta}-\frac{\mathbb{D}^{-1}y}{\sqrt{n}})}{\sqrt{n}}=& \mathbb{D}^{-1}\frac{L_n'(\widetilde{\theta})}{\sqrt{n}}-\mathbb{D}^{-1}\frac{L_n''(\widetilde{\theta})}{n}\mathbb{D}^{-1}y+\mathbb{D}^{-1}\frac{L_n'''(\widetilde{\theta})}{2n^{3/2}} [\mathbb{D}^{-1}y,\mathbb{D}^{-1}y]\\
	&-\frac{1}{2n^2}\mathbb{D}^{-1}\int_0^1(1-t)^2L_n''''\left(\widetilde{\theta}-t\frac{\mathbb{D}^{-1} y}{\sqrt{n}}\right)[\mathbb{D}^{-1}y,\mathbb{D}^{-1}y,\mathbb{D}^{-1}y]dt.
	\end{align*}
Plugging these Taylor expansions into the above norm and letting \\ 
$w_\pm := \frac{e^{{L_n(\widetilde{\theta} \pm \frac{\mathbb{D}^{-1}y}{\sqrt{n}})}}}{e^{L_n(\widetilde{\theta}+\frac{\mathbb{D}^{-1}y}{\sqrt{n}})}+e^{L_n(\widetilde{\theta}-\frac{\mathbb{D}^{-1}y}{\sqrt{n}})}}$, where, with a slight abuse of notation, we omit the explicit dependence on $\mathbb{D}^{-1}y$ to ease readability, we obtain the following:
\begin{align} \label{norma quadrato}
     & \left\| \mathbb{D}^{-1}\widetilde \Omega_n^{-1}\mathbb{D}^{-1}y+\frac{\mathbb{D}^{-1}L_n'(\widetilde{\theta}+\frac{\mathbb{D}^{-1}y}{\sqrt{n}})e^{L_n(\widetilde{\theta}+\frac{\mathbb{D}^{-1}y}{\sqrt{n}})}-\mathbb{D}^{-1}L_n'(\widetilde{\theta}-\frac{\mathbb{D}^{-1}y}{\sqrt{n}})e^{L_n(\widetilde{\theta}-\frac{\mathbb{D}^{-1}y}{\sqrt{n}})}}{\sqrt{n}\left(e^{L_n(\widetilde{\theta}+\frac{\mathbb{D}^{-1}y}{\sqrt{n}})}+e^{L_n(\widetilde{\theta}-\frac{\mathbb{D}^{-1}y}{\sqrt{n}})}\right)} \right\| \notag \\
     &  = \left\| \mathbb{D}^{-1}\widetilde \Omega_n^{-1}\mathbb{D}^{-1}y+\left(\mathbb{D}^{-1}\frac{L_n''(\widetilde{\theta})}{n}\mathbb{D}^{-1}y+\mathbb{D}^{-1}\frac{L_n'''(\widetilde{\theta})}{2n^{3/2}} [\mathbb{D}^{-1}y,\mathbb{D}^{-1}y]\right.\right. \notag \\ 
     & + \left. \frac{1}{2n^2}\mathbb{D}^{-1}\int_0^1(1-t)^2L_n''''\left(\widetilde{\theta}+t\frac{\mathbb{D}^{-1} y}{\sqrt{n}}\right)[\mathbb{D}^{-1}y,\mathbb{D}^{-1}y,\mathbb{D}^{-1}y]dt\right)w_+ \notag \\
     & - \left. \left(-\mathbb{D}^{-1}\frac{L_n''(\widetilde{\theta})}{n}\mathbb{D}^{-1}y+\mathbb{D}^{-1}\frac{L_n'''(\widetilde{\theta})}{2n^{3/2}} [\mathbb{D}^{-1}y,\mathbb{D}^{-1}y] \right. \right. \notag \\ 
     & \left. \left. - \frac{1}{2n^2}\mathbb{D}^{-1}\int_0^1(1-t)^2L_n''''\left(\widetilde{\theta}-t\frac{\mathbb{D}^{-1} y}{\sqrt{n}}\right)[\mathbb{D}^{-1}y,\mathbb{D}^{-1}y,\mathbb{D}^{-1}y]dt \right)w_- \right\| \notag\\
     & = \left \| \frac{\mathbb{D}^{-1}L_n'''(\widetilde{\theta})}{2n^{3/2}} [\mathbb{D}^{-1}y,\mathbb{D}^{-1}y]\tanh\left(\frac{L_n(\widetilde{\theta}+\frac{\mathbb{D}^{-1}y}{\sqrt{n}})-L_n(\widetilde{\theta}-\frac{\mathbb{D}^{-1}y}{\sqrt{n}})}{2}\right)  \right. \notag \\
     & + \left. \frac{1}{2n^2}\mathbb{D}^{-1}\int_0^1(1-t)^2L_n''''\left(\widetilde{\theta}+t\frac{\mathbb{D}^{-1} y}{\sqrt{n}}\right)[\mathbb{D}^{-1}y,\mathbb{D}^{-1}y,\mathbb{D}^{-1}y]dtw_+ \right. \notag \\
     &+ \left. \frac{1}{2n^2}\mathbb{D}^{-1}\int_0^1(1-t)^2L_n''''\left(\widetilde{\theta}-t\frac{\mathbb{D}^{-1} y}{\sqrt{n}}\right)[\mathbb{D}^{-1}y,\mathbb{D}^{-1}y,\mathbb{D}^{-1}y]dtw_-\right\|.
\end{align}
Now, we take the Taylor expansion of the argument of the hyperbolic tangent centered again at $y=0$: 
\begin{align*}
    &\tanh\left(\frac{L_n(\widetilde{\theta}+\frac{\mathbb{D}^{-1}y}{\sqrt{n}})-L_n(\widetilde{\theta}-\frac{\mathbb{D}^{-1}y}{\sqrt{n}})}{2}\right)  \\
    & = \tanh\left( \frac{L_n(\widetilde{\theta})}{2}-\frac{L_n(\widetilde{\theta})}{2}+\frac{L_n'(\widetilde{\theta})}{2\sqrt{n}}\mathbb{D}^{-1}y+\frac{L_n'(\widetilde{\theta})}{2\sqrt{n}}\mathbb{D}^{-1}y+ \frac{L_n''(\widetilde{\theta})}{4n} (\mathbb{D}^{-1}y)^{\otimes 2} \right. \\ 
    &  \left. -\frac{L_n''(\widetilde{\theta})}{4n}(\mathbb{D}^{-1}y)^{\otimes 2} +\frac{L_n'''(\widetilde{\theta})}{12n^{3/2}}(\mathbb{D}^{-1}y)^{\otimes 3} +\frac{L_n'''(\widetilde{\theta})}{12n^{3/2}}(\mathbb{D}^{-1}y)^{\otimes 3} \right. \\
    & + \left. \frac{1}{12n^2}\int_0^1(1-t)^3L_n''''\left(\widetilde{\theta}+t\frac{\mathbb{D}^{-1} y}{\sqrt{n}}\right)(\mathbb{D}^{-1}y)^{\otimes 4} dt \right.\\
    & -  \left. \frac{1}{12n^2}\int_0^1(1-t)^3L_n''''\left(\widetilde{\theta}-t\frac{\mathbb{D}^{-1} y}{\sqrt{n}}\right)(\mathbb{D}^{-1}y)^{\otimes 4} dt \right)\\
    & = \tanh\left(\frac{L_n'''(\widetilde{\theta})}{6n^{3/2}}(\mathbb{D}^{-1}y)^{\otimes 3} \right.\\
    &+ \left. \frac{1}{12n^2}\int_0^1(1-t)^3\left[L_n''''\left(\widetilde{\theta}+t\frac{\mathbb{D}^{-1} y}{\sqrt{n}}\right)-L_n''''\left(\widetilde{\theta}-t\frac{\mathbb{D}^{-1} y}{\sqrt{n}}\right)\right] (\mathbb{D}^{-1}y)^{\otimes 4}dt \right).
\end{align*}
In addition, for the following steps we use $|\tanh(x)| \le |x|, \forall \, x \in \mathbb{R}$, and the result that for a symmetric tensor $f$, the norms defined in \cref{tensor norm} of $||f||^*_\mathbb{D}$
are equivalent to \mbox{$\sup_{||\mathbb{D}u||=1} |<f,u^{\otimes3}>|$ }and $\sup_{||\mathbb{D}u||=1} |<f,u^{\otimes4}>|$ as described in \cite{zhang2012best}. 
We now plug this in \cref{FI divergence}, first observing that, for even functions, $\mathbb{E}_{Q^{*,\mathbb{D}\widetilde K_{0,n}^\mathbb{D}}_{0,n,(1)}}[\cdot]=\mathbb{E}_{\overline Q^{*,\mathbb{D}\widetilde K_{0,n}^\mathbb{D}}_{0,n}}[\cdot]$ by \cite[Proposition~6]{wang2004skew}. Therefore, we obtain
\begin{align} \label{bound norm log L2}
    &\left(\mathbb{E}_{{Q}^{*,\mathbb{D}\widetilde K_{0,n}^\mathbb{D}}_{0,n,(1)}} \left\| \mathbb{D}^{-1}\widetilde \Omega_n^{-1}\mathbb{D}^{-1}y+\frac{\mathbb{D}^{-1}L_n'(\widetilde{\theta}+\frac{\mathbb{D}^{-1}y}{\sqrt{n}})e^{L_n(\widetilde{\theta}+\frac{\mathbb{D}^{-1}y}{\sqrt{n}})}}{\sqrt{n}\left(e^{L_n(\widetilde{\theta}+\frac{\mathbb{D}^{-1}y}{\sqrt{n}})}+e^{L_n(\widetilde{\theta}-\frac{\mathbb{D}^{-1}y}{\sqrt{n}})}\right)} \right. \right. \notag \\
    & \left. \left. - \frac{\mathbb{D}^{-1}L_n'(\widetilde{\theta}-\frac{\mathbb{D}^{-1}y}{\sqrt{n}})e^{L_n(\widetilde{\theta}-\frac{\mathbb{D}^{-1}y}{\sqrt{n}})}}{\sqrt{n}\left(e^{L_n(\widetilde{\theta}+\frac{\mathbb{D}^{-1}y}{\sqrt{n}})}+e^{L_n(\widetilde{\theta}-\frac{\mathbb{D}^{-1}y}{\sqrt{n}})}\right)}\right\|^2\right)^{1/2} \notag \\
    &\le \left(\mathbb{E}_{\overline{Q}^{*,\mathbb{D}\widetilde K_{0,n}^\mathbb{D}}_{0,n,(1)}}\left[ \sup_{||r||=1} \left( \left \{ \left|\left<\mathbb{D}^{-1}\frac{L_n'''(\widetilde{\theta})}{2n^{3/2}}[\mathbb{D}^{-1}y,\mathbb{D}^{-1}y],r\right>\right|\right\} \left|\frac{L_n'''(\widetilde{\theta})}{6n^{3/2}}(\mathbb{D}^{-1}y)^{\otimes 3} \right. \right.\right. \right.  \notag \\
    & +  \left. \left. \left. \left. \frac{1}{12n^2}\int_0^1(1-t)^3\left[L_n''''\left(\widetilde{\theta}+t\frac{\mathbb{D}^{-1} y}{\sqrt{n}}\right)-L_n''''\left(\widetilde{\theta}-t\frac{\mathbb{D}^{-1} y}{\sqrt{n}}\right)\right](\mathbb{D}^{-1}y)^{\otimes 4} \right|  \right. \right. \right. \notag\\
    & \left. \left. \left. + \frac{1}  {2n^2}\int_0^1 \left<\mathbb{D}^{-1}(1-t)^2L_n''''\left(\widetilde{\theta}+t\frac{\mathbb{D}^{-1} y}{\sqrt{n}}\right)[\mathbb{D}^{-1}y,\mathbb{D}^{-1}y,\mathbb{D}^{-1}y],r \right> dt w_+\right. \right.\right. \notag \\
     & \left. \left. \left. +  \frac{1}  {2n^2}\int_0^1 \left<\mathbb{D}^{-1}(1-t)^2L_n''''\left(\widetilde{\theta}-t\frac{\mathbb{D}^{-1} y}{\sqrt{n}}\right)[\mathbb{D}^{-1}y,\mathbb{D}^{-1}y,\mathbb{D}^{-1}y],r \right> dt w_-\right) \right]^2 \right)^{1/2} \notag \\ 
     & \overset{(*)}{\le}  \left(\mathbb{E}_{\overline{Q}^{*,\mathbb{D}\widetilde K_{0,n}^\mathbb{D}}_{0,n}}\left\| \sup_{||r||=1} \left \{ \left|\left<\mathbb{D}^{-1}\frac{L_n'''(\widetilde{\theta})}{2n^{3/2}}[\mathbb{D}^{-1}y,\mathbb{D}^{-1}y],r\right>\right|\right\}\right\|^4\right)^{1/4}\notag \\
     & \times \left(\left(\mathbb{E}_{\overline{Q}^{*,\mathbb{D}\widetilde K_{0,n}^\mathbb{D}}_{0,n}} \left\|\frac{L_n'''(\widetilde{\theta})}{6n^{3/2}}(\mathbb{D}^{-1}y)^{\otimes 3} \right\|^4\right)^{1/4}\right.\notag \\
     & \left. +\left(\mathbb{E}_{\overline{Q}^{*,\mathbb{D}\widetilde K_{0,n}^\mathbb{D}}_{0,n}}  \left\| \frac{1}{12n^2}\int_0^1(1-t)^3L_n''''\left(\widetilde{\theta}+t\frac{\mathbb{D}^{-1} y}{\sqrt{n}}\right)(\mathbb{D}^{-1}y)^{\otimes 4} \right\|^4\right)^{1/4}  \right. \notag \\ 
     &  \left. +\left(\mathbb{E}_{\overline{Q}^{*,\mathbb{D}\widetilde K_{0,n}^\mathbb{D}}_{0,n}} \left\| \frac{1}{12n^2}\int_0^1(1-t)^3L_n''''\left(\widetilde{\theta}-t\frac{\mathbb{D}^{-1} y}{\sqrt{n}}\right)(\mathbb{D}^{-1}y)^{\otimes 4} \right\|^4\right)^{1/4}\right) \notag \\
     & + \left(\mathbb{E}_{\overline{Q}^{*,\mathbb{D}\widetilde K_{0,n}^\mathbb{D}}_{0,n}}\left\| \sup_{||r||=1}\frac{1}  {2n^2}\int_0^1 \left<\mathbb{D}^{-1}(1-t)^2L_n''''\left(\widetilde{\theta}+t\frac{\mathbb{D}^{-1} y}{\sqrt{n}}\right)(\mathbb{D}^{-1}y)^{\otimes 3},r \right> dt \right\|^2 \right)^{1/2} \notag \\
     & + \left(\mathbb{E}_{\overline{Q}^{*,\mathbb{D}\widetilde K_{0,n}^\mathbb{D}}_{0,n}}\left\| \sup_{||r||=1}\frac{1}  {2n^2}\int_0^1 \left<\mathbb{D}^{-1}(1-t)^2L_n''''\left(\widetilde{\theta}-t\frac{\mathbb{D}^{-1} y}{\sqrt{n}}\right)(\mathbb{D}^{-1}y)^{\otimes 3},r \right>dt \right\|^2 \right)^{1/2}
\end{align}
where the last passage denoted by $(*)$ is obtained using a combination of the triangle inequality and the Cauchy--Schwarz inequality. Moreover, since we analyze integrals of non-negative functions, under the choice of $c_0$ ensuring the required Gaussian and posterior tails decay and $n$ sufficiently large we have $\overline Q^*_{0,n}(\widetilde K_{0,n}^\mathbb{D}) >1/2$, so, $\mathbb{E}_{\overline Q_{0,n}^{*,\mathbb{D}\widetilde K_{0,n}^\mathbb{D}}}[\cdot]\le 2\mathbb{E}_{\overline Q^*_{0,n}}[\cdot]$. Then, we use \cite[Lemma E.2] {katsevich2023laplace} (see also \cite[Chapter 5.2.2]{bakry2014analysis}), where by hypercontractivity we obtain
\begin{align*}
    &\left( \mathbb{E}_{\overline{Q}^{*,\mathbb{D}\widetilde K_{0,n}^\mathbb{D}}_{0,n}}\left\|\frac{L_n'''(\widetilde{\theta})}{6n^{3/2}}(\mathbb{D}^{-1}y)^{\otimes 3} \right\|^4\right)^{1/4}  \le 2^{1/4}\sqrt{27} \left(\mathbb{E}_{\overline{Q}^{*}_{0,n}} \left\|\frac{L_n'''(\widetilde{\theta})}{6n^{3/2}}(\mathbb{D}^{-1}y)^{\otimes 3} \right\|^2\right)^{1/2} \\
    &\le 2^{1/4}\sqrt{27}\alpha_1(\mathbb{D})\left(\mathbb{E}_{\overline{Q}^{*}_{0,n}} \left\|\mathbb{D}^{-1}\frac{L_n'''(\widetilde{\theta})}{2n^{3/2}}(\mathbb{D}^{-1}y)^{\otimes 2} \right\|^2\right)^{1/2},
\end{align*}
where to obtain the final bound we use a Poincaré inequality, \Cref{Poincaré ineq}, after first observing that $\mathbb{E}_{\overline{Q}^{*}_{0,n}}\left[\frac{L_n'''(\widetilde{\theta})}{6n^{3/2}}(\mathbb{D}^{-1}y)^{\otimes 3}\right]=0$. This passage is justified because Gaussian measures satisfy the Poincaré inequality as proved in \cite[Proposition 4.1.1]{bakry2014analysis}. Returning to \cref{bound norm log L2}, we have:
\begin{align} \label{control norm}
    & \left(\mathbb{E}_{\overline{Q}^{*,\mathbb{D}\widetilde K_{0,n}^\mathbb{D}}_{0,n}}\left\| \sup_{||r||=1} \left \{ \left|\left<\mathbb{D}^{-1}\frac{L_n'''(\widetilde{\theta})}{2n^{3/2}}[\mathbb{D}^{-1}y,\mathbb{D}^{-1}y],r\right>\right|\right\}\right\|^4\right)^{1/4}\notag \\
     & \times \left(\left(\mathbb{E}_{\overline{Q}^{*,\mathbb{D}\widetilde K_{0,n}^\mathbb{D}}_{0,n}} \left\|\frac{L_n'''(\widetilde{\theta})}{6n^{3/2}}(\mathbb{D}^{-1}y)^{\otimes 3} \right\|^4\right)^{1/4}\right.\notag \\
     & \left. +\left(\mathbb{E}_{\overline{Q}^{*,\mathbb{D}\widetilde K_{0,n}^\mathbb{D}}_{0,n}}  \left\| \frac{1}{12n^2}\int_0^1(1-t)^3L_n''''\left(\widetilde{\theta}+t\frac{\mathbb{D}^{-1} y}{\sqrt{n}}\right)(\mathbb{D}^{-1}y)^{\otimes 4} \right\|^4\right)^{1/4}  \right. \notag \\ 
     &  \left. +\left(\mathbb{E}_{\overline{Q}^{*,\mathbb{D}\widetilde K_{0,n}^\mathbb{D}}_{0,n}} \left\| \frac{1}{12n^2}\int_0^1(1-t)^3L_n''''\left(\widetilde{\theta}-t\frac{\mathbb{D}^{-1} y}{\sqrt{n}}\right)(\mathbb{D}^{-1}y)^{\otimes 4} \right\|^4\right)^{1/4}\right) \notag \\
     & + \left(\mathbb{E}_{\overline{Q}^{*,\mathbb{D}\widetilde K_{0,n}^\mathbb{D}}_{0,n}}\left\| \sup_{||r||=1}\frac{1}  {2n^2}\int_0^1 \left<\mathbb{D}^{-1}(1-t)^2L_n''''\left(\widetilde{\theta}+t\frac{\mathbb{D}^{-1} y}{\sqrt{n}}\right)(\mathbb{D}^{-1}y)^{\otimes 3},r \right> dt \right\|^2 \right)^{1/2} \notag \\
     & + \left(\mathbb{E}_{\overline{Q}^{*,\mathbb{D}\widetilde K_{0,n}^\mathbb{D}}_{0,n}} \sup_{||r||=1}\frac{1}  {2n^2}\int_0^1\left| \left<\mathbb{D}^{-1}(1-t)^2L_n''''\left(\widetilde{\theta}-t\frac{\mathbb{D}^{-1} y}{\sqrt{n}}\right)(\mathbb{D}^{-1}y)^{\otimes 3},r \right> dt \right\|^2 \right)^{1/2} \notag \\
     & \le \left(\mathbb{E}_{\overline Q^{*,\mathbb{D}\widetilde K_{0,n}^\mathbb{D}}_{0,n}}\left\| \sup_{\substack{||\mathbb{D}u_i||=1, ||\mathbb{D}w||=1\\ i=1,2}} \frac{L_n'''(\widetilde{\theta})}{2n^{3/2}}[\|y\|u_i,w]\right\|^{4}\right)^{1/4} \notag \\
     & \times \left[ 2^{1/4}\sqrt{27}\alpha_1(\mathbb{D})\left(\mathbb{E}_{\overline Q^*_{0,n}}\left\|\sup_{\substack{||\mathbb{D}u_i||=1, ||\mathbb{D}w||=1\\ i=1,2}} \frac{L_n'''(\widetilde{\theta})}{2n^{3/2}}[\|y\|u_i,w]\right\|^2\right)^{1/2} \right. \notag \\
     & \left.+ \left(\mathbb{E}_{\overline Q^{*,\mathbb{D}\widetilde K_{0,n}^\mathbb{D}}_{0,n}}\left\|\sup_{\substack{||\mathbb{D}u_i||=1\\ i=1,2,3,4}}  \frac{1}{12n^2}\int_0^1(1-t)^3L_n''''\left(\widetilde{\theta}+t\frac{\mathbb{D}^{-1} y}{\sqrt{n}}\right)[\|y\|u_i]dt \right\|^4\right)^{1/4} \right.\notag \\
     &\left.  +  \left(\mathbb{E}_{\overline Q^{*,\mathbb{D}\widetilde K_{0,n}^\mathbb{D}}_{0,n}}\left\|\sup_{\substack{||\mathbb{D}u_i||=1\\ i=1,2,3,4}}  \frac{1}{12n^2}\int_0^1(1-t)^3L_n''''\left(\widetilde{\theta}-t\frac{\mathbb{D}^{-1} y}{\sqrt{n}}\right)[\|y\|u_i]dt \right\|^4\right)^{1/4} \right] \notag \\
     & + \left(\mathbb{E}_{\overline Q^{*,\mathbb{D}\widetilde K_{0,n}^\mathbb{D}}_{0,n}}\left\| \sup_{\substack{||\mathbb{D}u_i||=1, ||\mathbb{D}w||=1\\ i=1,2,3}} \frac{1}  {2n^2}\int_0^1(1-t)^2L_n''''\left(\widetilde{\theta}+t\frac{\mathbb{D}^{-1} y}{\sqrt{n}}\right)[\|y\|u_i,w]  dt \right\|^2\right)^{1/2} \notag \\
     & + \left(\mathbb{E}_{\overline Q^{*,\mathbb{D}\widetilde K_{0,n}^\mathbb{D}}_{0,n}}\left\| \sup_{\substack{||\mathbb{D}u_i||=1, ||\mathbb{D}w||=1\\ i=1,2,3}} \frac{1}  {2n^2}\int_0^1(1-t)^2L_n''''\left(\widetilde{\theta}-t\frac{\mathbb{D}^{-1} y}{\sqrt{n}}\right)[\|y\|u_i,w]  dt \right\|^2\right)^{1/2} \notag \\
     & \le\frac{L_{\mathbb{D},n}}{2n^{1/2}}\left(\mathbb{E}_{\overline Q^{*,\mathbb{D}\widetilde K_{0,n}^\mathbb{D}}_{0,n}} \| y\|^8\right)^{1/4} \left(2^{1/4}\sqrt{27}\alpha_1(\mathbb{D})\frac{L_{\mathbb{D},n}\left(\mathbb{E}_{\overline Q^*_{0,n}}\|y\|^{4}\right)^{1/2}}{2n^{1/2}} \right.\notag \\
     & \left.+ \frac{K_{\mathbb{D},n}\left(\mathbb{E}_{\overline Q^{*,\mathbb{D}\widetilde K_{0,n}^\mathbb{D}}_{0,n}} \| y\|^{16}\right)^{1/4}}{24n}\right)+\frac{K_{\mathbb{D},n}\left(\mathbb{E}_{\overline Q^{*,\mathbb{D}\widetilde K_{0,n}^\mathbb{D}}_{0,n}}\|y\|^6\right)^{1/2}}{3n}.
\end{align}
Then, what remains is the control of the norms $L^p, p=2,4$.

\begin{align*}
    & \left(\mathbb{E}_{\overline Q^{*,\mathbb{D}\widetilde K_{0,n}^\mathbb{D}}_{0,n}} \| y\|^8\right)^{1/4}   \le \left( 2\int\|y\|^8\overline q^*_{0,n}(\mathbb{D}^{-1}y)\det(\mathbb{D}^{-1})dy \right)^{1/4}  \\ &=\left( 2\int\|\mathbb{D}\widetilde h\|^8\overline q^*_{0,n}(\widetilde h)d\widetilde h \right)^{1/4} = \left(2 \int\|\mathbb{D}\widetilde \Omega_n^{1/2}z\|^8\phi(z,0,I_{d\times d})dz \right)^{1/4} \\
    &\le 210^{1/4}\text{Tr}[\widetilde \Omega_n^{1/2}\mathbb{D}^2\widetilde \Omega_n^{1/2}] \le 210^{1/4} p(\mathbb{D}), 
\end{align*}
\begin{align*}
    &\left(\mathbb{E}_{\overline Q^*_{0,n}}\|y\|^{4}\right)^{1/2}  = \left( \int\|y\|^4\overline q^*_{0,n}(\mathbb{D}^{-1}y)\det(\mathbb{D}^{-1})dy \right)^{1/2}  \\ 
    &=\left( \int\|\mathbb{D}\widetilde h\|^4\overline q^*_{0,n}(\widetilde h)d\widetilde h \right)^{1/2} = \left( \int\|\mathbb{D}\widetilde \Omega_n^{1/2}z\|^4\phi(z,0,I_{d\times d})dz
    \right)^{1/2}  \\ &\le \sqrt3\text{Tr}[\widetilde \Omega_n^{1/2}\mathbb{D}^2\widetilde \Omega_n^{1/2}] \le \sqrt3 p(\mathbb{D}), 
\end{align*}
\begin{align*}
    & \left(\mathbb{E}_{\overline Q^{*,\mathbb{D}\widetilde K_{0,n}^\mathbb{D}}_{0,n}} \| y\|^{16}\right)^{1/4} \le \left( 2\int\|y\|^{16}\overline q^*_{0,n}(\mathbb{D}^{-1}y)\det(\mathbb{D}^{-1})dy \right)^{1/4}  \\ 
    & =\left(2 \int\|\mathbb{D}\widetilde h\|^{16}\overline q^*_{0,n}(\widetilde h)d\widetilde h \right)^{1/4}= \left(2 \int\|\mathbb{D}\widetilde \Omega_n^{1/2}z\|^{16}\phi(z,0,I_{d\times d})dz\right)^{1/4} \\
    &\le 2^{1/4}38\text{Tr}[\widetilde \Omega_n^{1/2}\mathbb{D}^2\widetilde \Omega_n^{1/2}]^2 \le2^{1/4} 38p(\mathbb{D})^2, 
\end{align*}
\begin{align*}
   & \left(\mathbb{E}_{\overline Q^{*,\mathbb{D}\widetilde K_{0,n}^\mathbb{D}}_{0,n}}\|y\|^6\right)^{1/2} \le \left(2 \int\|y\|^6\overline q^*_{0,n}(\mathbb{D}^{-1}y)\det(\mathbb{D}^{-1})dy \right)^{1/2} \\
    &  = \left( 2\int\|\mathbb{D}\widetilde h\|^6\overline q^*_{0,n}(\widetilde h)d\widetilde h \right)^{1/2}= \left( 2\int\|\mathbb{D}\widetilde \Omega_n^{1/2}z\|^6\phi(z,0,I_{d\times d})dz \right)^{1/2} \\ 
    &\le \sqrt{30}\text{Tr}[\widetilde \Omega_n^{1/2}\mathbb{D}^2\widetilde \Omega_n^{1/2}]^{3/2} \le \sqrt{30}p(\mathbb{D})^{3/2},
\end{align*}
where $Z \sim N(0,I_{d \times d})$. In particular, in the last passage of each of the norms we can retrieve the definition of effective dimension by observing that we use the assumption $\alpha_1(\mathbb{D})\le1$. 
Then, using these evaluations in \cref{control norm} we obtain
\begin{align} \label{FI final bound}
    & \sqrt{FI_\mathbb{D}({Q}^{*,\widetilde K_{0,n}^\mathbb{D}}_{0,n,(1)}\,||\,{\Pi}^{\widetilde K_{0,n}^\mathbb{D}}_{0,n})} \notag \\
    & \le \frac{210^{1/4}L_{\mathbb{D},n}p(\mathbb{D})^2}{2n^{1/2}}\left(\frac{2^{1/4}\sqrt{3*27}L_{\mathbb{D},n}}{2n^{1/2}}+\frac{2^{1/4}38K_{\mathbb{D},n}p(\mathbb{D)}}{24n}\right) +\frac{\sqrt{30}K_{\mathbb{D},n}p(\mathbb{D})^{3/2}}{3n} 
\end{align}

To conclude we still have to define the log-Sobolev constant and this can be easily done using the Bakry-Émery criterion, \Cref{Bakry-Émery}, over the potential of the distirbution ${\pi}_{n}\left(\widetilde\theta + \frac{\mathbb{D}^{-1}y}{\sqrt{n}}\right)$, which is $U(\mathbb{D}^{-1}y) = -\log {\pi}_{n}\left(\widetilde\theta + \frac{\mathbb{D}^{-1}y}{\sqrt{n}}\right)$. We start by evaluating the Hessian of $U(\mathbb{D}^{-1}y)$
\begin{align} \label{Hessian symmetrized posterior}
    & - \frac{\partial^2 \log {\pi}_{n}\left(\widetilde\theta + \frac{\mathbb{D}^{-1}y}{\sqrt{n}}\right)}{\partial y\partial y^T} =  -  \mathbb{D}^{-1}\frac{L_n''\left(\widetilde \theta +\frac{\mathbb{D}^{-1}y}{\sqrt{n}}\right)}{n}\mathbb{D}^{-1} \notag \\
    &=  -\mathbb{D}^{-1}\frac{L_n''(\widetilde \theta)}{n} \mathbb{D}^{-1}- \mathbb{D}^{-1}\int_0^1 \frac{L_n'''\left(\widetilde \theta +t\frac{\mathbb{D}^{-1}y}{\sqrt{n}}\right)}{n^{3/2}} [\mathbb{D}^{-1}y]\mathbb{D}^{-1} dt \notag \\
    & \succeq \left(\alpha_1(\mathbb{D})^{-2} - \frac{L_{\mathbb{D},n}\|\widetilde h\|_\mathbb{D}}{n^{1/2}}\right)\times I_{d \times d} \succeq \left(\alpha_1(\mathbb{D})^{-2} - \frac{2L_{\mathbb{D},n}M_nd^{1/2}}{n^{1/2}}\right)\times I_{d\times d}
\end{align}
Completing \cref{Tv rist} with these results we conclude with:
\begin{align*}
   & \int|{\pi}^{\widetilde K_{0,n}^\mathbb{D}}_{0,n}(\widetilde{h})-{q}^{*,\widetilde K_{0,n}^\mathbb{D}}_{0,n,(1)}(\widetilde{h})|d\widetilde{h}  \\
   &\le \frac{\frac{210^{1/4}L_{\mathbb{D},n}p(\mathbb{D})^2}{2n^{1/2}}\left(\frac{2^{1/4}\sqrt{3*27}L_{\mathbb{D},n}}{2n^{1/2}}+\frac{2^{1/4}38K_{\mathbb{D},n}p(\mathbb{D)}}{24n}\right) +\frac{\sqrt{30}K_{\mathbb{D},n}p(\mathbb{D})^{3/2}}{3n}  }{\sqrt{\alpha_1(\mathbb{D})^{-2} - \frac{2L_{\mathbb{D},n}M_nd^{1/2}}{n^{1/2}}}}.
\end{align*}
\end{proof}

\subsubsection{Proof of the Kullback--Leibler and \texorpdfstring{$\alpha$-R{\'e}nyi}{alpha-Renyi}  divergence bound}
\begin{proof}
The proof follows the same strategy as that of previous section on the TV bound. The only difference is that we now consider
\begin{align*}
    & KL({Q}^*_{0,n,(1)}\,||\,{\Pi}_{0,n})   = Q_{0,n,(1)}^*(\widetilde K_{0,n}^\mathbb{D})KL({Q}^{*,\widetilde K_{0,n}^\mathbb{D}}_{0,n,(1)}\,||\,{\Pi}^{\widetilde K_{0,n}^\mathbb{D}}_{0,n}) \\
    & +  Q_{0,n,(1)}^*(\widetilde K_{0,n}^\mathbb{D})\log\frac{Q_{0,n,(1)}^*(\widetilde K_{0,n}^\mathbb{D})}{\Pi_{0,n}(\widetilde K_{0,n}^\mathbb{D})} + \int_{(\widetilde K_{0,n}^{\mathbb{D}})^c} \left(\log\frac{{q}^{*}_{0,n,(1)}(\widetilde h)}{{\pi}_{0,n}(\widetilde h)}\right) {q}^{*}_{0,n,(1)}(\widetilde h) d \widetilde h \\
    &\le  Q_{0,n,(1)}^*(\widetilde K_{0,n}^\mathbb{D})\frac{FI_\mathbb{D}({Q}^{*,\widetilde K_{0,n}^\mathbb{D}}_{0,n,(1)}\,||\,{\Pi}^{\widetilde K_{0,n}^\mathbb{D}}_{0,n})}{2\mu} +  Q_{0,n,(1)}^*(\widetilde K_{0,n}^\mathbb{D})\log\frac{Q_{0,n,(1)}^*(\widetilde K_{0,n}^\mathbb{D})}{\Pi_{0,n}(\widetilde K_{0,n}^\mathbb{D})}  \\
    & +\int_{(\widetilde K_{0,n}^{\mathbb{D}})^c} \left(\log\frac{{q}^{*}_{0,n,(1)}(\widetilde h)}{{\pi}_{0,n}(\widetilde h)}\right) {q}^{*}_{0,n,(1)}(\widetilde h) d\widetilde h,
\end{align*} 
where the first equality is obtained by first splitting the Kullback--Leibler divergence in $\widetilde K_{0,n}^\mathbb{D}$ and $(\widetilde K_{0,n}^{\mathbb{D}})^c$ and then observing that ${q}^*_{0,n,(1)}(\widetilde h)\mathds{1}_{\{\widetilde h \in \widetilde K_{0,n}^{\mathbb{D}}\}} =  Q_{0,n,(1)}^*(\widetilde K_{0,n}^\mathbb{D}){q}^{*,\widetilde K_{0,n}^\mathbb{D}}_{0,n,(1)}(\widetilde h)$ and ${\pi}_{0,n}(\widetilde h)\mathds{1}_{\{ \widetilde h \in \widetilde K_{0,n}^{\mathbb{D}}\}}= \Pi_{0,n}(\widetilde K_{0,n}^\mathbb{D}){\pi}^{\widetilde K_{0,n}^\mathbb{D}}_{0,n}(\widetilde h)$. This step is possible, since $\widetilde K_{0,n}^\mathbb{D}$ has nonempty interior and both $q^*_{0,n,(1)}$ and $\pi_{0,n}$ are continuous and strictly positive on $\widetilde K_{0,n}^\mathbb{D}$ , the conditional measures $Q^{*,\widetilde K_{0,n}^\mathbb{D}}_{0,n,(1)}$ and $\Pi^{\widetilde K_{0,n}^\mathbb{D}}_{0,n}$ are well defined and mutually absolutely continuous. Moreover, their density ratio is bounded on the compact set $\widetilde K_{0,n}^\mathbb{D}$, which ensures that
$\operatorname{KL}\bigl(Q^{*,\widetilde K_{0,n}^\mathbb{D}}_{0,n,(1)}\Vert\Pi^{\widetilde K_{0,n}^\mathbb{D}}_{0,n}\bigr)<\infty$.
Then, the last inequality is obtained using the $\operatorname{LSI}(\mu)$, \Cref{LSI}, with $\mu \in \mathbb{R}^+$ as the respective constant. 

First, we control the tail integral using \Cref{bound log posterior}:
\begin{align*}
    &T := \int_{(\widetilde K_{0,n}^{\mathbb{D}})^c} \left(\log\frac{{q}^{*}_{0,n,(1)}(\widetilde h)}{{\pi}_{0,n}(\widetilde h)}\right) {q}^{*}_{0,n,(1)}(\widetilde h) d \widetilde h  \\ 
    &\le  \|\mathbb{D}^{-1}\widetilde\Omega_n^{-1/2}\|_{\mathrm{op}}^2\int_{(\widetilde K_{0,n}^{\mathbb{D}})^c} ||\widetilde h||^2_\mathbb{D}{q}^{*}_{0,n,(1)}(\widetilde h)d\widetilde h + \int_{(\widetilde K_{0,n}^{\mathbb{D}})^c}s||\widetilde h||^{R}_\mathbb{D}{q}^{*}_{0,n,(1)}(\widetilde h)d\widetilde h \\
    &+C_{\widetilde \Omega_n, n}Q^*_{0,n,(1)}((\widetilde K^{\mathbb{D}}_{0,n})^c)\\
    & \overset{(*)}{=}\|\mathbb{D}^{-1}\widetilde\Omega_n^{-1/2}\|^2_\mathrm{op}\int_{(\widetilde K_{0,n}^{\mathbb{D}})^c} ||\widetilde h||^2_\mathbb{D}\overline{q}^{*}_{0,n}(\widetilde h)d\widetilde h + \int_{(\widetilde K_{0,n}^{\mathbb{D}})^c}s||\widetilde h||^{R}_\mathbb{D}\overline{q}^{*}_{0,n}(\widetilde h)d\widetilde h \\
    & +C_{\widetilde \Omega_n, n}\overline Q^*_{0,n}((\widetilde K^{\mathbb{D}}_{0,n})^c)  \\
    & \le \|\mathbb{D}^{-1}\widetilde\Omega_n^{-1/2}\|^2_\mathrm{op}\mathbb{E}_{_{\mathcal{N}(0,\widetilde \Omega_n)}}[||\widetilde h||_\mathbb{D}^4]^{1/2}\mathbb{P}_{\mathcal{N}(0,\widetilde \Omega_n)}(||\widetilde h||_\mathbb{D}>2M_n\sqrt{d})^{1/2}\\
    & +s\mathbb{E}_{_{\mathcal{N}(0,\widetilde \Omega_n)}}[||\widetilde h||^{2R}_\mathbb{D}]^{1/2}\mathbb{P}_{\mathcal{N}(0,\widetilde \Omega_n)}(||\widetilde h||_\mathbb{D}>2M_n\sqrt{d})^{1/2} + C_{\widetilde \Omega_n, n}\overline Q^*_{0,n}((\widetilde K^{\mathbb{D}}_{0,n})^c)\\
    & \le \sqrt{3}\|\mathbb{D}^{-1}\widetilde\Omega_n^{-1/2}\|^2_\mathrm{op}\alpha_1(\mathbb{D})^2p(\mathbb{D})n^{-\frac{c_0d}{4\alpha_1(\mathbb{D})^{2}}} +s\sqrt{C_{2R}}\alpha_1(\mathbb{D})^{R}p(\mathbb{D})^{R/2}n^{-\frac{c_0d}{4\alpha_1(\mathbb{D})^{2}}}\\
    & + C_{\widetilde \Omega_n, n}n^{-\frac{c_0d}{2\alpha_1(\mathbb{D})^{2}}},
\end{align*}
where $C_{\widetilde \Omega_n, n}=\log 2+\left|\frac{d}{2}\log(2\pi)+\frac{1}{2}\log\det\widetilde\Omega_n\right|$, $C_{2R} := 1\vee2^R\frac{\Gamma(R+\frac{1}{2})}{\sqrt{\pi}}$, with $\Gamma$ denoting the Gamma function, and $s>0$. In particular, the last inequality follows from  \Cref{gaussian decay mahalonobis} and the passage denoted by $(*)$ is obtained using the skew-symmetric invariance with respect to even functions on symmetric sets proved in \cite[Proposition 1.4]{azzalini2013skew}. Now, for the same $c_0$ defined in \Cref{c_0 rev-KL}, we have
\[
T=O_{P_0^n}\bigl((\|\mathbb{D}^{-1}\widetilde\Omega_n^{-1/2}\|^2_\mathrm{op}p(\mathbb{D})+p(\mathbb{D})^{R/2}+C_{\widetilde \Omega_n, n})\,n^{-2}\bigr).
\]
If $R$ is large, preserving the scaling regime $d=o(n^{1/2})$ may require a stronger lower bound on $c_0$ in \Cref{c_0 rev-KL}. Note, however, that this scenario would require $R>8$, which is typically uncommon. 
It remains to control the term involving the normalizing constants 
\begin{align}\label{bound normalizing constant KL 1}
    &Q_{0,n,(1)}^*(\widetilde K_{0,n}^\mathbb{D})\log\frac{ Q_{0,n,(1)}^*(\widetilde K_{0,n}^\mathbb{D})}{\Pi_{0,n}(\widetilde K_{0,n}^\mathbb{D})} \overset{(*)}{\le}  Q_{0,n,(1)}^*(\widetilde K_{0,n}^\mathbb{D})\left( \frac{ Q_{0,n,(1)}^*(\widetilde K_{0,n}^\mathbb{D})}{\Pi_{0,n}(\widetilde K_{0,n}^\mathbb{D})}-1 \right) \notag \\
    & = \frac{ Q_{0,n,(1)}^*(\widetilde K_{0,n}^\mathbb{D})}{\Pi_{0,n}(\widetilde K_{0,n}^\mathbb{D})}(Q_{0,n,(1)}^*(\widetilde K_{0,n}^\mathbb{D})-\Pi_{0,n}(\widetilde K_{0,n}^\mathbb{D})),
\end{align}
where in the passage denoted by $(*)$ we use $\log t\le t-1$. Then, with the assumption defined in the statement of this proposition and using \Cref{tails control post} with the same $c_0$ and $c_3$ as in \Cref{c_0 rev-KL} and $n$ sufficiently large, we have that $\Pi_{0,n}(\widetilde K_{0,n}^\mathbb{D})\ge 1/2$, leading to
\begin{align} \label{bound normalizing constant KL 2}
    &\frac{ Q_{0,n,(1)}^*(\widetilde K_{0,n}^\mathbb{D})}{\Pi_{0,n}(\widetilde K_{0,n}^\mathbb{D})}(Q_{0,n,(1)}^*(\widetilde K_{0,n}^\mathbb{D})-\Pi_{0,n}(\widetilde K_{0,n}^\mathbb{D}))  \le  2 |Q_{0,n,(1)}^*((\widetilde K_{0,n}^{\mathbb{D}})^c)-\Pi_{0,n}((\widetilde K_{0,n}^{\mathbb{D}})^c)| \notag \\ & \le 2(\Pi_{0,n}((\widetilde K_{0,n}^{\mathbb{D}})^c)+Q_{0,n,(1)}^*((\widetilde K_{0,n}^{\mathbb{D}})^c)).
\end{align}
For the control on $\Pi_{0,n}((\widetilde K_{0,n}^{\mathbb{D}})^c)$ we can use Lemma \ref{tails control post}, while for $Q_{0,n,(1)}^*((\widetilde K_{0,n}^{\mathbb{D}})^c)$ we can apply \cite[Proposition 6]{wang2004skew}, obtaining $Q_{0,n,(1)}^*((\widetilde K_{0,n}^{\mathbb{D}})^c)=\overline Q_{0,n}^*((\widetilde K_{0,n}^{\mathbb{D}})^c)$ and after that we can apply Lemma \ref{gaussian decay mahalonobis}. Therefore, we conclude
\begin{align*}
    Q_{0,n,(1)}^*(\widetilde K_{0,n}^\mathbb{D})\log\frac{ Q_{0,n,(1)}^*(\widetilde K_{0,n}^\mathbb{D})}{\Pi_{0,n}(\widetilde K_{0,n}^\mathbb{D})}\le 2\left(n^{-\frac{{c_0c_1d}}{2}}+n^{-\frac{c_0d}{2\alpha_1(\mathbb{D})^{2}}}\right),
\end{align*}
and taking $c_0$ and $c_3$ as defined in \Cref{c_0 rev-KL} we have that also this term is $O_{P^n_0}(n^{-2})$. 

To complete the argument, we need to bound the Fisher divergence arising from the application of the log-Sobolev inequality. Proceeding as in the proof of \Cref{Bound lap}, from \cref{FI final bound} we obtain the control on the Fisher divergence and from \cref{Hessian symmetrized posterior} we define the log-Sobolev constant. Finally, it follows that
\begin{align*}
& Q_{0,n,(1)}^*(\widetilde K_{0,n}^\mathbb{D})\frac{FI_\mathbb{D}({Q}^{*,\widetilde K_{0,n}^\mathbb{D}}_{0,n,(1)}\,||\,{\Pi}^{\widetilde K_{0,n}^\mathbb{D}}_{0,n})}{2\mu} 
 \le \frac{1}{2\mu} \mathbb{E}_{{Q}^{*,\widetilde K_{0,n}^\mathbb{D}}_{0,n,(1)}} \left\| \mathbb{D}^{-1}\nabla_{\widetilde h}\left(\log\frac{{q}^{*,\widetilde K_{0,n}^\mathbb{D}}_{0,n,(1)}(\widetilde h)}{{\pi}_{0,n}^{\widetilde K_{0,n}^\mathbb{D}}(\widetilde h)}\right)\right\|^2  \\
& \le   \frac{\frac{243\sqrt{105}}{8}
\frac{\alpha_1(\mathbb{D})^2
L_{\mathbb{D},n}^4 p(\mathbb{D})^4}{n^2}
+
\frac{361\sqrt{105}}{96}
\frac{L_{\mathbb{D},n}^2 K_{\mathbb{D},n}^2
p(\mathbb{D})^6}{n^3}
+
10\frac{K_{\mathbb{D},n}^2
p(\mathbb{D})^3}{n^2}}{2\left(\alpha_1(\mathbb{D})^{-2} - \frac{2L_{\mathbb{D},n}M_nd^{1/2}}{n^{1/2}}
\right)}.
\end{align*}

The corresponding bound for the $\alpha$-Rényi divergence, for $\alpha \in (0,1)$, follows immediately from 
\[
\mathcal{D}_{\alpha}(\cdot \,|\,| \cdot) \le KL(\cdot \,|\,| \cdot).
\]
\end{proof}
\subsection{Proof of Proposition \ref{Wasserstein skew-sym}}
\begin{proof}
    First of all, we observe that the control on 1-Wasserstein is obtained by controlling the 2-Wasserstein distance, since $W_{1,\mathbb{D}}(\cdot,\cdot)\le W_{2,\mathbb{D}}(\cdot,\cdot)$ by Jensen's inequality. So, we prove only the bound for 2-Wasserstein.
    
    We start by defining the 2-Wasserstein distance:
    \begin{align*}
        W_{2,\mathbb{D}}\left(\Pi_{0,n},Q^*_{0,n,(1)}\right) & \le W_{2,\mathbb{D}}\left(\Pi_{0,n}^{\widetilde K_{0,n}^\mathbb{D}},Q_{0,n,(1)}^{*,\widetilde K_{0,n}^\mathbb{D}}\right)+ W_{2,\mathbb{D}}\left(Q^*_{0,n,(1)},Q_{0,n,(1)}^{*,\widetilde K_{0,n}^\mathbb{D}}\right) \\
        & + W_{2,\mathbb{D}}\left(\Pi_{0,n},\Pi_{0,n}^{\widetilde K_{0,n}^\mathbb{D}}\right) =: U_{1,1} + U_{2,1} + U_{3,1},
    \end{align*}
where this inequality comes from the triangle inequality since the 2-Wasserstein is a distance on $\mathcal{P}_2(\mathbb{R}^d)$, which denotes the space of Borel probability measures on \(\mathbb{R}^d\) with finite second moment, and by \cite[ Gluing Lemma 2.1]{ambrosio2012user}.

Let us start with the analysis of term $U_{3,1}$, with respect to a Mahalanobis distance:
\begin{align} \label{tail post W2}
    W_{2,\mathbb{D}}^2\left(\Pi_{0,n},\Pi_{0,n}^{\widetilde K_{0,n}^\mathbb{D}}\right) = \inf_{\zeta \in \textit{Adm}(\Pi_{0,n},\Pi_{0,n}^{\widetilde K_{0,n}^\mathbb{D}})} \int \|x-y\|^2_\mathbb{D}d\zeta(x,y).
\end{align}
To bound this tail term, consider the following coupling:
\begin{align*}
    \zeta_0 = \Pi_{0,n}(\widetilde K_{0,n}^\mathbb{D})(Id,Id)_\#\Pi_{0,n}^{\widetilde K_{0,n}^\mathbb{D}} + (1-\Pi_{0,n}(\widetilde K_{0,n}^\mathbb{D}))
    (\Pi_{0,n}^{(\widetilde K_{0,n}^{\mathbb{D}})^c}\otimes \Pi_{0,n}^{\widetilde K_{0,n}^\mathbb{D}}).
\end{align*}
Then, we first verify that $\zeta_0$ is an admissible coupling, which then provides an upper bound for the infimum in \cref{tail post W2}. So, for two measurable sets $A, B \subseteq \mathbb{R}^d$ we have
\begin{align} \label{marginal post 1}
    \zeta_0(A\times \mathbb{R}^d) & =  \Pi_{0,n}(\widetilde K_{0,n}^\mathbb{D})(Id,Id)_\#\Pi_{0,n}^{\widetilde K_{0,n}^\mathbb{D}}(A\times \mathbb{R}^d) \notag \\
    &+ (1-\Pi_{0,n}(\widetilde K_{0,n}^\mathbb{D}))(\Pi_{0,n}^{(\widetilde K_{0,n}^{\mathbb{D}})^c}\otimes \Pi_{0,n}^{\widetilde K_{0,n}^\mathbb{D}})(A\times \mathbb{R}^d)\notag \\
    & =\Pi_{0,n}(\widetilde K_{0,n}^\mathbb{D})\Pi_{0,n}^{\widetilde K_{0,n}^\mathbb{D}}(A)+(1-\Pi_{0,n}(\widetilde K_{0,n}^\mathbb{D}))\Pi_{0,n}^{(\widetilde K_{0,n}^{\mathbb{D}})^c}(A)\notag \\
    & = \Pi_{0,n}(A)
\end{align}
\begin{align} \label{marginal post 2}
    \zeta_0(\mathbb{R}^d\times B) & = \Pi_{0,n}(\widetilde K_{0,n}^\mathbb{D})(Id,Id)_\#\Pi_{0,n}^{\widetilde K_{0,n}^\mathbb{D}}(\mathbb{R}^d\times B) \notag \\
    & + (1-\Pi_{0,n}(\widetilde K_{0,n}^\mathbb{D}))(\Pi_{0,n}^{(\widetilde K_{0,n}^{\mathbb{D}})^c}\otimes \Pi_{0,n}^{\widetilde K_{0,n}^\mathbb{D}})(\mathbb{R}^d\times B) \notag \\
    & = \Pi_{0,n}(\widetilde K_{0,n}^\mathbb{D})\Pi_{0,n}^{\widetilde K_{0,n}^\mathbb{D}}(B) + (1-\Pi_{0,n}(\widetilde K_{0,n}^\mathbb{D}))\Pi_{0,n}^{\widetilde K_{0,n}^\mathbb{D}}(B) \notag \\
    & = \Pi_{0,n}^{\widetilde K_{0,n}^\mathbb{D}}(B) .
\end{align}
Then, before coming back to \cref{tail post W2}, we note that $
\|x-y\|^2_\mathbb{D} \le 2\|x\|_\mathbb{D}^2+2\|y\|^2_\mathbb{D}$,
and that the component \((\mathrm{Id},\mathrm{Id})_\#\Pi^{\widetilde K_{0,n}^\mathbb{D}}_{0,n}\) is concentrated on the diagonal \(\{(x,y)\in\mathbb R^d\times\mathbb R^d:\ x=y\}\), where the quadratic cost vanishes. Hence,
\begin{align*}
    W_{2,\mathbb{D}}^2\left(\Pi_{0,n},\Pi_{0,n}^{\widetilde K_{0,n}^\mathbb{D}}\right) & = \inf_{\zeta \in \textit{Adm}\left(\Pi_{0,n},\Pi_{0,n}^{\widetilde K_{0,n}^\mathbb{D}}\right)} \int \|x-y\|^2_\mathbb{D}d\zeta(x,y)   \\ 
    & \le \int\|x-y\|^2_\mathbb{D}d(\Pi_{0,n}(\widetilde K_{0,n}^\mathbb{D})(Id,Id)_\#\Pi_{0,n}^{\widetilde K_{0,n}^\mathbb{D}}) \\
    &+ \int\int\|x-y\|^2_\mathbb{D}d( (1-\Pi_{0,n}(\widetilde K_{0,n}^\mathbb{D}))
    (\Pi_{0,n}^{(\widetilde K_{0,n}^{\mathbb{D}})^c}\otimes \Pi_{0,n}^{\widetilde K_{0,n}^\mathbb{D}})) \\ 
    & \le 2(1-\Pi_{0,n}(\widetilde K_{0,n}^\mathbb{D}))\int \int (\|x\|^2_\mathbb{D}+\|y\|^2_\mathbb{D})\pi_{0,n}^{(\widetilde K_{0,n}^{\mathbb{D}})^c}(x)\pi_{0,n}^{\widetilde K_{0,n}^\mathbb{D}}(y)dxdy \\
    & = 2 \Pi_{0,n}((\widetilde K_{0,n}^{\mathbb{D}})^c)\int\|x\|^2_\mathbb{D}\pi_{0,n}^{(\widetilde K_{0,n}^{\mathbb{D}})^c}(x)dx \\
    & + 2 \Pi_{0,n}((\widetilde K_{0,n}^{\mathbb{D}})^c)\int\|y\|^2_\mathbb{D}\pi_{0,n}^{\widetilde K_{0,n}^\mathbb{D}}(y)dy \\ 
    &\le 2 \int_{(\widetilde K_{0,n}^{\mathbb{D}})^c} \| x\|^2_\mathbb{D}\pi_{0,n}(x)dx + 8\Pi_{0,n}((\widetilde K_{0,n}^{\mathbb{D}})^c)M_n^2d \\
    & \le 2d^{1+\xi}n^{-\frac{c_0c_2d}{2}} + 8n^{-\frac{{c_0c_2d}}{2}}M_n^2d, \quad \text{for } \xi\geq 0,
\end{align*}
where in the last inequality we apply Lemma \ref{Lemma tail moment posterior} and so taking $c_0$ and $c_3$ defined in \cref{c_0 rev-KL 2} we obtain $U_{3,1} = O_{P^n_0}((d^{(1+\xi)/2}+M_n\sqrt{d})n^{-2})$, since from this assumption we obtain $U_{3,1}^2= O_{P^n_0}((d^{(1+\xi)}+M_n^2d)n^{-4})$, for $\xi\geq 0$. 

Now, we can repeat almost the same strategy for term $U_{2,1}$, where we define a similar transport plan: 
\begin{align*}
    \zeta_1 = Q^*_{0,n,(1)}(\widetilde K_{0,n}^\mathbb{D})(Id,Id)_\#Q_{0,n,(1)}^{*,\widetilde K_{0,n}^\mathbb{D}} + (1-Q^*_{0,n,(1)}(\widetilde K_{0,n}^\mathbb{D}))
    (Q_{0,n,(1)}^{*,(\widetilde K_{0,n}^{\mathbb{D}})^c}\otimes Q_{0,n,(1)}^{*,\widetilde K_{0,n}^\mathbb{D}}),
\end{align*}
where this transport plan is a coupling because it verifies the same marginalization property shown in \cref{marginal post 1} and \cref{marginal post 2}. Consequently, we have the following:
\begin{align*}
    & W_{2,\mathbb{D}}^2\left(Q^*_{0,n,(1)},Q_{0,n,(1)}^{*,\widetilde K_{0,n}^\mathbb{D}}\right) = \inf_{\zeta \in \textit{Adm}\left(Q^*_{0,n,(1)},Q_{0,n,(1)}^{*,\widetilde K_{0,n}^\mathbb{D}}\right)} \int \|x-y\|^2_\mathbb{D}d\zeta(x,y) \\
    & \le \int\|x-y\|^2_\mathbb{D}d(Q^*_{0,n,(1)}(\widetilde K_{0,n}^\mathbb{D})(Id,Id)_\#Q_{0,n,(1)}^{*,\widetilde K_{0,n}^\mathbb{D}}) \\
    &+ \int\int\|x-y\|^2_\mathbb{D}d( (1-Q^*_{0,n,(1)}(\widetilde K_{0,n}^\mathbb{D}))
    (Q_{0,n,(1)}^{*,(\widetilde K_{0,n}^{\mathbb{D}})^c}\otimes Q_{0,n,(1)}^{*,\widetilde K_{0,n}^\mathbb{D}})) \\ 
    & \le 2(1-Q^*_{0,n,(1)}(\widetilde K_{0,n}^\mathbb{D}))\int \int (\|x\|^2_\mathbb{D}+\|y\|^2_\mathbb{D})q^{*,(\widetilde K_{0,n}^{\mathbb{D}})^c}_{0,n,(1)}(x)q^{*,\widetilde K_{0,n}^\mathbb{D}}_{0,n,(1)}(y)dxdy \\
    & \overset{(*)}{=} 2 \overline Q^*_{0,n}((\widetilde K_{0,n}^{\mathbb{D}})^c)\int\|x\|^2_\mathbb{D}\overline q^{*,(\widetilde K_{0,n}^{\mathbb{D}})^c}_{0,n}(x)dx + 2 \overline Q^*_{0,n}((\widetilde K_{0,n}^{\mathbb{D}})^c)\int\|y\|^2_\mathbb{D}\overline q^{*,\widetilde K_{0,n}^\mathbb{D}}_{0,n}(y)dy \\ 
    &\le 2 \int_{(\widetilde K_{0,n}^{\mathbb{D}})^c} \| x\|^2_\mathbb{D}\overline q_{0,n}^*(x)dx + 8\overline Q^*_{0,n}((\widetilde K_{0,n}^{\mathbb{D}})^c)M_n^2d \\
    & \le 2 \int_0^\infty \mathbb{P}_{X\sim\mathcal{N}(0,\widetilde \Omega_n)}(\|X\|^2_\mathbb{D}\mathds{1}_{\{X\in (\widetilde K_{0,n}^{\mathbb{D}})^c\}}>t)dt+ 8\overline Q^*_{0,n}((\widetilde K_{0,n}^{\mathbb{D}})^c)M_n^2d \\
    & \le 2 \int_0^\infty \mathbb{P}_{X\sim\mathcal{N}(0,\widetilde \Omega_n)}(\|X\|^2_\mathbb{D}>\max\{ t, (2M_n\sqrt d)^2\})dt+ 8\overline Q^*_{0,n}((\widetilde K_{0,n}^{\mathbb{D}})^c)M_n^2d \\
    & \le 8M_n^2d\mathbb{P}_{X\sim\mathcal{N}(0,\widetilde \Omega_n)}(\|X\|^2_\mathbb{D}>4M_n^2d) + 2\int_{4M_n^2d}^\infty \mathbb{P}_{X\sim\mathcal{N}(0,\widetilde \Omega_n)}(\|X\|^2_\mathbb{D}>t) dt \\
    &+ 8\overline Q^*_{0,n}((\widetilde K_{0,n}^{\mathbb{D}})^c)M_n^2d\\
    & = 2\mathbb{E}_{X \sim \mathcal{N}(0,\widetilde \Omega_n)}\left(\|X\|^2_\mathbb{D}\mathds{1}_{\{ \|X\|^2_\mathbb{D}> 4M_n^2d\}}\right) + 8\overline Q^*_{0,n}((\widetilde K_{0,n}^{\mathbb{D}})^c)M_n^2d,
\end{align*}
where in the passage denoted by $(*)$ we are using the invariance for even functions over symmetric sets under skew-symmetric perturbation, \cite[Proposition 6]{wang2004skew}, i.e.  $Q^*_{0,n,(1)}((\widetilde K_{0,n}^{\mathbb{D}})^c) = \overline Q^*_{0,n}((\widetilde K_{0,n}^{\mathbb{D}})^c)$. Now we apply \Cref{gaussian decay mahalonobis}, obtaining
\begin{align} \label{w2 tail gauss}
    W_{2,\mathbb{D}}^2\left(Q^*_{0,n,(1)},Q_{0,n,(1)}^{*,\widetilde K_{0,n}^{\mathbb{D}}}\right)& \le  2\left(4M_n^2d+8\alpha_1(\mathbb D)^2\right)n^{-\frac{c_0d}{2\alpha_1(\mathbb{D})^{2}}}+8M_n^2dn^{-\frac{c_0d}{2\alpha_1(\mathbb{D})^{2}}},  
\end{align}
so for the same $c_0$ defined in \Cref{c_0 rev-KL 2} we have that $ U_{2,1} = O_{P_0^n}((M_n\sqrt{d}+1)n^{-2})$.

To complete the argument of this theorem, we need to derive a bound to the term $U_{1,1}$. However, by transportation-entropy (Talagrand) inequality, \Cref{Talagrand ineq}, and $\operatorname{LSI}(\mu)$, \Cref{LSI}, we obtain
\begin{align*}
     W_{2,\mathbb{D}}(Q^{*,\widetilde K_{0,n}^\mathbb{D}}_{0,n,(1)}, \Pi_{0,n}^{\widetilde K_{0,n}^\mathbb{D}}) & \le \sqrt{\frac{2KL(Q^{*,\widetilde K_{0,n}^\mathbb{D}}_{0,n,(1)}|| \Pi_{0,n}^{\widetilde K_{0,n}^\mathbb{D}})}{\mu}} \le \frac{1}{\mu} \sqrt{FI_\mathbb{D}(Q^{*,\widetilde K_{0,n}^\mathbb{D}}_{0,n,(1)}|| \Pi_{0,n}^{\widetilde K_{0,n}^\mathbb{D}})}.
\end{align*}
Applying the same strategy used to derive \cref{FI divergence}, we recover the bound in \cref{FI final bound}: 
\begin{align*}
    \sqrt{FI_\mathbb{D}(Q^{*,\widetilde K_{0,n}^\mathbb{D}}_{0,n,(1)}|| \Pi_{0,n}^{\widetilde K_{0,n}^\mathbb{D}})} & \le \frac{210^{1/4}L_{\mathbb{D},n}p(\mathbb{D})^2}{2n^{1/2}}\left(\frac{2^{1/4}\sqrt{3*27}L_{\mathbb{D},n}}{2n^{1/2}}+\frac{2^{1/4}38K_{\mathbb{D},n}p(\mathbb{D)}}{24n}\right) \\
    &+\frac{\sqrt{30}K_{\mathbb{D},n}p(\mathbb{D})^{3/2}}{3n}  .
\end{align*}
Using the log-Sobolev constant \(\mu\) from \cref{Hessian symmetrized posterior} and combining the preceding estimates, we obtain
\begin{align*}
    & U_{1,1 } \le \frac{\frac{210^{1/4}L_{\mathbb{D},n}p(\mathbb{D})^2}{2n^{1/2}}\left(\frac{2^{1/4}\sqrt{3*27}L_{\mathbb{D},n}}{2n^{1/2}}+\frac{2^{1/4}38K_{\mathbb{D},n}p(\mathbb{D)}}{24n}\right) +\frac{\sqrt{30}K_{\mathbb{D},n}p(\mathbb{D})^{3/2}}{3n}}{\alpha_1(\mathbb{D})^{-2} - \frac{2L_{\mathbb{D},n}M_nd^{1/2}}{n^{1/2}}}.
\end{align*}
\end{proof}

\subsection{Proof of Proposition \ref{reverse--KL q_1}}
\begin{proof}
The main difference from the previous proofs is the reversed order of the measures in the KL divergence. We apply the log-Sobolev inequality, \Cref{LSI}, with $\mu >0$: 
\begin{align} \label{split integral fisher posterior}
& KL(\Pi_{0,n}\,||\, Q^*_{0,n,(1)}  ) \overset{(*)}{=}  KL( \overline \Pi_{0,n}\,||\, \overline Q_{0,n}^* ) \notag\\
&  = \overline \Pi_{0,n}(\widetilde K_{0,n}^\mathbb{D})KL(\overline {\Pi}^{\widetilde K_{0,n}^\mathbb{D}}_{0,n}\,||\, \overline Q_{0,n}^{*,\widetilde K_{0,n}^\mathbb{D}})+\overline\Pi_{0,n}(\widetilde K_{0,n}^\mathbb{D})\log\frac{\overline\Pi_{0,n}(\widetilde K_{0,n}^\mathbb{D})}{ \overline Q_{0,n}^*(\widetilde K_{0,n}^\mathbb{D})} \notag  \\
    & +  \int_{(\widetilde K_{0,n}^{\mathbb{D}})^c} \left(\log \frac{\overline\pi_{0,n}(\widetilde h)}{\overline q^*_{0,n}(\widetilde h)} \right) \overline\pi_{0,n}(\widetilde h) d \widetilde h  \notag \\
    &\le \overline\Pi_{0,n}(\widetilde K_{0,n}^\mathbb{D})\frac{FI_{\widetilde\Omega_n^{-1/2}}(\overline {\Pi}^{\widetilde K_{0,n}^\mathbb{D}}_{0,n}\,||\, \overline{Q}^{*,\widetilde K_{0,n}^\mathbb{D}}_{0,n})}{2\mu} +  \overline\Pi_{0,n}(\widetilde K_{0,n}^\mathbb{D})\log\frac{\overline\Pi_{0,n}(\widetilde K_{0,n}^\mathbb{D})}{\overline Q_{0,n}^*(\widetilde K_{0,n}^\mathbb{D})} \notag \\
    & +\int_{(\widetilde K_{0,n}^{\mathbb{D}})^c} \left(\log \frac{\overline \pi_{0,n}(\widetilde h)}{\overline q^*_{0,n}(\widetilde h)} \right) \overline\pi_{0,n}(\widetilde h) d \widetilde h, 
\end{align}
where the passage with $(*)$ is justified by  \cite[Theorem 1]{pozza2026skew}. In this proposition it is convenient to work with the symmetrized version of the divergence for the calculations behind the log-Sobolev constant, arising in the last passage due to the $\operatorname{LSI}(\mu)$, \Cref{LSI}, since in this way it does not demand any additional requirements as \Cref{log-sob pos}. We first control the tail integral in \cref{split integral fisher posterior}.
Combining \Cref{bound log posterior},  Lemma \ref{Lemma tail moment posterior} and  \cite[Proposition 6]{wang2004skew}, which gives us $\overline\Pi_{0,n}((\widetilde K_{0,n}^{\mathbb{D}})^c) = \Pi_{0,n}((\widetilde K_{0,n}^{\mathbb{D}})^c)$, we obtain
\begin{align} \label{tail gaussian kl}
 T & :=  \int_{(\widetilde K_{0,n}^{\mathbb{D}})^c} \left(\log \frac{\overline \pi_{0,n}(\widetilde h)}{\overline q^*_{0,n}(\widetilde h)} \right) \overline\pi_{0,n}(\widetilde h) d \widetilde h \notag \\
 & \le \int_{(\widetilde K_{0,n}^{\mathbb{D}})^c} s\|\widetilde h\|_\mathbb{D}^{R}\pi_{0,n}(\widetilde h)d\widetilde h + \frac{1}{2}\int_{(\widetilde K_{0,n}^{\mathbb{D}})^c} \| \widetilde h\|_\mathbb{D}^2 \pi_{0,n}(\widetilde h) d\widetilde h + \overline C_{\widetilde \Omega_n, n} \Pi_{0,n}((\widetilde K_{0,n}^{\mathbb{D}})^c) \notag\\
  & \le sd^{\xi+\max\{1,R/2\}}n^{-\frac{c_0c_2d}{2}}+\frac{1}{2}d^{1+\xi}n^{-\frac{c_0c_2d}{2}} + \overline C_{\widetilde \Omega_n, n}n^{-\frac{{c_0c_2d}}{2}},
\end{align}
where $\overline C_{\widetilde \Omega_n, n}:=\left|\frac{d}{2}\log(2\pi)+\frac{1}{2}\log\det\widetilde\Omega_n\right|$ and $s>0,\xi\geq 0$.
So, for the same $c_0$ and $c_3$ defined in \Cref{c_0 rev-KL 2} and for $\xi\geq 0$ we have
\begin{align*}
    T = O_{P_0^n}((d^{\xi+\max\{1,R/2\}}+d^{1+\xi}+\overline C_{\widetilde \Omega_n, n})n^{-2}).
\end{align*}
Then we look at the term involving the masses in $\widetilde K_{0,n}^\mathbb{D}$, where we can apply the same ideas as in \cref{bound normalizing constant KL 1,bound normalizing constant KL 2}, except that now we have $\overline Q_{0,n}^*(\widetilde K_{0,n}^\mathbb{D})\ge 1/2$ using \Cref{gaussian decay mahalonobis} for the same $c_0$ in \Cref{c_0 rev-KL 2} and $n$ sufficiently large, obtaining 
\begin{align} \label{control mas rev-KL}
    \overline\Pi_{0,n}(\widetilde K_{0,n}^\mathbb{D})\log\frac{\overline\Pi_{0,n}(\widetilde K_{0,n}^\mathbb{D})}{ \overline Q_{0,n}^*(\widetilde K_{0,n}^\mathbb{D})} & \overset{(*)}{=}\Pi_{0,n}(\widetilde K_{0,n}^\mathbb{D})\log\frac{\Pi_{0,n}(\widetilde K_{0,n}^\mathbb{D})}{ \overline Q_{0,n}^*(\widetilde K_{0,n}^\mathbb{D})} \notag\\  
    & \le  2( \Pi_{0,n}((\widetilde K_{0,n}^{\mathbb{D}})^c)+\overline Q_{0,n}^*((\widetilde K_{0,n}^{\mathbb{D}})^c)) \notag \\
    & \le 2\left(n^{-\frac{{c_0c_2d}}{2}}+n^{-\frac{c_0d}{2}}\right),
\end{align}
where at $(*)$ we apply again  \cite[Proposition 6]{wang2004skew} and so taking $c_0$ and $c_3$ as defined in \Cref{c_0 rev-KL 2}  we conclude that also this term vanishes as $O_{P_0^n}(n^{-2})$.\\
Now, we focus on the integral over $\widetilde K_{0,n}^\mathbb{D}$ of \cref{split integral fisher posterior}, observing that what is inside the resulting Fisher divergence norm is precisely equal to what we obtain in \cref{norma quadrato},  for $\mathbb{D}=\widetilde\Omega_n^{-1/2}$ and $y = \widetilde\Omega_n^{-1/2}\widetilde h=\widetilde\Omega_n^{-1/2}\widetilde\Omega_n^{1/2}z=z$. From now on we work under whitened coordinates. The difference that we have to take into account with respect to the approach adopted in \Cref{Bound lap} is that we can no longer apply the hypercontractivity property since we are now integrating with respect to a general posterior distribution. This forces us to have a direct bound on the argument of the integral and not on the integral itself. In addition, for this argument we use the sharper bound for the hyperbolic tangent $| \tanh(x)|\le\min\{1,|x|\}$. Consequently, we start our analysis from \cref{norma quadrato}: 
\begin{align*}
    & \left\| \nabla_{z}\left(\log\frac{\overline q^{*,\widetilde K_{0,n}^{\mathbb{D}}}_{0,n}(\widetilde\Omega_n^{1/2}z)}{{\overline\pi}^{\widetilde K_{0,n}^{\mathbb{D}}}_{0,n}\left(\widetilde\Omega_n^{1/2}z\right)}\right)\right\| \le \sup_{||r||=1} \left \{ \left|\left<\frac{L_n'''(\tilde{\theta})}{2n^{3/2}}[\widetilde\Omega_n^{1/2}z,\widetilde\Omega_n^{1/2}z],\widetilde\Omega_n^{1/2}r\right>\right|\right\}  \notag \\
    & \min\left\{1,\left|\frac{L_n'''(\tilde{\theta})}{6n^{3/2}}(\widetilde\Omega_n^{1/2}z)^{\otimes 3}+  \frac{1}{12n^2}\int_0^1(1-t)^3L_n''''\left(\tilde{\theta}+t\frac{\widetilde\Omega_n^{1/2}z}{\sqrt{n}}\right)(\widetilde\Omega_n^{1/2}z)^{\otimes 4} dt \right.\right. \notag\\
    & \left. \left.-\frac{1}{12n^2}\int_0^1(1-t)^3 L_n''''\left(\tilde{\theta}-t\frac{\widetilde\Omega_n^{1/2}z}{\sqrt{n}}\right)(\widetilde\Omega_n^{1/2}z)^{\otimes 4} dt\right| \right\}  \notag\\
    & + \sup_{||r||=1} \frac{1}  {2n^2}\int_0^1\left| \left<(1-t)^2L_n''''\left(\tilde{\theta}+t\frac{\widetilde\Omega_n^{1/2}z}{\sqrt{n}}\right)[\widetilde\Omega_n^{1/2}z,\widetilde\Omega_n^{1/2}z,\widetilde\Omega_n^{1/2}z],\widetilde\Omega_n^{1/2}r \right>\right| dt\notag \\
     & +  \sup_{||r||=1} \frac{1}  {2n^2}\int_0^1\left| \left<(1-t)^2L_n''''\left(\tilde{\theta}-t\frac{\widetilde\Omega_n^{1/2}z}{\sqrt{n}}\right)[\widetilde\Omega_n^{1/2}z,\widetilde\Omega_n^{1/2}z,\widetilde\Omega_n^{1/2}z],\widetilde\Omega_n^{1/2}r \right>\right| dt \notag \\
     & \le \min\left\{\frac{2L_{d,n}M_n^2d}{n^{1/2}},\frac{8L^2_{d,n}M_n^5d^{5/2}}{3n} + \frac{4L_{d,n}K_{d,n}M_n^6d^3}{3n^{3/2}}\right\} + \frac{8K_{d,n}M_n^3d^{3/2}}{3n}
\end{align*}
We then square the preceding bound to control the integrand of the Fisher divergence, obtaining
\begin{align*}
    &\left\| \nabla_{z}\left(\log\frac{\overline q^{*,\widetilde K_{0,n}^{\mathbb{D}}}_{0,n}(\widetilde\Omega_n^{1/2}z)}{{\overline\pi}^{\widetilde K_{0,n}^{\mathbb{D}}}_{0,n}\left(\widetilde\Omega_n^{1/2}z\right)}\right)\right\|^2 \\ 
    &\le
\min\left\{
\frac{8L_{d,n}^2 M_n^4 d^2}{n},
\frac{256L_{d,n}^4 M_n^{10} d^5}{9n^2}
+
\frac{64L_{d,n}^2 K_{d,n}^2 M_n^{12} d^6}{9n^3}
\right\}
+
\frac{128K_{d,n}^2 M_n^6 d^3}{9n^2}.
\end{align*}
This bound also controls the whole Fisher divergence. Indeed, after taking the supremum over $\widetilde\Omega_n^{1/2}z\in \widetilde K_{0,n}^{\mathbb{D}}$ of the integrand, the remaining factor is the integral of a probability density over the ellipsoid $\widetilde K_{0,n}^\mathbb{D}$. Since ${\pi}^{\widetilde K_{0,n}^\mathbb{D}}_{0,n}$ is a probability density on $\widetilde K_{0,n}^{\mathbb{D}}$, its integral over $\widetilde K_{0,n}^{\mathbb{D}}$ equals one. 

We next determine the log-Sobolev constant. Here the reference measure is the Gaussian distribution $\overline Q^*_{0,n}$ and using the Bakry-Émery criterion, \Cref{Bakry-Émery}, on the potential of this distribution, which is $U(\widetilde h)=\frac{(\widetilde\Omega_n^{1/2}z)^T\widetilde \Omega_n^{-1}\widetilde\Omega_n^{1/2}z}{2}= \frac{z^Tz}{2}$, we obtain
\begin{align*}
    \frac{\partial^2U(\widetilde\Omega_n^{1/2}z)}{\partial z^T\partial z} =  I_{d \times d},
\end{align*}
leading to the log-Sobolev constant $\mu=1$. Then, combining these results, we obtain
\begin{align} \label{rate 3.3}
    & \frac{\overline\Pi_{0,n}(\widetilde K_{0,n}^\mathbb{D})}{2\mu}\int \left\| \nabla_{z}\left(\log\frac{\overline q^{*,\widetilde K_{0,n}^{\mathbb{D}}}_{0,n}(\widetilde\Omega_n^{1/2}z)}{{\overline\pi}^{\widetilde K_{0,n}^{\mathbb{D}}}_{0,n}\left(\widetilde\Omega_n^{1/2}z\right)}\right)\right\|^2\overline\pi_{0,n}^{\widetilde K_{0,n}^{\mathbb{D}}}(\widetilde\Omega_n^{1/2}z)\det( \widetilde\Omega_n^{1/2})dz \notag \\
    & \le \frac{1}{2\mu}\left[ \min \left\{
    \frac{8L_{d,n}^2 M_n^4 d^2}{n},
    \frac{256L_{d,n}^4 M_n^{10} d^5}{9n^2}
    +
    \frac{64L_{d,n}^2 K_{d,n}^2 M_n^{12} d^6}{9n^3}
    \right\} +
    \frac{128K_{d,n}^2 M_n^6 d^3}{9n^2}\right]\notag \\
    & = \frac{1}{2}\left[ \min\left\{
    \frac{8L_{d,n}^2 M_n^4 d^2}{n},
    \frac{256L_{d,n}^4 M_n^{10} d^5}{9n^2}
    +
    \frac{64L_{d,n}^2 K_{d,n}^2 M_n^{12} d^6}{9n^3}
    \right\}
    +
    \frac{128K_{d,n}^2 M_n^6 d^3}{9n^2}\right].
\end{align}
\end{proof}

\section{Proofs of theorem and corollaries for the Skew-cosh Laplace approximation} \label{app: skew-cos}

\subsection{Proof of Theorem \ref{TV q_2}}
\subsubsection{Proof of the TV bound}
\begin{proof}
The first part of the proof follows the argument used for \Cref{Bound lap}. We begin by decomposing the total variation distance:
\begin{align}\label{TV decomposition q2}
    &TV(\Pi_{0,n},Q^*_{0,n,(2)})=  \frac{1}{2}\int|\pi_{0,n}(\widetilde{h})-q^*_{0,n,(2)}(\widetilde{h})|d\widetilde{h} \notag \\
    & \leq\frac{1}{2} \int\left(|\pi_{0,n}(\widetilde{h})-\pi^{\widetilde K_{0,n}^\mathbb{D}}_{0,n}(\widetilde{h})|+|\pi^{\widetilde K_{0,n}^\mathbb{D}}_{0,n}(\widetilde{h})-q^{*,\widetilde K_{0,n}^\mathbb{D}}_{0,n,(2)}(\widetilde{h})|\right. \notag \\
    & \left. +|q^*_{0,n,(2)}(\widetilde{h})-q^{*,\widetilde K_{0,n}^\mathbb{D}}_{0,n,(2)}(\widetilde{h})|\right)d\widetilde{h},
\end{align} 
where $\pi^{\widetilde K_{0,n}^\mathbb{D}}_{0,n}$ is the same conditional density defined in \Cref{Bound lap} and similarly $q^{*,\widetilde K_{0,n}^\mathbb{D}}_{0,n,(2)}(\widetilde h) :=\frac{q^*_{0,n,(2)}(\widetilde{h})\mathds{1}_{\{\widetilde{h}\in\widetilde K_{0,n}^\mathbb{D}\}}}{\int q^*_{0,n,(2)}(w)\mathds{1}_{\{w\in\widetilde K_{0,n}^\mathbb{D}\}}dw}$.
The first term of \cref{TV decomposition q2} is bounded as in \Cref{Bound lap}, so for \Cref{tails control post} scales as $\int|\pi_{0,n}(\widetilde{h})-\pi^{\widetilde K_{0,n}^{\mathbb{D}}}_{0,n}(\widetilde{h})|d\widetilde{h}= 2\Pi_{0,n}((\widetilde K_{0,n}^{\mathbb{D}})^c)=O_{P_0^n}(n^{-2})$, for the same $c_0$ and $c_3$ as defined in \Cref{c_0 rev-KL}. Then, we analyze the third term of \cref{TV decomposition q2}:
\begin{align*}
    \int|q^*_{0,n,(2)}(\widetilde{h})-q^{*,\widetilde K_{0,n}^{\mathbb{D}}}_{0,n,(2)}(\widetilde{h})|d\widetilde{h} = 2\int_{(\widetilde K_{0,n}^{\mathbb{D}})^c} q^*_{0,n,(2)}(\widetilde h) d\widetilde h & \overset{(*)}{=} 2\int_{(\widetilde K_{0,n}^{\mathbb{D}})^c}\frac{\phi(\widetilde h,0,\widetilde \Omega_n)}{\mathbb{E}_{\mathcal{N}(0,\widetilde \Omega_n)}[J]} d\widetilde h \\
    & \le 2\overline Q_{0,n}^*((\widetilde K_{0,n}^{\mathbb{D}})^c),
\end{align*}
where the passage denoted by $(*)$ is justified by \cite[Proposition 2]{azzalini2003distributions}. Furthermore, the last inequality follows from $\cosh(\Delta_n(\widetilde h))\ge J(\widetilde h) \ge 1, \, \forall \, \widetilde h$ that leads to $\mathbb{E}[J(\widetilde h)]\ge1$ and so to the last bound. So, using \Cref{gaussian decay mahalonobis}, we can conclude that $\int|q^*_{0,n,(2)}(\widetilde{h})-q^{*,\widetilde K_{0,n}^{\mathbb{D}}}_{0,n,(2)}(\widetilde{h})|d\widetilde{h} = O_{P_0^n}(n^{-2})$, for the same $c_0$ as defined in \Cref{c_0 rev-KL}.

Lastly, we focus on the central term of \cref{TV decomposition q2}, where we apply again the scheme proposed in \Cref{Tv rist} based on the Pinsker's, \Cref{Pinsker ineq}, and log-Sobolev inequality, \Cref{LSI}:
\begin{align*}
     &\int|{\pi}^{\widetilde K_{0,n}^\mathbb{D}}_{0,n}(\widetilde{h})-{q}^{*,\widetilde K_{0,n}^{\mathbb{D}}}_{0,n,(2)}(\widetilde{h})|d\widetilde{h}=2\,TV({\Pi}^{\widetilde K_{0,n}^{\mathbb{D}}}_{0,n},{Q}^{*,\widetilde K_{0,n}^{\mathbb{D}}}_{0,n,(2)})  \\
     & {\leq} 2 \sqrt{\frac{1}{2}KL({Q}^{*,\widetilde K_{0,n}^{\mathbb{D}}}_{0,n,(2)}\,||\,{\Pi}^{\widetilde K_{0,n}^{\mathbb{D}}}_{0,n})}{\leq}\sqrt{\frac{{FI_{\widetilde\Omega_n^{-1/2}}({Q}^{*,\widetilde K_{0,n}^{\mathbb{D}}}_{0,n,(2)}\,||\,{\Pi}^{\widetilde K_{0,n}^{\mathbb{D}}}_{0,n})}}{\mu}} \\
     &= \sqrt{\frac{\int \left\| \nabla_{z}\left(\log\frac{{q}^{*,\widetilde K_{0,n}^{\mathbb{D}}}_{0,n,(2)}(\widetilde\Omega_n^{1/2}z)}{{\pi}^{\widetilde K_{0,n}^\mathbb{D}}_{0,n}(\widetilde\Omega_n^{1/2}z)}\right)\right\|^2 {q}^{*,\widetilde K_{0,n}^\mathbb{D}}_{0,n,(2)}(\widetilde\Omega_n^{1/2}z)\det(\widetilde\Omega_n^{1/2})dz}{\mu}},
\end{align*}
where $\mu \in \mathbb{R}^+$ stands for the log-Sobolev constant. In addition, for readability we recall the definition $\Delta_n(\widetilde\Omega_n^{1/2}z) = \frac{1}{2}\left( L_n(\widetilde \theta+ \frac{\widetilde\Omega_n^{1/2}z}{\sqrt{n}})- L_n(\widetilde \theta- \frac{\widetilde\Omega_n^{1/2}z}{\sqrt{n}}) \right) $.
We observe that for $\widetilde\Omega_n^{1/2}z\in \widetilde{K}_{0,n}^{\mathbb{D}}$, we have
\begin{align} \label{hyper representation skewing factor}
    w^*_{0,n}(\widetilde\Omega_n^{1/2}z)=\frac{e^{\Delta_n(\widetilde\Omega_n^{1/2}z)}}{2\cosh(\Delta_n(\widetilde\Omega_n^{1/2}z))}
\end{align}
and so $$J(\widetilde\Omega_n^{1/2}z)w^*_{0,n}(\widetilde\Omega_n^{1/2}z)=\frac{e^{\Delta_n(\widetilde\Omega_n^{1/2}z)}}{2}.$$ Thus
\begin{align*}
& \nabla_{z}\left(\log\frac{{q}^{*,\widetilde K_{0,n}^{\mathbb{D}}}_{0,n,(2)}(\widetilde\Omega_n^{1/2}z)}{{\pi}^{\widetilde K_{0,n}^{\mathbb{D}}}_{0,n}(\widetilde\Omega_n^{1/2}z)}\right)=\nabla_{z}\left[\log \phi(\widetilde\Omega_n^{1/2}z,0,\widetilde\Omega_n)+\Delta_n(\widetilde\Omega_n^{1/2}z)-L_n\left(\widetilde\theta+\frac{\widetilde\Omega_n^{1/2}z}{\sqrt{n}}\right)\right]\\
&=\nabla_{z}\left[\log \phi(\widetilde\Omega_n^{1/2}z,0,\widetilde\Omega_n)-\frac{L_n\left(\widetilde\theta+\frac{\widetilde\Omega_n^{1/2}z}{\sqrt{n}}\right)+L_n\left(\widetilde\theta-\frac{\widetilde\Omega_n^{1/2}z}{\sqrt{n}}\right)}{2}\right]\\
&= - z -\frac{\widetilde\Omega_n^{1/2}}{2\sqrt{n}}\left[L_n'\left(\widetilde\theta+\frac{\widetilde\Omega_n^{1/2}z}{\sqrt{n}}\right)-L_n'\left(\widetilde\theta-\frac{\widetilde\Omega_n^{1/2}z}{\sqrt{n}}\right)\right]\\
&=  -\frac{\widetilde\Omega_n^{1/2}}{4n^2} \int_0^1(1-t)^2L_n''''\left(\widetilde{\theta}+t\frac{  \widetilde\Omega_n^{1/2}z}{\sqrt{n}}\right)(\widetilde\Omega_n^{1/2}z)^{\otimes3}dt\\
&-\frac{\widetilde\Omega_n^{1/2}}{4n^2} \int_0^1(1-t)^2L_n''''\left(\widetilde{\theta}-t\frac{\widetilde\Omega_n^{1/2}z}{\sqrt{n}}\right)(\widetilde\Omega_n^{1/2}z)^{\otimes3}dt,
\end{align*}
where the last equality follows from  the following Taylor expansions of $L_n'(\theta\pm\frac{\widetilde\Omega_n^{1/2}z}{\sqrt{n}})/\sqrt{n}$ centered at $\widetilde\Omega_n^{1/2}z=0$.
\begin{align*}
 \frac{L_n'(\widetilde{\theta}+\frac{\widetilde\Omega_n^{1/2}z}{\sqrt{n}})}{\sqrt{n}}= & \frac{L_n'(\widetilde{\theta})}{\sqrt{n}}+  \frac{L_n''(\widetilde{\theta})}{n}\widetilde\Omega_n^{1/2}z+ \frac{L_n'''(\widetilde{\theta})}{2n^{3/2}} (\widetilde\Omega_n^{1/2}z)^{\otimes2}\\
&+\frac{1}{2n^2} \int_0^1(1-t)^2L_n''''\left(\widetilde{\theta}+t\frac{  \widetilde\Omega_n^{1/2}z}{\sqrt{n}}\right)(\widetilde\Omega_n^{1/2}z)^{\otimes3}dt \\
\frac{L_n'(\widetilde{\theta}-\frac{\widetilde\Omega_n^{1/2}z}{\sqrt{n}})}{\sqrt{n}}=
&  \frac{L_n'(\widetilde{\theta})}{\sqrt{n}}- \frac{L_n''(\widetilde{\theta})}{n}\widetilde\Omega_n^{1/2}z+ \frac{L_n'''(\widetilde{\theta})}{2n^{3/2}} (\widetilde\Omega_n^{1/2}z)^{\otimes2}\\
&-\frac{1}{2n^2} \int_0^1(1-t)^2L_n''''\left(\widetilde{\theta}-t\frac{  \widetilde\Omega_n^{1/2}z}{\sqrt{n}}\right)(\widetilde\Omega_n^{1/2}z)^{\otimes3}dt.
\end{align*}
Consequently, we obtain
\begin{align*}
    \left\| \nabla_{z}\left(\log\frac{{q}^{*,\widetilde K_{0,n}^\mathbb{D}}_{0,n,(2)}(\widetilde\Omega_n^{1/2}z)}{{\pi}^{\widetilde K_{0,n}^{\mathbb{D}}}_{0,n}(\widetilde\Omega_n^{1/2}z)}\right)\right\| & \leq \frac{K_{d,n}}{6n}\|z\|^3 = \frac{K_{d,n}}{6n}\|\widetilde\Omega_n^{-1/2}\widetilde h\|^3 = \frac{K_{d,n}}{6n}\|\widetilde h\|_\mathbb{D}^3 \\
    &\le \frac{4K_{d,n}M_n^3d^{3/2}}{3n}.
\end{align*}
This yields the following bound for the Fisher divergence:
\begin{align} \label{FI divergence cosh}
 \sqrt{\int \left\|\nabla_{z}\left(\log\frac{{q}^{*,\widetilde K_{0,n}^\mathbb{D}}_{0,n,(2)}(\widetilde\Omega_n^{1/2}z)}{{\pi}^{\widetilde K_{0,n}^\mathbb{D}}_{0,n}(\widetilde\Omega_n^{1/2}z)}\right)\right\|^2 {q}^{*,\widetilde K_{0,n}^\mathbb{D}}_{0,n,(2)}(\widetilde\Omega_n^{1/2}z)\det(\widetilde\Omega_n^{1/2})dz}  \le \frac{4K_{d,n}M_n^3d^{3/2}}{3n}
\end{align}
The last inequality follows from the uniform bound over the central region $\widetilde K_{0,n}^\mathbb{D}$, so the resulting bound naturally carries a dependence on $d$. Moreover, the remaining term is an integral of a probability distribution over the ellipsoid $\widetilde K_{0,n}^\mathbb{D}$ and by definition of ${q}^{*,\widetilde K_{0,n}^\mathbb{D}}_{0,n,(2)}$ the integral is equal to 1, which yields the claimed inequality.

Finally, to establish the log-Sobolev inequality, \Cref{LSI}, the argument again hinges on identifying a constant $\mu>0$ such that the negative Hessian of the log-density is uniformly bounded below, namely $ 
-\nabla^2_{\widetilde h}\,\log \overline\pi_{0,n}(\widetilde h)\;\succeq\;\mu\, \mathbb{D}^2.
$
Since we work in the standardized coordinates \(z=\widetilde\Omega_n^{-1/2}\widetilde h\), the Hessian lower bound is expressed in the Euclidean geometry. Equivalently, in the original coordinates, it corresponds to a lower bound proportional to \(\mathbb D^2\). We therefore begin by introducing the Hessian:
\begin{align} \label{Hessian symmetrized posterior 2}
    - \frac{\partial^2 \log \pi_{0,n}(\widetilde\Omega_n^{1/2}z)}{\partial z\partial z^T} & = -\widetilde\Omega_n^{1/2}\frac{L_n''(\widetilde \theta+\frac{\widetilde\Omega_n^{1/2}z}{\sqrt{n}})}{n}\widetilde\Omega_n^{1/2} \notag  \\
    & = -\widetilde\Omega_n^{1/2}\frac{L_n''(\widetilde \theta)}{n} \widetilde\Omega_n^{1/2}- \widetilde\Omega_n^{1/2}\left(\int_0^1 \frac{L_n'''(\widetilde \theta +t\frac{\widetilde\Omega_n^{1/2}z}{\sqrt{n}})}{n^{3/2}}\widetilde\Omega_n^{1/2}z dt\right) \widetilde\Omega_n^{1/2} \notag \\
    & \succeq \left(1 - \frac{L_{d,n}\|\widetilde\Omega_n^{1/2}z\|_\mathbb{D}}{n^{1/2}}\right)\times I_{d\times d} \succeq \left(1 - \frac{2L_{d,n}M_nd^{1/2}}{n^{1/2}}\right)\times I_{d\times d} 
\end{align}
Combining \cref{FI divergence cosh,Hessian symmetrized posterior 2}, we conclude with
\[
\begin{split}
    & \frac{1}{2}\int|{\pi}^{\widetilde K_{0,n}^\mathbb{D}}_{0,n}(\widetilde{h})-{q}^{*,\widetilde K_{0,n}^{\mathbb{D}}}_{0,n,(2)}(\widetilde{h})|d\widetilde{h}\le \frac{\frac{4K_{d,n}M_n^3d^{3/2}}{3n}}{2\sqrt{1 - \frac{2L_{d,n}M_nd^{1/2}}{n^{1/2}}}}.
\end{split}
\]
\end{proof} 
\noindent
\subsubsection{Proof of the Kullback--Leibler and \texorpdfstring{$\alpha$-R{\'e}nyi}{alpha-Renyi}  divergence bound}
\begin{proof}
The proof follows the same structure as \Cref{Bound lap} in the decomposition of the Kullback--Leibler divergence over the two regions $\widetilde K_{0,n}^\mathbb{D}$ and $(\widetilde K_{0,n}^{\mathbb{D}})^c$. The main differences concern, on one hand, the control of the tail contribution and, on the other hand, the treatment of the resulting Fisher divergence. In particular, while the tail term requires a separate argument, the Fisher divergence is controlled by following the strategy developed in the previous part controlling the total variation bound. In addition, we cannot directly apply the previous Cauchy–Schwarz argument under the Skew-cosh measure, after first observing that $\cosh (\Delta_n(\widetilde h))\ge J(\widetilde h) \ge1, \forall \, \widetilde h\in \mathbb{R}^d$ and so $Q_{0,n,(2)}^*((\widetilde K_{0,n}^{\mathbb{D}})^c)=\int_{(\widetilde K_{0,n}^{\mathbb{D}})^c}q_{0,n,(2)}^*(\widetilde h)d\widetilde h \overset{(*)}{=}\int_{(\widetilde K_{0,n}^{\mathbb{D}})^c}\frac{\phi(\widetilde h,0, \widetilde \Omega_n)}{\mathbb{E}_{\mathcal{N}(0,\widetilde \Omega_n)}[J]}d\widetilde h\le \int_{(\widetilde K_{0,n}^{\mathbb{D}})^c}\phi(\widetilde h,0,\widetilde \Omega_n)d\widetilde h=\overline Q_{0,n}^*((\widetilde K_{0,n}^{\mathbb{D}})^c)$. The equality denoted by $(*)$ follows from the skew-invariance of even functions with respect to centrally symmetric sets \cite[Proposition 1.4]{azzalini2013skew}. We begin by decomposing the Kullback--Leibler divergence over two regions:
    \begin{align*}
    KL({Q}^*_{0,n,(2)}\,||\,{\Pi}_{0,n})  & = Q_{0,n,(2)}^*(\widetilde K_{0,n}^{\mathbb{D}})KL({Q}^{*,\widetilde K_{0,n}^{\mathbb{D}}}_{0,n,(2)}\,||\,{\Pi}^{\widetilde K_{0,n}^{\mathbb{D}}}_{0,n})  \\
    & +  Q_{0,n,(2)}^*(\widetilde K_{0,n}^{\mathbb{D}})\log\frac{ Q_{0,n,(2)}^*(\widetilde K_{0,n}^{\mathbb{D}})}{\Pi_{0,n}(\widetilde K_{0,n}^{\mathbb{D}})}  \\
    & + \int_{(\widetilde K_{0,n}^{\mathbb{D}})^c} \left(\log\frac{{q}^{*}_{0,n,(2)}(\widetilde h)}{{\pi}_{0,n}(\widetilde h)}\right) {q}^{*}_{0,n,(2)}(\widetilde h) d\widetilde h \\
    &\le  Q_{0,n,(2)}^*(\widetilde K_{0,n}^{\mathbb{D}})\frac{FI_{\widetilde\Omega_n^{-1/2}}({Q}^{*,\widetilde K_{0,n}^{\mathbb{D}}}_{0,n,(2)}\,||\,{\Pi}^{\widetilde K_{0,n}^{\mathbb{D}}}_{0,n})}{2\mu} \\
    & +  Q_{0,n,(2)}^*(\widetilde K_{0,n}^{\mathbb{D}})\log\frac{ Q_{0,n,(2)}^*(\widetilde K_{0,n}^{\mathbb{D}})}{\Pi_{0,n}(\widetilde K_{0,n}^{\mathbb{D}})}  \\
    & +\int_{(\widetilde K_{0,n}^{\mathbb{D}})^c} \left(\log\frac{{q}^{*}_{0,n,(2)}(\widetilde h)}{{\pi}_{0,n}(\widetilde h)}\right) {q}^{*}_{0,n,(2)}(\widetilde h) d \widetilde h =: V_1 + V_2 + V_3.
\end{align*} 
We fist control $V_2$, where we replicate the scheme proposed in \cref{bound normalizing constant KL 1} and \cref{bound normalizing constant KL 2}, with the only difference that we have to substitute $ Q_{0,n,(1)}^*(\widetilde K_{0,n}^{\mathbb{D}})$ with $Q_{0,n,(2)}^*(\widetilde K_{0,n}^{\mathbb{D}})$, obtaining
\begin{align*}
    V_2 \le 2( \Pi_{0,n}((\widetilde K_{0,n}^{\mathbb{D}})^c)+ Q_{0,n,(2)}^*((\widetilde K_{0,n}^{\mathbb{D}})^c))\le 2( \Pi_{0,n}((\widetilde K_{0,n}^{\mathbb{D}})^c)+\overline Q_{0,n}^*((\widetilde K_{0,n}^{\mathbb{D}})^c)),
\end{align*}
where the last inequality follows from skew-symmetric invariance and the above mentioned property of $J(\widetilde h)$. Then, we can apply \Cref{gaussian decay mahalonobis,tails control post}, to obtain 
\begin{align*}
    V_2=Q_{0,n,(2)}^*(\widetilde K_{0,n}^{\mathbb{D}})\log\frac{ Q_{0,n,(2)}^*(\widetilde K_{0,n}^{\mathbb{D}})}{\Pi_{0,n}(\widetilde K_{0,n}^{\mathbb{D}})}\le 2\left(n^{-\frac{{c_0c_1d}}{2}}+n^{-\frac{c_0d}{2}}\right)
\end{align*}
and choosing $c_0$ and $c_3$ as in \Cref{c_0 rev-KL} we obtain $O_{P_0^n}(n^{-2})$. We next consider the tail contribution to the Kullback–Leibler divergence:
\begin{align*}
    V_3 
    & = \int_{(\widetilde K_{0,n}^{\mathbb{D}})^c}\log \frac{q_{0,n,(2)}^*(\widetilde h)}{\pi_{0,n}(\widetilde h)}q_{0,n,(2)}^*(\widetilde h)d\widetilde h \\
    & \le \int_{(\widetilde K_{0,n}^{\mathbb{D}})^c} \|\widetilde h\|^2_\mathbb{D}q_{0,n,(2)}^*(\widetilde h)d\widetilde h + \int_{(\widetilde K_{0,n}^{\mathbb{D}})^c} s\|\widetilde h\|^R_\mathbb{D}q_{0,n,(2)}^*(\widetilde h)d\widetilde h + C_{Q_2}Q_{0,n,(2)}^*((\widetilde K_{0,n}^{\mathbb{D}})^c)\\ 
    & \le \int_{(\widetilde K_{0,n}^{\mathbb{D}})^c} \|\widetilde h\|^2_\mathbb{D}\phi(\widetilde h,0,\widetilde \Omega_n)d\widetilde h + \int_{(\widetilde K_{0,n}^{\mathbb{D}})^c}s \|\widetilde h\|^R_\mathbb{D}\phi(\widetilde h,0,\widetilde \Omega_n)d\widetilde h+C_{Q_2}\overline Q_{0,n}^*((\widetilde K_{0,n}^{\mathbb{D}})^c)\\
    & = \mathbb{E}_{\mathcal{N}(0,\widetilde \Omega_n)}[\|\widetilde h \|^2_\mathbb{D}\mathds{1}_{\|\widetilde h\|_\mathbb{D}>2M_n\sqrt d}]+s\mathbb{E}_{\mathcal{N}(0,\widetilde \Omega_n)}[\|\widetilde h \|_\mathbb{D}^R\mathds{1}_{\|\widetilde h\|_\mathbb{D}>2M_n\sqrt d}] +C_{Q_2}\overline Q_{0,n}^*((\widetilde K_{0,n}^{\mathbb{D}})^c)\\
    & \le \mathbb{E}_{\mathcal{N}(0,\widetilde \Omega_n)}[\|\widetilde h \|_\mathbb{D}^4]^{1/2}\overline Q^*_{0,n}((\widetilde K_{0,n}^{\mathbb{D}})^c)^{1/2} + s\mathbb{E}_{\mathcal{N}(0,\widetilde \Omega_n)}[\|\widetilde h \|_\mathbb{D}^{2R}]^{1/2}\overline Q^*_{0,n}((\widetilde K_{0,n}^{\mathbb{D}})^c)^{1/2} \\
    &+C_{Q_2}\overline Q_{0,n}^*((\widetilde K_{0,n}^{\mathbb{D}})^c) \\ 
    &  \le n^{-\frac{c_0d}{4}}\left(\sqrt3d+s\sqrt{C_{2R}d^R}\right)+n^{-\frac{c_0d}{2}}C_{Q_2},
\end{align*}
where $C_{Q_2}:= \log 2+\left|\frac{d}{2}\log(2\pi)+\frac{1}{2}\log\det\widetilde\Omega_n+\log \int \phi(\widetilde{h},0,\widetilde \Omega_n)J(\widetilde h)d\widetilde h\right|$, $C_{2R}=1\vee2^R\frac{\Gamma(R+\frac{1}{2})}{\sqrt{\pi}}$, with $\Gamma(\cdot)$ denoting the Gamma function, and $s>0$. In order to obtain the bound we are using \Cref{gaussian decay mahalonobis}, and $\mathbb{E}_{\mathcal{N}(0,\widetilde \Omega_n)}[\|\widetilde h \|_\mathbb{D}^{2R}]\le C_{2R}\text{Tr}(I_{d\times d})^{R}= C_{2R}d^{R}$. So, taking $c_0$ as defined in \Cref{c_0 rev-KL} we have that $V_3=O_{P_0^n}\left(\left( d+d^{R/2}+C_{Q_2}\right)n^{-2}\right)$. 
Finally, in order to obtain the rate for the mass inside $\widetilde K_{0,n}^\mathbb{D}$ we can use \cref{FI divergence cosh}, which gives:
\begin{align*}
     \left\| \nabla_{z}\left(\log\frac{{q}^{*,\widetilde K_{0,n}^\mathbb{D}}_{0,n,(2)}(\widetilde\Omega_n^{1/2}z)}{{\pi}^{\widetilde K_{0,n}^\mathbb{D}}_{0,n}(\widetilde\Omega_n^{1/2}z)}\right)\right\|     &\le  \frac{4K_{d,n}M_n^3d^{3/2}}{3n},
\end{align*}
    leading to
    \begin{align*}
        FI_{\widetilde\Omega_n^{-1/2}}({Q}^{*,\widetilde K_{0,n}^\mathbb{D}}_{0,n,(2)}\,||\,{\Pi}^{\widetilde K_{0,n}^\mathbb{D}}_{0,n})\le \frac{16K_{d,n}^2M_n^6d^3}{9n^2}.
    \end{align*}
   Following the same argument used to derive \cref{Hessian symmetrized posterior 2}, we obtain
    \begin{equation*} 
    \begin{split}
    -\frac{\partial^2 \log \pi_{0,n}(\widetilde\Omega_n^{1/2}z)}{\partial z\partial z^T} & \succeq\left(1 - \frac{2L_{d,n}M_nd^{1/2}}{n^{1/2}}\right) \times I_{d\times d}
\end{split}
\end{equation*}
Combining these estimates, we have
    \begin{align*}
        &  V_1=Q_{0,n,(2)}^*(\widetilde K_{0,n}^\mathbb{D})\frac{FI_{\widetilde\Omega_n^{-1/2}}({Q}^{*,\widetilde K_{0,n}^\mathbb{D}}_{0,n,(2)}\,||\,{\Pi}^{\widetilde K_{0,n}^\mathbb{D}}_{0,n})}{2\mu}  \le \frac{\frac{16K_{d,n}^2M_n^6d^3}{9n^2}}{2\left(1 - \frac{2L_{d,n}M_nd^{1/2}}{n^{1/2}}\right)}.
    \end{align*} 

The corresponding bound for the $\alpha$-Rényi divergence, for $\alpha \in (0,1)$, follows immediately from 
\[
\mathcal{D}_{\alpha}(\cdot \,|\,| \cdot) \le KL(\cdot \,|\,| \cdot).
\]
    
\end{proof}

\subsection{Proof of Proposition \ref{Wasserstein q_2}}
\begin{proof}
The proof follows the strategy used for \Cref{Wasserstein skew-sym}. So, we start by defining the 2-Wasserstein distance:
    \begin{align*}
        W_{2,{\widetilde\Omega_n^{-1/2}}}\left(\Pi_{0,n},Q^*_{0,n,(2)}\right) & \le W_{2,{\widetilde\Omega_n^{-1/2}}}\left(\Pi_{0,n}^{\widetilde K_{0,n}^\mathbb{D}},Q_{0,n,(2)}^{*,\widetilde K_{0,n}^\mathbb{D}}\right)+ W_{2,{\widetilde\Omega_n^{-1/2}}}\left(Q^*_{0,n,(2)},Q_{0,n,(2)}^{*,\widetilde K_{0,n}^{\mathbb{D}}}\right) \\
        & + W_{2,{\widetilde\Omega_n^{-1/2}}}\left(\Pi_{0,n},\Pi_{0,n}^{\widetilde K_{0,n}^{\mathbb{D}}}\right) =: U_{1,2} + U_{2,2} + U_{3,2},
    \end{align*}
where this inequality comes from the triangle inequality since the 2-Wasserstein is a distance on $\mathcal{P}_2(\mathbb{R}^d)$ and by \cite[Gluing Lemma 2.1]{ambrosio2012user}. We note that $U_{3,2} = U_{3,1}$, with the only difference that here we use $\mathbb{D}=\widetilde\Omega_n^{-1/2}$, but the same argument remains applicable. So for the same choice of $c_0$ and $c_3$ as defined in \Cref{c_0 rev-KL 2} we have $U_{3,2}  = O_{P^n_0}((d^{(1+\xi)/2}+M_n\sqrt{d})n^{-2})$, for $\xi\geq 0$.

We now deal with $U_{2,2}^2$:
\begin{align*}
    W_{2,{\widetilde\Omega_n^{-1/2}}}^2\left(Q^*_{0,n,(2)},Q_{0,n,(2)}^{*,\widetilde K_{0,n}^{\mathbb{D}}}\right) = \inf_{\zeta \in \textit{Adm}(Q^*_{0,n,(2)},Q_{0,n,(2)}^{*,\widetilde K_{0,n}^\mathbb{D}})} \int \|x-y\|_\mathbb{D}^2d\zeta(x,y).
\end{align*}
To bound this tail term of our Skew-cosh Laplace approximation, first we define $Q^*_{0,n,(2)}(A)=\int_{A}q^*_{0,n,(2)}(\widetilde h)d\widetilde h$ and $Q^{*,\widetilde K_{0,n}^\mathbb{D}}_{0,n,(2)}(A) = \frac{Q^*_{0,n,(2)}(A\cap\widetilde K_{0,n}^\mathbb{D})}{Q^*_{0,n,(2)}(\widetilde K_{0,n}^{\mathbb{D}})}$ for $A\subseteq\mathbb{R}^d $, and to simplify the calculations we define the following coupling: 
\begin{align*}
    \zeta_2 = Q^*_{0,n,(2)}(\widetilde K_{0,n}^\mathbb{D})(Id,Id)_\#Q_{0,n,(2)}^{*,\widetilde K_{0,n}^\mathbb{D}} + (1-Q^*_{0,n,(2)}(\widetilde K_{0,n}^\mathbb{D}))
    (Q_{0,n,(2)}^{*,(\widetilde K_{0,n}^{\mathbb{D}})^c}\otimes Q_{0,n,(2)}^{*,\widetilde K_{0,n}^{\mathbb{D}}}).
\end{align*}
In particular, this is a coupling because the two marginals are exactly the entire distribution and the distribution restricted to the ellipsoid $\widetilde K_{0,n}^\mathbb{D}$. In fact, the proof of this property follows exactly the same steps shown in \cref{marginal post 1} and \cref{marginal post 2}. So, we can conclude with the result proposed in \cref{w2 tail gauss}, but first notice that we can adopt the same steps because $Q^*_{0,n,(2)}((\widetilde K_{0,n}^{\mathbb{D}})^c) \le \overline Q_{0,n}^*((\widetilde K_{0,n}^{\mathbb{D}})^c)$ due to the fact that 
$\cosh (\Delta_n(\widetilde h))\ge J(\widetilde h) \ge1, \forall \, \widetilde h\in \mathbb{R}^d$ and also $\int_{(\widetilde K_{0,n}^{\mathbb{D}})^c}\|\widetilde h\|^2_\mathbb{D}q_{0,n,(2)}^*(\widetilde h)d\widetilde h = \int_{(\widetilde K_{0,n}^{\mathbb{D}})^c}\|\widetilde h\|^2_\mathbb{D}\frac{\phi(\widetilde h,0, \widetilde \Omega_n)}{\mathbb{E}_{\mathcal{N}(0,\widetilde \Omega_n)}[J]}d\widetilde h\le \int_{(\widetilde K_{0,n}^{\mathbb{D}})^c}\|\widetilde h\|^2_\mathbb{D}\phi(\widetilde h,0,\widetilde \Omega_n)d\widetilde h$. Indeed, from these observations, we conclude that: 
\begin{align*}
    W_{2,{\widetilde\Omega_n^{-1/2}}}^2\left(Q^*_{0,n,(2)},Q_{0,n,(2)}^{*,\widetilde K_{0,n}^{\mathbb{D}}}\right) \le2\left(4M_n^2d+8\right)n^{\frac{-c_0d}{2}}+8M_n^2dn^{-\frac{c_0d}{2}},
\end{align*}
 so for the same $c_0$ defined in \Cref{c_0 rev-KL 2} we have $U_{2,2} = O_{P_0^n}((M_n\sqrt{d}+1)n^{-2})$. Here, the only difference with respect to \cref{w2 tail gauss} is that we are using $\mathbb{D} = \widetilde\Omega_n^{-1/2}$ and this implies that $\alpha_1(\widetilde\Omega_n^{-1/2})^2=1$.

To conclude the proof, it remains to control the term $U_{1,2}$. This can be done by combining  Talagrand inequality, \Cref{Talagrand ineq}, and the log-Sobolev inequality, \Cref{LSI}. The resulting argument follows the same steps used in the control of the total variation distance in this theorem. Consequently, we have
\begin{align*}
     W_{2,{\widetilde\Omega_n^{-1/2}}}(\Pi_{0,n}^{\widetilde K_{0,n}^\mathbb{D}},Q^{*,\widetilde K_{0,n}^{\mathbb{D}}}_{0,n,(2)}) & \le \sqrt{\frac{2KL(Q^{*,\widetilde K_{0,n}^{\mathbb{D}}}_{0,n,(2)}|| \Pi_{0,n}^{\widetilde K_{0,n}^{\mathbb{D}}})}{\mu}} \le \frac{1}{\mu} \sqrt{FI_{{\widetilde\Omega_n^{-1/2}}}(Q^{*,\widetilde K_{0,n}^{\mathbb{D}}}_{0,n,(2)}|| \Pi_{0,n}^{\widetilde K_{0,n}^{\mathbb{D}}})}
\end{align*}
and using \cref{FI divergence cosh} and \cref{Hessian symmetrized posterior 2} we conclude: 
\begin{align*}
    & W_{{2,{\widetilde\Omega_n^{-1/2}}}}(\Pi_{0,n}^{\widetilde K_{0,n}^{\mathbb{D}}},Q^{*,\widetilde K_{0,n}^{\mathbb{D}}}_{0,n,(2)}) \le \frac{\frac{4K_{d,n}M_n^3d^{3/2}}{3n}}{1 - \frac{2L_{d,n}M_nd^{1/2}}{n^{1/2}}}.
\end{align*}

Lastly, we observe that the control on 1-Wasserstein is obtained controlling the 2-Wasserstein distance since $W_{1,{\widetilde\Omega_n^{-1/2}}}(\cdot,\cdot)\le W_{2,{\widetilde\Omega_n^{-1/2}}}(\cdot,\cdot)$, by Jensen's inequality.
\end{proof}

\subsection{Proof of Proposition \ref{KL rev q2}}
\begin{proof}
The proof of this proposition follows a different approach compared to \Cref{reverse--KL q_1}, since here we no longer symmetrize the Kullback--Leibler divergence. This choice is justified by an equal result in the control of the resulting Fisher divergence in the central region, but a log-Sobolev constant that requires a less stringent condition, due to a cancelation of terms induced by the hyperbolic correction. Then, the decomposition into the central region and its complement is
\begin{align*} 
& KL(\Pi_{0,n}\,||\, Q^*_{0,n,(2)}  )  =  \Pi_{0,n}(\widetilde K_{0,n}^\mathbb{D})KL( {\Pi}^{\widetilde K_{0,n}^\mathbb{D}}_{0,n}\,||\,  Q_{0,n,(2)}^{*,\widetilde K_{0,n}^\mathbb{D}}) +\Pi_{0,n}(\widetilde K_{0,n}^\mathbb{D})\log\frac{\Pi_{0,n}(\widetilde K_{0,n}^\mathbb{D})}{  Q_{0,n,(2)}^*(\widetilde K_{0,n}^\mathbb{D})} \notag  \\
    & +  \int_{(\widetilde K_{0,n}^{\mathbb{D}})^c} \left(\log \frac{\pi_{0,n}(\widetilde h)}{ q^*_{0,n,(2)}(\widetilde h)} \right) \pi_{0,n}(\widetilde h) d \widetilde h  \notag \le \Pi_{0,n}(\widetilde K_{0,n}^\mathbb{D})\frac{FI_{\widetilde\Omega_n^{-1/2}}({\Pi}^{\widetilde K_{0,n}^\mathbb{D}}_{0,n}\,||\, {Q}^{*,\widetilde K_{0,n}^\mathbb{D}}_{0,n,(2)})}{2\mu}  \notag \\
    & +  \Pi_{0,n}(\widetilde K_{0,n}^\mathbb{D})\log\frac{\Pi_{0,n}(\widetilde K_{0,n}^\mathbb{D})}{Q_{0,n,(2)}^*(\widetilde K_{0,n}^\mathbb{D})} +\int_{(\widetilde K_{0,n}^{\mathbb{D}})^c} \left(\log \frac{ \pi_{0,n}(\widetilde h)}{ q^*_{0,n,(2)}(\widetilde h)} \right) \pi_{0,n}(\widetilde h) d \widetilde h, 
\end{align*}
Although we apply the log-Sobolev inequality directly to the non-symmetrized distributions restricted to the central region, the tail contribution can still be controlled through skew-symmetric invariance. Indeed, the density ratio coincides with that of the corresponding symmetrized distributions and is therefore even.
Indeed, we can apply the same strategy adopted in \Cref{reverse--KL q_1}, since we recall that $\overline q^*_{0,n,(2)}(\widetilde h) = \frac{\phi(\widetilde h,0, \widetilde \Omega_n)}{\mathbb{E}_{\mathcal{N}(0,\widetilde \Omega_n)}[J]}$  holds in the tails, from \cref{hyperbolic correction}. We observe that  $\cosh (\Delta_n(\widetilde h))\ge J(\widetilde h) \ge1, \forall \, \widetilde h\in \mathbb{R}^d$ and so $ Q_{0,n,(2)}^*((\widetilde K_{0,n}^{\mathbb{D}})^c)=\int_{(\widetilde K_{0,n}^{\mathbb{D}})^c}\ q_{0,n,(2)}^*(\widetilde h)d\widetilde h \overset{(*)}{=} \int_{(\widetilde K_{0,n}^{\mathbb{D}})^c}\frac{\phi(\widetilde h,0, \widetilde \Omega_n)}{\mathbb{E}_{\mathcal{N}(0,\widetilde \Omega_n)}[J]}d\widetilde h\le \int_{(\widetilde K_{0,n}^{\mathbb{D}})^c}\phi(\widetilde h,0,\widetilde \Omega_n)d\widetilde h=\overline Q_{0,n}^*((\widetilde K_{0,n}^{\mathbb{D}})^c)$, where $(*)$ follows from the skew-invariance for even functions over centrally symmetric sets \cite[Proposition 6]{wang2004skew}. Thus, we conclude from \cref{tail gaussian kl} that for the same $c_0$ and $c_3$ as in \Cref{c_0 rev-KL 2}, the tail contribution is of order $O_{P_0^n}((d^{\xi+\max\{1,R/2\}}+d^{1+\xi}+\overline C_{Q_2})n^{-2})$, for $\overline C_{Q_2}:= \left|\frac{d}{2}\log(2\pi)+\frac{1}{2}\log\det\widetilde\Omega_n+\log \int \phi(\widetilde{h},0,\widetilde \Omega_n)J(\widetilde h)d\widetilde h\right|$. 

Then, to deal with the terms involving the truncated normalizing constants we apply the same strategy as in \cref{control mas rev-KL}:
\begin{align*}
    \Pi_{0,n}(\widetilde K_{0,n}^{\mathbb{D}})\log\frac{\Pi_{0,n}(\widetilde K_{0,n}^{\mathbb{D}})}{ Q_{0,n,(2)}^*(\widetilde K_{0,n}^{\mathbb{D}})} &  \le  2( \Pi_{0,n}((\widetilde K_{0,n}^{\mathbb{D}})^c)+\overline Q_{0,n,(2)}^*((\widetilde K_{0,n}^{\mathbb{D}})^c))\\
    & \le  2( \Pi_{0,n}((\widetilde K_{0,n}^{\mathbb{D}})^c)+\overline Q_{0,n}^*((\widetilde K_{0,n}^{\mathbb{D}})^c)) \\
    &\le  2\left(n^{-\frac{{c_0c_2d}}{2}}+n^{-\frac{c_0d}{2}}\right),
\end{align*}
so taking the same $c_0$ and $c_3$ as in \Cref{c_0 rev-KL 2} we have a decay of order $O_{P_0^n}(n^{-2})$.  

We now focus on the central region where the argument follows the strategy used in the proof of \Cref{TV q_2}. In particular, the same pointwise gradient bound used to establish \cref{FI divergence cosh} also applies to the reversed density ratio, since $
\nabla_z\log\frac{\pi_{0,n}^{\widetilde K_{0,n}^\mathbb{D}}}{q_{0,n,(2)}^{\widetilde K_{0,n}^\mathbb{D}}} = -\nabla_z\log\frac{q_{0,n,(2)}^{\widetilde K_{0,n}^\mathbb{D}}}{\pi_{0,n}^{\widetilde K_{0,n}^\mathbb{D}}}$. Therefore
\begin{align*}
    FI_{\widetilde\Omega_n^{-1/2}}({\Pi}^{\widetilde K_{0,n}^\mathbb{D}}_{0,n}\,||\, {Q}^{*,\widetilde K_{0,n}^\mathbb{D}}_{0,n,(2)})\le \frac{16K_{d,n}^2M_n^6d^3}{9n^2}.
\end{align*} 
To determine the log-Sobolev constant, we use the interpretation of the skewing factor given in \cref{hyper representation skewing factor}, which leads to the following simplification inside $\widetilde K_{0,n}^{\mathbb{D}}$
\begin{align*}
    q^{*}_{0,n,(2)}(\widetilde\Omega_n^{1/2}z)&\propto2\phi(\widetilde\Omega_n^{1/2}z,0,\widetilde\Omega_n) \cosh(\Delta_n(\widetilde\Omega_n^{1/2}z))w^*_{0,n}(\widetilde\Omega_n^{1/2}z)\\
    &=\phi(\widetilde\Omega_n^{1/2}z,0,\widetilde\Omega_n) e^{\Delta_n(\widetilde\Omega_n^{1/2}z)},
\end{align*}
leading to the following study of the potential
\begin{align*}
    &-\frac{\partial^2\log q_{0,n,(2)}^{*}(\widetilde\Omega_n^{1/2}z)}{\partial z^T\partial z}  = I_{d\times d}-\frac{\widetilde\Omega_n^{1/2}}{2n}\left(L_n''\left(\widetilde \theta+ \frac{\widetilde\Omega_n^{1/2}z}{\sqrt{n}}\right)- L_n''\left(\widetilde \theta- \frac{\widetilde\Omega_n^{1/2}z}{\sqrt{n}}\right) \right)\widetilde\Omega_n^{1/2}  \\ 
    &= I_{d\times d}-\frac{\widetilde\Omega_n^{1/2}}{2}\left( \int^1_0\left[\frac{L_n'''\left(\widetilde \theta+ t\frac{\widetilde\Omega_n^{1/2}z}{\sqrt{n}}\right)}{n^{3/2}}+ \frac{L_n'''\left(\widetilde \theta- t\frac{\widetilde\Omega_n^{1/2}z}{\sqrt{n}}\right)}{n^{3/2}}\right]\widetilde\Omega_n^{1/2}zdt\right)\widetilde\Omega_n^{1/2} \\
    & \succeq \left(1 - \frac{L_{d,n}\|\widetilde\Omega_n^{1/2}z\|_\mathbb{D}}{n^{1/2}}\right)\times I_{d\times d} \succeq \left(1 - \frac{2L_{d,n}M_nd^{1/2}}{n^{1/2}}\right)\times I_{d\times d}
\end{align*}
When we combine these two results we obtain:
\begin{align*}
\Pi_{0,n}(\widetilde K_{0,n}^{\mathbb{D}})\frac{FI_{\widetilde\Omega_n^{-1/2}}({\Pi}^{\widetilde K_{0,n}^\mathbb{D}}_{0,n}\,||\, {Q}^{*,\widetilde K_{0,n}^\mathbb{D}}_{0,n,(2)})}{2\mu}  & \le \frac{\frac{16K_{d,n}^2M_n^6d^3}{9n^2}}{2\left(1 - \frac{2L_{d,n}M_nd^{1/2}}{n^{1/2}}\right)}.
\end{align*}
\end{proof}

\section{Assumptions and proofs of the Bernstein-von Mises theorems} \label{app: Bvm}

\subsection{Assumptions of Theorem \ref{BvM skew-lap} and Theorem \ref{BvM Skew-cosh}}\label{app: assump BvM}
\ifnum\AOSVersion=2\relax
  \setcounterref{assumption}{inf norm fin operator}
\fi

In this section, we present the assumptions needed in \Cref{BvM skew-lap} and \Cref{BvM Skew-cosh} using the notation defined in \Cref{sec:bvm}.

\begin{assumption} \label{unique proj}
    The pseudo-true parameter $\theta^* \in \Theta$ defined in \Cref{sec:norms_and_derivatives} is unique. 
\end{assumption}

\begin{assumption} \label{diff log-posterior 1}
     For $M_n^* = \sqrt{c_4\log \delta_n}$ and $c_4>0$, with $P_0^n$-probability tending to one, $L_n$ is finite and four times differentiable on an open subset of $\Theta$, containing 
     \[
    \left\{\theta^*+\frac{v}{\delta_n}\,:\,\|v\|\leq 3M_n^*\sqrt{d}\right\}.
    \]
\end{assumption}

\begin{assumption} \label{FIM bounded BVM 1}
    There exist two positive constants $\nu_1^*$ and $\nu_2^*$ such that the event ${E}_{0,n}^*=\{\lambda_{\min}( (\Omega_n^*)^{-1})>\nu_1^*\}\cap\{\lambda_{\max}((\Omega_n^*)^{-1})<\nu_2^*\}$ holds with probability $P_0^n({E}_{0,n}^*)=1-o(1)$. In addition, we assume that for $s_n:=\Omega_n^{*}\frac{L_n'(\theta^*)}{\delta_n}$, it holds 
    \begin{align*}
        \|s_n\| = \left\| \Omega_n^{*}\frac{L_n'(\theta^*)}{\delta_n}\right\| = O_{P_0^n}(\sqrt{d}).
    \end{align*}
\end{assumption} 
\begin{remark}
    In a classical parametric setting with an ordinary likelihood and an interior pseudo-true parameter, the standard choice is $\delta_n = \sqrt{n}$ or, more generally, $\delta_n$ such that $n / \delta_n^2 = O(1)$. Suppose therefore that $n / \delta_n^2 = O(1)$. In order to justify \Cref{FIM bounded BVM 1} we observe that on ${E}_{0,n}^*$ we have
    \begin{align*}
        \|s_n\| \le \frac{1}{\nu_1^*}\left\|\frac{L_n'(\theta^*)}{\delta_n}\right\|.
    \end{align*}
    Then, using the definition of $\theta^*$ as the minimizer of the Kullback--Leibler divergence $KL(P_0^n||P^n_\theta) = \mathbb{E}_{P_0^n}[\log P_0^n] - \mathbb{E}_{P_0^n}[\log P_\theta^n]$, where $P_\theta^n$ is the model distribution. Since $\theta^*$ is the minimizer of $KL(P_0^n\|P_\theta^n)$ and assuming differentiation under the expectation is justified, the first-order condition gives
    \[
    0 = \nabla_\theta KL(P_0^n\|P_\theta^n)\big|_{\theta=\theta^*}
    = -\nabla_\theta \mathbb E_{P_0^n}\log P_\theta^n\big|_{\theta=\theta^*}
    = -\mathbb E_{P_0^n}\ell_n'(\theta^*),
    \]
    and therefore
    $
    \mathbb E_{P_0^n}\ell_n'(\theta^*)=0$. So, to control $s_n$, we decompose the log-posterior score as $L_n'(\theta^*) = \ell_n'(\theta^*) +  [\log \pi(\theta^*)]'$. We first focus on evaluating the second moment of the likelihood component for independent non identically distributed data: 
    \begin{align*}
        \mathbb{E}_{P^n_0}\left\|\frac{\ell_n'(\theta^*)}{\delta_n}\right\|^2 & = \frac{1}{\delta_n^2}\text{Tr}\left[Var_{P_{0}^n}\left(\sum_{i=1}^{n}\ell_{i}'(\theta^*,X_i)\right)\right] \\
        &= \frac{1}{\delta_n^2}\sum_{i=1}^n\text{Tr}\left[Var_{P_{0,i}^n}\left(\ell_{i}'(\theta^*,X_i)\right)\right] =O(d),
    \end{align*}
    where the last equality is justified if we assume that the score vector evaluated has bounded variance for each observation.
    It remains to observe that the prior's contribution to the scaled score is asymptotically negligible compared to that of the log-likelihood. Specifically, assuming the gradient of the log-prior is bounded by a dimension-dependent constant, i.e., $\| [\log \pi(\theta^*)]'\| = O(C_{d})$, its impact vanishes provided that $C_{d} / \delta_n \to 0$ as $n \to \infty$. Combining these bounds, we obtain
    \begin{align*}
        \|s_n\| = O_{P_0^n}(\sqrt{d}).
    \end{align*} 
\end{remark}

\begin{assumption} \label{bound log-post third*}
    There exist two positive quantities $L^*_{d,n}$ and $K^*_{d,n}$ such that the inequalities $||L_n'''(\theta)||_{I_{d\times d}}^*/\delta_n^2<L^*_{d,n}$ and $||L_n''''(\theta)||_{I_{d\times d}}^*/\delta_n^2<K^*_{d,n}$, hold uniformly over $\theta \in  K_{n}^*(\theta^*)=\{\theta \in \Theta:||\delta_n(\theta- \theta^*)||<3M_n^*\sqrt{d}\}$.
\end{assumption}
\begin{assumption} \label{cond c_4*}
    Assume that the constant $c_4$ in $M_n^*=\sqrt{c_4\log\delta_n}$ satisfies
    $c_4>2/\nu_1^*$, where $\nu_1^*$ is the same constant as in \Cref{FIM bounded BVM 1}.
\end{assumption}
\begin{assumption} \label{* log-sob}
    For the same $\nu_1^*$ as in \Cref{FIM bounded BVM 1} and $L^*_{d,n}$ as in \Cref{bound log-post third*}, assume  
     \begin{align*}
        \nu_1^*>\frac{3L^*_{d,n}M_n^*d^{1/2}}{\delta_n},
     \end{align*}
     with $\frac{3L^*_{d,n}M_n^*d^{1/2}}{\delta_n} = o(1)$.
\end{assumption}

\begin{assumption} \label{ass tail post BVM 1}
    Assume that \[
    \lim_{\delta_n\rightarrow\infty}P_0^n\left\{\Pi_n\left(\|\theta - \theta^*\| > \frac{M_n^*\sqrt{ d}}{\delta_n}\right)\le \frac{1}{\delta_n^2}\right\}=1\]
    holds.
\end{assumption}
\subsection{Proof of Theorem \ref{BvM skew-lap}}
\begin{proof}
We begin with the definition of the total variation distance using $u = h^* -s_n= \delta_n(\theta-\theta^*)-
\Omega_n^*\frac{L_n'(\theta^*)}{\delta_n}$: 
\begin{align*}
    TV(\Pi_{u,n}^*,Q_{*,(1)}) & = \frac{1}{2} \int|\pi_{u,n}^*(u)-q_{*,(1)}(u)|du \\
    & = \frac{1}{2}\left(\int|\pi_{u,n}^*(u)\pm\pi_{u,n}^{*,K^*_{0,n}}(u)-q_{*,(1)}(u)\pm q_{*,(1)}^{K^*_{0,n}}(u)|du \right) \\
    & \le  \frac{1}{2}\left(\int|\pi_{u,n}^{*,K^*_{0,n}}(u)- q_{*,(1)}^{K^*_{0,n}}(u)|du+ \int|\pi_{u,n}^*(u)-\pi_{u,n}^{*,K^*_{0,n}}(u)|du \right. \\
    & \left.+ \int| q_{*,(1)}(u)-q_{*,(1)}^{K^*_{0,n}}(u)|du   \right) \\ 
    & =:\frac{1}{2}\left( I_{1,*} +I_{2,*}+I_{3,*}\right),
\end{align*}
where $q^{K^*_{0,n}}_{*,(1)}(u) := \frac{q_{*,(1)}(u)\mathds{1}_{\{u \in K^*_{0,n}\}}}{\int_{K^*_{0,n}} q_{*,(1)}(w)
dw}$ and $ \pi^{*,K^*_{0,n}}_{u,n}(u) := \frac{\pi_{u,n}^*(u)\mathds{1}_{\{u \in K^*_{0,n}\}}}{\int_{K^*_{0,n}}\pi_{u,n}^*(w)dw}$. We first control the posterior tail term:
\begin{align*}
    I_{2,*} & =\int|\pi_{u,n}^*(u)-\pi^{*,K^*_{0,n}}_{u,n}(u)|du \\&=\int_{K^*_{0,n}}|\pi_{u,n}^*(u)-\pi^{*,K^*_{0,n}}_{u,n}(u)|du + \int_{\left(K_{0,n}^{*}\right)^c} |\pi_{u,n}^*(u)-\pi^{*,K^*_{0,n}}_{u,n}(u)|du \\
    & = \int_{K^*_{0,n}} \left|\pi_{u,n}^*(u) \left( 1-\frac{1}{\Pi_{u,n}^*(K^*_{0,n})}\right)\right|du+\Pi_{u,n}^*(\left(K_{0,n}^{*}\right)^c) \\ 
    & =\left( \frac{1}{\Pi_{u,n}^*(K^*_{0,n})}-1\right) \int_{K^*_{0,n}} \pi_{u,n}^*(u)du + \Pi_{u,n}^*(\left(K_{0,n}^{*}\right)^c) \\
    & = (1 - \Pi_{u,n}^*(K^*_{0,n})) + \Pi_{u,n}^*(\left(K_{0,n}^{*}\right)^c) \\
    & = 2\Pi_{u,n}^*(\left(K_{0,n}^{*}\right)^c),
\end{align*}
Before continuing the proof we highlight that due to \Cref{FIM bounded BVM 1} we have that the following event $H_n^*:=\{\|s_n\|\le M_n^*\sqrt d\}$ holds with probability going to one under $P^n_0$. In fact, we have that:
\begin{align*}
    P_0^n(\|s_n\|>C_\epsilon\sqrt d)<\epsilon, \, \forall \,\epsilon>0,
\end{align*}
so, eventually for $n\rightarrow\infty $ we have that $M_n^*>C_\epsilon$, giving:
\begin{align*}
    P^n_0((H_n^{*})^c)=P^n_0(\|s_n\|>M_n^*\sqrt d) \le P_0^n(\|s_n\|>C_\epsilon\sqrt d)<\epsilon, \,\forall \, \epsilon>0.
\end{align*}
Then, on $H_n^*$ we have $\{\|u\|>2M_n^*\sqrt d\}\subseteq \{\|\delta_n(\theta-\theta^*)\|>M_n^*\sqrt d\}$, from \Cref{ass tail post BVM 1} we have that  $\Pi_{u,n}^*(\left(K_{0,n}^{*}\right)^c) = O_{P_0^n}(\delta_n^{-2})$, which yields
\begin{align} \label{BvM tail post}
    \int|\pi_{u,n}^*(u)-\pi^{*,K^*_{0,n}}_{u,n}(u)|du =  O_{P_0^n}(\delta_n^{-2}).
\end{align}
Then, we look at the tails of the skewed approximation:
\begin{align*}
    I_{3,*} = \int| q_{*,(1)}(u)-q_{*,(1)}^{K^*_{0,n}}(u)|du & = 2 \int_{\left(K_{0,n}^{*}\right)^c}2\phi(u,0,(\mathcal{I^*})^{-1})w^\#_{0,n}(u)du \\ 
    & = 2 \int_{\left(K_{0,n}^{*}\right)^c}\phi(u,0,(\mathcal{I^*})^{-1})du,
\end{align*}
where in the last equality we are applying the skew invariance of even functions with respect to centrally symmetric sets,  \cite[Proposition 1.4]{azzalini2013skew}. Then, to apply Gaussian concentration inequalities, we have to ensure that $\mathcal{I}^*$ is positive definite and has eigenvalues lying in a bounded positive range, it is enough to show that $\mathcal{I}^*$ is a sufficiently small perturbation of $(\Omega_n^*)^{-1}$. Now, considering the maximum distance with the operator norm under the true parameter distribution $P_0^n$, we can verify this requirement:
\begin{align*}
   \epsilon_{d,n}:= \| \mathcal{I^*}-(\Omega_n^*)^{-1}\| & = \left\|(\Omega_n^*)^{-1}- \frac{L_n'''( \theta^*)}{\delta_n^3}[s_n,\cdot,\cdot]-(\Omega_n^*)^{-1}\right\| \notag \\
    &= \left\| \frac{L_n'''( \theta^*)}{\delta_n^3}[s_n,\cdot,\cdot]\right\| = O_{P^n_0}\left( \frac{ L^*_{d,n}\sqrt{d}}{\delta_n}\right).
\end{align*}
Now, using \Cref{* log-sob}, for $\frac{L_{d,n}^*\sqrt d}{\delta_n}=o(1)$, we have that $\epsilon_{d,n} = o_{P^n_0}(1)$ and so with probability tending to one under $P^n_0$ we have that $\frac{ L^*_{d,n}\|L'_n(\theta^*)\|}{\nu_1^*\delta_n^2}\le \frac{\nu_1^*}{2}$. Then, by Weyl's inequalities (e.g. \cite{tao2023topics}) we have that:
\begin{align*}
    &\lambda_{\min}(\mathcal{I}^*) \ge \lambda_{\min}((\Omega_n^*)^{-1}) - \epsilon_{d,n} \ge \nu_1^*-\frac{\nu_1^*}{2} = \frac{\nu_1^*}{2} \\
    & \lambda_{\max}(\mathcal{I^*})\le\lambda_{\max}((\Omega_n^*)^{-1}) + \epsilon_{d,n} \le \nu_2^*+\frac{\nu_1^*}{2}.
\end{align*}\\
So, defining $U^*_{0,n}:=\left\{\frac{\nu_1^*}{2}I_{d\times d} \preceq\mathcal{I}^*\preceq \left(\nu_2^*+\frac{\nu_1^*}{2}\right)I_{d\times d}\right\}$, which implies that the precision matrix $\mathcal{I^*}$ has eigenvalues that belong to a positive bounded range, we can say that $P_0^n(U^*_{0,n})\rightarrow1$. Then, using a union bound argument, we have that $P^n_0(U_{0,n}^*\cap H_n^*\cap E_{0,n}^*)\rightarrow1$. For this reason,we continue the proof on the intersection of these three events. Exploiting this conditioning and first defining $G_n:=\mathbb{P}_{\mathcal{N}(0,(\mathcal{I}^{*})^{-1})}(\|u\|>2M_n^*\sqrt{d})$, we can proceed:
\begin{align*}
     P_0^n(\delta_n^2G_n>\gamma)  & = P_0^n([\delta_n^2G_n>\gamma]\cap U^*_{0,n}) + P_0^n([\delta_n^2G_n>\gamma]\cap U^{c,*}_{0,n}) \\
    & =  P_0^n([\delta_n^2G_n>\gamma]\cap U^*_{0,n}) + o(1) \\ 
    & \le P_0^n(\exp(-\nu_1^*(M_n^*)^2)\delta_n^2>\gamma|U^*_{0,n}) + o(1) =o(1), \quad \forall \, \gamma>0.
\end{align*}
Choosing $c_4$ as in \Cref{cond c_4*} we conclude that
\begin{align} \label{BvM skew-lap tail}
    I_{3,*}\le2 \int_{\left(K_{0,n}^{*}\right)^c}\phi(u,0,(\mathcal{I}^{*})^{-1})du = o_{P^n_0}(\delta_n^{-2}).
\end{align}

It remains to analyze the term $I_{1,*}$, which involves the central regions of both distributions. In order to obtain a bound on this term we first apply Pinsker's inequality, \Cref{Pinsker ineq}, on the total variation and then the log-Sobolev's inequality, \Cref{LSI}, on the obtained Kullback--Leibler divergence:
\begin{align} \label{Inner region BVM 1}
    \frac{1}{2}I_{1,*} =  \frac{1}{2}\int|\pi_{u,n}^{*,K^*_{0,n}}(u)- q_{*,(1)}^{K^*_{0,n}}(u)|du & \le \sqrt{\frac{KL(Q_{*,(1)}^{K^*_{0,n}}\|\Pi_{u,n}^{*,K^*_{0,n}})}{2}} \notag \\
    & \le \sqrt{\frac{FI(Q_{*,(1)}^{K^*_{0,n}}\|\Pi_{u,n}^{*,K^*_{0,n}})}{4\mu}}
\end{align}
 Now, we divide the problem into two parts, first deriving a bound for the Fisher divergence and then determining the log-Sobolev constant. We begin with the divergence:
 \begin{align} \label{FI * 1}
     &FI(Q_{*,(1)}^{K^*_{0,n}}\|\Pi_{u,n}^{*,K^*_{0,n}})  = \int\left\|\nabla_u \log \frac{q_{*,(1)}(u)}{\pi_{u,n}^*(u)}\right\|^2q_{*,(1)}^{K^*_{0,n}}(u)du \notag \\ 
     & = \int \left\|\nabla_u \log\phi(u,0,(\mathcal{I}^*)^{-1}) + \nabla_u\log w^\#_{0,n}(u) - \nabla_u\log\pi_{u,n}^*(u)\right\|^2q_{*,(1)}^{K^*_{0,n}}(u)du  \notag\\
     & =\int \left\|\nabla_u \log\phi(u,0,(\mathcal{I}^*)^{-1}) + \nabla_u\log \frac{\exp\{L_n(\theta^*+\frac{s_n+u}{\delta_n})\}}{\exp\{L_n(\theta^*+\frac{s_n+u}{\delta_n})\}+\exp\{L_n(\theta^* +\frac{s_n-u}{\delta_n})\}} \right. \notag \\
     & \left. - \nabla_u\log\exp\left\{L_n\left(\theta^*+\frac{s_n+u}{\delta_n}\right)\right\}\right\|^2q_{*,(1)}^{K^*_{0,n}}(u)du \notag \\ 
     & = \int \left\|-\mathcal{I^*}u - \frac{L_n'(\theta^*+\frac{s_n+u}{\delta_n})\exp\{L_n(\theta^*+\frac{s_n+u}{\delta_n})\}}{\delta_n(\exp\{L_n(\theta^*+\frac{s_n+u}{\delta_n})\}+\exp\{L_n(\theta^*+\frac{s_n-u}{\delta_n})\})} \right. \notag  \\ 
     & \left. + \frac{L_n'(\theta^*+\frac{s_n-u}{\delta_n})\exp\{L_n(\theta^*+\frac{s_n-u}{\delta_n})\}}{\delta_n(\exp\{L_n(\theta^*+\frac{s_n+u}{\delta_n})\}+\exp\{L_n(\theta^*+\frac{s_n-u}{\delta_n})\})}\right\|^2q_{*,(1)}^{K^*_{0,n}}(u)du
 \end{align}
Then, we focus on the norm, but before doing this we take the Taylor expansions centered at $u = \mp s_n$ of the gradients of the log-posterior:
\begin{align*}
    \frac{L_n'(\theta^*+\frac{s_n+u}{\delta_n})}{\delta_n} &= \frac{L_n'(\theta^*)}{\delta_n} +  \frac{L_n''(\theta^*)}{\delta_n^2}(u+s_n) + \frac{L_n'''(\theta^*)}{2\delta_n^3}(u+s_n)^{\otimes 2} \\
    & + \frac{1}{2\delta_n^4}\int_0^1 (1-t)^2L_n''''\left(\theta^*+t\frac{s_n+u}{\delta_n}\right) (u+s_n)^{\otimes 3}dt
\end{align*}
\begin{align*}
    \frac{L_n'(\theta^*+\frac{s_n-u}{\delta_n})}{\delta_n} &= \frac{L_n'(\theta^*)}{\delta_n} -  \frac{L_n''(\theta^*)}{\delta_n^2}(u-s_n) + \frac{L_n'''(\theta^*)}{2\delta_n^3}(u-s_n)^{\otimes 2} \\
    & - \frac{1}{2\delta_n^4}\int_0^1 (1-t)^2L_n''''\left(\theta^*+t\frac{s_n-u}{\delta_n}\right) (u-s_n)^{\otimes 3}dt.
\end{align*}
 So, now defining $w^\#_{\pm} := \frac{\exp\{L_n(\theta^*+\frac{s_n\pm u}{\delta_n})\}}{\exp\{L_n(\theta^*+\frac{s_n+u}{\delta_n})\}+\exp\{L_n(\theta^*+\frac{s_n-u}{\delta_n})\}}$, where, with a slight abuse of notation, we omit the explicit dependence on $s_n\pm u$ to ease readability, from \cref{FI * 1} we obtain:
 \begin{align*} 
     & \left\|-\mathcal{I^*}u - \frac{L_n'(\theta^*+\frac{s_n+u}{\delta_n})\exp\{L_n(\theta^*+\frac{s_n+u}{\delta_n})\}-L_n'(\theta^*+\frac{s_n-u}{\delta_n})\exp\{L_n(\theta^*+\frac{s_n-u}{\delta_n})\}}{\delta_n(\exp\{L_n(\theta^*+\frac{s_n+u}{\delta_n})\}+\exp\{L_n(\theta^*+\frac{s_n-u}{\delta_n})\})}\right\| \notag \\
     & = \left\| -\mathcal{I^*}u - w_+^\#\left(\frac{L_n'(\theta^*)}{\delta_n} +  \frac{L_n''(\theta^*)}{\delta_n^2}(u+s_n) + \frac{L_n'''(\theta^*)}{2\delta_n^3}(u+s_n)^{\otimes 2} \right. \right. \notag\\
     & \left. \left. + \frac{1}{2\delta_n^4}\int_0^1 (1-t)^2L_n''''\left(\theta^*+t\frac{s_n+u}{\delta_n}\right) (u+s_n)^{\otimes 3}dt \right) \right. \notag \\
     & \left.+ w^\#_-\left( \frac{L_n'(\theta^*)}{\delta_n} -  \frac{L_n''(\theta^*)}{\delta_n^2}(u-s_n) + \frac{L_n'''(\theta^*)}{2\delta_n^3}(u-s_n)^{\otimes 2}\right. \right. \notag \\
    & \left. \left. - \frac{1}{2\delta_n^4}\int_0^1 (1-t)^2L_n''''\left(\theta^*+t\frac{s_n-u}{\delta_n}\right) (u-s_n)^{\otimes 3}dt\right) \right\| \notag \\ 
    &  = \left\| -((\Omega_n^*)^{-1}- \frac{L_n'''(\theta^*)}{\delta_n^3}[s_n,\cdot,\cdot])u - w_+^\#\left(\frac{L_n'(\theta^*)}{\delta_n} -(\Omega_n^*)^{-1}\left(u+\Omega_n^{*}\frac{L_n'(\theta^*)}{\delta_n}\right)  \right. \right. \notag \\
     & \left. \left. + \frac{L_n'''(\theta^*)}{2\delta_n^3}(u+s_n)^{\otimes 2} + \frac{1}{2\delta_n^4}\int_0^1 (1-t)^2L_n''''\left(\theta^*+t\frac{s_n+u}{\delta_n}\right) (u+s_n)^{\otimes 3}dt \right) \right. \notag \\
     & \left. + w^\#_-\left( \frac{L_n'(\theta^*)}{\delta_n} +  (\Omega_n^*)^{-1}\left(u-\Omega_n^{*}\frac{L_n'(\theta^*)}{\delta_n}\right) + \frac{L_n'''(\theta^*)}{2\delta_n^3}(u-s_n)^{\otimes 2}\right. \right. \notag \\
    & \left. \left. - \frac{1}{2\delta_n^4}\int_0^1 (1-t)^2L_n''''\left(\theta^*+t\frac{s_n-u}{\delta_n}\right) (u-s_n)^{\otimes 3}dt\right) \right\| \notag \\
    & = \left\| -\left(\frac{L_n'''(\theta^*)}{2\delta_n^3}u^{\otimes 2} + \frac{L_n'''(\theta^*)}{2\delta_n^3}s_n^{\otimes 2}\right)\tanh\left(\frac{L_n(\theta^*+\frac{u+s_n}{\delta_n})-L_n(\theta^*+\frac{s_n-u}{\delta_n})}{2}\right)  \right. \notag \\
    & \left. - \frac{w^\#_+}{2\delta_n^4}\int_0^1 (1-t)^2L_n''''\left(\theta^*+t\frac{s_n+u}{\delta_n}\right) (u+s_n)^{\otimes 3}dt \right. \notag \\
    & \left.- \frac{w^\#_-}{2\delta_n^4}\int_0^1 (1-t)^2L_n''''\left(\theta^*+t\frac{s_n-u}{\delta_n}\right) (u-s_n)^{\otimes 3}dt \right\|.
 \end{align*}
Then, we take a Taylor expansion of $\Delta(u)^* := L_n({\theta}^*+\frac{u+s_n}{\delta_n})-L_n({\theta}^*-\frac{u-s_n}{\delta_n})$:
\begin{align*}
    \Delta(u)^* & = L_n\left({\theta}^*+\frac{s_n+u}{\delta_n}\right)-L_n\left({\theta}^*+\frac{s_n-u}{\delta_n}\right)= L_n(\theta^*) - L_n(\theta^*) + \frac{L_n'(\theta^*)}{\delta_n}(u+s_n) \\ 
    & + \frac{L_n'(\theta^*)}{\delta_n}(u-s_n) + \frac{L_n''(\theta^*)}{2\delta_n^2}(u+s_n)^{\otimes 2} - \frac{L_n''(\theta^*)}{2\delta_n^2}(u-s_n)^{\otimes 2} + \frac{L_n'''(\theta^*)}{6\delta_n^3}(u+s_n)^{\otimes 3} \\ 
    & +\frac{L_n'''(\theta^*)}{6\delta_n^3}(u-s_n)^{\otimes 3 } +\frac{1}{6\delta_n^4}\int_0^1 (1-t)^3L_n''''\left(\theta^*+t\frac{s_n+u}{\delta_n}\right)(u+s_n)^{\otimes 4}dt \\ 
    & -\frac{1}{6\delta_n^4}\int_0^1 (1-t)^3L_n''''\left(\theta^*+t\frac{s_n-u}{\delta_n}\right)(u-s_n)^{\otimes 4}dt \\ 
    & = 2 \frac{L_n'(\theta^*)}{\delta_n}u + \frac{L_n''(\theta^*)}{2\delta_n^2}[(u+s_n)^{\otimes 2} - (u-s_n)^{\otimes 2}] \\ & + \frac{L_n'''(\theta^*)[u,u,u]}{6\delta_n^3}  + \frac{L_n'''(\theta^*)[u,u,s_n]}{2\delta_n^3}  + \frac{L_n'''(\theta^*)[u,s_n,s_n]}{2\delta_n^3}  \\ 
    & + \frac{L_n'''(\theta^*)[s_n,s_n,s_n]}{6\delta_n^3} + \frac{L_n'''(\theta^*)[u,u,u]}{6\delta_n^3}  - \frac{L_n'''(\theta^*)[u,u,s_n]}{2\delta_n^3} + \frac{L_n'''(\theta^*)[u,s_n,s_n]}{2\delta_n^3} \\
    & - \frac{L_n'''(\theta^*)[s_n,s_n,s_n]}{6\delta_n^3} + \frac{1}{6\delta_n^4}\int_0^1 (1-t)^3L_n''''\left(\theta^*+t\frac{s_n+u}{\delta_n}\right)(u+s_n)^{\otimes 4}dt \\
    & -\frac{1}{6\delta_n^4}\int_0^1 (1-t)^3L_n''''\left(\theta^*+t\frac{s_n-u}{\delta_n}\right)(u-s_n)^{\otimes 4}dt \\ 
    & = 2 \frac{L_n'(\theta^*)}{\delta_n}u + 4\frac{L_n''(\theta^*)}{2\delta_n^2} s_n \otimes u + \frac{L_n'''(\theta^*)[u,u,u]}{3\delta_n^3} +\frac{L_n'''(\theta^*)[u,s_n,s_n]}{\delta_n^3} \\
    & +\frac{1}{6\delta_n^4}\int_0^1 (1-t)^3L_n''''\left(\theta^*+t\frac{s_n+u}{\delta_n}\right)(u+s_n)^{\otimes 4}dt \\ 
    & -\frac{1}{6\delta_n^4}\int_0^1 (1-t)^3L_n''''\left(\theta^*+t\frac{s_n-u}{\delta_n}\right)(u-s_n)^{\otimes 4} dt \\
    & = \frac{L_n'''(\theta^*)[u,u,u]}{3\delta_n^3}  \\
    & +\frac{L_n'''(\theta^*)[u,s_n,s_n]}{\delta_n^3} +\frac{1}{6\delta_n^4}\int_0^1 (1-t)^3L_n''''\left(\theta^*+t\frac{s_n+u}{\delta_n}\right)(u+s_n)^{\otimes 4}dt \\ 
    & -\frac{1}{6\delta_n^4}\int_0^1 (1-t)^3L_n''''\left(\theta^*+t\frac{s_n-u}{\delta_n}\right)(u-s_n)^{\otimes 4} dt.
\end{align*}
Now that we have the Taylor expansion of the argument of the hyperbolic tangent, we come back to \cref{FI * 1} exploiting $|\tanh(x)| \le |x|$ and the Cauchy--Schwarz inequality after first observing that for even functions, $\mathbb{E}_{Q_{*,(1)}^{K^*_{0,n}}}[\cdot]=\mathbb{E}_{\overline Q_{*,(1)}^{K^*_{0,n}}}[\cdot]$ by \cite[Proposition~6]{wang2004skew}. Therefore, we obtain:
\begin{align*}
    &\left(\int \left\|-\mathcal{I^*}u - \frac{L_n'(\theta^*+\frac{s_n+u}{\delta_n})\exp\{L_n(\theta^*+\frac{s_n+u}{\delta_n})\}}{\delta_n(\exp\{L_n(\theta^*+\frac{s_n+u}{\delta_n})\}+\exp\{L_n(\theta^*+\frac{s_n-u}{\delta_n})\})} \right. \right. \notag  \\ 
     & \left. \left. + \frac{L_n'(\theta^*+\frac{s_n-u}{\delta_n})\exp\{L_n(\theta^*+\frac{s_n-u}{\delta_n})\}}{\delta_n(\exp\{L_n(\theta^*+\frac{s_n+u}{\delta_n})\}+\exp\{L_n(\theta^*+\frac{s_n-u}{\delta_n})\})}\right\|^2q_{*,(1)}^{K^*_{0,n}}(u)du \right)^{1/2}\\ 
     & \le \left ( \mathbb{E}_{\overline Q_{*,(1)}^{K^*_{0,n}}}\left[ \frac{1}{2}\left\|\frac{L_n'''(\theta^*)}{2\delta_n^3}u^{\otimes 2} + \frac{L_n'''(\theta^*)}{2\delta_n^3}s_n^{\otimes 2}\right\| \left|\frac{L_n'''(\theta^*)[u,u,u]}{3\delta_n^3}  \right. \right. \right. \\
    & \left. \left. \left. \left. +\frac{L_n'''(\theta^*)[u,s_n,s_n]}{\delta_n^3} +\frac{1}{6\delta_n^4}\int_0^1 (1-t)^3L_n''''\left(\theta^*+t\frac{s_n+u}{\delta_n}\right)(u+s_n)^{\otimes 4}dt \right. \right. \right. \right. \\ 
    & \left. \left. \left. \left. -\frac{1}{6\delta_n^4}\int_0^1 (1-t)^3L_n''''\left(\theta^*+t\frac{s_n-u}{\delta_n}\right)(u-s_n)^{\otimes 4} dt \right|  \right. \right. \right. \notag\\
    & \left. \left. \left. + \left\| \frac{1}{2\delta_n^4}\int_0^1 (1-t)^2L_n''''\left(\theta^*+t\frac{s_n+u}{\delta_n}\right) (u+s_n)^{\otimes 3}dt\right\| \right. \right.\right. \notag \\
     & \left. \left. + \left\| \frac{1}{2\delta_n^4}\int_0^1 (1-t)^2L_n''''\left(\theta^*+t\frac{s_n-u}{\delta_n}\right) (u-s_n)^{\otimes 3}dt \right\|  \right]^2  \right)^{1/2} \\ 
     & \le \frac{1}{2}\left(\mathbb{E}_{\overline Q_{*,(1)}^{K^*_{0,n}}}\left\|\frac{L_n'''(\theta^*)}{2\delta_n^3}u^{\otimes 2} + \frac{L_n'''(\theta^*)}{2\delta_n^3}s_n^{\otimes 2}\right\|^4\right)^{1/4}\left(\left(\mathbb{E}_{\overline Q_{*,(1)}^{K^*_{0,n}}}\left\|\frac{L_n'''(\theta^*)[u,u,u]}{3\delta_n^3}\right\|^4\right)^{1/4}\right.  \\
    & \left.  + \left(\mathbb{E}_{\overline Q_{*,(1)}^{K^*_{0,n}}}\left\|\frac{L_n'''(\theta^*)[u,s_n,s_n]}{\delta_n^3}\right\|^4\right)^{1/4} \right. \\
    & \left. + \left(\mathbb{E}_{\overline Q_{*,(1)}^{K^*_{0,n}}}\left\| \frac{1}{6\delta_n^4}\int_0^1 (1-t)^3L_n''''\left(\theta^*+t\frac{s_n+u}{\delta_n}\right)(u+s_n)^{\otimes 4}dt\right\|^4\right)^{1/4} \right.  \\ 
    & \left.  + \left(\mathbb{E}_{\overline Q_{*,(1)}^{K^*_{0,n}}}\left\| \frac{1}{6\delta_n^4}\int_0^1 (1-t)^3L_n''''\left(\theta^*+t\frac{s_n-u}{\delta_n}\right)(u-s_n)^{\otimes 4} dt  \right\|^4\right)^{1/4} \right)\\ 
    & + \left(\mathbb{E}_{\overline Q_{*,(1)}^{K^*_{0,n}}} \left\| \frac{1}{2\delta_n^4}\int_0^1 (1-t)^2L_n''''\left(\theta^*+t\frac{s_n+u}{\delta_n}\right) (u+s_n)^{\otimes 3}dt \right\|^2\right)^{1/2}\\
    & +  \left(\mathbb{E}_{\overline Q_{*,(1)}^{K^*_{0,n}}}\left\|\frac{1}{2\delta_n^4}\int_0^1 (1-t)^2L_n''''\left(\theta^*+t\frac{s_n-u}{\delta_n}\right) (u-s_n)^{\otimes 3}dt\right\|^2\right)^{1/2}.
\end{align*}
For $c_4$ as in \Cref{cond c_4*} ensuring the required convergence of the Gaussian tails and since the integrand is non-negative, we have $Q_{*,(1)}(K^*_{0,n}) >1/2$, so, $\mathbb{E}_{\overline Q_{*,(1)}^{K^*_{0,n}}}[\cdot]\le 2\mathbb{E}_{\overline Q_{*,(1)}}[\cdot]$.
Then, we use \cite[Lemma E.2] {katsevich2023laplace} (see also \cite[Chapter 5.2.2]{bakry2014analysis}), where by a hypercontractivity argument we obtain:
\begin{align*}
\left(\mathbb{E}_{\overline Q_{*,(1)}^{K^*_{0,n}}}\left\|\frac{L_n'''(\theta^*)[u,u,u]}{3\delta_n^3}\right\|^4\right)^{1/4} &\le 2^{1/4}\sqrt{27}\left(\mathbb{E}_{\overline Q_{*,(1)}}\left\|\frac{L_n'''(\theta^*)[u,u,u]}{3\delta_n^3}\right\|^2\right)^{1/2} \\
& \le 2^{1/4}\sqrt{\frac{54}{\nu_1^*}}\left(\mathbb{E}_{\overline Q_{*,(1)}}\left\|\frac{L_n'''(\theta^*)[u,u,\cdot]}{\delta_n^3}\right\|^2\right)^{1/2},
\end{align*}
\begin{align*}
\left(\mathbb{E}_{\overline Q_{*,(1)}^{K^*_{0,n}}}\left\|\frac{L_n'''(\theta^*)[u,s_n,s_n]}{\delta_n^3}\right\|^4\right)^{1/4}& \le 2^{1/4} \sqrt{3}\left(\mathbb{E}_{\overline Q_{*,(1)}}\left\|\frac{L_n'''(\theta^*)[u,s_n,s_n]}{\delta_n^3}\right\|^2\right)^{1/2}\\
& \le 2^{1/4}\sqrt{\frac{6}{\nu_1^*}}\left(\mathbb{E}_{\overline Q_{*,(1)}}\left\|\frac{L_n'''(\theta^*)[\cdot,s_n,s_n]}{\delta_n^3}\right\|^2\right)^{1/2},
\end{align*}
while the last inequality is obtained exploiting the Poincaré inequality, \Cref{Poincaré ineq}, after first observing that $\mathbb{E}_{\overline{Q}_{*,(1)}}\left[\frac{L_n'''({\theta^*})}{3\delta_n^{3}}[u,u,u]\right]=0$ and $\mathbb{E}_{\overline{Q}_{*,(1)}}\left[\frac{L_n'''({\theta^*})}{\delta_n^{3}}[u,s_n,s_n]\right]=0$. This passage is justified because Gaussian measures satisfy the Poincaré inequality as proved in \cite[Proposition 4.1.1]{bakry2014analysis}. Therefore, applying this chain of inequalities to the previous result leads to:
\begin{align*}
    & \frac{1}{2} \left(\mathbb{E}_{\overline Q_{*,(1)}^{K^*_{0,n}}}\left\|\frac{L_n'''(\theta^*)}{2\delta_n^3}u^{\otimes 2} + \frac{L_n'''(\theta^*)}{2\delta_n^3}s_n^{\otimes 2}\right\|^4\right)^{1/4}\left(\left(\mathbb{E}_{\overline Q_{*,(1)}^{K^*_{0,n}}}\left\|\frac{L_n'''(\theta^*)[u,u,u]}{3\delta_n^3}\right\|^4\right)^{1/4}\right.  \\
    & \left.  + \left(\mathbb{E}_{\overline Q_{*,(1)}^{K^*_{0,n}}}\left\|\frac{L_n'''(\theta^*)[u,s_n,s_n]}{\delta_n^3}\right\|^4\right)^{1/4} \right. \\
    & \left. + \left(\mathbb{E}_{\overline Q_{*,(1)}^{K^*_{0,n}}}\left\| \frac{1}{6\delta_n^4}\int_0^1 (1-t)^3L_n''''\left(\theta^*+t\frac{s_n+u}{\delta_n}\right)(u+s_n)^{\otimes 4}dt\right\|^4\right)^{1/4} \right.  \\ 
    & \left.  + \left(\mathbb{E}_{\overline Q_{*,(1)}^{K^*_{0,n}}}\left\| \frac{1}{6\delta_n^4}\int_0^1 (1-t)^3L_n''''\left(\theta^*+t\frac{s_n-u}{\delta_n}\right)(u-s_n)^{\otimes 4} dt  \right\|^4\right)^{1/4} \right)\\ 
    & + \left(\mathbb{E}_{\overline Q_{*,(1)}^{K^*_{0,n}}} \left\| \frac{1}{2\delta_n^4}\int_0^1 (1-t)^2L_n''''\left(\theta^*+t\frac{s_n+u}{\delta_n}\right) (u+s_n)^{\otimes 3}dt \right\|^2\right)^{1/2}\\
    & +  \left(\mathbb{E}_{\overline Q_{*,(1)}^{K^*_{0,n}}}\left\|\frac{1}{2\delta_n^4}\int_0^1 (1-t)^2L_n''''\left(\theta^*+t\frac{s_n-u}{\delta_n}\right) (u-s_n)^{\otimes 3}dt\right\|^2\right)^{1/2} \\  
    & \le \frac{1}{2} \left(\frac{L_{d,n}^*}{2\delta_n} \left[\left(\mathbb{E}_{\overline Q_{*,(1)}^{K^*_{0,n}}}\|u\|^8\right)^{1/4}+\|s_n\|^2\right] \right)\left(2^{1/4}\sqrt{\frac{54}{\nu_1^*}}\frac{L_{d,n}^*}{\delta_n}\left(\mathbb{E}_{\overline Q_{*,(1)}}\|u\|^4\right)^{1/2}\right. \\
    & \left. +2^{1/4}\sqrt{\frac{6}{\nu_1^*}}\frac{L_{d,n}^*}{\delta_n}\|s_n\|^2  + \frac{2K_{d,n}^*}{3\delta_n^2}\left[\left(\mathbb{E}_{\overline Q_{*,(1)}^{K^*_{0,n}}}\|u\|^{16}\right)^{1/4}+\|s_n\|^4\right]\right) \\
    & + \frac{4 K_{d,n}^*}{3\delta_n^2}\left[\left(\mathbb{E}_{\overline Q_{*,(1)}^{K^*_{0,n}}}\|u\|^6\right)^{1/2}+\|s_n\|^3\right] \\
    &\le \frac{1}{2}\sqrt{\frac{3}{\nu_1^*}}\,
    \left(
    \frac{2\sqrt[4]{105}}{\nu_1^*}+ \frac{\|s_n\|^2}{d}
    \right)
    \left(
    \frac{6\sqrt{3}}{\nu_1^*}+\frac{\|s_n\|^2}{d}
    \right)
    \frac{(L_{d,n}^*)^2 d^2}{\delta_n^2}\\
    &+\frac{\sqrt{2}}{6}\,
    \left(
    \frac{2\sqrt[4]{105}}{\nu_1^*} + \frac{\|s_n\|^2}{d}
    \right)
    \left(
    \frac{4\sqrt[4]{2027025}}{(\nu_1^*)^2}+\frac{\|s_n\|^4}{d^2}
    \right)
    \frac{L_{d,n}^* K_{d,n}^* d^3}{\delta_n^3}\\
    &+\frac{4\sqrt{2}}{3}\,
    \left(
    \frac{2\sqrt{30}}{(\nu_1^*)^{3/2}}+\frac{\|s_n\|^3}{d^{3/2}}
    \right)
    \frac{K_{d,n}^* d^{3/2}}{\delta_n^2}.
\end{align*}
Then, we can come back to \cref{Inner region BVM 1}: 
\begin{align*}
   & \sqrt{\frac{FI(Q_{*,(1)}^{K^*_{0,n}}\|\Pi_{u,n}^{*,K^*_{0,n}})}{4\mu}} 
   \le \left(\frac{1}{2}\sqrt{\frac{3}{\nu_1^*}}\,
    \left(
    \frac{2\sqrt[4]{105}}{\nu_1^*}+\frac{\|s_n\|^2}{d}
    \right)
    \left(
    \frac{6\sqrt{3}}{\nu_1^*}+\frac{\|s_n\|^2}{d}
    \right)
    \frac{(L_{d,n}^*)^2 d^2}{\delta_n^2} \right. \\
    &\left. +\frac{\sqrt{2}}{6}\,
    \left(
    \frac{2\sqrt[4]{105}}{\nu_1^*}+\frac{\|s_n\|^2}{d}
    \right)
    \left(
    \frac{4\sqrt[4]{2027025}}{(\nu_1^*)^2}+\frac{\|s_n\|^4}{d^2}
    \right)
    \frac{L_{d,n}^* K_{d,n}^* d^3}{\delta_n^3} \right. \\
    &\left. +\frac{4\sqrt{2}}{3}\,
    \left(
    \frac{2\sqrt{30}}{(\nu_1^*)^{3/2}}+\frac{\|s_n\|^3}{d^{3/2}}
    \right) \frac{K_{d,n}^* d^{3/2}}{\delta_n^2}\right)\left(\sqrt{4\mu}\right)^{-1}.
\end{align*}
It still remains to determine the log-Sobolev constant, where in particular we use the Bakry-Émery criterion, \Cref{Bakry-Émery}.
\begin{align} \label{log-sob const BvM}
    - \frac{\partial^2 \log \pi^*_{u,n}(u)}{\partial u\partial u^T} = & -  \frac{L_n''( \theta^* +\frac{s_n+u}{\delta_n})}{\delta_n^2} \notag =  -\frac{L_n''(\theta^*)}{\delta_n^2} - \int_0^1 \frac{L_n'''(\theta^* +t\frac{s_n+u}{\delta_n})}{\delta_n^{3}} [u+s_n, \cdot, \cdot] dt \notag \\
    & \succeq \left(\nu_1^* - \frac{L^*_{d,n}(\| u\|+\|s_n\|)}{\delta_n}\right)\times I_{d\times d} \notag \\
    & \succeq \left(\nu_1^* - \frac{3L^*_{d,n}M_n^*d^{1/2}}{\delta_n}\right)\times I_{d\times d}
\end{align}
So, we can conclude the analysis of $I_{1,*}$:
\begin{align*}
    &\sqrt{\frac{FI(Q_{*,(1)}^{K^*_{0,n}}\|\Pi_{u,n}^{*,K^*_{0,n}})}{4\mu}} \le\left(\frac{1}{2}\sqrt{\frac{3}{\nu_1^*}}\,
    \left(
    \frac{2\sqrt[4]{105}}{\nu_1^*}+\frac{\|s_n\|^2}{d}
    \right)
    \left(
    \frac{6\sqrt{3}}{\nu_1^*}+\frac{\|s_n\|^2}{d}
    \right)
    \frac{(L_{d,n}^*)^2 d^2}{\delta_n^2} \right. \\
    &\left. +\frac{\sqrt{2}}{6}\,
    \left(
    \frac{2\sqrt[4]{105}}{\nu_1^*}+\frac{\|s_n\|^2}{d}
    \right)
    \left(
    \frac{4\sqrt[4]{2027025}}{(\nu_1^*)^2}+\frac{\|s_n\|^4}{d^2}
    \right)
    \frac{L_{d,n}^* K_{d,n}^* d^3}{\delta_n^3} \right. \\
    &\left. +\frac{4\sqrt{2}}{3}\,
    \left(
    \frac{2\sqrt{30}}{(\nu_1^*)^{3/2}}+\frac{\|s_n\|^3}{d^{3/2}}
    \right) \frac{K_{d,n}^* d^{3/2}}{\delta_n^2}\right)\left(2\sqrt{\nu_1^* - \frac{3L^*_{d,n}M_n^*d^{1/2}}{\delta_n}}\right)^{-1}.
\end{align*}  
Finally, combining all the bounds for $I_{1,*} , \,I_{2,*} $ and $I_{3,*}$ and $\frac{\|s_n\|}{\sqrt{d}}=O_{P^n_0}(1)$, we obtain:
\begin{align*}
        TV(\Pi_{u,n}^*,Q_{*,(1)})
    =
    O_{P_0^n}\!\left(
    \frac{
    1+(L_{d,n}^*)^2d^2
    +K_{d,n}^*d^{3/2}
    \left(
    1+\frac{L_{d,n}^*d^{3/2}}{\delta_n}
    \right)
    }{\delta_n^2}
    \right)
\end{align*}
\end{proof}
\subsection{Proof of Theorem \ref{BvM Skew-cosh}}
\begin{proof}
    We begin by decomposing the total variation distance into three terms:
    \begin{align*}
        TV(\Pi_{u,n}^*,Q_{*,(2)}) & = \frac{1}{2} \int|\pi_{u,n}^*(u)-q_{*,(2)}(u)|du \\
        & = \frac{1}{2}\left(\int|\pi_{u,n}^*(u)\pm\pi_{u,n}^{*,K^*_{0,n}}(u)-q_{*,(2)}(u)\pm q_{*,(2)}^{K^*_{0,n}}(u)|du \right) \\
        & \le  \frac{1}{2}\left(\int|\pi_{u,n}^{*,K^*_{0,n}}(u)- q_{*,(2)}^{K^*_{0,n}}(u)|du+ \int|\pi_{u,n}^*(u)-\pi_{u,n}^{*,K^*_{0,n}}(u)|du \right. \\
        & \left.+ \int| q_{*,(2)}(u)-q_{*,(2)}^{K^*_{0,n}}(u)|du   \right) \\ 
        & =:\frac{1}{2}\left( V_{1,*} +V_{2,*}+V_{3,*}\right),
    \end{align*}
    where $\pi_{u,n}^{*,K^*_{0,n}}$ is as in \Cref{BvM skew-lap} and $q_{*,(2)}^{K^*_{0,n}}:=\frac{q_{*,(2)}(u)\mathds{1}_{\{u \in K^*_{0,n}\}}}{\int_{K^*_{0,n}} q_{*,(2)}(w)dw}$.
    Since \(V_{2,*}=I_{2,*}\), the argument leading to \cref{BvM tail post} applies directly, yielding \(V_{2,*}=O_{P_0^n}(\delta_n^{-2})\) on the same high-probability event.
    
    We next consider \(V_{3,*}\). Since \(\left(K_{0,n}^{*}\right)^c\) is centrally symmetric, skew-symmetric invariance applies. Moreover, \(J^*(u)=1\) on \(\left(K_{0,n}^{*}\right)^c\) and \(J^*(u)\ge1\) for all \(u\in\mathbb R^d\). Therefore, we obtain: $\cosh (\Delta^*(u))\ge J^*(u) \ge1, \forall \, u \in \mathbb{R}^d$ we have: \[\int_{ \left(K_{0,n}^{*}\right)^c}q_{*,(2)}(u)du = \int_{\left(K_{0,n}^{*}\right)^c}\frac{\phi(u,0, (\mathcal{I}^*)^{-1})}{\mathbb{E}_{\mathcal{N}(0,(\mathcal{I}^*)^{-1})}[J^*]}du\le \int_{\left(K_{0,n}^{*}\right)^c}\phi(u,0,(\mathcal{I}^*)^{-1})du,\] for:
    \begin{align*}
        J^*(u)=\cosh \left(\frac{L_n(\theta^*+ \frac{s_n+u}{\delta_{n}})- L_n(\theta^*+ \frac{s_n-u}{\delta_{n}})}{2}\right)\mathds{1}_{\left\{ u \in  K^*_{0,n}\right\}}+\mathds{1}_{\left\{ u \in  \left(K_{0,n}^{*}\right)^c\right\}}.
    \end{align*}
    Combining this observation with \cref{BvM skew-lap tail} we obtain $V_{3,*} = o_{P^n_0}(\delta_n^{-2})$.

    It remains to control $V_{1,*}$, for which we apply the same approach proposed in \cref{Inner region BVM 1} based on Pinsker's inequality, \Cref{Pinsker ineq}, and log-Sobolev inequality, \Cref{LSI}, obtaining:
    \begin{align*}
        \frac{1}{2}V_{1,*} &\le \sqrt{\frac{FI(Q_{*,(2)}^{K^*_{0,n}}\|\Pi_{u,n}^{*,K^*_{0,n}})}{4\mu}} \\
        & =\sqrt{\frac{\int \left\| \nabla_{u}\left(\log\frac{{q}^{ K^*_{0,n}}_{*,(2)}(u)}{{\pi}^{*, K^*_{0,n}}_{u,n}(u)}\right)\right\|^2 {{q}^{ K^*_{0,n}}_{*,(2)}(u)du}}{4\mu}},
    \end{align*}
    where $\mu \in \mathbb{R}^+$ denotes the log-Sobolev constant. In addition, for readability, we recall the definition $\Delta^*(u) = {L_n(\theta^*+ \frac{s_n+u}{\delta_{n}})- L_n(\theta^*+ \frac{s_n-u}{\delta_{n}})}  $.
We notice that for $u\in {K}_{0,n}^*$, we have
$$
w^\#_{0,n}(u)=\frac{e^{\Delta^*(u)/2}}{2\cosh(\Delta^*(u)/2)}
$$
and so $$J^*(u)w^\#_{0,n}(u)=\frac{e^{\Delta^*(u)/2}}{2}.$$ Thus
\begin{align*}
&\nabla_{u}\left(\log\frac{{q}^{ K^*_{0,n}}_{*,(2)}(u)}{{\pi}^{*, K^*_{0,n}}_{u,n}(u)}\right)=\nabla_{u}\left[\log \phi(u,0,(\mathcal{I}^*)^{-1})+\frac{\Delta^*(u)}{2}-L_n\left(\theta^*+ \frac{s_n+u}{\delta_{n}}\right)\right]\\
&= \nabla_{u}\left[\log  \phi(u,0,(\mathcal{I}^*)^{-1})-\frac{L_n\left(\theta^*+ \frac{s_n+u}{\delta_{n}}\right)+L_n\left(\theta^*+ \frac{s_n-u}{\delta_{n}}\right)}{2}\right]\\
&= - \mathcal{I}^*u-\frac{1}{2\delta_{n}}\left[L'_n\left(\theta^*+ \frac{s_n+u}{\delta_{n}}\right)-L'_n\left(\theta^*+ \frac{s_n-u}{\delta_{n}}\right)\right]\\
&=  -\frac{1}{4\delta_n^4} \int_0^1(1-t)^2\left[L''''_n\left(\theta^*+ t\frac{s_n+u}{\delta_{n}}\right)\right] (u+s_n)^{\otimes3}dt \\
&  -\frac{1}{4\delta_n^4} \int_0^1(1-t)^2\left[L''''_n\left(\theta^*+ t\frac{s_n-u}{\delta_{n}}\right)\right] (u-s_n)^{\otimes3}dt,
\end{align*}
where the last equality follows from  the following Taylor expansions of $L'_n\left(\theta^*+ \frac{s_n\pm u}{\delta_{n}}\right)/\delta_{n}$ centered at $u=\mp s_n$.
\begin{align*}
 \frac{L'_n\left(\theta^*+ \frac{ s_n+u}{\delta_{n}}\right)}{\delta_{n}}= & \frac{L_n'(\theta^*)}{\delta_{n}}+  \frac{L_n''(\theta^*)}{\delta_n^2}(u+s_n)+ \frac{L_n'''(\theta^*)}{2\delta_n^{3}} (u+s_n)^{\otimes2}\\
&+\frac{1}{2\delta_n^4} \int_0^1(1-t)^2L''''_n\left(\theta^*+ t\frac{s_n+u}{\delta_{n}}\right)(u+s_n)^{\otimes3}dt \\
 \frac{L'_n\left(\theta^*+ \frac{s_n-u}{\delta_{n}}\right)}{\delta_{n}}=
 & \frac{L_n'(\theta^*)}{\delta_{n}}-  \frac{L_n''(\theta^*)}{\delta_n^2}(u-s_n)+ \frac{L_n'''(\theta^*)}{2\delta_n^{3}} (u-s_n)^{\otimes2}\\
&-\frac{1}{2\delta_n^4} \int_0^1(1-t)^2L''''_n\left(\theta^*+ t\frac{s_n-u}{\delta_{n}}\right)(u-s_n)^{\otimes3}dt.
\end{align*}
Consequently, we obtain
\begin{align*}
    \left\| \nabla_{u}\left(\log\frac{{q}^{ K^*_{0,n}}_{*,(2)}(u)}{{\pi}^{*,  K^*_{0,n}}_{u,n}(u)}\right)\right\| \le \frac{K_{d,n}^*}{12\delta_n^2}(\|u+s_n\|^3+\|u-s_n\|^3) \le \frac{27K^*_{d,n}(M_n^*)^3d^{3/2}}{6\delta_n^2}.
\end{align*}
It remains to determine an admissible log-Sobolev constant. Following the same argument used to establish \cref{log-sob const BvM}, we obtain
\begin{align*}
     - \frac{\partial^2 \log \pi^*_{u,n}(u)}{\partial u\partial u^T}  \succeq \left(\nu_1^* - \frac{3L^*_{d,n}M_n^*d^{1/2}}{\delta_n}\right)\times I_{d\times d}.
\end{align*}
Therefore, combining these estimates yields
\begin{align*}
    \frac{1}{2}V_{1,*} &\le\frac{\frac{27K^*_{d,n}(M_n^*)^3d^{3/2}}{6\delta_n^2}}{2\sqrt{\nu_1^* - \frac{3L^*_{d,n}M_n^*d^{1/2}}{\delta_n}}}.
\end{align*}
Combining the bounds for $V_{1,*}, \, V_{2,*}$ and $V_{3,*}$, we conclude
\begin{align*}
    TV(\Pi_{u,n}^*,Q_{*,(2)}) = O_{P^n_0}\left(  \frac{K^*_{d,n}(M_n^*)^3d^{3/2}}{\delta_n^2}+\delta_n^{-2}\right).
\end{align*}
\end{proof}

\section{Technical derivations for section \ref{sec: bip}} \label{app: tec bip}
\subsection{Summary of the derivation and bounds for the third and fourth derivatives of the log-posterior} \label{app: third deriv}

In this section, we derive local bounds for the third and fourth derivatives of the log-posterior for a general admissible $\gamma_0\le\gamma$, provided $M_n\sqrt d\,S_\tau(\gamma_0)=O(1)$, for $S_\tau(\gamma_0) :=\left( \sum_{k=1}^d \frac{1}{n + k^{2\gamma_0+2\beta}}\right)^{1/2}$. We subsequently specialize to $\gamma_0=\gamma_0^*$ and verify this condition under the assumptions of \Cref{BIP bound eff}.
\subsubsection{General bounds for \texorpdfstring{$\gamma_0$}{}} \label{gen bound S_tau}
The derivation of the third-derivative bound follows \cite{katsevich2025unified}, whereas the fourth-derivative bound is derived here. For a detailed analysis of the third derivative, see \cite[section C.2]{katsevich2025unified}. In particular, in this section we assume that $2\beta+2\gamma_0>\lambda$ holds.

We have that $\|L_n'''(\theta)\|^*_{\mathbb{D}} = \sup_{\|\mathbb{D}v\|=1}\left< L_n'''(\theta), v^{\otimes 3}\right>$, as described in \cite{zhang2012best}. Then, we can observe that: 
\begin{align*}
    L_n'''(\theta)= -\sum_{j=1}^n [h'''(R_j^T\theta)] R_j^{\otimes3}.
\end{align*}
Recalling the definition of the norm in \cref{tensor norm} and $R_j^T\theta = (\mathcal{R}f_\theta)(j/n)$, from \cite[eq. C.3]{katsevich2025unified}  we obtain 
\begin{align*}
    \|L_n'''(\theta)\|^*_{\mathbb{D}(\gamma_0)} \le \| h'''(\mathcal{R}f_\theta)\|_\infty \sup_{\left\|\mathbb{D}(\gamma_0)v\right\|=1} \sum_{j=1}^n|R_j^Tv|^3.  
\end{align*}
Thus, for a set $\widetilde K_{n}^{\mathbb{D}(\gamma_0)/\sqrt{n}}(\widetilde \theta) = \{\theta \in \Theta: \|\mathbb{D}(\gamma_0)(\theta-\widetilde \theta)\|<2M_n\sqrt d\}$ we have: 
\begin{align*}
    \sup_{\theta \in \widetilde K_{n}^{\mathbb{D}(\gamma_0)/\sqrt{n}}(\widetilde \theta)} \| L_n'''(\theta)\|^*_{\mathbb{D}(\gamma_0)} \le \sup_{\theta \in \widetilde K_{n}^{\mathbb{D}(\gamma_0)/\sqrt{n}}(\widetilde \theta)}\|h'''(\mathcal{R}f_\theta)\|_\infty\sup_{\left\|\mathbb{D}(\gamma_0)v\right\|=1} \sum_{j=1}^n|R_j^Tv|^3,
\end{align*}
by \cite[eq. C.4]{katsevich2025unified}. Focusing on the supremum, \cite[eq. C.6]{katsevich2025unified}, gives 
\begin{align*}
    \sup_{\left\|\mathbb{D}(\gamma_0)v\right\|=1} \sum_{j=1}^n|R_j^Tv|^3 \le  \sup_{\left\|\mathbb{D}(\gamma_0)v\right\|=1}  \| \mathcal{R}f_v\|_\infty  \sup_{\left\|\mathbb{D}(\gamma_0)v\right\|=1}  v^TR^TRv.
\end{align*}
It remains to prove that $\sup_{\left\|\mathbb{D}(\gamma_0)v\right\|=1}  v^TR^TRv \lesssim 1$ and $\sup_{\left\|\mathbb{D}(\gamma_0)v\right\|=1}  \| \mathcal{R}f_v\|_\infty  \lesssim \left( \sum_{k=1}^d \frac{1}{n + k^{2\gamma_0+2\beta}}\right)^{1/2}$, where in particular we use \cite[Lemma C.1]{katsevich2025unified}. Specifically, the first claim follows from  \cite[Lemma 3.10]{katsevich2025unified}, which shows that $-\ell''_n(\widetilde\theta)\asymp R^\top R$. In particular, using the assumption $2\beta + 2\gamma_0 >\lambda$ and notation $\Lambda=\text{diag}(\lambda_1,\dots,\lambda_d)$, we have that:
\begin{align} \label{loewner order on smoothing op}
    R^TR = \Lambda^{1/2}\Psi\Lambda^{1/2} & = n\Lambda + \Lambda^{1/2}(\Psi-nI_{d\times d})\Lambda^{1/2} \notag \\
    &\overset{(*)}{\precsim} \text{diag}\left(\frac{n}{k^{2\beta}} \right)_{k=1}^d + \text{diag}(k^{\lambda-2\beta})_{k=1}^d \notag \\ 
    & \preceq \text{diag}\left(\frac{n}{k^{2\beta}} \right)_{k=1}^d + \text{diag}(k^{2\gamma_0})_{k=1}^d \notag \\
    & \asymp R^TR+G_0^2 \asymp -\ell_n''(\widetilde \theta) + G_0^2 = \mathbb{D}^2(\gamma_0), 
\end{align}
where at $(*)$ we use \Cref{err bip bound}
together with $\lambda_k \asymp k^{-2\beta}$. Therefore, for any $v\in\mathbb{R}^d$, it holds that $v^\top R^\top R\, v \le c_5\, v^\top \mathbb{D}(\gamma_0)^\top \mathbb{D}(\gamma_0)\, v = c_5 \left\|\mathbb{D}(\gamma_0)v\right\|^2$ for some constant $c_5>0$. Taking the supremum over all $v$ such that $\left\|\mathbb{D}(\gamma_0)v\right\|=1$ yields the desired bound. 

To bound the infinity norm of $\mathcal{R}f_v$, we recall the definition of auxiliary functions $\mathcal{R}\phi_k = \sqrt{\lambda_k}\psi_k$, we use the assumptions $ \lambda_k \asymp k^{-2\beta}$ and $\|\psi_k\|_\infty \lesssim 1$. 
So from \cite[eq. C.10]{katsevich2025unified}, we have:
\begin{align} \label{bound norm finite dim smoothing}
    \|\mathcal{R}f_v\|_\infty & \le \sum_{k=1}^d|v_k|\|\mathcal{R}\phi_k\|_\infty \lesssim \sum_{k=1}^d |v_k|k^{-\beta} \notag  \\
    & \le \sqrt{\sum_{k=1}^d\frac{k^{-2\beta}}{\frac{n}{k^{2\beta}}+k^{2\gamma_0}}}\sqrt{\sum_{k=1}^dv_k^2\left(\frac{n}{k^{2\beta}}+k^{2\gamma_0}\right)} \notag \\
    & \lesssim \left( \sum_{k=1}^d \frac{1}{n + k^{2\gamma_0+2\beta}}\right)^{1/2} \left\|\mathbb{D}(\gamma_0)v\right\|,
\end{align}
so taking the supremum over $\left\|\mathbb{D}(\gamma_0)v\right\|=1$ we obtain the result. 
Gathering the previous arguments, we obtain 
\begin{align} \label{upper bound with infty norm}
    \sup_{\theta\in \widetilde K_{n}^{\mathbb{D}(\gamma_0)/\sqrt{n}}(\widetilde \theta)}\|L_n'''(\theta)\|^*_{\mathbb{D}(\gamma_0)}& \lesssim\sup_{\theta \in \widetilde K_{n}^{\mathbb{D}(\gamma_0)/\sqrt{n}}(\widetilde \theta)}\|h'''(\mathcal{R}f_\theta)\|_\infty  \left( \sum_{k=1}^d \frac{1}{n + k^{2\gamma_0+2\beta}}\right)^{1/2} .
\end{align} 
Without loss of generality, we postpone to the end of this section the analysis on the $\sup_{\theta \in \widetilde K_{n}^{\mathbb{D}(\gamma_0)/\sqrt{n}}(\widetilde \theta)}\|h'''(\mathcal{R}f_\theta)\|_\infty$.

We now summarize the arguments that lead to the proof of \cite[Lemma 3.12]{katsevich2025unified}.
We first derive the lower bound 
\begin{align*}
    \sum_{k=1}^d \frac{1}{n + k^{2\gamma_0+2\beta}} \ge \sum_{k=1}^{d\wedge m_0} \frac{1}{n + k^{2\gamma_0+2\beta}} \ge \sum_{k=1}^{d\wedge m_0} \frac{1}{2n} = \frac{m_0 \wedge d}{2n},
\end{align*}
because $n\ge k^{2\gamma_0+2\beta}$ if $k \le m_0 \wedge d$, for $m_0 := n^{\frac{1}{2\beta+2\gamma_0}}$. Then, we analyze the upper bound by \cite[Lemma C.5]{katsevich2025unified}, where we obtain: 
\begin{align} \label{gen upp bound S_tau}
    \sum_{k=1}^d \frac{1}{n + k^{2\gamma_0+2\beta}} & \le \frac{m_0}{n}+\sum_{k>m_0} k^{-2\beta-2\gamma_0} \le \frac{m_0}{n}+(2\beta +2\gamma_0-1)^{-1}m_0^{1-2\beta-2\gamma_0} \notag \\ 
    & = (1 +(2\beta +2\gamma_0-1)^{-1})\frac{m_0}{n}.
\end{align}
This entire derivation holds for $d\geq m_0$, while if $d<m_0$ the sum defined above is at most $\frac{d}{n}.$
Then, combining the two results we obtain: 
\begin{align*}
    \frac{m_0\wedge d}{2n} \le  \sum_{k=1}^d \frac{1}{n + k^{2\gamma_0+2\beta}} \le (1+(2\beta + 2\gamma_0-1)^{-1})\frac{m_0\wedge d}{n}\implies S_\tau(\gamma_0)^2
    \asymp \frac{m_0\wedge d}{n},
\end{align*}
when \(\gamma_0>\tfrac12-\beta\).

Finally, coming back to \cref{upper bound with infty norm} we can apply \cite[Lemma 3.11]{katsevich2025unified} combined with this last result, obtaining
\begin{align*}
    \sup_{\theta \in \widetilde K_{n}^{\mathbb{D}(\gamma_0)/\sqrt{n}}(\widetilde \theta)}\|h'''(\mathcal{R}f_\theta)\|_\infty \le H_3 (C(1\vee2M_n\sqrt{d}S_\tau(\gamma_0))),
\end{align*} 
where $C>0$ is an absolute constant and $H_3(K):= \sup_{|t|\le K}|h'''(t)|$. 
Thus, for \(M_n\sqrt d\,S_\tau(\gamma_0)=O(1)\) the interval defining \(H_3\) is eventually fixed.
By continuity of \(h'''\), \(H_3(K)=O(1)\), yielding
\[
\sup_{\theta\in\widetilde K_n^{\mathbb D(\gamma_0)/\sqrt n}
(\widetilde\theta)}
\|h'''(\mathcal R f_\theta)\|_\infty=O(1).
\]
Therefore, we conclude the analysis of \cref{upper bound with infty norm} by
\begin{align*}
     \sup_{\theta\in \widetilde K_{n}^{\mathbb{D}(\gamma_0)/\sqrt{n}}(\widetilde \theta)}\|L_n'''(\theta)\|^*_{\mathbb{D}(\gamma_0)}\lesssim\left( \sum_{k=1}^d \frac{1}{n + k^{2\gamma_0+2\beta}}\right)^{1/2}.
\end{align*}
The same fixed-interval argument, together with the continuity of
\(h''''\), yields \(H_4(K)=O(1)\), where
\(H_4(K):=\sup_{|t|\le K}|h''''(t)|\). 
Consequently, the fourth-derivative estimate below verifies the
remaining bound in \Cref{bound log-post third} by choosing
\(K_{\mathbb D(\gamma_0)/\sqrt n,n}\) as a sufficiently large
constant multiple of \(nS_\tau(\gamma_0)^2\).
Repeating the estimate above with fourth powers yields
\begin{align*}
    \sup_{\theta \in \widetilde K_{n}^{\mathbb{D}(\gamma_0)/\sqrt{n}}(\widetilde \theta)} \| L_n''''(\theta)\|^*_{\mathbb{D}(\gamma_0)} & \le \sup_{\theta \in \widetilde K_{n}^{\mathbb{D}(\gamma_0)/\sqrt{n}}(\widetilde \theta)}\|h''''(\mathcal{R}f_\theta)\|_\infty\sup_{\left\|\mathbb{D}(\gamma_0)v\right\|=1} \sum_{j=1}^n|R_j^Tv|^4 \\
    & \lesssim \sup_{\left\|\mathbb{D}(\gamma_0)v\right\|=1}  \| \mathcal{R}f_v\|_\infty^2  \sup_{\left\|\mathbb{D}(\gamma_0)v\right\|=1}  v^TR^TRv.
\end{align*}
Finally, using \cref{loewner order on smoothing op,bound norm finite dim smoothing} we obtain the result:
\begin{align*}
    \sup_{\theta\in \widetilde K_{n}^{\mathbb{D}(\gamma_0)/\sqrt{n}}(\widetilde \theta)}\|L_n''''(\theta)\|^*_{\mathbb{D}(\gamma_0)}\lesssim  \sum_{k=1}^d \frac{1}{n + k^{2\gamma_0+2\beta}}.
\end{align*}

\subsubsection{Specialization of the bound to the optimal choice \texorpdfstring{$\gamma_0^*$}{}} \label{specialization bound S_tau}
We now specialize the preceding bounds to the choice $\gamma_0=\gamma_0^*$ introduced in \cref{conditions BIP} and justified in the discussion following \cref{justification gamma_0}.
The previous derivation applies to any $\gamma_0$ satisfying the conditions used above.
It therefore remains to verify that $\gamma_0^*$ satisfies these conditions under the
assumptions and dimension-sample size requirement of \Cref{BIP bound eff}.
Recall from \cref{conditions BIP} that 
$\gamma_0^*
=
\gamma-\frac{1}{2}-\frac{1}{2m},
\,
m=n^{1/(2\beta+2\gamma)}$, and that $2\beta+2\gamma>\max\{2+\sqrt{2},\lambda+1\}.$
Hence, it remains to choose $n$ sufficiently large so that both
$2\beta+2\gamma_0^*>1+\sqrt{2}$ and $2\beta+2\gamma_0^*>\lambda$ hold.
For notational convenience, let $A:=2\beta+2\gamma.$
For the first condition
\begin{align*}
2\beta+2\gamma_0^* &= 2\beta+2\gamma-1-n^{-1/(2\beta+2\gamma)} = A-1-n^{-1/A}>1+\sqrt{2} \\
&\iff n^{-1/A}<A-2-\sqrt{2} \iff n>(A-2-\sqrt{2})^{-A} \\
&\iff n>(2\beta+2\gamma-2-\sqrt{2})^{-(2\beta+2\gamma)},
\end{align*}
where $2\beta+2\gamma>2+\sqrt{2}$ ensures that $A-2-\sqrt{2}>0$.
Similarly, the second condition is equivalent to
\begin{align*}
2\beta+2\gamma_0^*
&=
A-1-n^{-1/A}>\lambda
\iff
n^{-1/A}<A-1-\lambda
\\
&\iff
n>
(2\beta+2\gamma-1-\lambda)^{-(2\beta+2\gamma)},
\end{align*}
where $2\beta+2\gamma>\lambda+1$ ensures that
$A-1-\lambda>0$.
Combining the two requirements, it is sufficient to impose
\[
n>(2\beta+2\gamma-1-\max\{1+\sqrt2,\lambda\})^{-(2\beta+2\gamma)}.
\]
In addition, we note that the specialization to $\gamma_0^*$ requires further attention on the upper bound obtained in \cref{gen upp bound S_tau}. Setting $\gamma_0=\gamma_0^*$ in \cref{gen upp bound S_tau}:
\begin{align*}
    S_\tau(\gamma_0^*)^2
    \le \left(1+(2\beta+2\gamma-2-1/m)^{-1}\right)\frac{m_0^*}{n}
    \le \left(1+(\beta+\gamma-1)^{-1}\right)\frac{m_0^*}{n}, 
\end{align*}
where the last step is to derive a sample size threshold ensuring that the multiplicative constant in the preceding upper bound is independent of $m$. This can be done by imposing $n>(\beta+\gamma-1)^{-(2\beta+2\gamma)}$. Combining this requirement with the preceding sample size condition yields 
\begin{align*}
    n>
\max\left\{
(\beta+\gamma-1)^{-(2\beta+2\gamma)},
\,
(2\beta+2\gamma-1-\max\{1+\sqrt2,\lambda\})^{-(2\beta+2\gamma)}
\right\}. 
\end{align*}
These sample size requirements allow us to obtain
\[
S_\tau(\gamma_0^*)^2=\sum_{k=1}^d
\frac{1}{n+k^{2\gamma_0^*+2\beta}}
\asymp
\frac{m_0^*\wedge d}{n}.
\]

Since \(S_\tau(\gamma_0^*)\lesssim \sqrt{\frac{m_0^*}{n}}\), the condition
\(dm^*_0\log n/n\to0\) implies
\(M_n\sqrt d\,S_\tau(\gamma_0^*)\to0\).
Therefore, under the assumptions of
\Cref{BIP bound eff} and $n$ large enough, the choice $\gamma_0=\gamma_0^*$ satisfies all the
conditions required by the preceding, in Appendix \ref{gen bound S_tau}.
We thus obtain the result stated in \Cref{remark bound S_tau}: 
\begin{align*}
    \sup_{\theta \in \widetilde{K}_n^{\mathbb{D}(\gamma_0^*)/\sqrt{n}}(\widetilde\theta)}||L_n'''( \theta)||^*_{\mathbb{D}(\gamma_0^*)} \lesssim S_\tau(\gamma_0^*),\quad  \sup_{\theta \in \widetilde{K}_n^{\mathbb{D}(\gamma_0^*)/\sqrt{n}}(\widetilde\theta)}||L_n''''( \theta)||^*_{\mathbb{D}(\gamma_0^*)} \lesssim S_\tau(\gamma_0^*)^2 .
\end{align*}

\subsection{Summary of the effective dimension bound in section \ref{sec: bip}} \label{app: sum bound eff dim}
We first bound the effective dimension \(p(\mathbb D(\gamma_0))\) for an admissible \(\gamma_0<\gamma-\tfrac12\), retaining the dependence on \(\gamma_0\). We then follow \cite{katsevich2025unified} and specialize to \(\gamma_0^*\), which is chosen close to \(\gamma-\tfrac12\) to reduce \(S_\tau\) while keeping the effective dimension of order \(m\wedge d\).

Firstly, we observe that from the definition of $\mathbb{D}^2(\gamma_0)$ and effective dimension $p(\mathbb{D}(\gamma_0))$, we have that: 
\begin{equation*}
    p(\mathbb{D}(\gamma_0)) \asymp \sum_{k=1}^d \frac{n + k^{2\gamma_0+2\beta}}{n + k^{2\gamma+2\beta}}.
\end{equation*}
Then, we first establish a lower bound of order \(m\wedge d\) adopting the same technique and observation,  $n\ge k^{2\gamma+2\beta}$ if $k \le m \wedge d$, that we use in the previous section: 
\begin{align*}
     \sum_{k=1}^d \frac{n + k^{2\gamma_0+2\beta}}{n + k^{2\gamma+2\beta}} \ge  \sum_{k=1}^{m\wedge d} \frac{n + k^{2\gamma_0+2\beta}}{n + k^{2\gamma+2\beta}}  \ge  \sum_{k=1}^{m\wedge d}  \frac{n}{2n} = \frac{m\wedge d}{2}. 
\end{align*}
Then, we want to find an upper bound to this term and using \cite[Lemma C.4]{katsevich2025unified} we obtain 
\begin{align} \label{justification gamma_0}
    \sum_{k=1}^d \frac{n + k^{2\gamma_0+2\beta}}{n + k^{2\gamma+2\beta}} & \le m + \sum_{k>m} \frac{n + k^{2\gamma_0+2\beta}}{k^{2\gamma+2\beta}} \notag \\ 
    & = m + n\sum_{k>m} k^{-(2\gamma+2\beta)} + \sum_{k>m} k^{2\gamma_0-2\gamma} \notag \\
    & \lesssim m+\frac{nm^{1-(2\gamma +2\beta)}}{2\beta+2\gamma-1} + \frac{m^{2\gamma_0-2\gamma}}{2\gamma-2\gamma_0-1}m \notag \\
    &\le [1+(2\gamma+2\beta-1)^{-1}+(2\gamma-2\gamma_0-1)^{-1}m^{2\gamma_0-2\gamma}]m.
\end{align} 
 We seek to take $\gamma_0$ as large as possible to reduce $m_0=n^{1/(2\beta+2\gamma_0)}$ and hence improve the bound on $S_\tau$, while ensuring that $(2\gamma-2\gamma_0-1)^{-1}m^{2\gamma_0-2\gamma}\le1$. This motivates the admissible choice $\gamma_0^*=\gamma-\frac12-\frac{1}{2m}$. Therefore, setting $\gamma_0=\gamma_0^*$ gives
\begin{align*}
    \sum_{k=1}^d \frac{n + k^{2\gamma_0^*+2\beta}}{n + k^{2\gamma+2\beta}} \lesssim (2+(2\beta+2\gamma-1)^{-1})m.
\end{align*}
If $m\ge d$ we can always bound $\frac{n + k^{2\gamma_0^*+2\beta}}{n + k^{2\gamma+2\beta}}\le 1$ leading to $p(\mathbb{D}(\gamma_0^*)) \le d$ and so:
\begin{align*}
    \sum_{k=1}^d \frac{n + k^{2\gamma_0^*+2\beta}}{n + k^{2\gamma+2\beta}}  \lesssim (2+(2\beta+2\gamma-1)^{-1})(m\wedge d). 
\end{align*}
Taken together, these results yield: 
\begin{align*}
    \frac{m\wedge d}{2} \lesssim p(\mathbb{D}(\gamma_0^*)) \lesssim  (2+(2\beta+2\gamma-1)^{-1})(m\wedge d)
\end{align*}

\subsection{Verification of Assumption \ref{prior mass condition}} \label{valid ass 6}
In this section we show that under the assumptions of \Cref{BIP bound eff} we verify \Cref{prior mass condition}. We start by observing that by the exponential family representation, we have
\begin{align*}
    \ell_i(\theta^*,X_i)-\ell_i(\theta,X_i)& = \log \exp \left\{R_i^T\theta^*X_i-h(R_i^T\theta^*) -R_i^T\theta X_i+h(R_i^T\theta) \right\} \\ 
    & = h(R_i^T\theta^*+ R_i^T(\theta-\theta^*))-h(R_i^T\theta^*)-R_i^T(\theta-\theta^*)X_i.
\end{align*}
Then, we verify the expected value and variance of this log-ratio with respect to the true distribution $P_0^n$. For notational convenience, let $\Gamma_i := R_i^T(\theta-\theta^*)=\mathcal Rf_{\theta -\theta^*}(i/n)$ 
\begin{align} \label{mean true par}
   \frac{1}{n} \sum_{i=1}^n \mathbb E_{P_{0,i}}\left[\ell_i(\theta^*,X_i)-\ell_i(\theta,X_i)\right]&  = \frac{1}{n} \sum_{i=1}^n \mathbb E_{P_{0,i}}\left[ h'(R_i^T\theta^*)\Gamma_i - \Gamma_iX_i \right.  \notag \\
   & \left. + \Gamma_i^2\int_0^1(1-t)h''(R_i^T\theta^*+t\Gamma_i)dt\right] \notag \\ 
   & = \frac{1}{n} \sum_{i=1}^n\Gamma_i^2\int_0^1(1-t)h''(R_i^T\theta^*+t\Gamma_i)dt,
\end{align}
where last equality follows from the first-order optimality condition for the pseudo-true parameter \(\theta^*\), assumed to be an interior minimizer of $KL(P^n_{0}\|P^n_{\theta})$. By the triangle inequality and \Cref{inf norm fin operator}, it holds
\begin{align*}
    \|\mathcal Rf_{\theta^*}\|_\infty \le \|\mathcal Rf_{\widetilde \theta}\|_\infty + \|\mathcal Rf_{ \theta^*}-\mathcal Rf_{\widetilde \theta}\|_\infty \le a +\|\mathcal Rf_{ \theta^*}-\mathcal Rf_{\widetilde \theta}\|_\infty
\end{align*}Then from \cref{bound norm finite dim smoothing} we have
\begin{align*} 
    \|\mathcal Rf_{\theta^*}-\mathcal Rf_{\widetilde\theta}\|_\infty \lesssim S_\tau(\gamma_0^*)\|\mathbb{D}(\gamma_0^*)(\theta^*-\widetilde\theta)\| \overset{(*)}{\lesssim} O_{P^n_0}(S_\tau(\gamma_0^*)\sqrt d )= o_{P^n_0}(1),
\end{align*}
where in $(*)$ we use \Cref{MAP concentration} and for the last equality we use $\frac{dm_0^*\log n}{n}\to 0$ and $ S_\tau(\gamma_0^*) \asymp \sqrt{\frac{m^*_0}{n}}$, as at the end of \Cref{app: third deriv}. Since \(\theta^*\) is deterministic, the preceding high-probability argument ensures that \(\|Rf_{\theta^*}\|_\infty\le a+1\) for all sufficiently large \(n\). Now restrict the parameters to the set that satisfy
\begin{align*}
    \|\mathcal Rf_\theta -\mathcal  Rf_{\theta^*}\|_\infty \le c\sqrt{\frac{d\log n}{n}},
\end{align*}
in such a way, we obtain 
\begin{align*}
    |R_i^T\theta^*+t\Gamma_i| \le a +1  + c\sqrt{\frac{d\log n}{n}} \le a+2,
\end{align*}
for $n$ sufficiently large. So, $h''(R_i^T\theta^*+t\Gamma_i) \le \sup_{|s|<a+2}h''(s):=H_2$. This allows us to bound the term in \cref{mean true par} in the following way: 
\begin{align*}
    \frac{1}{n} \sum_{i=1}^n\Gamma_i^2\int_0^1(1-t)h''(R_i^T\theta^*+t\Gamma_i)dt \le \frac{H_2}{2n}\sum_{i=1}^n\Gamma_i^2 \le \frac{H_2}{2} \|\mathcal Rf_{\theta -\theta^*}\|_\infty^2.
\end{align*}
The variance bound follows directly by observing that only the term involving $X_i$ contributes to the variance and by exploiting the assumption $ \frac{1}{n}\sum_{i=1}^n Var_{P_{0,i}}X_i \le V$. Combining these two observations, we obtain 
\begin{align*}
    \frac{1}{n}\sum_{i=1}^n Var_{P_{0,i}}\left[\ell_i(\theta^*,X_i)-\ell_i(\theta,X_i)\right] = \frac{1}{n}\sum_{i=1}^n \Gamma_i^2Var_{P_{0,i}}X_i \le V  \|\mathcal Rf_{\theta -\theta^*}\|_\infty^2.
\end{align*}
Combining these estimates yields 
\begin{align*}
    \{\theta:\|\mathcal Rf_{\theta -\theta^*}\|_\infty \le c\epsilon_n\} \subseteq B_n(\epsilon_n),
\end{align*}
for $0<c\le (\max\{\sup_{|s|<a+2}h''(s)/2,V\})^{-1/2}$.
To lower-bound the prior mass of this set, we use a similar procedure as used in \cite[Lemma 5.1]{ray2013bayesian}, where we truncate the expansion of $\theta^*$ to its first $k$ coordinates. Truncating this vector can reduce the shift cost by discarding high-frequency components that are penalized by the prior but attenuated by the forward operator, provided that the resulting approximation error in the forward image remains within the prescribed tolerance. So, we define
\begin{align*}
    T_{\theta_k^*}=(\theta^*_1,...,\theta^*_k,0,...,0).
\end{align*}
Choose a truncation index such that
$$
\|\mathcal Rf_{\theta^*-T_{\theta_k^*}}\|_\infty
\le \frac{c\epsilon_n}{2}.
$$
This approximation requirement can always be met by retaining all coordinates. For the selected index, assume that
$$
\|UT_{\theta_k^*}\|^2
=
\sum_{l=1}^k
l^{2\gamma}|\theta_l^*|^2
\lesssim d\log n.
$$
Thus, the shift cost is controlled only on the retained coordinates; retaining all coordinates recovers the untruncated condition.

By the Cauchy–Schwarz inequality, \Cref{L_inf bound eigenfun}, and $\lambda_k\asymp k^{-2\beta}$, we have, uniformly over the domain,
\begin{align*}
\|\mathcal Rf_v\|_\infty
&\le
\left(
\sum_{\ell=1}^d
\lambda_\ell\ell^{-2\gamma}\|\psi_\ell\|_\infty^2
\right)^{1/2}\left(\sum_{k=1}^dk^{2\gamma }v_k^2\right)^{1/2}\\
&\lesssim
\left(
\sum_{\ell=1}^d
\ell^{-2\beta-2\gamma}
\right)^{1/2}\|Uv\|
\lesssim\|Uv\|,
\qquad v\in\mathbb R^d.
\end{align*}
Consequently, for a sufficiently small positive constant, independent of $n$ and $d$, every parameter satisfying
$$
\|U(\theta-T_{\theta_k^*})\|
\le c'\epsilon_n
$$
also satisfies
$$
\|\mathcal Rf_{\theta-T_{\theta_k^*}}\|_\infty
\le \frac{c\epsilon_n}{2}.
$$
Combining this bound with the approximation requirement gives
$$
\begin{aligned}
\|\mathcal Rf_{\theta-\theta^*}\|_\infty
&\le
\|\mathcal Rf_{\theta-T_{\theta_k^*}}\|_\infty
+
\|\mathcal Rf_{T_{\theta_k^*}-\theta^*}\|_\infty
\le c\epsilon_n.
\end{aligned}
$$
Therefore,
$$
\left\{
\theta:
\|U(\theta-T_{\theta_k^*})\|
\le c'\epsilon_n
\right\}
\subseteq B_n(\epsilon_n).
$$

Let $Z\sim\mathcal{N}(0,I_{d \times d})$. By the Gaussian shift inequality and the symmetry of the ball
\begin{align*}
\Pi\left(
\|U(\theta-T_{\theta_k^*})\|
\le c'\epsilon_n
\right)
&=
\mathbb P_{\mathcal{N}(0,I_{d\times d})}\left(
\|Z-UT_{\theta_k^*}\|
\le c'\epsilon_n
\right) \\
&\ge
e^{-\|UT_{\theta_k^*}\|^2/2}
\mathbb P\mathcal{N}(0,I_{d\times d})\left(\|Z\|\le c'\epsilon_n\right).
\end{align*}
Moreover, by independence of the Gaussian coordinates,
$$
\begin{aligned}
\mathbb P_{\mathcal{N}(0,I_{d\times d})}\left(\|Z\|\le c'\epsilon_n\right)
&\ge
\left[
\mathbb P_{\mathcal{N}(0,1)}\left(
|Z_1|\le\frac{c'\epsilon_n}{\sqrt d}
\right)
\right]^d\ge
\left[c_6\sqrt{\frac{\log n}{n}}\right]^d
\ge e^{-Cd\log n},
\end{aligned}
$$
for sufficiently large sample sizes, where the constants are independent of the sample size and dimension.

Combining these estimates with the assumed bound on the shift cost, we obtain
$$
\begin{aligned}
\Pi(B_n(\epsilon_n))
&\ge
\Pi\left(
\|U(\theta-T_{\theta_k^*})\|
\le c'\epsilon_n
\right)\ge
\exp\left\{
-\frac12
\sum_{\ell=1}^k
\left(\frac{\theta_\ell^*}{\ell^{-\gamma}}\right)^2
-Cd\log n
\right\}\\
&\ge
e^{-c_\pi d\log n}
=
e^{-c_\pi n\epsilon_n^2},
\end{aligned}
$$
for a constant $c_\pi$, independent of $n$ and $d$, proving \Cref{prior mass condition}.

\subsection{Verification of Assumption \ref{bound likelihood}} \label{valid ass 4}
We establish the likelihood-tail bound in the geometry induced by \(\mathbb D_G\), which allows us to cover both \Cref{BIP bound eff} and the full-dimensional setting considered in \Cref{sec: BIP comparison Skew-symmetric} under their respective assumptions. Indeed, since \(\mathbb D(\gamma_0^*)^2\preceq\mathbb D_G^2\), the tail region associated with \(\mathbb D(\gamma_0^*)\) is contained in the corresponding region associated with \(\mathbb D_G\).

We first observe that due to the linearity of the smoothing operator, we have
\begin{align*}
    L_n(\widetilde\theta)-L_n(\widetilde\theta+\delta/\sqrt{n}) & = \sum_{i=1}^n\left[h\left(R_i^T\widetilde\theta + R_i^T\frac{\delta}{\sqrt{n}}\right)-h(R_i^T\widetilde\theta)-X_iR_i^T\frac{\delta}{\sqrt{n}}\right] \\
    &+ \frac{1}{2}\left(\left\|U\left(\widetilde\theta+\frac{\delta}{\sqrt{n}}\right)\right\|^2-\|U\widetilde\theta\|^2\right) \\
    &= \sum_{i=1}^n\left[h\left(R_i^T\widetilde\theta + R_i^T\frac{\delta}{\sqrt{n}}\right)-h(R_i^T\widetilde\theta)-X_iR_i^T\frac{\delta}{\sqrt{n}}\right] \\
    & +\widetilde\theta^TU^2\frac{\delta}{\sqrt{n}}+\frac{1}{2n}\|U\delta\|^2.
\end{align*}
Here, we write \(\delta=\sqrt n(\theta-\widetilde\theta)\) instead of \(\widetilde h\) to distinguish the local parameter increment from the log-partition function \(h\) of the exponential family under consideration. Since $\widetilde\theta$ is an interior maximizer of the log-posterior and by properties of the exponential families, we have
\begin{align*}
    &0= L_n'(\widetilde \theta) = \sum_{i=1}^nR_i\left[X_i-h'(R_i^T\widetilde\theta)\right] -U^2\widetilde\theta\\
    &\Rightarrow \widetilde\theta^TU^2\frac{\delta}{\sqrt{n}} = \left(\sum_{i=1}^nR_i\left[X_i-h'(R_i^T\widetilde\theta)\right] \right)^T\frac{\delta}{\sqrt{n}}
\end{align*}
and substituting in the previous log-posterior difference, we obtain
\begin{align*}
    L_n(\widetilde\theta)-L_n(\widetilde\theta+\delta/\sqrt{n}) &= \sum_{i=1}^n\left[h\left(R_i^T\widetilde\theta + R_i^T\frac{\delta}{\sqrt{n}}\right)-h(R_i^T\widetilde\theta)-h'(R_i^T\widetilde\theta)R_i^T\frac{\delta}{\sqrt{n}}\right]\\
    &+ \frac{1}{2n}\|U\delta\|^2 \\ 
   & = \sum_{i=1}^nKL(P_{R_i^T\widetilde\theta }\|P_{R_i^T\widetilde\theta + R_i^T\frac{\delta}{\sqrt{n}}})+\frac{1}{2n}\|U\delta\|^2,
\end{align*}
where $P_\cdot$ is the law of the exponential family. In order to be able to prove \Cref{bound likelihood} we need $KL(P_{R_i^T\widetilde\theta }\|P_{R_i^T\widetilde\theta + R_i^T\frac{\delta}{\sqrt{n}}})\ge c_a\frac{(R_i^T\delta)^2/n}{1+\left|R_i^T\frac{\delta}{\sqrt{n}}\right|}$, for some constant $c_a>0$ being independent of $d$ and $n$. Then, we can distinguish three regimes for $R_i^T\frac{\delta}{\sqrt{n}}$. Firstly, when $\left|R_i^T\frac{\delta}{\sqrt{n}}\right|\le 1$, we have
\begin{align*}
    KL(P_{R_i^T\widetilde\theta }\|P_{R_i^T\widetilde\theta + R_i^T\frac{\delta}{\sqrt{n}}}) = \frac{(R_i^T\delta)^2}{n}\int_0^1(1-u)h''\left(R_i^T\widetilde\theta +uR_i^T\frac{\delta}{\sqrt{n}}\right)du \ge \frac{(R_i^T\delta)^2}{2n}c_{inf},
\end{align*}
where the last passage is due to a combination of $h''(\cdot)>0$, its continuity and \Cref{inf norm fin operator}. Then, since we work with the exponential family, this gives that every trajectory $R_i^T\widetilde\theta +uR_i^T\frac{\delta}{\sqrt{n}} \in [-a-1,a+1]$, and $c_{inf}:= \inf_{|w|\le a+1}h''(w)>0$.

When $1<\left|R_i^T\frac{\delta}{\sqrt{n}}\right|< T$, we can find a function $q\left(R_i^T\widetilde\theta,R_i^T\frac{\delta}{\sqrt{n}}\right)$, such that
\begin{align*}
    q\left(R_i^T\widetilde\theta,R_i^T\frac{\delta}{\sqrt{n}}\right) = \frac{KL(P_{R_i^T\widetilde\theta }\|P_{R_i^T\widetilde\theta + R_i^T\frac{\delta}{\sqrt{n}}})\left(1+\left|R_i^T\frac{\delta}{\sqrt{n}}\right|\right)}{(R_i^T\delta)^2/n}.
\end{align*}
Then, we can define $c_{mid}:=\inf_{1<\left|\frac{R_i^T\delta}{\sqrt{n}}\right|< T,|R_i^T\widetilde\theta|\le a }q\left(R_i^T\widetilde\theta,R_i^T\frac{\delta}{\sqrt{n}}\right)>0$, since $q(\cdot,\cdot)$ is a continuous function and strictly positive on the compact
closure \(\{(s,t): |s|\le a,\ 1\le |t|\le T\}\) of the domain.

It remains the case $\left|R_i^T\frac{\delta}{\sqrt{n}}\right|\ge T$, where we focus first on the case that $R_i^T\frac{\delta}{\sqrt{n}}>T$. Here, we seek a linear lower bound and in order to have it, we fix a point $x_+ = \frac{\max_{|s|\le a}h'(s)+b}{2}$ when $b<\infty$, for $b:=\inf\{b\in \mathbb{R}: \nu([b,+\infty])=0\}$ where $\nu(\cdot)$ is the measure of the exponential family. Instead, when $b=\infty$ we take $x_+ = \max_{|s|\le a}h'(s)+1$. Indeed, we have
\begin{align*}
    e^{h\left(R_i^T\widetilde\theta + R_i^T\frac{\delta}{\sqrt{n}}\right)} = \int_{\mathbb{R}} e^{\left(R_i^T\widetilde\theta + R_i^T\frac{\delta}{\sqrt{n}}\right)x} \nu(dx)&\ge \int_{[x_+,+\infty]} e^{\left(R_i^T\widetilde\theta + R_i^T\frac{\delta}{\sqrt{n}}\right)x} \nu(dx)\\
    &\ge e^{\left(R_i^T\widetilde\theta + R_i^T\frac{\delta}{\sqrt{n}}\right)x_+}B_+,
\end{align*}
$B_+:= \nu([x_+,+\infty])>0$. Then, going back to the Kullback--Leibler divergence, we have
\begin{align*}
    KL(P_{R_i^T\widetilde\theta }\|P_{R_i^T\widetilde\theta + R_i^T\frac{\delta}{\sqrt{n}}}) & = h\left(R_i^T\widetilde\theta + R_i^T\frac{\delta}{\sqrt{n}}\right)-h(R_i^T\widetilde\theta)-h'(R_i^T\widetilde\theta)R_i^T\frac{\delta}{\sqrt{n}} \\
    & \ge [x_+-h'(R_i^T\widetilde\theta)]R_i^T\frac{\delta}{\sqrt{n}}+R_i^T\widetilde\theta x_+ +\log B_+-h(R_i^T\widetilde\theta) \\
    & \ge c_{sup,+}\frac{R_i^T\delta}{2\sqrt{n}},
\end{align*}
for $T>2\frac{\sup_{|R_i^T\widetilde\theta|<a} [h(R_i^T\widetilde\theta)-R_i^T\widetilde\theta x_+ -\log B_+]_+}{c_{sup,+}}$, obtaining the linear trend that we require, where $c_{sup,+}:=x_+-\sup_{|s|\le a} h'(s)>0$. When $R_i^T\frac{\delta}{\sqrt{n}}<-T$, we can repeat the same argument but taking $x_-$ as the point below every possible mean and the remaining interval $[-\infty,x_-]$, with $c_{sup,-}:=\inf_{|s|\le a} h'(s)-x_->0$. Choose \(T>\max\{1,a\}\) sufficiently large that the preceding linear lower bounds hold uniformly over \(|s|\le a\) in both tails. Then, we define $c_{tot}:=\min\{c_{inf}/2,c_{mid},c_{sup,+}/2,c_{sup,-}/2\}$.

Combining these bounds yields to the following lower bound
\begin{align*}
     L_n(\widetilde\theta)-L_n(\widetilde\theta+\delta/\sqrt{n}) \ge  \sum_{i=1}^n c_{tot}\frac{(R_i^T\delta)^2/n}{1+\left|R_i^T\frac{\delta}{\sqrt{n}}\right|} + \frac{1}{2n}\|U\delta\|^2\\
     \ge c_{tot}\frac{\|R\delta\|^2/n}{1+\left\|R\frac{\delta}{\sqrt{n}}\right\|_\infty} + \frac{1}{2n}\|U\delta\|^2.
\end{align*}
Then, from \cref{bound norm finite dim smoothing} we have $\|\frac{R_i^T\delta}{\sqrt{n}}\|_\infty \le C S_\tau(\gamma)\left\|\frac{\mathbb{D}_G}{\sqrt{n}}\delta\right\|$, for $C>0$, and we observe that 
\begin{align*}
    \delta^T\frac{\mathbb{D}_G^2}{n}\delta = \sum_{i=1}^nh''(R_i^T\widetilde\theta)\left(R_i^T\frac{\delta}{\sqrt{n}}\right)^2 + \left\|U\frac{\delta}{\sqrt{n}}\right\|^2 \le A\left\|R\frac{\delta}{\sqrt{n}}\right\|^2 + \left\|U\frac{\delta}{\sqrt{n}}\right\|^2, \, A>0.
\end{align*}
Combining these estimates gives the difference of log-posteriors in the following way:
\begin{align*}
    L_n(\widetilde\theta)-L_n(\widetilde\theta+\delta/\sqrt{n}) \ge c_{tot}\frac{\left\|R\frac{\delta}{\sqrt{n}}\right\|^2}{1+\left\|R\frac{\delta}{\sqrt{n}}\right\|_\infty} +\frac{1/2\left\|U\frac{\delta}{\sqrt{n}}\right\|^2}{1+\left\|R\frac{\delta}{\sqrt{n}}\right\|_\infty} \ge \kappa \frac{\left\|\frac{\mathbb{D}_G}{\sqrt{n}}\delta\right\|^2}{1+S_\tau(\gamma)\left\|\frac{\mathbb{D}_G}{\sqrt{n}}\delta\right\|},
\end{align*}
where $\kappa := \frac{\min \{c_{tot},1/2\}}{AC}$ taking $A,C>1$.
Then, by Markov's inequality and \Cref{MAP concentration} we have 
\begin{align*}
\{\|\mathbb D(\gamma_0^*)(\theta-\theta^*)\|
>M_n\sqrt d\}
&\subseteq
\{\|\mathbb D(\gamma_0^*)(\theta-\widetilde\theta)\|
>M_n\sqrt d/2\}\\
&\subseteq
\{\|\mathbb D_G(\theta-\widetilde\theta)\|
>M_n\sqrt d/2\}.
\end{align*}
We now consider the difference between the log-likelihoods in \Cref{bound likelihood}
\begin{align*}
    &\ell_n(\widetilde\theta)-\ell_n(\theta^*)  = \sum_{i=1}^nX_iR_i^T({\widetilde\theta-\theta^*})- h\left(R_i^T\theta^*+R_i^T({\widetilde\theta-\theta^*})\right) + h(R_i^T\theta^*) \\ 
    & = \sum_{i=1}^n[X_i-h'(R_i^T\theta^*)]R_i^T({\widetilde\theta-\theta^*})\\
    &- \sum_{i=1}^n\left[h\left(R_i^T\theta^*+R_i^T({\widetilde\theta-\theta^*})\right)-h(R_i^T\theta^*)-h'(R_i^T\theta^*)R_i^T({\widetilde\theta-\theta^*})\right] \\ 
    & =\ell_n'(\theta^*)({\widetilde\theta-\theta^*}) - \sum_{i=1}^nKL(P_{R_i^T\theta^*}\|P_{R_i^T\widetilde\theta}) \le \ell_n'(\theta^*)({\widetilde\theta-\theta^*})\\
    &\le \left\|\left({\mathbb{D}(\gamma_0^*)}\right)^{-1}\ell_n'(\theta^*)\right\|\left\|{\mathbb{D}(\gamma_0^*)}(\widetilde\theta-\theta^*)\right\| = O_{P_0^n}(d),
\end{align*}
where the last passage is obtained because $\mathbb{D}(\gamma_0^*)\preceq\mathbb{D}_G$ and then by \Cref{MAP concentration} we have $\left\|{\mathbb{D}(\gamma_0^*)}(\widetilde\theta-\theta^*)\right\|=O_{P_0^n}(\sqrt{d})$. Instead, for the first norm we observe that taking the mean of the $\ell_n'(\theta^*)$ with respect to $P_0^n$ is equal to zero, and the second moment can be bounded as follows
\begin{align*}
    \mathbb{E}_{P_0^n}\left[\left\|\left({\mathbb{D}(\gamma_0^*)}\right)^{-1}\ell_n'(\theta^*)\right\|^2\mathds{1}_{\{\|\mathcal R f_{\widetilde \theta}\|_\infty \le a\}}\right] & \lesssim \frac{1}{n}\sum_{i=1}^n Var_{P_0^n}(X_i)\sum_{k=1}^d\frac{nR_{ik}^2}{nk^{-2\beta}+k^{2\gamma_0^*}} \\
    &\lesssim \sum_{k=1}^d \frac{nk^{-2\beta}}{nk^{-2\beta}+k^{2\gamma_0^*}} \lesssim d,
\end{align*}
where we use $\frac{1}{n}\sum_{i=1}^n Var_{P_0^n}(X_i)\le V$ and \cref{loewner order on smoothing op}, specialized to the case $\gamma_0=\gamma_0^*$.

Then, combining these bounds with the preceding inclusion and defining \(K_{0,n}^{\mathbb{D},c}(\theta^*):=\{\theta:\|\mathbb{D}(\gamma_0^*)(\theta-\theta^*)\|>M_n\sqrt d\}\), we obtain:
\begin{align*}
   &\int_{K_{0,n}^{\mathbb{D},c}(\theta^*)} e^{\ell_n(\theta)-\ell_n(\theta^*)}\Pi(d\theta) \\
   &= \int_{\delta: \widetilde\theta +\frac{\delta}{\sqrt{n}}\in K_{0,n}^{\mathbb{D},c}(\theta^*)}\frac{\det U}{(2\pi n)^{d/2}}e^{\ell_n(\widetilde \theta)-\ell_n(\theta^*)-\frac{\|U\widetilde\theta\|^2}{2}-L_n(\widetilde \theta)+L_n(\widetilde\theta+\delta/\sqrt{n})}d\delta \\
   & \le e^{O_{P_0^n}(d)}\frac{\det U}{(2\pi n)^{d/2}}\int_{\left\|\frac{\mathbb{D}_G}{\sqrt{n}}\delta\right\|>\frac{M_n\sqrt{d}}{2}}e^{-\kappa \frac{\left\|\frac{\mathbb{D}_G}{\sqrt{n}}\delta\right\|^2}{1+S_\tau(\gamma)\left\|\frac{\mathbb{D}_G}{\sqrt{n}}\delta\right\|}}d\delta \\
   & \le e^{O_{P_0^n}(d)}\frac{\det U}{\det \mathbb{D}_G}(2\pi )^{-d/2}\int_{\|z\|>\frac{M_n\sqrt{d}}{2}}e^{-\kappa\frac{\left\|z\right\|^2}{1+S_\tau(\gamma)\left\|z\right\|}}dz \\
   & \le e^{O_{P_0^n}(d)}2\pi )^{-d/2}\left[\int_{\frac{M_n\sqrt{d}}{2}\le\|z\|\le\frac{1}{S_\tau(\gamma)}}e^{-\kappa\frac{\left\|z\right\|^2}{1+S_\tau(\gamma)\left\|z\right\|}}dz + \int_{\|z\|>\frac{1}{S_\tau(\gamma)}}e^{-\kappa\frac{\left\|z\right\|^2}{1+S_\tau(\gamma)\left\|z\right\|}}dz\right] \\
   & \le  e^{O_{P_0^n}(d)}(2\pi )^{-d/2}\left[e^{-\kappa\frac{M_n^2d}{16}}\int_{\mathbb{R}^d}e^{-\kappa\frac{\left\|z\right\|^2}{4}}dz + \int_{\|z\|>\frac{1}{S_\tau(\gamma)}}e^{-\frac{\kappa}{4S_\tau(\gamma)^2}-\kappa\frac{\|z\|}{4S_\tau(\gamma)}}dz\right] \\
   & \le e^{O_{P_0^n}(d)}\left[(2/\kappa)^{d/2}e^{-\kappa\frac{M_n^2d}{16}}+e^{-\kappa/(2S_\tau(\gamma))^{2}}\left(\frac{8S_\tau(\gamma)\sqrt{d}}{\kappa\sqrt{2\pi}}\right)^d\right] \le e^{-\kappa\frac{M_n^2d}{16}+O_{P_0^n}(d)},
\end{align*}
where the final inequality follows because $\frac{dm_0^*\log n}{n}\rightarrow0$, and so $\frac{1/S_\tau(\gamma)^2}{M_n^2d}\rightarrow\infty$. Since \(M_n^2=c_0\log n\), the preceding bound is of order \(\exp\{-\kappa c_0d\log n/16+O_{P_0^n}(d)\}\). Therefore, for any fixed \(0<c_1<\kappa/16\), the required prior-integrated likelihood bound holds with \(P_0^n\)-probability tending to one, establishing \Cref{bound likelihood}  under the conditions of \Cref{BIP bound eff}.

\subsection{Proof of Corollary \ref{BIP bound eff}} \label{proof BIP}
We prove \Cref{BIP bound eff} by applying \Cref{Bound lap} with \(\mathbb{D}=\mathbb D(\gamma_0^*)/\sqrt n\). \Cref{diff log-posterior} follows from the smoothness of the log-partition function, while \Cref{MAP concentration,c_0 rev-KL} are imposed in the statement.

Since the assumptions of \Cref{BIP bound eff} imply that $2\beta+2\gamma_0>\lambda$, the derivative bounds established in \Cref{app: third deriv} ensure that \Cref{bound log-post third} holds, with
\[
L_{\mathbb D(\gamma_0^*)/\sqrt n,n}\asymp\sqrt n\,S_\tau(\gamma_0^*),
\qquad
K_{\mathbb D(\gamma_0^*)/\sqrt n,n}\asymp nS_\tau(\gamma_0^*)^2.
\]
Moreover, the same section establishes \(S_\tau(\gamma_0^*)^2\asymp m_0^*/n\), while \Cref{app: sum bound eff dim} gives \(p(\mathbb D(\gamma_0^*))\asymp m\). Since \(\mathbb D(\gamma_0^*)^2\preceq\mathbb D_G^2\), we have \(\alpha_1(\mathbb D(\gamma_0^*)/\sqrt{n})\le1\). Consequently,
\[
\frac{2L_{\mathbb D(\gamma_0^*)/\sqrt n,n}M_n\sqrt d}{\sqrt n}
\lesssim M_n\sqrt d\,S_\tau(\gamma_0^*)
\lesssim
\sqrt{\frac{d m_0^*\log n}{n}}
=o(1),
\]
which verifies \Cref{log-sob pos} for sufficiently large \(n\).

Finally, \Cref{valid ass 6} verifies \Cref{prior mass condition}, and \Cref{valid ass 4} verifies \Cref{bound likelihood}. All the hypotheses of \Cref{Bound lap} are therefore satisfied. Substituting the preceding bounds into its conclusion and setting \(a_n=m^2m_0^*/n\), we obtain
\[
TV(\Pi_{0,n},Q^*_{0,n,(1)})
=
O_{P_0^n}\!\left(
a_n+a_n^{3/2}+\frac{a_n}{\sqrt m}+n^{-2}
\right).
\]
Under the conditions in \cref{conditions BIP}, \(a_n\to0\), \(m\to\infty\), and \(n^{-2}=o(a_n)\). Hence the preceding bound is \(O_{P_0^n}(a_n)\), proving \Cref{BIP bound eff}.
\subsection{Explicit derivation of the error bound given in \texorpdfstring{\cite{pozza2026skew}}{Pozza et al. (2026)}} \label{app: bound TV Pozza}
In this part of the appendix we adapt the proof of the bound obtained in \cite{pozza2026skew} for the Skew-symmetric Laplace to our notation. We need an error bound expressed in terms of the third and fourth derivatives of the log-posterior. We consider only total variation, since this is the metric used in \Cref{sec: bip}.

First of all, we note that the same tail control as in the proof of \Cref{Bound lap} in Appendix \ref{app: skewed_laplace} applies, for this reason we concentrate the analysis on the ball $\widetilde K_{0,n}^\mathbb{D}$, for $\mathbb{D}=\mathbb{D}_G/\sqrt{n}$. Similarly to \Cref{app: skew-cos} we take the reparametrization $\widetilde h = \widetilde \Omega_n^{1/2}z$, since $\mathbb{D}_G/\sqrt{n} = \widetilde \Omega_n^{-1/2}$. Then, the problem reduces to bounding:
\begin{align} \label{TV Pozza}
    &\left| \log \left[ \frac{\exp \left\{ L_n\left( \widetilde \theta+\frac{\widetilde \Omega_n^{1/2}z}{\sqrt n}\right)-L_n\left( \widetilde \theta\right)\right\}+\exp\left\{ L_n\left( \widetilde \theta-\frac{\widetilde \Omega_n^{1/2}z}{\sqrt n}\right)-L_n\left( \widetilde \theta\right)\right\}}{2} \right]\right.\notag \\
    & \left. +\frac{(\widetilde \Omega_n^{1/2}z)^T\widetilde \Omega_n^{-1}\widetilde \Omega_n^{1/2}z}{2}\right|.
\end{align}
This quantity is the absolute difference between the log-density of the unnormalized symmetrized posterior and that of the unnormalized Laplace approximation $\overline Q_{0,n}^*$. This is the quantity used in \cite[Theorem 3]{pozza2026skew} to arrive to their result, particularly in \cite[eq. A.14]{pozza2026skew}. Then, taking the Taylor expansion:
\begin{align*}
    L_n\left( \widetilde \theta\pm\frac{\widetilde \Omega_n^{1/2}z}{\sqrt n}\right) - L_n\left( \widetilde \theta\right) & = - \frac{(\widetilde \Omega_n^{1/2}z)^T\widetilde \Omega_ n^{-1}\widetilde \Omega_n^{1/2}z}{2} \pm \frac{L_n'''(\widetilde \theta)}{6n^{3/2}}(\widetilde \Omega_n^{1/2}z)^{\otimes 3} \\
    & + \frac{1}{6n^2}\int_0^1(1-t)^3L_n''''\left(\widetilde \theta \pm t\frac{\widetilde \Omega_n^{1/2}z}{\sqrt n}\right)(\widetilde \Omega_n^{1/2}z)^{\otimes 4}dt.
\end{align*}
Substituting this expansion into \cref{TV Pozza} we obtain
\begin{align*}
    & \left| \log \left[ \frac{\exp \left\{\frac{L_n'''(\widetilde \theta)}{6n^{3/2}}(\widetilde \Omega_n^{1/2}z)^{\otimes 3} + \int_0^1\frac{(1-t)^3}{6n^2}L_n''''\left(\widetilde \theta + t\frac{\widetilde \Omega_n^{1/2}z}{\sqrt n}\right)(\widetilde \Omega_n^{1/2}z)^{\otimes 4}dt\right\}}{2} \right.\right. \\
    & +\left. \left. \frac{\exp\left\{-\frac{L_n'''(\widetilde \theta)}{6n^{3/2}}(\widetilde \Omega_n^{1/2}z)^{\otimes 3} +\int_0^1\frac{(1-t)^3}{6n^2}L_n''''\left(\widetilde \theta - t\frac{\widetilde \Omega_n^{1/2}z}{\sqrt n}\right)(\widetilde \Omega_n^{1/2}z)^{\otimes 4}dt\right\}}{2}\right]\right| \\ 
    & \le \frac{ 2K_{d,n}M_n^4d^2}{3n} + \left| \log \left[ \frac{\exp \left\{\frac{L_n'''(\widetilde \theta)}{6n^{3/2}}(\widetilde \Omega_n^{1/2}z)^{\otimes 3} \right\}+\exp\left\{-\frac{L_n'''(\widetilde \theta)}{6n^{3/2}}(\widetilde \Omega_n^{1/2}z)^{\otimes 3} \right\}}{2} \right]\right| \\
    & = \frac{2K_{d,n}M_n^4d^2}{3n} + \log \cosh \left[ \frac{L_n'''(\widetilde \theta)}{6n^{3/2}}(\widetilde \Omega_n^{1/2}z)^{\otimes 3}  \right]  \le \frac{2K_{d,n}M_n^4d^2}{3n} + \frac{\left( \frac{L_n'''(\widetilde \theta)}{6n^{3/2}}(\widetilde \Omega_n^{1/2}z)^{\otimes 3}  \right)^2}{2} \\ 
    & \le \frac{ 2K_{d,n}M_n^4d^2}{3n} + \frac{ 8L_{d,n}^2M_n^6d^3}{9n}.
\end{align*}
Now since we can apply the same control on the tails of \Cref{Bound lap} in Appendix \ref{app: skewed_laplace}, using the following  conditions:
\begin{align*}
    L_{d,n} \gtrsim \frac{1}{(nM_n^6d^3)^{1/2}}, \qquad K_{d,n} \gtrsim  \frac{1}{nM_n^4d^2};
\end{align*}
we conclude that the rate obtained in \cite{pozza2026skew}, scales as:
\begin{align*}
    TV(\Pi_{0,n},Q^*_{0,n,(1)}) = O_{P^n_0}\left(\frac{K_{d,n}M_n^4d^2}{n} + \frac{ L_{d,n}^2M_n^6d^3}{n} \right).
\end{align*}

\section{Additional material for Section \ref{sec: logistic regression}} \label{app: logi reg}
\subsection{Analysis of the construction of the composite-rejection sampler: choice of \texorpdfstring{$c_0$}{c0} and refinements over the local bounds} \label{analysis sampler}
In the logistic regression application of \Cref{sec: logistic regression}, we use an adaption of \Cref{alg:local}. Implementing this algorithm requires choosing a value for $c_0$, which determines the size of the central ellipsoid. From \Cref{central ellipsoid},
\begin{align*}
    \widetilde K_{0,n}^{\mathbb D}
    &= \left\{\widetilde h\in\mathbb R^d:
        \|\widetilde h\|_{\mathbb D}\le 2M_n\sqrt d\right\}= \left\{\widetilde h\in\mathbb R^d:
        \|\widetilde h\|_{\mathbb D}^2\le 4c_0d\log n\right\}.
\end{align*}
We calibrate this ellipsoid using the Gaussian base of the Skew-cosh Laplace approximation, under which
$\widetilde h\sim N(0,\widetilde\Omega_n)$.
Since $\mathbb D=\widetilde\Omega_n^{-1/2}$, we have
$\|\widetilde h\|_{\mathbb D}^2\sim\chi_d^2$. Thus,
\begin{align*}
    \mathbb P\left(
        \|\widetilde h\|_{\mathbb D}^2\le 4c_0d\log n
    \right)=\alpha
    \quad\Longleftrightarrow\quad
    c_0=\frac{\chi^2_{d,\alpha}}{4d\log n},
\end{align*}
where $\chi^2_{d,\alpha}$ is the chi-square quantile.
We set $\alpha=0.999$. The resulting ellipsoid contains $99.9\%$ of the Gaussian base mass, with its axes determined by $\widetilde\Omega_n$. For the numerical implementation, we adopt this finite-sample calibration of \(c_0\), which is distinct from the fixed-\(c_0\) asymptotic regime considered in the theoretical results.

We now describe the construction of the sampler, focusing on successive refinements of the upper bounds within each subregion. Each refinement retains more information about the variation of the hyperbolic-cosine factor while keeping the envelope tractable to integrate and sample. Previously computed valid envelopes remain available, and a new candidate is retained only when it reduces the integrated envelope mass.

We first take the Cholesky factorization $\widetilde\Omega_n=LL^\top$ and write $\widetilde h=Lz$, so that $\theta=\widetilde\theta+Lz/\sqrt n$. The Gaussian base is standard normal in $z$, and the central ellipsoid becomes $\{z:\|z\|\le R\}$, with $R^2=4c_0d\log n$. Set $B=XL/\sqrt n$, let $b_i^\top$ denote its $i$th row, and define $\eta_i=x_i^\top\widetilde\theta$, $p_i=(1+e^{-\eta_i})^{-1}$, and $a(x)=\log(1+e^x)$. We use $\Delta_n(z)$ to denote the odd log-posterior correction evaluated at $\theta=\widetilde\theta+Lz/\sqrt n$. As in \Cref{sec:skew-cos}, the goal is to bound $\log J$, or equivalently $\log\cosh\Delta_n$, on each subregion of the central ellipsoid.

For the derivation, assume that $\widetilde\theta$ is an exact interior MAP and that the log-posterior is differentiable there. The linear likelihood and prior contributions then cancel, giving the exact decomposition
\begin{align*}
    F_i(t)&:=p_it-\frac{a(\eta_i+t)-a(\eta_i-t)}2,\\
    R_\pi(z)&:=\frac{\log\pi(\widetilde\theta+Lz/\sqrt n)
                      -\log\pi(\widetilde\theta-Lz/\sqrt n)}2
                -\nabla\log\pi(\widetilde\theta)^\top\frac{Lz}{\sqrt n},\\
    \Delta_n(z)&=\sum_{i=1}^n F_i(b_i^\top z)+R_\pi(z),
\end{align*}
where $\pi$ is the prior density. The implementation also retains $s^\top z$, with $s=L^\top\nabla\log\pi_n(\widetilde\theta)/\sqrt n$ and $\pi_n$ the posterior density, to account for a nonzero numerical score. This term vanishes under the exact-MAP assumption.

The likelihood remainder starts at cubic order: $F_i(t)=-p_i(1-p_i)(1-2p_i)t^3/6+O(t^5)$. The factor $n^{-1/2}$ is already included in $b_i$. For the prior, we use a valid uniform bound $|R_\pi(z)|\le B_\pi(r)$ for $\|z\|\le r$; this remainder is identically zero for a quadratic log-prior.

A global baseline follows by setting:
\[
    m_{3,i}:=\sup_{x\in[\eta_i-R\|b_i\|,\eta_i+R\|b_i\|]}|a'''(x)|,
    \qquad
    K_3:=B^\top\operatorname{diag}(m_{3,i}\|b_i\|)B.
\]
For $\|z\|\le R$, Taylor's theorem and Cauchy--Schwarz inequality give
\[
    \left|\sum_{i=1}^n F_i(b_i^\top z)\right|
    \le\frac16\sum_{i=1}^n m_{3,i}|b_i^\top z|^3
    \le\frac{\|z\|}{6}z^\top K_3z
    \le\frac{\lambda_{\max}(K_3)}6\|z\|^3.
\]
The matrix $K_3$ retains information about the transformed design $B$. However, bounding the contributions separately discards cancellations between observations. The subsequent refinements recover some of this information by retaining a signed cubic term and bounding only its remainder.

We first adapt the cubic coefficient to the predictor interval under consideration, since its Taylor value at the origin may be less suitable farther away. For the logistic likelihood,
\[
    F_i'(t)=\frac{\tanh(\eta_i/2)(\cosh t-1)}{2(\cosh\eta_i+\cosh t)}.
\]
Define $q_i(t)=|F_i'(t)|/t^2$ for $t\ne0$, with its continuous extension at zero. This function is even, and $F_i(t)=\operatorname{sign}(\eta_i)\int_0^t q_i(u)u^2\,du$. Let $\underline q_i$ and $\overline q_i$ bound $q_i$ uniformly on $[0,r\|b_i\|]$. Adding and subtracting their midpoint gives
\[
    F_i(t)=-\frac{c_i}{6}t^3+\varepsilon_i(t),
    \qquad
    c_i=-\operatorname{sign}(\eta_i)(\underline q_i+\overline q_i),
    \qquad
    |\varepsilon_i(t)|\le\frac{e_i}{6}|t|^3,
\]
for $|t|\le r\|b_i\|$, where $e_i=\overline q_i-\underline q_i$. The midpoint minimizes the worst-case deviation allowed by these two bounds: $c_i$ determines the retained cubic contribution, while $e_i$ controls its error. The integrated refinement applies the same idea directly to bounds for $6|F_i(t)|/|t|^3$, obtained by integrating bounds for $q_i$ over smaller intervals.

Setting $T=\sum_{i=1}^n c_i b_i^{\otimes3}$ and $K_e=B^\top\operatorname{diag}(e_i\|b_i\|)B$, we obtain
\[
    \sum_{i=1}^n F_i(b_i^\top z)=-\frac16T[z,z,z]+\varepsilon(z),
    \qquad
    |\varepsilon(z)|\le\frac16\sum_{i=1}^n e_i|b_i^\top z|^3
                        \le\frac{\|z\|}{6}z^\top K_ez.
\]
We then use the harmonic decomposition
\[
    T[z,z,z]=H[z,z,z]+\frac{3}{d+2}(v^\top z)\|z\|^2,
    \qquad v_j=\sum_{k=1}^d T_{jkk},
\]
where $H$ is a symmetric trace-free tensor whose cubic polynomial is harmonic \cite[Proposition 5.5]{axler2001harmonic}. This separates a term that is linear in $z$ at fixed radius. The remaining harmonic part satisfies $|H[z,z,z]|\le\|H_{(1)}\|_{\mathrm{op}}\|z\|^3$, where $H_{(1)}\in\mathbb R^{d\times d^2}$ is its mode-one unfolding and the operator norm is computed from its largest singular value.

Consider a shell $B_I=\{z:a\le\|z\|\le b\}$, with $0\le a<b\le R$, using coefficients valid throughout $\|z\|\le b$. Set $\ell=-v/[2(d+2)]$, $g=b^2\ell$, and $r=\|z\|$. The preceding decomposition gives $\Delta_n(z)=(r^2/b^2)g^\top z+e(z)$, where
\[
    |e(z)|\le M_I:=\frac{\|H_{(1)}\|_{\mathrm{op}}+\lambda_{\max}(K_e)}6b^3+B_\pi(b).
\]
A nonzero numerical score adds $\|s\|b$ to this bound. Since $(r/b)^2\in[0,1]$, we have $\cosh\Delta_n(z)\le e^{M_I}\cosh(g^\top z)$ on the shell. The resulting envelope has the Gaussian-mixture representation
\[
    e^{M_I} \phi(z,0,I_{d \times d})\cosh(g^\top z)
    =\frac{e^{M_I+\|g\|^2/2}}2
      \{\phi(z,g,I_{d \times d})+\phi(z,-g,I_{d \times d})\}.
\]
Thus the proposal is a mixture of two shifted Gaussians conditioned on the shell, and its unnormalised envelope mass is
\[
    C_I=e^{M_I+\|g\|^2/2}
        \mathbb P\{a^2\le\chi_d^2(\|g\|^2)\le b^2\},
\]
where the chi-square distribution is noncentral. In composition--rejection sampling, each region is selected with probability $C_I/\sum_J C_J$, with the sum including all regions, including the exterior of the central ellipsoid, where the correction is one.

The shell envelope retains a linear tilt but still treats the remaining directional variation uniformly. To refine it, we select a unit direction $u$ and an orthogonal matrix $Q$ with $Qe_1=u$, and write $z=Qy$, with $y=(t,w)$ and $w\in\mathbb R^{d-1}$. Set $A=BQ$ and write its rows as $a_i^\top=(\alpha_i,\beta_i^\top)$; likewise, write $Q^\top s=(s_t,s_w)$. A directional cell is $B_I=\{(t,w):l\le t\le h,\ a^2\le t^2+\|w\|^2\le b^2\}$. For sampling, we enclose it in the cylinder $D_I=[l,h]\times\{w:\rho_-\le\|w\|\le\rho_+\}$, where
\[
    \rho_-^2=\max\{0,a^2-\max(l^2,h^2)\},
    \qquad
    \rho_+^2=\max\{0,b^2-\operatorname{dist}(0,[l,h])^2\}.
\]
In these coordinates, the cubic term becomes
\[
    T[Qy,Qy,Qy]=ct^3+3t^2\beta^\top w+3t\,w^\top C_Tw+D_T[w,w,w],
\]
with $C_T=\sum_i c_i\alpha_i\beta_i\beta_i^\top$ and $c:=\sum_{i=1}^n c_i\alpha_i^3$ and $\beta:=\sum_{i=1}^n c_i\alpha_i^2\beta_i$ denote the axial and axial–transverse cubic coefficients, respectively. We apply the harmonic decomposition to $D_T$, with trace vector $v_T$ and harmonic part $H_T$. Set $t_c=(l+h)/2$ and $q_c=(\rho_-^2+\rho_+^2)/2$. The latter centres $\|w\|^2$, rather than the vector $w$. Adding and subtracting $t_c^2$ and $q_c$ retains the linear coefficient $g_\perp=s_w-t_c^2\beta/2-q_cv_T/[2(d+1)]$. With $\Delta_{t^2}=\max_{t\in[l,h]}|t^2-t_c^2|$, the corresponding errors are bounded by
\[
    \frac{\Delta_{t^2}}2\|\beta\|\rho_+,
    \qquad
    \frac{\|v_T\|}{4(d-1+2)}(\rho_+^2-\rho_-^2)\rho_+.
\]
The harmonic part contributes at most $\|H_{T,(1)}\|_{\mathrm{op}}\rho_+^3/6$. Expanding $t^3$ around $t_c$ leaves a residual bounded by $|c|((h-l)/2)^3/6$. These terms, together with the likelihood remainder and prior bound, form a uniform error $E_I$.

For each $\sigma\in\{-1,+1\}$, we bound the remaining mixed term by $-\sigma t\,w^\top C_Tw\le\gamma_\sigma\|w\|^2$, where $\gamma_\sigma=\max_{x\in\{l,h\}}\lambda_{\max}(-\sigma xC_T)$. Consequently, on $B_I$,
\begin{align*}
    \cosh\Delta_n(Qy)
    \le\frac12\sum_{\sigma=\pm1}\exp\Bigl\{
       &E_I-\frac{\sigma ct_c^3}{6}
       +\sigma\Bigl(s_t+\frac{ct_c^2}{2}\Bigr)t
       +\sigma g_\perp^\top w-\frac{\sigma ct_c}{2}t^2
       +\frac{\gamma_\sigma}{2}\|w\|^2\Bigr\}.
\end{align*}
Multiplying each branch by the Gaussian base and completing the square gives a Gaussian factor in $t$ and a shifted isotropic Gaussian factor in $w$, provided the quadratic coefficients are below $1$. When necessary, the coefficients are reduced below this threshold and the maximal difference on the bounded cylinder is added to the branch constant. The envelope therefore remains valid, with cylinder mass 
\[
    C_I=\sum_{\sigma=\pm1}A_\sigma
        \mathbb P_{\mathcal{N}\left(\frac{\sigma(s_t+ct_c^2/2)}{1+\sigma ct_c},\frac{1}{1+\sigma ct_c}\right)}(l\le T\le h)
        \mathbb P_{\mathcal N\left( \frac{\sigma g\perp}{1-\gamma_\sigma},\frac{1}{1-\gamma_\sigma}I_{d-1}\right)}(\rho_-^2\le\|W\|^2\le\rho_+^2),
\]
where $A_\sigma$ includes the Gaussian normalising factor and the branch weight. The second probability is obtained from a scaled noncentral chi-square distribution. Regions are again selected proportionally to $C_I$, and proposals in $D_I\setminus B_I$ are rejected geometrically.

The next refinement replaces the uniform likelihood error by a quadratic bound. For $R_i(t)=F_i(t)+c_it^3/6$, we choose a new cubic coefficient and a valid $r_i\ge0$ such that $|t|\,|6F_i(t)/t^3+c_i|\le r_i$ on $0<|t|\le\ b\|b_i\|_2=b\|a_i\|_2$, with the continuous extension at zero. The search balances the upper and lower weighted errors by bisection, using interval bounds that cover the whole predictor range. It follows that
\begin{align*}
    \left|\sum_{i=1}^nR_i(a_i^\top y)\right|
    \le\frac16\sum_{i=1}^n r_i(a_i^\top y)^2
    =\frac12y^\top My,
    \qquad M=A^\top\operatorname{diag}(r_i/3)A.
\end{align*}
The new coefficients also define a new cubic tensor, to which we apply the same directional decomposition. The remainder is now retained as a quadratic term in each exponential branch, rather than absorbed into $E_I$.

Partitioning $M$ into axial and transverse blocks gives
\[
    \frac12y^\top My=\frac{m_{tt}}2t^2+t\,m_{tw}^\top w+\frac12w^\top M_{ww}w.
\]
Writing $t=t_c+(t-t_c)$ in the mixed term adds $t_cm_{tw}$ to the linear coefficient in $w$; the remaining term is bounded by $(h-l)\|m_{tw}\|\rho_+/2$ and added to the uniform error. Combining the quadratic terms with the cubic envelope gives
\[
    \alpha_\sigma^{(0)}=m_{tt}-\sigma ct_c,
    \qquad
    \gamma_\sigma^{(0)}=\max_{x\in\{l,h\}}\lambda_{\max}(M_{ww}-\sigma xC_T).
\]
We then apply the same coefficient reduction and Gaussian integration as before. The candidate is retained only when its cylinder mass is smaller than that of the available envelopes.

A further refinement uses the shorter predictor interval associated with each directional cell. For observation $i$, take $\xi_i=\alpha_it_c$, fit a new cubic coefficient, and set $G_i(t)=F_i(t)+c_it^3/6$. Expanding around $\xi_i$ gives
\[
    G_i(t)=G_i(\xi_i)+G_i'(\xi_i)(t-\xi_i)+\frac12D_i(t)(t-\xi_i)^2.
\]
The affine terms update the branch constants and linear coefficients, and the fitted coefficients update the cubic tensor. Uniform bounds $\underline D_i\le D_i(t)\le\overline D_i$, including bounds between grid points, then yield separate quadratic matrices: $M_+=A^\top\operatorname{diag}(\overline D_i)A$ and $M_-=A^\top\operatorname{diag}(-\underline D_i)A$. Partitioned into axial and transverse blocks as above, these matrices act on the centred coordinates $(t-t_c,w)$, since $a_i^\top y-\xi_i=\alpha_i(t-t_c)+\beta_i^\top w$. Their mixed terms are bounded by $(h-l)\|m_{\sigma,tw}\|\rho_+/2$. This preserves the sign of the local remainder and avoids imposing the same quadratic bound on both exponential branches.

The preceding Gaussian proposals bound the transverse curvature by a scalar multiple of $\|w\|^2$. The final refinement retains its matrix structure to obtain an anisotropic angular envelope. Since $|t-t_c|\le(h-l)/2$, we have
\[
    \frac12w^\top(M_{\sigma,ww}-\sigma tC_T)w
    \le\frac12w^\top H_\sigma w,
    \qquad
    H_\sigma=M_{\sigma,ww}-\sigma t_cC_T+\frac{h-l}{2}|C_T|,
\]
where $|C_T|$ is the spectral absolute value of $C_T$. This bound covers the variation in $t$ while preserving the transverse directions. Let $g_\sigma$ denote the transverse linear coefficient of the updated signed branch. Applying \cite[eq. (3)]{jaakkola1997variational} with argument $2g_\sigma^\top w$, together with $e^x=2\operatorname{logit}^{-1}(2x)\cosh x$, gives
\begin{align}\label{ACG}
    \exp\Bigl\{g_\sigma^\top w+\frac12w^\top H_\sigma w\Bigr\}
    \le 2\operatorname{logit}^{-1}(2g_\sigma^\top w)
          \exp\Bigl\{a_\xi+\frac12w^\top S_\sigma w\Bigr\},
\end{align}
where $b_\xi=\tanh(\xi)/(2\xi)$, $a_\xi=\log\cosh\xi-b_\xi\xi^2$, and $S_\sigma=H_\sigma+2b_\xi g_\sigma g_\sigma^\top$. At $\xi=0$, we use the continuous limit $b_0=1/2$.

Writing $w=\rho u$, with $u\in\mathbb R^{d-1}$ and $\|u\|=1$, and choosing $\lambda\ge\lambda_{\max}(S_\sigma)$ gives
\[
    \frac12w^\top S_\sigma w
    =\frac{\lambda\rho^2}{2}-\frac{\rho^2}{2}u^\top(\lambda I-S_\sigma)u
    \le\frac{\lambda\rho^2}{2}-\frac{\rho_-^2}{2}u^\top(\lambda I-S_\sigma)u.
\]
This separates a radial quadratic term from an anisotropic angular term. Applying \cite[eq. (3.4)]{kent2013new}, with $0<\tau\le d-1=k$, yields
\[
    \exp\Bigl\{-\frac{\rho_-^2}{2}u^\top(\lambda I-S_\sigma)u\Bigr\}
    \le e^{-(k-\tau)/2}\Bigl(\frac{k}{\tau}\Bigr)^{k/2}
         (u^\top\Omega_{\mathrm{ACG}}u)^{-k/2},
    \\
    \Omega_{\mathrm{ACG}}=I+\frac{\rho_-^2}{\tau}(\lambda I-S_\sigma).
\]
The last factor is an Angular Central Gaussian density, up to normalization, relative to uniform measure on the sphere. We sample its direction by drawing $V\sim N_k(0,\Omega_{\mathrm{ACG}}^{-1})$ and setting $U=V/\|V\|$. To recover the linear tilt in \eqref{ACG}, we retain $U$ with probability $\operatorname{logit}^{-1}(2\rho g_\sigma^\top U)$ and flip its sign otherwise. The axial coordinate and radius are sampled separately, with the same coefficient reduction used to keep the Gaussian factors integrable. The code compares several choices of $\xi$ and retains the angular candidate only when it reduces the envelope mass. Thus each stage retains more local information while preserving a valid, tractable envelope for composite-rejection sampling.

\subsection{Simpler Bayesian logistic regression}
\leavevmode\unskip\footnote{The code for this section is available at: https://github.com/Alberto-Peiretti/Skew-cosh-Laplace-Approximation}\enspace
\label{app: simpler logistic regression}

In this section, we consider a simplified version of the simulation study presented in \Cref{sec: logistic regression}. We use the same data-generating mechanism and the same prior specification, but consider larger sample sizes $n\approx d^{2.5}$. We consider the following four dimension-sample size configurations:
\[
    (d,n)\in
    \left\{
        (20,2100),
        (30,4400),
        (40,9500),
        (50,12500)
    \right\}.
\]

\begin{figure}[htbp]
    \centering
    \includegraphics[width=\linewidth,height=0.4\textheight]{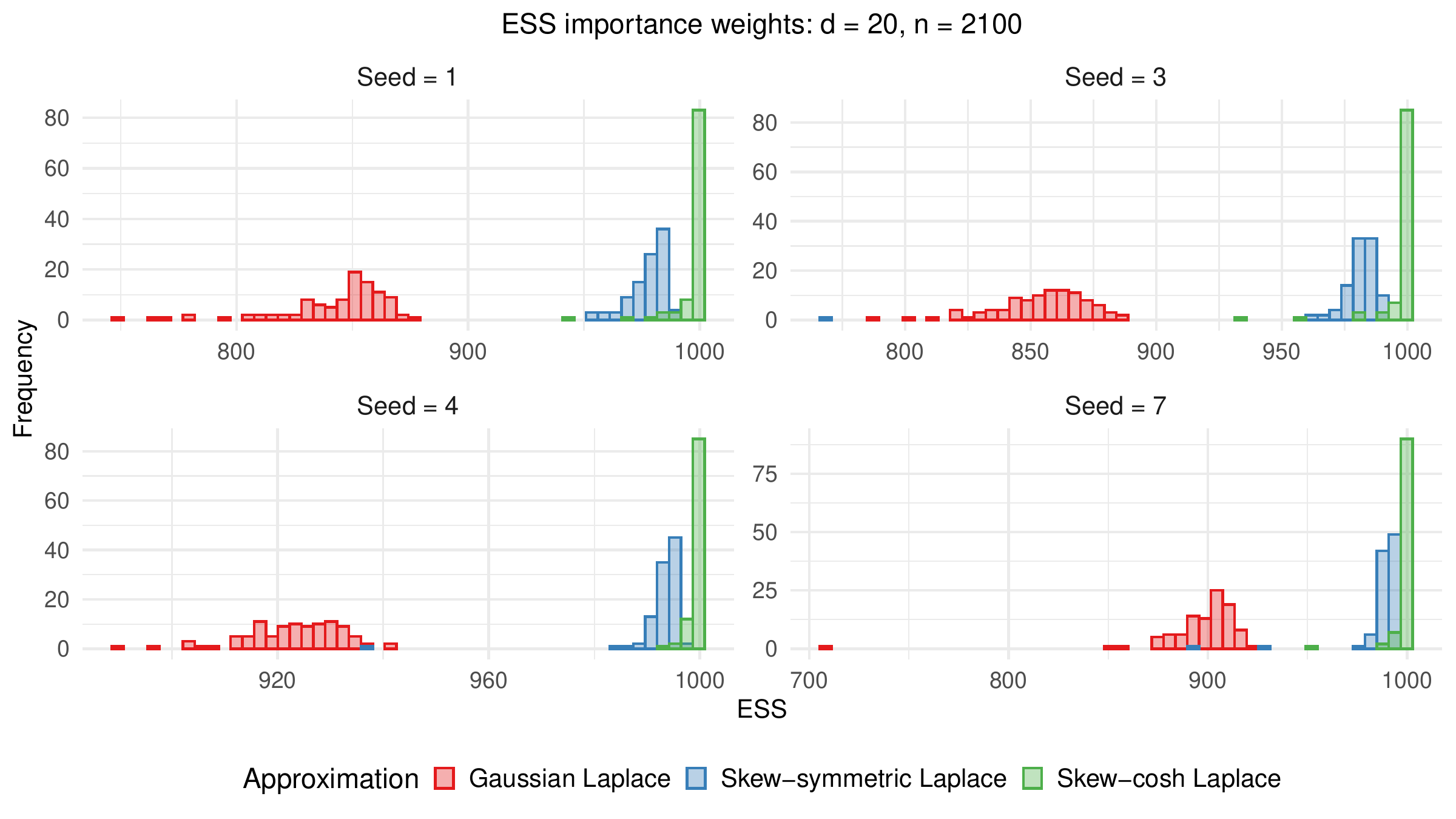}
    \caption{Effective Sample Size comparison among the Laplace approximation, the Skew-symmetric Laplace and the Skew-cosh Laplace across the four different datasets for $d=20$ and $n=2100$.}
    \label{ESS_2100}
\end{figure}
\begin{figure}[htbp]
    \centering
    \includegraphics[width=\linewidth,height=0.4\textheight]{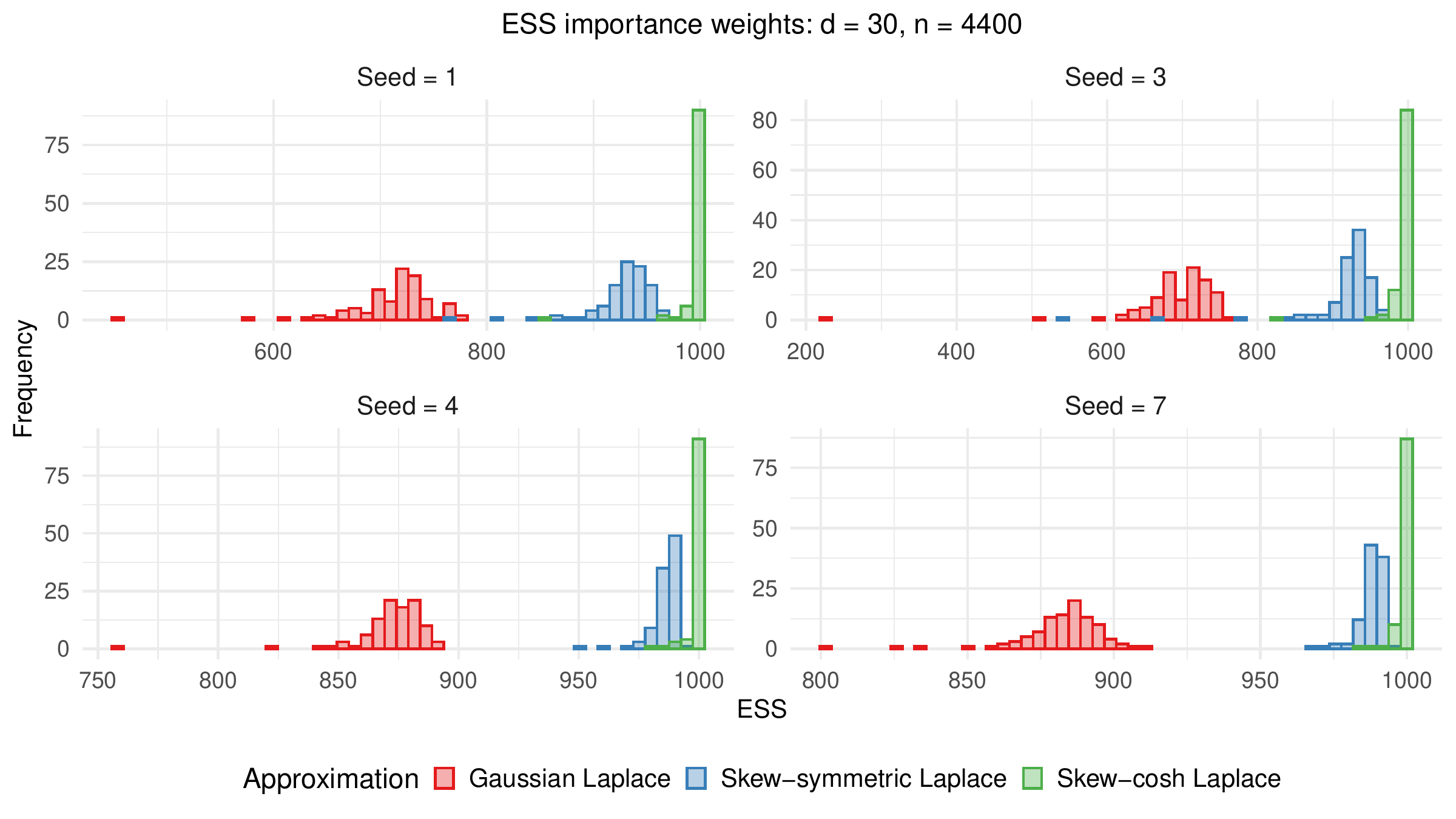}
    \caption{Effective Sample Size comparison among the Laplace approximation, the Skew-symmetric Laplace and the Skew-cosh Laplace across the four different datasets for $d=30$ and $n=4400$.}
    \label{ESS_4400}
\end{figure}
\begin{figure}[htbp]
    \centering
    \includegraphics[width=\linewidth,height=0.4\textheight]{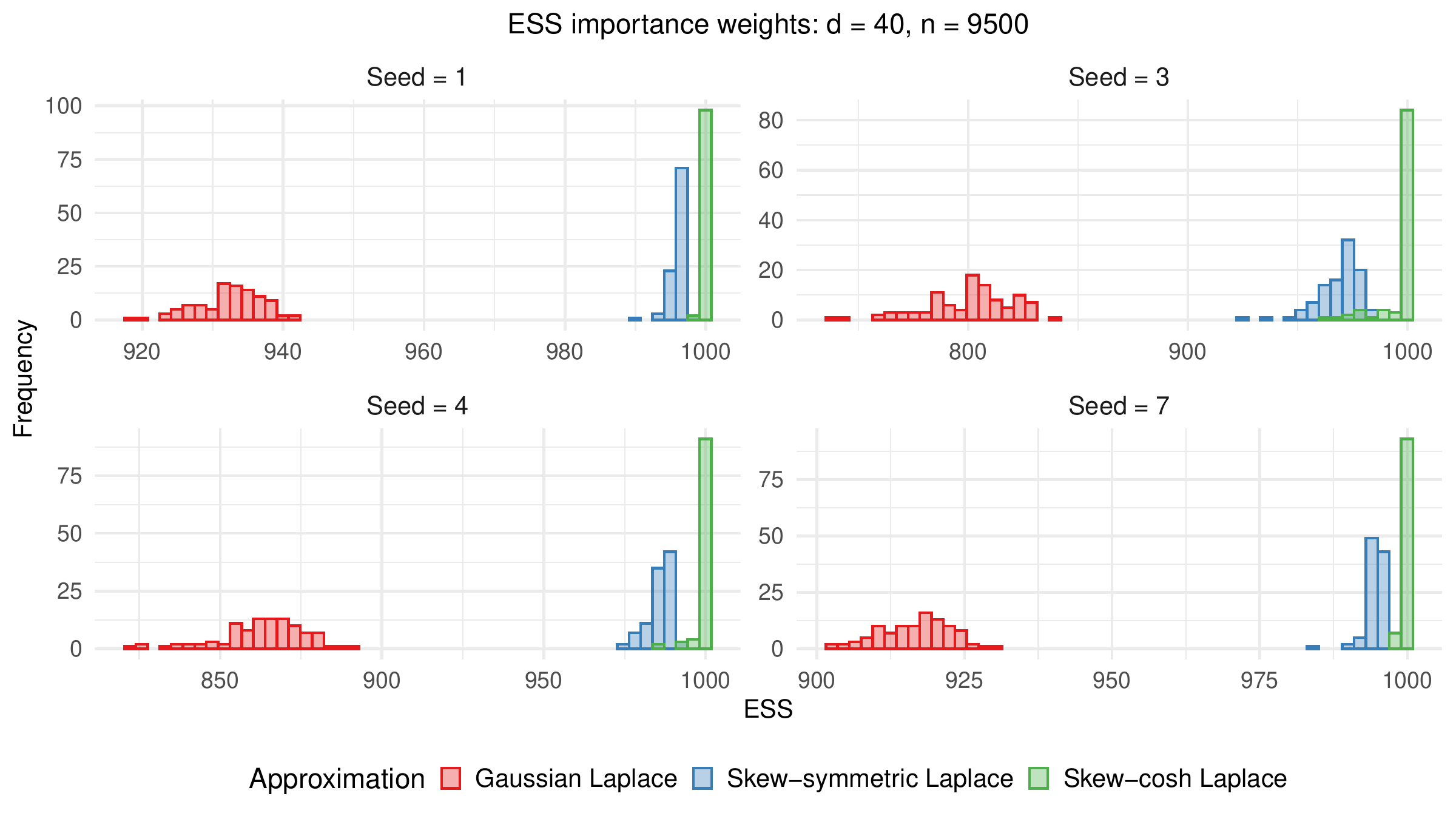}
    \caption{Effective Sample Size comparison among the Laplace approximation, the Skew-symmetric Laplace and the Skew-cosh Laplace across the four different datasets for $d=40$ and $n=9500$.}
    \label{ESS_9500}
\end{figure}
\begin{figure}[htbp]
    \centering
    \includegraphics[width=\linewidth,height=0.4\textheight]{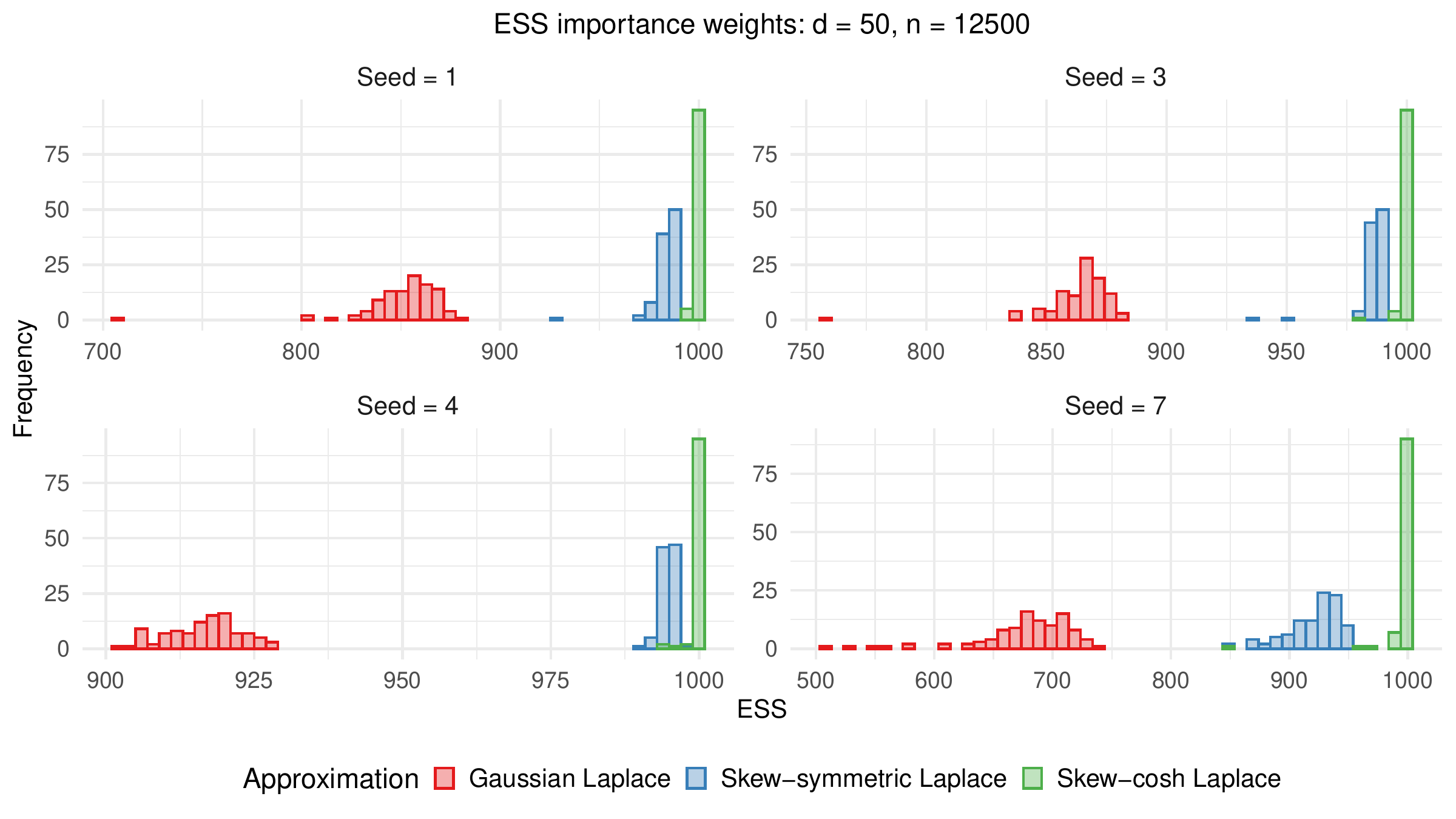}
    \caption{Effective Sample Size comparison among the Laplace approximation, the Skew-symmetric Laplace and the Skew-cosh Laplace across the four different datasets for $d=50$ and $n=12500$.}
    \label{ESS_12500}
\end{figure}

\begin{table}[htbp]
    \centering
    \begingroup
\fontsize{10}{12}\selectfont

\begin{tabular}[t]{lrcrrr}
\toprule
\multicolumn{6}{c}{Minimum ESS of importance weights} \\
\cmidrule(l{3pt}r{3pt}){1-6}
Dimension & $n$ & Seed & Gaussian Laplace & Skew-symmetric Laplace & Skew-cosh Laplace\\
\midrule
 & 2,100 & 1 & 748.7 & 944.6 & 945.8\\

 & 2,100 & 3 & 786.1 & 768.4 & 932.7\\

 & 2,100 & 4 & 889.7 & 935.8 & 994.1\\

\multirow[t]{-3}{*}[\normalbaselineskip]{\raggedright\arraybackslash $d = 20$} & 2,100 & 7 & 708.3 & 893.5 & 950.0\\
\cmidrule{1-6}
 & 4,400 & 1 & 454.0 & 763.3 & 855.3\\

 & 4,400 & 3 & 226.2 & 545.4 & 825.6\\

 & 4,400 & 4 & 758.2 & 950.8 & 977.8\\

\multirow[t]{-3}{*}[\normalbaselineskip]{\raggedright\arraybackslash $d = 30$} & 4,400 & 7 & 801.6 & 968.7 & 984.7\\
\cmidrule{1-6}
 & 9,500 & 1 & 918.3 & 990.1 & 998.6\\

 & 9,500 & 3 & 737.8 & 923.1 & 962.9\\

 & 9,500 & 4 & 822.2 & 973.7 & 984.1\\

\multirow[t]{-3}{*}[\normalbaselineskip]{\raggedright\arraybackslash $d = 40$} & 9,500 & 7 & 902.5 & 983.3 & 997.8\\
\cmidrule{1-6}
 & 12,500 & 1 & 707.4 & 928.6 & 993.5\\

 & 12,500 & 3 & 758.1 & 934.2 & 980.3\\

 & 12,500 & 4 & 902.0 & 989.2 & 993.6\\

\multirow[t]{-3}{*}[\normalbaselineskip]{\raggedright\arraybackslash $d = 50$} & 12,500 & 7 & 508.3 & 844.1 & 852.1\\
\bottomrule
\end{tabular}
\endgroup

    \caption{Comparison of Effective Sample Size's minima for the Laplace approximation, the Skew-symmetric Laplace and the Skew-cosh Laplace across the four different datasets and $d=\{20,30,40,50\}$.}
    \label{table ESS minima}
\end{table}

From \Cref{ESS_2100,ESS_4400,ESS_9500,ESS_12500} we observe that the ordering described in \Cref{sec: logistic regression} remains valid in this simplified setting across all configurations. Indeed, the Laplace approximation exhibits a wider distribution of ESS values and a clearly smaller median, whereas the Skew-cosh Laplace approximation performs best, with ESS values more strongly concentrated near their maximum, with an increased frequency. Moreover, \Cref{table ESS minima} shows that, in all cases, the Skew-cosh Laplace approximation displays a shorter left tail than the other two approximations, indicating a more reliable behaviour even in the least favourable scenarios.

This simplified case study also shows that, when the dimensionality constraint is less restrictive, both the Laplace and the Skew-symmetric Laplace approximations already yield relatively stable importance weights. Therefore, the Skew-cosh Laplace approximation appears to be particularly useful in more challenging configurations with smaller sample size relative to dimension, where the additional correction becomes more relevant.

\FloatBarrier
\section{Technical lemmas} \label{app: tec lemm}
\begin{lemma} \label{gaussian decay mahalonobis}
    Let $\mathbb{D}$ be a symmetric positive-definite matrix. For a Gaussian distribution $\mathcal{N}(0,\widetilde \Omega_n)$ and assume that $\alpha_1(\mathbb{D}) = \|\mathbb{D}\widetilde\Omega_n^{1/2}\|\le 1$, it hold
    \begin{align*}
        \mathbb P_{\widetilde h \sim \mathcal{N}(0,\widetilde \Omega_n)}(\|\widetilde h\|_\mathbb{D}> 2M_n\sqrt{d}) \le n^{-\frac{c_0d}{2\alpha_1(\mathbb{D})^{2}}}, \text{ for } M_n=\sqrt{c_0\log n},
    \end{align*} 
    \begin{align*}
        \mathbb{E}_{\widetilde h \sim \mathcal{N}(0,\widetilde \Omega_n)}\left(\|\widetilde h\|^2_\mathbb{D}\mathds{1}_{\{ \|\widetilde h\|^2_\mathbb{D}> 4M_n^2d\}}\right) \le \left(4M_n^2d+8\alpha_1(\mathbb D)^2\right)n^{\frac{-c_0d}{2\alpha_1(\mathbb{D})^{2}}}.
    \end{align*}
    \end{lemma}
    \begin{proof}
    By Gaussian concentration for Lipschitz functions:
    \[
    \mathbb{P}_{Z\sim\mathcal{N}(0,I_{d\times d})}\left(\|\mathbb D\widetilde\Omega_n^{1/2}Z\|\geq \alpha_1(\mathbb{D})\sqrt{p(\mathbb D)}+\alpha_1(\mathbb{D})r_n\right)\leq e^{-r_n^2/2}
    \]
    because $z\mapsto \mathbb D\widetilde\Omega_n^{1/2}z$ is $\alpha_1(\mathbb D)$-Lipschitz and \[\mathbb{E}\|\mathbb D\widetilde\Omega_n^{1/2}Z\|\leq \sqrt{\mathbb{E}\|\mathbb{D}\widetilde{\Omega}^{1/2}_nZ\|^2}=\sqrt{\text{Tr}\left(\mathbb D\widetilde\Omega_n^{1/2}\left(\mathbb  D\widetilde\Omega_n^{1/2}\right)^T \right)}=\alpha_1(\mathbb D)\sqrt{p(\mathbb{D})}.\]
    Since $\alpha_1(\mathbb D)\le 1$, $p(\mathbb D)\le d$, and
$M_n=\sqrt{c_0\log n}\to\infty$, for all sufficiently large $n$ we have
\[ \alpha_1(\mathbb D)\sqrt{p(\mathbb D)}
\le \sqrt d \le M_n\sqrt d.
\]
Hence, setting $r_n = \frac{2M_n\sqrt d}{\alpha_1(\mathbb D)} - \sqrt{p(\mathbb D)}$,
we have $r_n \ge \frac{M_n\sqrt d}{\alpha_1(\mathbb D)} >0$. Then,
    \begin{align*}
    \mathbb P_{\widetilde h \sim\mathcal{N}(0,\widetilde \Omega_n)}(\|\widetilde h\|_{\mathbb D}\geq 2M_n\sqrt{d}) & \leq \exp\left(-\frac{1}{2}\left(\frac{2M_n\sqrt{d}}{\alpha_1(\mathbb D)}-\sqrt{p(\mathbb D)}\right)^2 \right) \\
    & \le \exp\left(-\frac{M_n^2d}{2\alpha_1(\mathbb D)^2} \right) = n^{-\frac{c_0d}{2\alpha_1(\mathbb{D})^{2}}}.
    \end{align*}
Then, we can use the same Lipschitz concentration argument to prove the second claim. Indeed, for $t\geq 4\alpha_1(\mathbb D)^2p(\mathbb{D})$,
    \[
     \mathbb P_{\widetilde h \sim\mathcal{N}(0,\widetilde \Omega_n)}(\|\widetilde h\|^2_{\mathbb D}\geq t)\leq \exp\left(-\frac{1}{2}\left(\frac{\sqrt{t}}{\alpha_1(\mathbb D)}-\sqrt{p(\mathbb D)}\right)^2\right)\leq \exp\left(-\frac{t}{8\alpha_1(\mathbb{D})^2}\right).
    \]
We can integrate this. Now, if  $4M_n^2d\geq 4\alpha_1(\mathbb D)^2p(\mathbb D)$, we have
    \[
    \int_{4M_n^2d}^{\infty}\mathbb P_{\widetilde h \sim\mathcal{N}(0,\widetilde \Omega_n)}(\|\widetilde h\|^2_{\mathbb D}\geq t)dt\leq 8\alpha_1(\mathbb D)^2\exp\left(-\frac{4M_n^2d}{8\alpha_1(\mathbb{D})^2}\right) = 8\alpha_1(\mathbb D)^2n^{\frac{-c_0\alpha_1(\mathbb{D})^{-2}d}{2}}
    \]
    and
    \[\mathbb{E}\left[\|\widetilde h\|^2_{\mathbb D}\mathds{1}_{\{\|\widetilde h\|^2_{\mathbb D}>4M_n^2d\}}\right]\leq \left(4M_n^2d+8\alpha_1(\mathbb D)^2\right)n^{\frac{-c_0d}{2\alpha_1(\mathbb{D})^{2}}}.\]
\end{proof}

\begin{lemma} \label{Lemma prior mass condition}
      For every $\epsilon_n>0$, $\Delta_i(\theta):=\ell_i(\theta^*,X_i)-\ell_i(\theta,X_i)$ and any distribution $W$ supported on the set
    \begin{align*}
        B_n(\epsilon_n)
        := &\left\{ {\theta}\in \mathbb{R}^d: \frac{1}{n}\sum_{i=1}^n \mathbb{E}_{P_{0,i}}\left[\Delta_i(\theta)\right]\le \epsilon_n^2, \quad \frac{1}{n}\sum_{i=1}^n Var_{P_{0,i}}\left[\Delta_i(\theta)\right]\le \epsilon_n^2\right\},
    \end{align*}
    and for every $c_3>0$, we have
    \begin{align*} \label{statement prior mass}
        P_0^n\left(\int e^{\sum_{i=1}^n \ell_i(\theta,X_i)-\ell_i(\theta^*,X_i)}dW(\theta) \le e^{-(1+c_3) n\epsilon_n^2}\right)\le \frac{1}{c_3^2n\epsilon_n^2},
    \end{align*}
    for all sufficiently large $n$.
\end{lemma}
\begin{proof}
    This lemma extends previous denominator bounds to independent, non-identically distributed (i.n.i.d.) observations under model misspecification. \cite[Lemma 3.1]{kleijn2012bernstein} defines this result for iid data for misspecified models, \cite[Lemma 10]{ghosal2007convergence} for (i.n.i.d) data under well specified models and \cite[Lemma 8.1]{ghosal2000convergence} for iid data.
    
    To prove the lemma, we begin by considering the logarithm of the integral appearing inside the probability under $P_0^n$, exploiting the concavity of the logarithm. Then, applying Jensen's inequality we obtain 
    \begin{align*}
         \log \left(\int e^{\sum_{i=1}^n \ell_i(\theta,X_i)-\ell_i(\theta^*,X_i)}dW(\theta) \right)\ge -\int \sum_{i=1}^n \Delta_i(\theta)dW(\theta).
    \end{align*}
    To apply Chebyshev’s inequality, we first compute the mean of the integrated log-likelihood ratio.
    \begin{align*}
    \mathbb{E}_{P_{0}^n} \left[ \int \sum_{i=1}^n(\ell_i(\theta,X_i) -\ell_i(\theta^*,X_i))dW(\theta)\right] =   -\int \mathbb{E}_{P_{0}^n} \left[\sum_{i=1}^n \Delta_i(\theta)\right]dW(\theta) \ge -n\epsilon_n^2,
    \end{align*}
   where the last inequality follows from the fact that \(W\) is supported on $B_n(\epsilon_n)$ and for each $\theta$ in this support we have the inequality defined above and first passage is obtained by Fubini's theorem. Then, we analyze also the variance
    \begin{align*}
        Var_{P^n_0}\left[ \int\sum_{i=1}^n\Delta_i(\theta)dW(\theta)\right]  & = \mathbb{E}_{P^n_{0}}\left[\left( \int \left[\sum_{i=1}^n\Delta_i(\theta)-\mathbb{E}_{P_0^n}\left(\sum_{i=1}^n\Delta_i(\theta)\right)\right]dW(\theta)\right)^2\right] \\
        & \overset{(*)}{\le}  \int \mathbb{E}_{P^n_{0}}\left[\left(\sum_{i=1}^n\Delta_i(\theta)-\mathbb{E}_{P_0^n}\left[\sum_{i=1}^n\Delta_i(\theta)\right]\right)^2\right]dW(\theta) \\
        & = \int \sum_{i=1}^n Var_{P_{0,i}}(\Delta_i(\theta))dW(\theta) \\
        & \le n\epsilon_n^2,
    \end{align*}
    where in the passage denoted by (*) we use Jensen's inequality, in the passage after we use the independence of data, and in the last inequality we apply the bound defined in the set $B_n(\epsilon_n)$. We conclude
    \begin{align*}
        & P_0^n\left(\int e^{\sum_{i=1}^n\ell_i(\theta,X_i)-\ell_i(\theta^*,X_i)}dW(\theta) \le e^{-(1+c_3) n\epsilon_n^2}\right)\\
        &\le  P_0^n\left( \int -\sum_{i=1}^n\Delta_i(\theta)dW(\theta)\le {-(1+c_3) n\epsilon_n^2}\right) \\
        & \le  P_0^n\left( \int -\sum_{i=1}^n\Delta_i(\theta)dW(\theta) +\mathbb{E}_{P_{0}^n} \left[ \int \sum_{i=1}^n\Delta_i(\theta)dW(\theta)\right] \le {- nc_3\epsilon_n^2}\right) \\
        & \le P_0^n\left(\left|-\int \sum_{i=1}^n\Delta_i(\theta)dW(\theta) +\mathbb{E}_{P_{0}^n} \left[ \int \sum_{i=1}^n \Delta_i(\theta)dW(\theta)\right]\right| \ge {nc_3\epsilon_n^2}\right) \\
        & \le \frac{ Var_{P^n_0}\left[\int \sum_{i=1}^n \Delta_i(\theta)dW(\theta)\right] }{c_3^2n^2\epsilon_n^4} \le \frac{1}{c_3^2n\epsilon_n^2}.
    \end{align*}
\end{proof}

\begin{lemma} \label{tails control post}
    Suppose that \Cref{MAP concentration,bound likelihood,prior mass condition} hold. Assume also that 
    \[
    c_0 \ge \frac{2 (1+c_3+c_\pi)}{c_1},
    \]
    for $c_3$ as in \Cref{Lemma prior mass condition} and $c_\pi$ as in \Cref{prior mass condition}.
    Then, we have
    \[
    \Pi_{0,n}((\widetilde K_{0,n}^{\mathbb{D}})^c)\le n^{-\frac{{c_0c_1d}}{2}},
    \]
    holds with probability going to one under $P_0^n$ and $c_1$ is the same constant defined in \Cref{bound likelihood}.
\end{lemma} \noindent
\begin{proof}

We first establish an inclusion used to control the posterior tails. We define
$ A_n = \left\{\|\widetilde\theta-\theta^*\|_{\mathbb{D}}\le  M_n\sqrt{\frac{d}{n}} \right\}=\left\{\|\widetilde\theta-\theta^*\|_{\mathbb{D}}^2\le  M_n^2\frac{d}{n}\right\}$ , then by Markov's inequality
\begin{align} \label{Markov ineq MAP and pseudo}
    P^n_0(A_n^c)=P_0^n\left(\|\widetilde\theta-\theta^*\|_{\mathbb{D}}^2>  M_n^2\frac{d}{n}\right)\le\frac{\mathbb{E}_{P^n_0}[\|\widetilde\theta-\theta^*\|^2_{\mathbb{D}}]}{M_n^2d/n} \overset{(*)}{=}O(M_n^{-2}) = o(1),
\end{align}
where $(*)$ follows from \Cref{MAP concentration} and the last term is $o(1)$ since $M_n \rightarrow \infty$.
On the event $A_n$, by the triangle inequality
\begin{align*}
    \|\theta-\theta^*\|_{\mathbb{D}}\ge\|\theta-\widetilde\theta\|_{\mathbb{D}}-\|\widetilde\theta-\theta^*\|_{\mathbb{D}} >2M_n\sqrt{\frac{d}{n}}-M_n\sqrt{\frac{d}{n}} = M_n\sqrt{\frac{d}{n}}.
\end{align*}
This implies that $\left\{\widetilde \theta+\frac{\widetilde h}{\sqrt{n}}: \widetilde h \in (\widetilde K_{0,n}^{\mathbb{D}})^c \right\}\subseteq  \left\{ \theta: \|\theta-\theta^*\|_{\mathbb{D}}>\frac{M_n\sqrt{d}}{\sqrt{n}}\right\}$ on $A_n$, which allows us to apply \Cref{bound likelihood}.

We now bound the posterior tail probability by noting that

\begin{align*}
    \Pi_{0,n}((\widetilde K_{0,n}^{\mathbb{D}})^c)& =\frac{\int_{(\widetilde K_{0,n}^{\mathbb{D}})^c}e^{\ell_n\left( \widetilde \theta+\frac{\widetilde h}{\sqrt{n}}\right)}\pi\left(\widetilde \theta+\frac{\widetilde h}{\sqrt{n}}\right)/e^{\ell_n(\theta^*)} d\widetilde h}{\int e^{\ell_n\left( \widetilde \theta+\frac{\widetilde h}{\sqrt{n}}\right)}\pi\left(\widetilde \theta+\frac{\widetilde h}{\sqrt{n}}\right)/e^{\ell_n( \theta^*)}d\widetilde h} \\
    & \overset{(*)}{\le} \frac{n^{-c_0c_1d}n^{d/2}}{n^{d/2}\Pi(B_n(\epsilon_n))\int_{B_n(\epsilon_n)}e^{\ell_n\left( \theta\right)}\pi^{B_n(\epsilon_n)}\left(\theta\right)/e^{\ell_n( \theta^*)}d\theta} \\
    & \overset{(**)}{\le} \frac{n^{-c_0c_1d}}{\Pi(B_n(\epsilon_n))e^{-(1+c_3)n\epsilon_n^2}\int_{B_n(\epsilon_n)}\pi^{B_n(\epsilon_n)}\left(\theta\right)d\theta} \\
    & = \frac{n^{-c_0c_1d}}{\Pi(B_n(\epsilon_n))e^{-(1+c_3)n\epsilon_n^2}} \le \frac{n^{-c_0c_1d}}{e^{-(1+c_3+c_\pi)d\log n}}\\
    & \le  n^{-\frac{c_0c_1d}{2}},
\end{align*}
where $\pi^{B_n(\epsilon_n)}(\theta) = \frac{\pi(\theta)\mathds{1}_{\{\theta \in B_n(\epsilon_n)\}}}{\int\pi(w)\mathds{1}_{\{w\in B_n(\epsilon_n)\}}dw}$.
Steps $(*)$ follows from the inclusion established above and \Cref{bound likelihood}, $(**)$ is justified by \Cref{Lemma prior mass condition} and the last inequality follows from \Cref{prior mass condition} togheter with the choice
\begin{align*}
     c_0 \ge \frac{2 (1+c_3+c_\pi)}{c_1}
\end{align*}

\end{proof}
\begin{lemma} \label{Lemma tail moment posterior}
    Suppose that \Cref{MAP concentration,test functions,prior mass condition} hold. Fix $R>0$.
    Assume further that $\mathbb{\|\mathbb{D}\|}_{\mathrm{op}}=O_{P^n_0}(1)$, $\|\theta^*\|_{\infty}=O(1)$, $M_\Pi = \sup_{\|u\|=1} \mathbb{E}_\Pi|u^T\theta|^R=O( d^\xi)$ for $\xi \ge 0$ and
    \begin{align*}
        c_0 > \frac{2(1+c_3+c_\pi)+R}{c_2},
    \end{align*}
    for $c_3$ as in \Cref{Lemma prior mass condition}, $c_\pi$ as in \Cref{prior mass condition} and $c_2$ as in \Cref{test functions}. Then,
    we have that
    \begin{align*}
    &\int_{(\widetilde K_{0,n}^{\mathbb{D}})^c}\|\widetilde h\|_\mathbb{D}^R\pi_{0,n}(\widetilde h)d\widetilde h\lesssim d^{\xi+\max\{1,R/2\}}n^{-\frac{c_0c_2d}{2}}, \\
   &\int_{(\widetilde K_{0,n}^{\mathbb{D}})^c}\pi_{0,n}(\widetilde h)d\widetilde h\lesssim n^{-\frac{c_0c_2d}{2}},
    \end{align*}
    hold with probability going to one under $P_0^n$ and for the same $c_2$ defined in \Cref{test functions}.   
\end{lemma}
\begin{proof}
Consider
\begin{align} \label{tail moment posterior}
\int_{(\widetilde K_{0,n}^{\mathbb{D}})^c}\|\widetilde h\|^R_\mathbb{D}\pi_{0,n}(\widetilde h)d\widetilde h = \frac{\int_{(\widetilde K_{0,n}^{\mathbb{D}})^c}\|\widetilde h\|^R_\mathbb{D}e^{\ell_n\left( \widetilde \theta+\frac{\widetilde h}{\sqrt{n}}\right)}\pi\left(\widetilde \theta+\frac{\widetilde h}{\sqrt{n}}\right)/e^{\ell_n(\theta^*)} d\widetilde h}{\int e^{\ell_n\left( \widetilde \theta+\frac{\widetilde h}{\sqrt{n}}\right)}\pi\left(\widetilde \theta+\frac{\widetilde h}{\sqrt{n}}\right)/e^{\ell_n( \theta^*)}d\widetilde h}.
\end{align}
We observe that the denominator can be controlled exactly as in \Cref{tails control post}, obtaning:
\begin{align*}
    \int e^{\ell_n\left( \widetilde \theta+\frac{\widetilde h}{\sqrt{n}}\right)}\pi\left(\widetilde \theta+\frac{\widetilde h}{\sqrt{n}}\right)/e^{\ell_n( \theta^*)}d\widetilde h \ge e^{-(1+c_3+c_\pi)d\log n}n^{d/2}.
\end{align*}
We now look at the numerator of \cref{tail moment posterior}, where we use a similar approach to \cite[eq (2.16)]{kleijn2012bernstein}. 
\begin{align*} 
    &\int_{(\widetilde K_{0,n}^{\mathbb{D}})^c}\|\widetilde h\|^R_\mathbb{D}e^{\ell_n\left( \widetilde \theta+\frac{\widetilde h}{\sqrt{n}}\right)}\pi\left(\widetilde \theta+\frac{\widetilde h}{\sqrt{n}}\right)/e^{\ell_n(\theta^*)} d\widetilde h \notag \\
    &\le2^R n^{R/2+d/2}\int_{\|\theta-\theta^*\|_{\mathbb{D}}>\frac{M_n\sqrt{d}}{\sqrt{n}}}\|\theta-\theta^*\|^R_\mathbb{D}e^{\ell_n(\theta)-\ell_n(\theta^*)}\pi\left(\theta\right)d\theta.
\end{align*}
The inequality comes from the fact that we work at the intersection of the event $\left\{\|\widetilde\theta-\theta^*\|_\mathbb{D}\le M_n\sqrt{\frac{d}{n}}\right\}$, using the same procedure described in \cref{Markov ineq MAP and pseudo}.
Using Tonelli theorem and \Cref{test functions}, we obtain:
\begin{align} \label{mean control of the numerator tail post}
    & \mathbb{E}_{P_0^n}\left[(1-\phi_n)\int_{\|\theta-\theta^*\|_{\mathbb{D}}>\frac{M_n\sqrt{d}}{\sqrt{n}}}\|\theta-\theta^*\|^Re^{\ell_n(\theta)-\ell_n(\theta^*)}\pi\left(\theta\right)d\theta\right] \notag \\
    & \le C_Tn^{-c_2c_0d}  \int\|\theta-\theta^*\|^R\pi(\theta)d\theta.
\end{align}
To conclude, we observe that:
\begin{align*}
   & \int\|\theta-\theta^*\|^R\pi(\theta)d\theta \le C_R\left(\|\theta^*\|^R+\int\|\theta\|^R\pi(\theta)d\theta\right)\\
   &\lesssim  C_R\left(d^{R/2}\|\theta^*\|_\infty^R+d^{\xi+\max\{1,R/2\}}\right) \lesssim C_Rd^{\xi+\max\{1,R/2\}},
\end{align*}
where $C_R:=2^{\max\{R-1,0\}}$.
Returning to \cref{tail moment posterior}, let $I_T:=\int_{\|\theta-\theta^*\|_{\mathbb{D}}>M_n\sqrt{d/n}}\|\theta-\theta^*\|^R e^{\ell_n(\theta)-\ell_n(\theta^*)}\pi(\theta)\,d\theta$. On the intersection of the events on which the preceding bounds hold and $\{\phi_n=0\}$, we obtain:
\begin{align*}
    \int_{(\widetilde K_{0,n}^{\mathbb{D}})^c}\|\widetilde h\|^R_\mathbb{D}\pi_{0,n}(\widetilde h)d\widetilde h \le \frac{2^R n^{R/2+d/2}\|\mathbb{D}\|^R_{\mathrm{op}}I_T}{n^{d/2-(1+c_3+c_\pi)d}} = 2^R n^{R/2+(1+c_3+c_\pi)d}\|\mathbb{D}\|^R_{\mathrm{op}}(1-\phi_n)I_T.
\end{align*}
Consequently, by a union bound argument and Markov's inequality, we obtain:
\begin{align*}
    & P_0^n\left( \int_{(\widetilde K_{0,n}^{\mathbb{D}})^c}\|\widetilde h\|_\mathbb{D}^R\pi_{0,n}(\widetilde h)d\widetilde h>d^{\xi+\max\{1,R/2\}}n^{-\frac{c_0c_2d}{2}} \right) \le P_0^n\left(\|\widetilde\theta-\theta^*\|_\mathbb{D}>M_n\sqrt{\frac{d}{n}}\right) \\ & + P_0^n\left(\int e^{\ell_n\left( \widetilde \theta+\frac{\widetilde h}{\sqrt{n}}\right)}\pi\left(\widetilde \theta+\frac{\widetilde h}{\sqrt{n}}\right)/e^{\ell_n( \theta^*)}d\widetilde h < e^{-(1+c_3+c_\pi)d\log n}n^{d/2}\right) + P_0^n(\phi_n=1) \\ 
    & + P_0^n\!\left(
    2^R\|\mathbb D\|_{\mathrm{op}}^R
    n^{R/2+(1+c_3+c_\pi+c_0c_2/2)d}
    (1-\phi_n)I_T>d^{\xi+\max\{1,R/2\}}
    \right). 
\end{align*}
This probability tends to zero for $c_0> \frac{2(1+c_3+c_\pi)+R}{c_2}$. 

For the second statement, if $R=0$ we can retrieve a bound on the posterior tail mass. The major difference with respect to the previous passages is that \cref{mean control of the numerator tail post}, becomes:
\begin{align*}
    \mathbb{E}_{P_0^n}\left[(1-\phi_n)\int_{\|\theta-\theta^*\|_{\mathbb{D}}>\frac{M_n\sqrt{d}}{\sqrt{n}}}e^{\ell_n(\theta)-\ell_n(\theta^*)}\pi\left(\theta\right)d\theta\right] & \le C_Tn^{-c_2c_0d}  \int\pi(\theta)d\theta\\
    &=C_Tn^{-c_2c_0d}.
\end{align*}
This implies that:
\begin{align*}
    & P_0^n\left( \int_{(\widetilde K_{0,n}^{\mathbb{D}})^c}\pi_{0,n}(\widetilde h)d\widetilde h>n^{-\frac{c_0c_2d}{2}} \right) \le P_0^n\left(\|\widetilde\theta-\theta^*\|_\mathbb{D}>M_n\sqrt{\frac{d}{n}}\right) \\ & + P_0^n\left(\int e^{\ell_n\left( \widetilde \theta+\frac{\widetilde h}{\sqrt{n}}\right)}\pi\left(\widetilde \theta+\frac{\widetilde h}{\sqrt{n}}\right)/e^{\ell_n( \theta^*)}d\widetilde h < e^{-(1+c_3+c_\pi)d\log n}n^{d/2}\right) + P_0^n(\phi_n=1) \\ 
    & + P_0^n\!\left(
    n^{(1+c_3+c_\pi+c_0c_2/2)d}
    (1-\phi_n)\int_{\|\theta-\theta^*\|_{\mathbb{D}}>\frac{M_n\sqrt{d}}{\sqrt{n}}}e^{\ell_n(\theta)-\ell_n(\theta^*)}\pi\left(\theta\right)d\theta>1
    \right),
\end{align*}
tends to zero for $c_0> \frac{2(1+c_3+c_\pi)}{c_2}.$ This concludes the proof.
\end{proof}

\end{appendix}
\fi 
\bibliographystyle{imsart-number} 
\bibliography{bibliography}       

\begin{thebibliography}{50}

\bibitem{adler2007random}
\begin{bbook}[author]
\bauthor{\bsnm{Adler},~\bfnm{Robert~J}\binits{R.~J.}} \AND \bauthor{\bsnm{Taylor},~\bfnm{Jonathan~E}\binits{J.~E.}}
(\byear{2007}).
\btitle{Random fields and geometry}.
\bpublisher{Springer}.
\end{bbook}
\endbibitem

\bibitem{ambrosio2012user}
\begin{bincollection}[author]
\bauthor{\bsnm{Ambrosio},~\bfnm{Luigi}\binits{L.}} \AND \bauthor{\bsnm{Gigli},~\bfnm{Nicola}\binits{N.}}
(\byear{2012}).
\btitle{A user’s guide to optimal transport}.
In \bbooktitle{Modelling and Optimisation of Flows on Networks: Cetraro, Italy 2009, Editors: Benedetto Piccoli, Michel Rascle}
\bpages{1--155}.
\bpublisher{Springer}.
\end{bincollection}
\endbibitem

\bibitem{axler2001harmonic}
\begin{bbook}[author]
\bauthor{\bsnm{Axler},~\bfnm{Sheldon}\binits{S.}}, \bauthor{\bsnm{Bourdon},~\bfnm{Paul}\binits{P.}} \AND \bauthor{\bsnm{Ramey},~\bfnm{Wade}\binits{W.}}
(\byear{2001}).
\btitle{Harmonic function theory}
\bvolume{137}.
\bpublisher{Springer Science \& Business Media}.
\end{bbook}
\endbibitem

\bibitem{azzalini2013skew}
\begin{bbook}[author]
\bauthor{\bsnm{Azzalini},~\bfnm{Adelchi}\binits{A.}}
(\byear{2013}).
\btitle{The skew-normal and related families}
\bvolume{3}.
\bpublisher{Cambridge University Press}.
\end{bbook}
\endbibitem

\bibitem{azzalini2003distributions}
\begin{barticle}[author]
\bauthor{\bsnm{Azzalini},~\bfnm{Adelchi}\binits{A.}} \AND \bauthor{\bsnm{Capitanio},~\bfnm{Antonella}\binits{A.}}
(\byear{2003}).
\btitle{Distributions generated by perturbation of symmetry with emphasis on a multivariate skew t-distribution}.
\bjournal{Journal of the Royal Statistical Society Series B: Statistical Methodology}
\bvolume{65}
\bpages{367--389}.
\end{barticle}
\endbibitem

\bibitem{bakry2014analysis}
\begin{bbook}[author]
\bauthor{\bsnm{Bakry},~\bfnm{Dominique}\binits{D.}}, \bauthor{\bsnm{Gentil},~\bfnm{Ivan}\binits{I.}}, \bauthor{\bsnm{Ledoux},~\bfnm{Michel}\binits{M.}} \betal{et~al.}
(\byear{2014}).
\btitle{Analysis and geometry of Markov diffusion operators}
\bvolume{103}.
\bpublisher{Springer}.
\end{bbook}
\endbibitem

\bibitem{bishop2006pattern}
\begin{bbook}[author]
\bauthor{\bsnm{Bishop},~\bfnm{Christopher~M}\binits{C.~M.}} \AND \bauthor{\bsnm{Nasrabadi},~\bfnm{Nasser~M}\binits{N.~M.}}
(\byear{2006}).
\btitle{Pattern recognition and machine learning}
\bvolume{4}.
\bpublisher{Springer}.
\end{bbook}
\endbibitem

\bibitem{blei2017variational}
\begin{barticle}[author]
\bauthor{\bsnm{Blei},~\bfnm{David~M}\binits{D.~M.}}, \bauthor{\bsnm{Kucukelbir},~\bfnm{Alp}\binits{A.}} \AND \bauthor{\bsnm{McAuliffe},~\bfnm{Jon~D}\binits{J.~D.}}
(\byear{2017}).
\btitle{Variational inference: A review for statisticians}.
\bjournal{Journal of the American Statistical Association}
\bvolume{112}
\bpages{859--877}.
\end{barticle}
\endbibitem

\bibitem{brooks2011handbook}
\begin{bbook}[author]
\bauthor{\bsnm{Brooks},~\bfnm{Steve}\binits{S.}}, \bauthor{\bsnm{Gelman},~\bfnm{Andrew}\binits{A.}}, \bauthor{\bsnm{Jones},~\bfnm{Galin}\binits{G.}} \AND \bauthor{\bsnm{Meng},~\bfnm{Xiao-Li}\binits{X.-L.}}
(\byear{2011}).
\btitle{Handbook of markov chain monte carlo}.
\bpublisher{CRC press}.
\end{bbook}
\endbibitem

\bibitem{daxberger2021laplace}
\begin{barticle}[author]
\bauthor{\bsnm{Daxberger},~\bfnm{Erik}\binits{E.}}, \bauthor{\bsnm{Kristiadi},~\bfnm{Agustinus}\binits{A.}}, \bauthor{\bsnm{Immer},~\bfnm{Alexander}\binits{A.}}, \bauthor{\bsnm{Eschenhagen},~\bfnm{Runa}\binits{R.}}, \bauthor{\bsnm{Bauer},~\bfnm{Matthias}\binits{M.}} \AND \bauthor{\bsnm{Hennig},~\bfnm{Philipp}\binits{P.}}
(\byear{2021}).
\btitle{Laplace redux-effortless bayesian deep learning}.
\bjournal{Advances in Neural Information Processing Systems}
\bvolume{34}
\bpages{20089--20103}.
\end{barticle}
\endbibitem

\bibitem{dehaene2019deterministic}
\begin{barticle}[author]
\bauthor{\bsnm{Dehaene},~\bfnm{Guillaume~P}\binits{G.~P.}}
(\byear{2019}).
\btitle{A deterministic and computable Bernstein-von Mises theorem}.
\bjournal{arXiv preprint arXiv:1904.02505}.
\end{barticle}
\endbibitem

\bibitem{durante2024skewed}
\begin{barticle}[author]
\bauthor{\bsnm{Durante},~\bfnm{Daniele}\binits{D.}}, \bauthor{\bsnm{Pozza},~\bfnm{Francesco}\binits{F.}} \AND \bauthor{\bsnm{Szabo},~\bfnm{Botond}\binits{B.}}
(\byear{2024}).
\btitle{Skewed Bernstein--von Mises theorem and skew-modal approximations}.
\bjournal{The Annals of Statistics}
\bvolume{52}
\bpages{2714--2737}.
\end{barticle}
\endbibitem

\bibitem{fischer2022normal}
\begin{barticle}[author]
\bauthor{\bsnm{Fischer},~\bfnm{Adrian}\binits{A.}}, \bauthor{\bsnm{Gaunt},~\bfnm{Robert~E}\binits{R.~E.}}, \bauthor{\bsnm{Reinert},~\bfnm{Gesine}\binits{G.}} \AND \bauthor{\bsnm{Swan},~\bfnm{Yvik}\binits{Y.}}
(\byear{2022}).
\btitle{Normal approximation for the posterior in exponential families}.
\bjournal{arXiv preprint arXiv:2209.08806}.
\end{barticle}
\endbibitem

\bibitem{gelman1995bayesian}
\begin{bbook}[author]
\bauthor{\bsnm{Gelman},~\bfnm{Andrew}\binits{A.}}, \bauthor{\bsnm{Carlin},~\bfnm{John~B}\binits{J.~B.}}, \bauthor{\bsnm{Stern},~\bfnm{Hal~S}\binits{H.~S.}} \AND \bauthor{\bsnm{Rubin},~\bfnm{Donald~B}\binits{D.~B.}}
(\byear{1995}).
\btitle{Bayesian data analysis}.
\bpublisher{Chapman and Hall/CRC}.
\end{bbook}
\endbibitem

\bibitem{ghosal2000convergence}
\begin{barticle}[author]
\bauthor{\bsnm{Ghosal},~\bfnm{Subhashis}\binits{S.}}, \bauthor{\bsnm{Ghosh},~\bfnm{Jayanta~K}\binits{J.~K.}} \AND \bauthor{\bsnm{Van Der~Vaart},~\bfnm{Aad~W}\binits{A.~W.}}
(\byear{2000}).
\btitle{Convergence rates of posterior distributions}.
\bjournal{Annals of Statistics}
\bpages{500--531}.
\end{barticle}
\endbibitem

\bibitem{ghosal2007convergence}
\begin{barticle}[author]
\bauthor{\bsnm{Ghosal},~\bfnm{Subhashis}\binits{S.}} \AND \bauthor{\bparticle{van~der} \bsnm{Vaart},~\bfnm{Aad~W.}\binits{A.~W.}}
(\byear{2007}).
\btitle{Convergence rates of posterior distributions for noniid observations}.
\bjournal{The Annals of Statistics}
\bvolume{35}
\bpages{192--223}.
\bdoi{10.1214/009053606000001172}
\end{barticle}
\endbibitem

\bibitem{gozlan2009characterization}
\begin{barticle}[author]
\bauthor{\bsnm{Gozlan},~\bfnm{Nathael}\binits{N.}}
(\byear{2009}).
\btitle{A characterization of dimension free concentration in terms of transportation inequalities}.
\bjournal{The Annals of Probability}
\bvolume{37}
\bpages{2480--2498}.
\bdoi{10.1214/09-AOP470}
\end{barticle}
\endbibitem

\bibitem{helin2022non}
\begin{barticle}[author]
\bauthor{\bsnm{Helin},~\bfnm{Tapio}\binits{T.}} \AND \bauthor{\bsnm{Kretschmann},~\bfnm{Remo}\binits{R.}}
(\byear{2022}).
\btitle{Non-asymptotic error estimates for the Laplace approximation in Bayesian inverse problems}.
\bjournal{Numerische Mathematik}
\bvolume{150}
\bpages{521--549}.
\end{barticle}
\endbibitem

\bibitem{hormann2004automatic}
\begin{bbook}[author]
\bauthor{\bsnm{H{\"o}rmann},~\bfnm{Wolfgang}\binits{W.}}, \bauthor{\bsnm{Leydold},~\bfnm{Josef}\binits{J.}} \AND \bauthor{\bsnm{Derflinger},~\bfnm{Gerhard}\binits{G.}}
(\byear{2004}).
\btitle{Automatic nonuniform random variate generation}.
\bpublisher{Springer}.
\end{bbook}
\endbibitem

\bibitem{huggins2018practical}
\begin{barticle}[author]
\bauthor{\bsnm{Huggins},~\bfnm{Jonathan~H}\binits{J.~H.}}, \bauthor{\bsnm{Campbell},~\bfnm{Trevor}\binits{T.}}, \bauthor{\bsnm{Kasprzak},~\bfnm{Miko{\'L}}\binits{M.}}, \bauthor{\bsnm{Broderick},~\bfnm{Tamara}\binits{T.}} \betal{et~al.}
(\byear{2018}).
\btitle{Practical bounds on the error of Bayesian posterior approximations: A nonasymptotic approach}.
\bjournal{arXiv preprint arXiv:1809.09505}.
\end{barticle}
\endbibitem

\bibitem{jaakkola1997variational}
\begin{binproceedings}[author]
\bauthor{\bsnm{Jaakkola},~\bfnm{Tommi~S}\binits{T.~S.}} \AND \bauthor{\bsnm{Jordan},~\bfnm{Michael~I}\binits{M.~I.}}
(\byear{1997}).
\btitle{A variational approach to Bayesian logistic regression models and their extensions}.
In \bbooktitle{Sixth International Workshop on Artificial Intelligence and Statistics}
\bpages{283--294}.
\bpublisher{PMLR}.
\end{binproceedings}
\endbibitem

\bibitem{kasprzak2025good}
\begin{barticle}[author]
\bauthor{\bsnm{Kasprzak},~\bfnm{Mikolaj~J}\binits{M.~J.}}, \bauthor{\bsnm{Giordano},~\bfnm{Ryan}\binits{R.}} \AND \bauthor{\bsnm{Broderick},~\bfnm{Tamara}\binits{T.}}
(\byear{2025}).
\btitle{How good is your Laplace approximation of the Bayesian posterior? Finite-sample computable error bounds for a variety of useful divergences}.
\bjournal{Journal of Machine Learning Research}
\bvolume{26}
\bpages{1--81}.
\end{barticle}
\endbibitem

\bibitem{katsevich2023laplace}
\begin{barticle}[author]
\bauthor{\bsnm{Katsevich},~\bfnm{Anya}\binits{A.}}
(\byear{2023}).
\btitle{The Laplace approximation accuracy in high dimensions: a refined analysis and new skew adjustment}.
\bjournal{arXiv preprint arXiv:2306.07262}.
\end{barticle}
\endbibitem

\bibitem{katsevich2025improved}
\begin{barticle}[author]
\bauthor{\bsnm{Katsevich},~\bfnm{Anya}\binits{A.}}
(\byear{2025}).
\btitle{Improved dimension dependence in the Bernstein--von Mises theorem via a new Laplace approximation bound}.
\bjournal{Information and Inference: A Journal of the IMA}
\bvolume{14}
\bpages{iaaf020}.
\end{barticle}
\endbibitem

\bibitem{katsevich2026high}
\begin{barticle}[author]
\bauthor{\bsnm{Katsevich},~\bfnm{Alexander}\binits{A.}} \AND \bauthor{\bsnm{Katsevich},~\bfnm{Anya}\binits{A.}}
(\byear{2026}).
\btitle{High-dimensional Laplace asymptotics up to the concentration threshold}.
\bjournal{arXiv preprint arXiv:2602.23151}.
\end{barticle}
\endbibitem

\bibitem{katsevich2025unified}
\begin{barticle}[author]
\bauthor{\bsnm{Katsevich},~\bfnm{Anya}\binits{A.}} \AND \bauthor{\bsnm{Spokoiny},~\bfnm{Vladimir}\binits{V.}}
(\byear{2025}).
\btitle{A unified theory of the high-dimensional Laplace approximation with application to Bayesian inverse problems}.
\bjournal{arXiv preprint arXiv:2509.07952}.
\end{barticle}
\endbibitem

\bibitem{kent2013new}
\begin{barticle}[author]
\bauthor{\bsnm{Kent},~\bfnm{John~T}\binits{J.~T.}}, \bauthor{\bsnm{Ganeiber},~\bfnm{Asaad~M}\binits{A.~M.}} \AND \bauthor{\bsnm{Mardia},~\bfnm{Kanti~V}\binits{K.~V.}}
(\byear{2013}).
\btitle{A new method to simulate the Bingham and related distributions in directional data analysis with applications}.
\bjournal{arXiv preprint arXiv:1310.8110}.
\end{barticle}
\endbibitem

\bibitem{kleijn2012bernstein}
\begin{barticle}[author]
\bauthor{\bsnm{Kleijn},~\bfnm{Bas J.~K.}\binits{B.~J.~K.}} \AND \bauthor{\bparticle{van~der} \bsnm{Vaart},~\bfnm{Aad~W.}\binits{A.~W.}}
(\byear{2012}).
\btitle{The Bernstein-von-Mises theorem under misspecification}.
\bjournal{Electronic Journal of Statistics}
\bvolume{6}
\bpages{354--381}.
\bdoi{10.1214/12-EJS675}
\end{barticle}
\endbibitem

\bibitem{kolesnikov2016riemannian}
\begin{barticle}[author]
\bauthor{\bsnm{Kolesnikov},~\bfnm{Alexander~V}\binits{A.~V.}} \AND \bauthor{\bsnm{Milman},~\bfnm{Emanuel}\binits{E.}}
(\byear{2016}).
\btitle{Riemannian metrics on convex sets with applications to Poincar{\'e} and log-Sobolev inequalities}.
\bjournal{Calculus of Variations and Partial Differential Equations}
\bvolume{55}
\bpages{77}.
\end{barticle}
\endbibitem

\bibitem{kong1992note}
\begin{barticle}[author]
\bauthor{\bsnm{Kong},~\bfnm{Augustine}\binits{A.}}
(\byear{1992}).
\btitle{A note on importance sampling using standardized weights}.
\bjournal{University of Chicago, Dept. of Statistics, Tech. Rep}
\bvolume{348}
\bpages{14}.
\end{barticle}
\endbibitem

\bibitem{kong1994sequential}
\begin{barticle}[author]
\bauthor{\bsnm{Kong},~\bfnm{Augustine}\binits{A.}}, \bauthor{\bsnm{Liu},~\bfnm{Jun~S}\binits{J.~S.}} \AND \bauthor{\bsnm{Wong},~\bfnm{Wing~Hung}\binits{W.~H.}}
(\byear{1994}).
\btitle{Sequential imputations and Bayesian missing data problems}.
\bjournal{Journal of the American Statistical Association}
\bvolume{89}
\bpages{278--288}.
\end{barticle}
\endbibitem

\bibitem{kristiadi2020being}
\begin{binproceedings}[author]
\bauthor{\bsnm{Kristiadi},~\bfnm{Agustinus}\binits{A.}}, \bauthor{\bsnm{Hein},~\bfnm{Matthias}\binits{M.}} \AND \bauthor{\bsnm{Hennig},~\bfnm{Philipp}\binits{P.}}
(\byear{2020}).
\btitle{Being bayesian, even just a bit, fixes overconfidence in relu networks}.
In \bbooktitle{International Conference on Machine Learning}
\bpages{5436--5446}.
\bpublisher{PMLR}.
\end{binproceedings}
\endbibitem

\bibitem{lidley1980approximate}
\begin{barticle}[author]
\bauthor{\bsnm{Lindley},~\bfnm{D.~V.}\binits{D.~V.}}
(\byear{1980}).
\btitle{Approximate Bayesian methods}.
\bjournal{Trabajos de Estadistica Y de Investigacion Operativa}
\bvolume{31}
\bpages{223--245}.
\bdoi{10.1007/BF02888353}
\end{barticle}
\endbibitem

\bibitem{mackay1992practical}
\begin{barticle}[author]
\bauthor{\bsnm{MacKay},~\bfnm{David~JC}\binits{D.~J.}}
(\byear{1992}).
\btitle{A practical Bayesian framework for backpropagation networks}.
\bjournal{Neural computation}
\bvolume{4}
\bpages{448--472}.
\end{barticle}
\endbibitem

\bibitem{massart2007concentration}
\begin{bbook}[author]
\bauthor{\bsnm{Massart},~\bfnm{Pascal}\binits{P.}}
(\byear{2007}).
\btitle{Concentration inequalities and model selection: Ecole d'Et{\'e} de Probabilit{\'e}s de Saint-Flour XXXIII-2003}.
\bpublisher{Springer}.
\end{bbook}
\endbibitem

\bibitem{minka2001expectation}
\begin{binproceedings}[author]
\bauthor{\bsnm{Minka},~\bfnm{Tp}\binits{T.}}
(\byear{2001}).
\btitle{Expectation propagation for approximate Bayesian inference}.
In \bbooktitle{Uncertainty in Artificial Intelligence}
\bvolume{17}
\bpages{362--369}.
\end{binproceedings}
\endbibitem

\bibitem{pereyra2016proximal}
\begin{barticle}[author]
\bauthor{\bsnm{Pereyra},~\bfnm{Marcelo}\binits{M.}}
(\byear{2016}).
\btitle{{Proximal Markov Chain Monte Carlo algorithms}}.
\bjournal{Statistics and Computing}
\bvolume{26}
\bpages{745--760}.
\end{barticle}
\endbibitem

\bibitem{peyre2019computational}
\begin{bbook}[author]
\bauthor{\bsnm{Peyr{\'e}},~\bfnm{Gabriel}\binits{G.}} \AND \bauthor{\bsnm{Cuturi},~\bfnm{Marco}\binits{M.}}
(\byear{2019}).
\btitle{Computational optimal transport: With applications to data science}.
\bpublisher{Now Foundations and Trends}.
\end{bbook}
\endbibitem

\bibitem{pozza2026skew}
\begin{barticle}[author]
\bauthor{\bsnm{Pozza},~\bfnm{Francesco}\binits{F.}}, \bauthor{\bsnm{Durante},~\bfnm{Daniele}\binits{D.}} \AND \bauthor{\bsnm{Szabo},~\bfnm{Botond}\binits{B.}}
(\byear{2026}).
\btitle{Skew-symmetric approximations of posterior distributions}.
\bjournal{Journal of the Royal Statistical Society Series B: Statistical Methodology}
\bvolume{88}
\bpages{1181–1209}.
\end{barticle}
\endbibitem

\bibitem{ray2013bayesian}
\begin{barticle}[author]
\bauthor{\bsnm{Ray},~\bfnm{Kolyan}\binits{K.}}
(\byear{2013}).
\btitle{Bayesian inverse problems with non-conjugate priors}.
\bjournal{Electronic Journal of Statistics}
\bvolume{7}
\bpages{2516--2549}.
\bdoi{10.1214/13-EJS851}
\end{barticle}
\endbibitem

\bibitem{robert2007bayesian}
\begin{bbook}[author]
\bauthor{\bsnm{Robert},~\bfnm{Christian~P}\binits{C.~P.}}
(\byear{2007}).
\btitle{The Bayesian choice: from decision-theoretic foundations to computational implementation}.
\bpublisher{Springer}.
\end{bbook}
\endbibitem

\bibitem{robert2004monte}
\begin{bbook}[author]
\bauthor{\bsnm{Robert},~\bfnm{Christian~P}\binits{C.~P.}}, \bauthor{\bsnm{Casella},~\bfnm{George}\binits{G.}} \AND \bauthor{\bsnm{Casella},~\bfnm{George}\binits{G.}}
(\byear{2004}).
\btitle{Monte Carlo statistical methods}
\bvolume{2}.
\bpublisher{Springer}.
\end{bbook}
\endbibitem

\bibitem{rossell2021approximate}
\begin{barticle}[author]
\bauthor{\bsnm{Rossell},~\bfnm{David}\binits{D.}}, \bauthor{\bsnm{Abril},~\bfnm{Oriol}\binits{O.}} \AND \bauthor{\bsnm{Bhattacharya},~\bfnm{Anirban}\binits{A.}}
(\byear{2021}).
\btitle{Approximate Laplace approximations for scalable model selection}.
\bjournal{Journal of the Royal Statistical Society Series B: Statistical Methodology}
\bvolume{83}
\bpages{853--879}.
\end{barticle}
\endbibitem

\bibitem{schillings2019convergence}
\begin{barticle}[author]
\bauthor{\bsnm{Schillings},~\bfnm{Claudia}\binits{C.}}, \bauthor{\bsnm{Sprungk},~\bfnm{Bj{\"o}rn}\binits{B.}} \AND \bauthor{\bsnm{Wacker},~\bfnm{Philipp}\binits{P.}}
(\byear{2019}).
\btitle{On the convergence of the Laplace approximation and noise-level-robustness of Laplace-based Monte Carlo methods for Bayesian inverse problems}.
\bjournal{arXiv preprint arXiv:1901.03958}.
\end{barticle}
\endbibitem

\bibitem{spokoiny2023dimension}
\begin{barticle}[author]
\bauthor{\bsnm{Spokoiny},~\bfnm{Vladimir}\binits{V.}}
(\byear{2023}).
\btitle{Dimension free nonasymptotic bounds on the accuracy of high-dimensional Laplace approximation}.
\bjournal{SIAM/ASA Journal on Uncertainty Quantification}
\bvolume{11}
\bpages{1044--1068}.
\end{barticle}
\endbibitem

\bibitem{tao2023topics}
\begin{bbook}[author]
\bauthor{\bsnm{Tao},~\bfnm{Terence}\binits{T.}}
(\byear{2023}).
\btitle{Topics in random matrix theory}
\bvolume{132}.
\bpublisher{American Mathematical Society}.
\end{bbook}
\endbibitem

\bibitem{tierney1986accurate}
\begin{barticle}[author]
\bauthor{\bsnm{Tierney},~\bfnm{Luke}\binits{L.}} \AND \bauthor{\bsnm{Kadane},~\bfnm{Joseph~B}\binits{J.~B.}}
(\byear{1986}).
\btitle{Accurate approximations for posterior moments and marginal densities}.
\bjournal{Journal of the American Statistical Association}
\bvolume{81}
\bpages{82--86}.
\end{barticle}
\endbibitem

\bibitem{villani2009optimal}
\begin{bbook}[author]
\bauthor{\bsnm{Villani},~\bfnm{C{\'e}dric}\binits{C.}} \betal{et~al.}
(\byear{2009}).
\btitle{Optimal transport: old and new}
\bvolume{338}.
\bpublisher{Springer}.
\end{bbook}
\endbibitem

\bibitem{wang2004skew}
\begin{barticle}[author]
\bauthor{\bsnm{Wang},~\bfnm{Jiuzhou}\binits{J.}}, \bauthor{\bsnm{Boyer},~\bfnm{Joseph}\binits{J.}} \AND \bauthor{\bsnm{Genton},~\bfnm{Marc~G}\binits{M.~G.}}
(\byear{2004}).
\btitle{A skew-symmetric representation of multivariate distributions}.
\bjournal{Statistica Sinica}
\bpages{1259--1270}.
\end{barticle}
\endbibitem

\bibitem{zhang2012best}
\begin{barticle}[author]
\bauthor{\bsnm{Zhang},~\bfnm{Xinzhen}\binits{X.}}, \bauthor{\bsnm{Ling},~\bfnm{Chen}\binits{C.}} \AND \bauthor{\bsnm{Qi},~\bfnm{Liqun}\binits{L.}}
(\byear{2012}).
\btitle{The best rank-1 approximation of a symmetric tensor and related spherical optimization problems}.
\bjournal{SIAM Journal on Matrix Analysis and Applications}
\bvolume{33}
\bpages{806--821}.
\end{barticle}
\endbibitem

\end{thebibliography}


\end{document}